\documentclass[11pt,reqno]{amsart}
\usepackage[letterpaper,left=1.14in,right=1.14in,top=1.07in,bottom=1.12in,headheight=14pt]{geometry}
\usepackage{amssymb}
\IfFileExists{lmodern.sty}{%
  \usepackage[T1]{fontenc}
  \usepackage{lmodern}
}{}
\IfFileExists{microtype.sty}{\usepackage{microtype}}{}
\usepackage[unicode,hidelinks,bookmarksnumbered=true,pdfdisplaydoctitle=true,
 pdftitle={Relative hyperbolicity of one-relator groups and their Baumslag-Solitar subgroups}]{hyperref}
 \author{Olga Kharlampovich \and Alexei Miasnikov}

\newtheorem{thm}{Theorem}[section]
\newtheorem{lemma}[thm]{Lemma}
\newtheorem{cor}[thm]{Corollary}
\newtheorem{prop}[thm]{Proposition}
\newtheorem{major}{Theorem}

\numberwithin{equation}{section}
\newcommand{\ORZ}{\mathbb Z}
\newcommand{\ORN}{\mathbb N}
\newcommand{\ORD}{\mathcal D}
\newcommand{\ORrk}{\operatorname{rk}}
\newcommand{\ORrr}{\overline{\operatorname{rk}}}
\newcommand{\ORel}{\mathrm{el}}
\newcommand{\ORComm}{\operatorname{Comm}}
\newcommand{\ORStab}{\operatorname{Stab}}
\newcommand{\ORM}{\mathcal M}
\newcommand{\ORBS}{\operatorname{BS}}
\newcommand{\ORPP}{\mathcal P}
\newcommand{\ORG}{\Gamma_{\infty}}
\newcommand{\ORHull}{\operatorname{Hull}}
\newcommand{\ORax}{\operatorname{Ax}}
\newcommand{\ORT}{\mathcal T}
\newcommand{\ORX}{\mathcal X}
\newcommand{\ORA}{\mathcal A}
\newcommand{\ORlen}{\mathcal N}
\newcommand{\ORbd}{\partial^2}
\newcommand{\ORCC}{\mathcal C}
\newcommand{\ORB}{\mathcal B}
\newcommand{\ORR}{\mathbb R}
\newcommand{\ORQQ}{\mathcal Q}
\title[Relative hyperbolicity of one-relator groups]{Relative hyperbolicity of one-relator groups\\
and their Baumslag--Solitar subgroups}
\date{}
\makeatletter
\@ifundefined{subjclassname@2020}{%
  \@namedef{subjclassname@2020}{\textup{2020} Mathematics Subject Classification}%
}{}
\makeatother
\begin{document}
\begin{abstract}
Let $G$ be a finitely generated torsion-free one-relator group.
We prove that $G$ is hyperbolic relative to the least malnormal
family of subgroups carrying all its Baumslag--Solitar subgroups,
including the free abelian subgroups of rank two. This family
has finitely many conjugacy classes and its members are finitely
generated. It is the universal relatively hyperbolic structure on
$G$. Every Magnus subgroup is relatively quasiconvex for every
relatively hyperbolic structure on $G$. In particular every
finitely generated torsion-free CSA one-relator group is toral
relatively hyperbolic and its Magnus subgroups are undistorted.
We obtain Gersten's conjecture as a corollary and prove the
relative hyperbolicity conjecture of Louder and Wilton for
relators of primitivity rank two.
\end{abstract}
\maketitle

\section{Introduction}\label{I:intro}
Which subgroups of a one-relator group have to be taken as
peripheral subgroups to make the group relatively hyperbolic?
The first restriction on the answer comes from the groups
\[
 \ORBS(m,n)=\langle b,s\mid sb^ms^{-1}=b^n\rangle,\qquad
 m,n\in\ORZ,\quad mn\ne0.
\]
Throughout the paper a Baumslag--Solitar subgroup is a subgroup
isomorphic to some $\ORBS(m,n)$. In particular we include
$\ORBS(1,1)=\ORZ^2$.

Let $G$ be a group. A subgroup $D$ of $G$ is \emph{malnormal}
if $D\cap gDg^{-1}=1$ for every $g\in G\setminus D$.
A conjugation-invariant family of nontrivial subgroups is
\emph{malnormal} if its members are malnormal and distinct
members intersect trivially. We say that a family carries a
subgroup if one of its members contains the subgroup, and that it
carries another family if it carries each of its members.

Denote by $\ORM(G)$ the least malnormal family carrying all
Baumslag--Solitar subgroups of $G$. Thus every malnormal family
carrying these subgroups carries $\ORM(G)$. We give an explicit
construction in Section~\ref{E:forced}. If $G$ contains no such
subgroup, $\ORM(G)$ is empty.

We use the fine graph definition of relative hyperbolicity
\cite{Bow,MPW}. A graph is \emph{fine} if each edge belongs to
only finitely many simple circuits of each given length. A group
is \emph{hyperbolic relative to} a conjugation-invariant family
$\ORPP$ of infinite subgroups if it acts without inversions on a
connected fine hyperbolic graph with finite edge stabilizers and
finitely many edge orbits, and the infinite vertex stabilizers
are precisely the members of $\ORPP$. We specify such a structure
by a finite set of representatives up to conjugation. We allow
$\{G\}$ when $G$ is infinite. The empty family gives ordinary
hyperbolicity. A relatively hyperbolic structure carried by every
other one is called \emph{universal} \cite[Definition 4.1]{MOY}.

\begin{major}\label{I:ma}
Let $G$ be a finitely generated torsion-free one-relator group.
Then $\ORM(G)$ has finitely many conjugacy classes, every member
of $\ORM(G)$ is finitely generated, and $G$ is hyperbolic relative
to $\ORM(G)$. This is the universal relatively hyperbolic structure
on $G$.
\end{major}

For an infinite $G$ the existence of a relatively hyperbolic
structure with all peripheral subgroups proper is therefore
equivalent to $G\notin\ORM(G)$. The case $\ORM(G)=\{G\}$ occurs,
for instance, for every Baumslag--Solitar group. At the other
extreme, taking $\ORM(G)=\varnothing$ gives Gersten's conjecture.
We shall also see that a member $D$ of $\ORM(G)$ has no relatively
hyperbolic structure other than $\{D\}$.

\subsection{Magnus subgroups}
For a one-relator presentation $G=\langle X\mid w=1\rangle$ with
$w$ cyclically reduced, a \emph{Magnus subgroup} is generated by
a subset of $X$ omitting a letter occurring in $w$ up to inversion.
It is free on this subset by the Freiheitssatz. We allow all
one-relator presentations. For a free group we also allow free
factors.

Let $G$ be finitely generated and hyperbolic relative to $\ORPP$.
The relative Cayley graph is obtained by adjoining to a finite
generating set the nonidentity elements of the peripheral
representatives, using disjoint alphabets. A subgroup is
\emph{relatively quasiconvex} if each vertex of a relative
geodesic with endpoints in the subgroup lies within bounded
ordinary word distance of it, uniformly over the endpoints.
A finitely generated subgroup is \emph{undistorted} if its
inclusion is a quasi-isometric embedding for ordinary word metrics.

\begin{major}\label{I:mb}
Every Magnus subgroup of a finitely generated torsion-free
one-relator group $G$ is relatively quasiconvex for every
relatively hyperbolic structure on $G$.
\end{major}

For the empty structure this is Linton's quasiconvexity theorem
for hyperbolic one-relator groups in the torsion-free case
\cite[Theorem 4.7]{LinHyp}. Ordinary undistortion would
be false in general. For example, in $\ORBS(1,2)$ the element
$b^{2^j}$ has length at most $2j+1$ in the given generators
and length $2^j$ in the Magnus subgroup $\langle b\rangle$.

Recall that a group is \emph{CSA} if its maximal abelian subgroups
are malnormal. A finitely generated torsion-free group is
\emph{toral relatively hyperbolic} if it is hyperbolic relative
to finitely many finitely generated abelian subgroups, up to
conjugacy. The following consequence answers the question
discussed in \cite[Section 11.4]{KM}.

\begin{major}\label{I:mc}
Every finitely generated torsion-free CSA one-relator group is
toral relatively hyperbolic. Moreover, every Magnus subgroup is
undistorted and relatively quasiconvex.
\end{major}

For these groups $\ORM(G)$ consists precisely of the maximal
noncyclic abelian subgroups. We use this structure in
Theorem~\ref{I:mc}.

\subsection{Relation to earlier work}
Gersten's conjecture asserts that a finitely generated one-relator
group containing no Baumslag--Solitar subgroup is hyperbolic.
The preprint \cite[Theorem 1.1]{OAI} gives a proof. Theorem~\ref{I:ma}
applies also when such subgroups occur, with no restriction on the
integers $m,n$ or on how the subgroups intersect. Its proof gives
another proof of Gersten's conjecture, using Newman's spelling
theorem in the torsion case. We do not use the hyperbolicity
conclusion of \cite{OAI}. We use the construction of a cyclic
cover with prescribed character and adapt the stationary current
argument of \cite[Sections 3--5 and 8]{OAI}.

Two features of the relative problem require different arguments.
An automorphism obtained by returning along a line in the
Bass--Serre tree can have periodic conjugacy classes. We prove
the requisite expansion using a linear relative isoperimetric
inequality in the mapping torus of a power of this automorphism.
Also, the intersections of the peripheral subgroups with an
associated subgroup can have infinitely many conjugacy classes
in that subgroup. We give an example in Section~\ref{R:rays}.
It forces us to distinguish the relative metric on an edge group
from the two metrics induced by the adjacent vertex groups.

\subsection{The proof}
We argue by induction on a Magnus hierarchy
\cite[Theorem 4.13 and Remark 4.14]{OL}, stopping at a free group.
At each step $G$ is an HNN extension with base $H$ and associated
Magnus subgroups $A,B$. By induction $H$ is hyperbolic relative
to $\ORM(H)$. We have to describe $D\cap H$ and $D\cap A$ for
$D\in\ORM(G)$. Here $D\cap H$ may properly contain a member of $\ORM(H)$.

Let $w$ be the relator of $H$ in a free group $F$. Its
\emph{primitivity rank} $\pi(w)$ is the least rank of a subgroup
of $F$ containing $w$ in which $w$ belongs to no basis. If there
is no such subgroup, put $\pi(w)=\infty$. If $\pi(w)>2$, then $H$ is
hyperbolic \cite{LW,OL}. For $\pi(w)=2$ Louder and
Wilton associate with $w$ a two-generator one-relator subgroup
$P$ of $H$. In Part I we prove their conjecture
\cite[Conjecture 1.12]{LW} that $H$ is hyperbolic relative to $P$.
Each Magnus subgroup is relatively quasiconvex for this structure
and meets every conjugate of $P$ in a cyclic or trivial subgroup
(Theorem~\ref{G:geo-main}). Corollary~\ref{G:reduction} describes
$\ORM(H)$ in terms of $\ORM(P)$.

In Part II we prove a bound on the ranks of the edge intersections.
Writing $\ORrr U=\max\{\ORrk U-1,0\}$ for reduced rank of a free group,
we obtain
\[
           \sum_{[E]_A}\ORrr E\le\ORrr A ,
     \qquad E=D\cap A,\quad D\in\ORM(G),
\]
where the sum is over distinct $A$-conjugacy classes.
The proof uses first homology with coefficients in a division
ring. We show that the injectivity assertion underlying this
bound passes to successive bases. Induction in the opposite
direction gives finite generation of the vertex intersections.
A change of peripheral structure then gives relative quasiconvexity
of $D\cap H$ and of $A,B$ with respect to $\ORM(H)$
(Theorems~\ref{H:main}, \ref{H:fg:main} and \ref{H:g:main}).

In Part III we consider the subtree $T_D$ consisting of the
vertices and edges with nontrivial stabilizer in $D$. We prove
that $D\backslash T_D$ consists of a finite graph carrying $D$
and finitely many rays. The rank bound above gives no information
on cyclic edge groups. In particular, the entire quotient can be a
circuit with infinite cyclic vertex and edge groups. A separate
argument with inverse limits of finite graphs counts the conjugacy
classes in this case (Corollary~\ref{U:cor:F}).

In Part IV we retain a finite subgraph carrying $D$ in each
quotient. Let $\tau$ denote stable length in $A$ relative to
the retained edge groups. If a nonidentity element fixes a
segment of $n$ edges and has successive edge coordinates
$c_1,\ldots,c_n\in A$, Theorem~\ref{A:area} gives
\[
           \sum_{i=1}^n\tau(c_i)
             \le C\bigl(\tau(c_1)+\tau(c_n)\bigr)
\]
with $C$ independent of the segment and the element.
In Part V we pass from cyclic annuli to arbitrary thin hallways,
derive a linear isoperimetric inequality and prove fineness after
collapsing the peripheral subtrees. The resulting combination
theorem (Theorem~\ref{C:main}) completes the induction in
Section~\ref{F:last}.

\clearpage
\begingroup
\fontsize{9.5}{10.6}\selectfont
\tableofcontents
\endgroup
\clearpage

\section{Peripheral subgroups and malnormality}\label{E:forced}
We first describe the family $\ORM(G)$ for an arbitrary group $G$.
Fix a Baumslag--Solitar subgroup $S$ of $G$. Consider all
malnormal families carrying every Baumslag--Solitar subgroup of
$G$, including the family $\{G\}$. In each family there is a
unique member containing $S$. Let $M_G(S)$ be the intersection
of these members over all such families. Intersections of malnormal subgroups are malnormal.
If $M_G(S)$ and $M_G(S')$ meet nontrivially, the two members
used in any one family agree. Hence $M_G(S)=M_G(S')$.
Conjugating gives $M_G(gSg^{-1})=gM_G(S)g^{-1}$. Therefore
\[
             \ORM(G)=\{M_G(S)\mid S\le G
                    \text{ is a Baumslag--Solitar subgroup}\}.
\]
In particular $\ORM(G)$ is invariant under automorphisms of $G$.
Every member is noncyclic. When there is no such $S$, the family
is empty.

The necessity of the family in Theorem~\ref{I:ma} holds for a
larger class of groups.

\begin{lemma}\label{E:necessary}
Let $G$ be torsion-free and hyperbolic relative to $\ORPP$. Then
$\ORPP$ carries $\ORM(G)$.
\end{lemma}
\begin{proof}
The family $\ORPP$ is malnormal by \cite[Theorem 1.4]{Osin}. Let
$S=\langle b,s\rangle$ be a copy of $\ORBS(m,n)$ in $G$, with
the generators as in the introduction. Every element of $S$
commensurates $\langle b\rangle$, that is, conjugates some
nonzero power of $b$ to a nonzero power of $b$.

An element of infinite order is \emph{parabolic} if it belongs
to a member of $\ORPP$ and \emph{loxodromic} otherwise. Suppose
that $b$ is loxodromic.
Every nonzero power of $b$ is loxodromic and belongs to the
same unique maximal virtually cyclic subgroup $E(b)$ of $G$
\cite[Definition 4.2 and Theorem 4.3]{OE}. Thus an element
commensurating $\langle b\rangle$ normalizes $E(b)$. Since
$G$ is torsion-free, $E(b)$ is infinite cyclic. Its normalizer
conjugates $b$ to $b^{\pm1}$ and hence lies in $E(b)$ by the
same theorem. This would make $S$ cyclic. Consequently $b$ lies
in some $Q\in\ORPP$, and malnormality gives $S\le Q$.
The definition of $\ORM(G)$ proves the assertion.
\end{proof}

\begin{prop}\label{E:irreducible}
For any group $G$ and any $D\in\ORM(G)$ we have $\ORM(D)=\{D\}$.
If $G$ is torsion-free, $D$ admits no proper relatively hyperbolic
structure.
\end{prop}
\begin{proof}
In $\ORM(G)$ replace $D$ and all its conjugates by $\ORM(D)$ and
the corresponding conjugates of this family. The replacement is
well defined since $N_G(D)=D$. A nontrivial intersection of two
new members identifies their containing conjugates of $D$, and
then identifies the members inside that conjugate. The same
argument applied to an element conjugating a new member to meet
itself proves malnormality. The new family still carries every
Baumslag--Solitar subgroup of $G$. Minimality implies that one
of its members contains $D$. This member must lie in $D$ and
therefore equals $D$. Now apply Lemma~\ref{E:necessary} inside $D$.
\end{proof}

\subsection{Why the free abelian groups of rank two are needed}
For a subgroup $U$ of $G$ its \emph{commensurator} $\ORComm_G(U)$
consists of all $g\in G$ such that $U\cap gUg^{-1}$ has finite
index in both $U$ and $gUg^{-1}$. We give an example in which
even the maximal commensurators of nonabelian Baumslag--Solitar
subgroups miss one of the peripheral subgroups.

\begin{prop}\label{E:cusps}
There is a torsion-free two-generator one-relator group $G$ in
which the least malnormal family carrying the nonabelian
Baumslag--Solitar subgroups consists of the conjugates of a
single proper subgroup $P\cong\ORBS(2,2)$. The group $G$ is not
hyperbolic relative to $P$. The family $\ORM(G)$ has exactly two
conjugacy classes, represented by $P$ and a copy of $\ORZ^2$.
\end{prop}
\begin{proof}
Let $H$ be the group of the Whitehead link. Put
\[
 w(x,y)=yxy^{-1}x^{-1}y^{-1}xy .
\]
By the two-bridge presentation
in \cite[p.~1241]{NT},
\[
       H=\langle x,y\mid [x,w(x,y)]=1\rangle,
\]
where $x,y$ are meridians of the two components. The complement
is a complete finite-volume hyperbolic three-manifold with two
cusps \cite{Agol}. Thus $H$ is torsion-free and hyperbolic
relative to the two cusp groups $A,B\cong\ORZ^2$.
Choose $A$ to contain $x$. A meridian is primitive in the
fundamental group of the boundary torus, so $A=\langle x,z\rangle$
for a suitable $z\in A$.

Fix an integer $k\ge2$ and adjoin a $k$th root of $x$. We obtain
\[
 \begin{aligned}
 G&=H*_{\langle x\rangle=\langle r^k\rangle}\langle r\rangle
    =\langle r,y\mid [r^k,w(r^k,y)]=1\rangle,\\
 P&=A*_{\langle x\rangle=\langle r^k\rangle}\langle r\rangle
    =\langle r,z\mid [r^k,z]=1\rangle\cong\ORBS(k,k).
 \end{aligned}
\]
Both amalgams are torsion-free by the normal form theorem, and
$G=H*_A P$. In particular $P\cap H=A$, so $P<G$.

By the combination theorem of Bigdely and Wise
\cite[Theorem 1.4]{BW}, $G$ is hyperbolic relative to $P,B$.
Indeed, use the peripheral structures $\{A,B\}$ on $H$ and
$\{P\}$ on $P$. In the Bass--Serre tree the edges incident to a
$P$-vertex all have their groups in that copy of $P$. At the other
end of each edge there is precisely one incident edge for the
specified conjugate of $A$, since $N_H(A)=A$. Thus the corresponding
parabolic tree is a star with stabilizer $P$, up to conjugacy.
The vertices corresponding to $B$ are isolated in the parabolic
forest. This gives exactly the two asserted classes.

Every nonabelian Baumslag--Solitar subgroup is therefore conjugate
into $P$. In fact the intersection of all malnormal subgroups containing any given nontrivial subgroup of $P$ is $P$. If $1\ne u\in P$ and $M\le G$ is malnormal
with $u\in M$, then $C_G(u)\le M$. Hence $r^k\in M$ and
$P\le C_G(r^k)\le M$. Conversely $P$ is malnormal.
Since $P$ itself is a nonabelian Baumslag--Solitar subgroup, the least malnormal family carrying the nonabelian Baumslag--Solitar subgroups consists precisely of its conjugates.
But $B$ meets every conjugate of $P$ trivially. Relative
hyperbolicity with respect to $P$ alone would put $B$ in such a
conjugate, a contradiction. Finally, both $P$ and $B$ are Baumslag--Solitar subgroups. By Lemma~\ref{E:necessary} and minimality, their conjugates constitute $\ORM(G)$. Take $k=2$.
\end{proof}

If $U\le P$ is a nonabelian Baumslag--Solitar
subgroup, then $\operatorname{Comm}_G(U)\le P$ by malnormality of
$P$, and $\operatorname{Comm}_G(P)=P$. Thus even the maximal
commensurators give just the conjugates of $P$. The second cusp
still prevents relative hyperbolicity with respect to them.

\clearpage
\part{The peripheral subgroup of Louder and Wilton}\label{part:w}

\section{The subgroup associated with a relator of primitivity rank two}
\label{G:sec:w-subgroup}
We first describe the peripheral subgroup that will be used at
an intermediate stage of the induction. It depends on the relator.
We prove its malnormality and then establish the relative
hyperbolicity conjectured by Louder and Wilton. For the induction
we also need relative quasiconvexity of the Magnus subgroups.

For a graph $Y$ denote by $V(Y)$ and $E(Y)$ its vertices and edges.
A graph immersion is a graph map injective on the oriented edges
issuing from each vertex. Unless specified otherwise, edges have
length one.

Let $\Sigma$ be a finite connected graph, $S$ a circle with a marked
vertex $s$, and $\lambda\colon S\to\Sigma$ an immersion. Put
\[
 F=\pi_1(\Sigma,\lambda(s)),\quad w=[\lambda],\quad
 X=\Sigma\cup_\lambda D^2,\quad
 G=\pi_1(X,\lambda(s))=F/\langle\!\langle w\rangle\!\rangle_F .
\]
Here $\langle\!\langle w\rangle\!\rangle_F$ is the normal closure of
$w$ in $F$. Denote by $\eta\colon F\to G$ the canonical epimorphism.

Recall that an element of a free group is \emph{primitive} if it
belongs to a basis of the group. The \emph{primitivity rank} $\pi(w)$
of $w$ is the least rank of a subgroup of $F$ in which $w$ is
contained and is not primitive. If no such subgroup exists, put
$\pi(w)=\infty$.

Suppose that $\pi(w)=2$. In particular, $w$ is not a proper power.
By \cite[Definition~6.1 and Proposition~6.19]{LW} there is a unique
subgroup $K$ of $F$ of rank two which contains $w$ as a nonprimitive
element and is maximal among subgroups with these properties.
This is the \emph{$w$-subgroup} of $F$. Indeed, $w$ cannot become
primitive in an overgroup of $K$, by the Kurosh subgroup theorem.
By \cite[Theorem~6.17]{LW} the homomorphism
\[
 K/\langle\!\langle w\rangle\!\rangle_K\longrightarrow G,\qquad
 k\langle\!\langle w\rangle\!\rangle_K\longmapsto\eta(k)
\]
is injective. Its image $P=\eta(K)$ is called the \emph{$w$-subgroup}
of $G$. Since $w$ is neither primitive in $K$ nor a proper power,
it does not lie in a proper free factor of $K$. By
\cite[Remark~6.6]{LW}, $P$ is at most one-ended. Its abelianization
has rank at least one, so $P$ is nonfree.

We shall use the following realization of $P$. Denote by
$\iota\colon \Lambda\to\Sigma$ the based immersion of the finite core graph
corresponding to $K$. Thus $\Lambda$ is the union of the reduced
closed paths at the base vertex in the covering of $\Sigma$
corresponding to $K$. The circuit $\lambda$ has a unique closed lift
$\lambda_K\colon S\to\Lambda$ by \cite[Lemma~6.3]{LW}. It traverses every
edge of $\Lambda$ at least twice by the proof of
\cite[Lemma~6.4]{LW}. The complex $Q=\Lambda\cup_{\lambda_K}D^2$
admits the natural immersion $j\colon Q\to X$ extending $\iota$.
We take $\lambda_K(s)$ as the base vertex of $Q$.
Here and in the following proof one may first remove all hanging
trees in $\Sigma$, since $\lambda$ is immersed. By an immersion
of these complexes we mean a map which is an immersion on graphs,
takes each open disc homeomorphically onto the open disc in the
target, and is injective on the corners over any one vertex.
A corner is an occurrence of the vertex on a disc boundary.

The malnormality of $K$ in $F$ is proved in \cite[Lemma~6.3]{LW}.
We prove the corresponding assertion in the quotient.

\begin{prop}\label{G:prop:w-malnormal}
If $\pi(w)=2$, then $P$ is malnormal in $G$.
\end{prop}

\begin{proof}
Suppose that $u,v\in P$, $g\in G$, and $u=gvg^{-1}\ne 1$.
We modify the proof of \cite[Theorem~6.17]{LW} by adjoining a loop
representing $g$ and imposing this conjugacy relation.

Choose $a,b\in K$ and $c\in F$ with
$\eta(a)=u$, $\eta(b)=v$, $\eta(c)=g$. Write
\[
 acb^{-1}c^{-1}=\prod_{i=1}^{n} c_i w^{\varepsilon_i}c_i^{-1},
 \qquad c_i\in F,\quad \varepsilon_i\in\{1,-1\}.
\]
Let $V=\langle K,c,c_iwc_i^{-1}\ (1\le i\le n)\rangle$ and let
$p\colon \Gamma\to\Sigma$ be the based immersion of its finite core graph.
In the covering corresponding to $V$, the circuit $\lambda$ lifts
to a closed path at the base vertex and at the endpoint of the lift
of each $c_i$ starting at the base vertex. All these circuits lie in
$\Gamma$, since they are cyclically reduced. The reduced paths from
the base vertex representing the $c_i$ lie there as well.

Attach a single disc along the lift at each of these distinct
vertices and denote the resulting complex by $Y$. We call the disc
attached at the base vertex the \emph{marked disc}. The natural map
$f\colon Y\to X$ extending $p$ is an immersion. Indeed, if two occurrences
of the same position on $S$ have the same image in $\Gamma$, lifting
the path back to $s$ gives the same initial vertex for both circuits.
The inclusion $K\le V$ induces a based immersion $i\colon Q\to Y$ with
$f i=j$.

The maps on fundamental groups will be denoted by
$i_*\colon\pi_1(Q)\to\pi_1(Y)$, $f_*\colon\pi_1(Y)\to G$ and
$j_*\colon\pi_1(Q)\to G$. The group $\pi_1(Y)$ is generated by the image of $K$ and the
element $t$ represented by $c$, since all the elements $c_iwc_i^{-1}$
are trivial in $\pi_1(Y)$. As $f_*i_*=j_*$ is injective, we identify
$i_*(\pi_1(Q))$ with $P$. Thus
\[
 \pi_1(Y)=\langle P,t\rangle,\qquad u=tvt^{-1}.
\]
All these maps use the indicated base vertices.

We claim that $\chi(Y)\ge 0$. The group $G$ is torsion-free by the
one-relator torsion theorem. Hence $\mathbb QG$ embeds in a
division ring $D$ by the strong Atiyah theorem
\cite[Corollary~1.3]{JZLA}. For a group $L$ and a homomorphism
$\rho\colon L\to G$, denote by $\operatorname{Der}_{\rho}(L,D)$ the right
$D$-vector space of all maps $d\colon L\to D$ satisfying
\[
 d(xy)=d(x)+\rho(x)d(y)\qquad(x,y\in L).
\]
If $L$ has a presentation with $r$ generators and $q$ defining
relations, then this space has dimension at least $r-q$.
Indeed, arbitrary values on the generators define a derivation
on the free group, and each relator gives one right $D$-linear
equation on these values.

For the inclusion $P\hookrightarrow G$ this dimension is at most
one. To see this, take a shortest nonempty reduced relation in two
generators of $P$. Its proper prefixes, including the empty prefix,
represent distinct elements of $P$. In the equation obtained from
the relation, a positive occurrence of a generator contributes the
prefix preceding it to its coefficient. A negative occurrence
contributes the negative of the prefix ending at this occurrence.
For a fixed generator these positions are distinct modulo the length
of the relation, since a shortest relation is cyclically reduced. Thus the
coefficient of any generator occurring in the relation is nonzero
in $\mathbb QG$ and hence in $D$.

The restriction map
\[
 \operatorname{Der}_{f_*}(\pi_1(Y),D)
 \longrightarrow \operatorname{Der}_{f_*|_P}(P,D),
 \qquad d\longmapsto d|_P
\]
is injective. Indeed, if $d|_P=0$, applying $d$ to $ut=tv$ gives
$(1-u)d(t)=0$. Hence $d(t)=0$, as required. Collapsing a maximal
tree in $\Gamma$ gives a presentation of $\pi_1(Y)$ with
$r=\ORrk(V)$ generators and as many relations $q$ as there are discs
in $Y$. It follows that
\[
 1-\chi(Y)=r-q\le
 \dim_D\operatorname{Der}_{f_*}(\pi_1(Y),D)\le 1 .
\]

Successively collapse each edge occurring just once among the
attaching paths together with its incident disc, and delete hanging
trees. The image of $Q$ survives these collapses, since every edge
in it is traversed at least twice by the boundary of the marked disc.
We obtain a connected subcomplex $Y_0$ of $Y$ with no free faces,
with core graph as its one-skeleton, and with
$\chi(Y_0)=\chi(Y)\ge 0$. The inclusion $Y_0\hookrightarrow Y$ is a based homotopy
equivalence. In particular the map $f|_{Y_0}\colon Y_0\to X$
is an immersion whose domain still contains the marked disc.

Since $\chi(Y_0)\ge 2-\pi(w)$, \cite[Lemma~6.10]{LW} gives two
possibilities. Either $Y_0$ has the homotopy type of a graph, or
$f|_{Y_0}$ factors through the complex of a $w$-subgroup. The first
case is impossible because $\pi_1(Y_0)$ contains the nonfree group
$P$. In the second case uniqueness of $K$ gives a map
$\psi\colon Y_0\to Q$ with $j\psi=f|_{Y_0}$. This map takes
the marked circuit to $\lambda_K$ by uniqueness of the lift of
$\lambda$. In particular, it preserves the base vertex. Hence
$f_*(\pi_1(Y))\le P$, so $g=f_*(t)\in P$.
\end{proof}

\begin{cor}\label{G:cor:w-conjugacy}
Suppose that $\pi(w)=2$. Every nonfree two-generated subgroup of
$G$ is contained in a unique conjugate of $P$. In particular, this
holds for every Baumslag--Solitar subgroup of $G$, including
$\ORZ^2$.
\end{cor}
\begin{proof}
Existence follows from \cite[Corollary~1.10]{LW}, and uniqueness
follows from Proposition~\ref{G:prop:w-malnormal}.
\end{proof}

\begin{cor}\label{G:reduction}
If $\pi(w)=2$, then
\[
       \ORM(G)=\{gDg^{-1}\mid D\in\ORM(P),\ g\in G\}.
\]
In particular, inclusion induces a bijection from the set of
$P$-conjugacy classes in $\ORM(P)$ onto the set of $G$-conjugacy
classes in $\ORM(G)$.
\end{cor}
\begin{proof}
By Proposition~\ref{G:prop:w-malnormal} the family on the right
is malnormal. Indeed, a nontrivial intersection first identifies
the two conjugates of $P$, and inside that conjugate we use
malnormality of the family $\ORM(P)$. By Corollary~\ref{G:cor:w-conjugacy}
this family of $G$-conjugates carries all Baumslag--Solitar
subgroups of $G$, hence it carries $\ORM(G)$.

Conversely, the nontrivial intersections of members of $\ORM(G)$
with $P$ form a malnormal family in $P$ carrying all its
Baumslag--Solitar subgroups. This family carries $\ORM(P)$.
Thus the two families in the formula carry each other. They
are equal since distinct members of either family meet trivially.
Finally, an element of $G$ conjugating two members of $\ORM(P)$
must belong to $P$ by malnormality of $P$.
\end{proof}

\section{Relative hyperbolicity at primitivity rank two}
\label{G:sec:localstatement}

For a finite symmetric generating set $X$ of $G$, write
$|\cdot|_X\colon G\to\mathbb Z_{\ge0}$ for word length and
$d_X\colon G\times G\to\mathbb Z_{\ge0}$ for the word metric,
$d_X(g,h)=|g^{-1}h|_X$. We put $\ORN=\{1,2,\ldots\}$ and
$\ORN_0=\ORN\cup\{0\}$.

Let $\Sigma$ be a finite connected graph. Let
$\lambda\colon S^1\to\Sigma$ be a nonconstant immersed circuit,
that is, a cyclically reduced closed edge path, allowed to pass
through a vertex more than once. We subdivide the circle into edges. The complex obtained
by attaching a disc along $\lambda$ is called a one-relator
complex. A connected subgraph $C$ of $\Sigma$ is a \emph{Magnus
subgraph} if it omits an edge traversed by $\lambda$.

Choose a vertex $v$ of $C$ and denote the one-relator complex by
$X_0$. By the group of $C$ in $X_0$ we mean the image of
$\pi_1(C,v)\to\pi_1(X_0,v)$ induced by inclusion. We suppress base
points when the subgroup is considered up to conjugacy.

The group of $C$ is a Magnus subgroup for a suitable basis.
Indeed, extend a spanning tree of $C$ to one of
$\Sigma$. The basis of $\pi_1 C$ is then part of a basis of
$\pi_1\Sigma$, with base point in $C$. If the cyclically reduced
word representing $\lambda$ used only basis elements from $C$,
its conjugacy class would have a representative in $C$. Its unique
immersed representative would therefore lie in $C$, a contradiction.
This proves the assertion also when the omitted edge separates
$\Sigma$.
Conversely, on a rose each Magnus subgroup for the given basis
is represented by such a subgraph.

\begin{thm}\label{G:geo-main}
Let $F$ be a free group of finite rank, $w\in F$ of primitivity
rank two, $G=F/\langle\!\langle w\rangle\!\rangle_F$ and $P$ the
$w$-subgroup of $G$. Then $G$ is hyperbolic relative to $P$.
For every realization of $w$ by an immersed circuit in a finite
connected graph with fundamental group $F$, the group of each
Magnus subgraph is relatively quasiconvex in $G$ and meets every
conjugate of $P$ in a cyclic or trivial subgroup.
\end{thm}

The first assertion is Conjecture 1.12 of \cite{LW}. If $\ORrk F=2$,
then $P=G$. If $\ORrk F>2$, there exists an epimorphism $F\to\ORZ$
vanishing on $K$, since the image of $K$ in the abelianization
of $F$ has rank at most two. This epimorphism factors through $G$
and kills $P$. In particular $P$ is proper in this case.

We shall use this epimorphism to construct an HNN splitting
in which $P$ lies in the base group. The splitting is stable in
the sense of Section~\ref{G:stable}. Theorem~\ref{G:height} gives the
estimate needed for stability. Theorem~\ref{G:elliptic} gives relative
hyperbolicity of the extension and relative quasiconvexity of its
base. Proposition~\ref{G:pass} deals with Magnus subgraphs that need
not lie in the base. We use relative word metrics throughout this
last argument, since cyclic subgroups of $P$ may be distorted.
The proof of Theorem~\ref{G:geo-main} is completed in
Section~\ref{G:sec:domain}.

\subsection{Relative quasiconvexity}
Let $Q$ be a finitely generated torsion-free group hyperbolic
relative to a finite family $\mathcal P$. The \emph{induced peripheral structure} on a relatively quasiconvex subgroup $U$
consists of one representative of each $U$-conjugacy class of
nontrivial intersections $U\cap gPg^{-1}$, $P\in\mathcal P$,
$g\in Q$. This structure is finite and $U$ is hyperbolic relative
to it. Relative quasiconvexity passes to intersections. A subgroup
of $U$ is relatively quasiconvex in $Q$ if and only if it is
relatively quasiconvex in $U$ with this structure
\cite[Theorem 9.1 and Corollaries 9.3, 9.5]{Hr}.

We recall a useful consequence of the fine graph criterion.
Distances in a relative Cayley graph are called relative or electric
distances. Replacing the edges for a peripheral coset by a new
vertex joined to each element of the coset by an edge of length
$1/2$ gives the coned Cayley graph. It is fine and hyperbolic and
the distances between ordinary vertices are unchanged
\cite{Osin,MPW}.
\begin{lemma}\label{G:criterion}
Let $U$ be a finitely generated subgroup of $Q$ and let
$L_1,\ldots,L_k\le U$ each lie in some conjugate of a member of
$\mathcal P$. Give $U$ the word metric for a finite generating
set together with the elements of the $L_i$. If the inclusion
$U\to Q$ is a quasi-isometric embedding for this metric and
the relative metric on $Q$, then $U$ is relatively quasiconvex in $Q$.
\end{lemma}
\begin{proof}
For every finite generator choose a path from $1$ to it in the
coned Cayley graph of $Q$. For each $i$ choose a path from $1$
to a cone fixed by $L_i$. The union of all $U$-translates of these
paths, together with $U$, is a connected $U$-invariant subgraph
with finitely many edge orbits. Its intrinsic distance from $1$ to
an element of any $L_i$ is uniformly bounded, by going to the
chosen cone and back along a translate. The hypothesis now bounds
the intrinsic distance between any two elements of $U$ by a linear
function of their ambient distance. Every vertex of the subgraph
is within uniformly bounded intrinsic distance of $U$. Thus the
subgraph is quasi-isometrically embedded. Apply
\cite[Definition 1.3 and Theorem 1.7]{MPW}.
\end{proof}

\section{Stable splittings and ranks of segment stabilizers}\label{G:stable}

Let $H$ be a finitely generated torsion-free group, let $A,B\le H$
be finitely generated free groups, and let $\varphi\colon A\to B$
be an isomorphism. Put
\[
 G=\langle H,t\mid tat^{-1}=\varphi(a)\ (a\in A)\rangle,\qquad
 I=A\cap B,\qquad J=t^{-1}It.
\]
For a finitely generated free group $S$ put
$\ORrr(S)=\max\{0,\ORrk(S)-1\}$, where $\ORrk(S)$ is its rank.
We impose the following two conditions, as in \cite[Theorem 3.1]{OAI}.
\begin{enumerate}
\item[(i)] For every ordered pair $(U,V)\in\{A,B\}^2$ and every
$h\in H\setminus UV$, the intersection $U\cap hVh^{-1}$ is
cyclic or trivial.
\item[(ii)] The subgroups $I$ and $J$ are finitely generated.
For every finitely generated subgroup $S\le A$ we have
\[
 \sum_{SxI\in S\backslash A/I}\ORrr(S\cap xIx^{-1})\le\ORrr(S),
 \qquad
 \sum_{SxJ\in S\backslash A/J}\ORrr(S\cap xJx^{-1})\le\ORrr(S).
\]
\end{enumerate}
Let $T$ be the Bass--Serre tree of this HNN extension.
Its vertices are the cosets $gH$ and its edges are the cosets
$gA$. The edge $e=A$ goes from $t^{-1}H$ to $H$. Orient the
other edges by translation. Write $G_x$ for the stabilizer of a
vertex or edge $x$ and $K_U$ for the pointwise stabilizer of a
path $U$ in $T$. The edge group is $A$.
The two embeddings $A\to H$ are $a\mapsto a$ and
$a\mapsto tat^{-1}=\varphi(a)$.

We say that this splitting is \emph{stable} if there exists
$N\ge1$ such that $K_U$ is cyclic or trivial for each segment
$U$ of $N$ edges. The length of a segment is its number of edges.

A positive path traverses all its edges in the given orientation.
A segment with distinguished edge $e$ is called centered. Its shape
is the pair consisting of the numbers of edges before and after
$e$. We recall the rank bound of \cite[Section 3]{OAI}.

\begin{lemma}\label{G:lem:rank}
Every segment with noncyclic stabilizer can be oriented positively.
For a fixed shape, the positive centered segments $U$ with noncyclic
stabilizer have finitely generated stabilizers and satisfy
\begin{equation}\label{G:eq:ranks}
  \sum_{[U]}\ORrr(K_U)\le\ORrr(A),
\end{equation}
where $[U]$ ranges over the $A$-orbits of these segments.
\end{lemma}

\begin{proof}
If the traversal sign changes at a vertex, the two consecutive
edges are distinct and both point into that vertex or both point
away from it. In suitable vertex coordinates their stabilizers are
$U_0$ and $hU_0h^{-1}$ with $U_0\in\{A,B\}$ and $h\in H\setminus U_0$.
Their intersection is at most cyclic by (i). This proves the first
assertion.

Translate the current edge to $e$. A positive successor has the form
$hte$ with $h\in H$. If the two-edge stabilizer $A\cap hBh^{-1}$
is noncyclic, then $h\in AB$ by (i). As $B$ stabilizes $te$, the
successor is $pte$ with $p\in A$. Two such choices give the same
edge precisely when they give the same coset $pI\in A/I$.
The stabilizer of the two edges is $pIp^{-1}$. At the opposite end
the corresponding predecessor, coset and stabilizer are $pt^{-1}e$,
$pJ\in A/J$ and $pJp^{-1}$.

Suppose that $S\le A$ is the stabilizer of the current segment
in the coordinates of its last edge. The positive extensions with
noncyclic stabilizer correspond, up to the action of $S$, to
the double cosets $SpI$ with $S\cap pIp^{-1}$ noncyclic. The latter
intersection is the new stabilizer. For extension at the first
edge the same statement holds with $J$ in place of $I$.
The intersections are finitely generated if $S$ is, by Howson's
theorem for free groups.
Starting with the single edge $e$, we apply (ii) at each extension
and sum over the orbits at the previous step. This proves
\eqref{G:eq:ranks}, since every subsegment of a segment with noncyclic
stabilizer also has noncyclic stabilizer.

\end{proof}

\section{An index bound for homomorphisms to \texorpdfstring{$\ORZ$}{Z}}\label{G:heightsec}

Let $F$ be a free group of finite rank and let $1\ne w\in F$
be neither primitive nor a proper power. Put
$G=F/\langle\!\langle w\rangle\!\rangle$ and denote the canonical
epimorphism by $\pi\colon F\to G$. Suppose that an epimorphism
$\chi\colon F\to\ORZ$ satisfies $\chi(w)=0$ and
\begin{equation}\label{G:kill}
 \chi(K)=0\quad\text{for every rank-two }K\le F
 \text{ containing }w\text{ as a nonprimitive element}.
\end{equation}
Denote the induced epimorphism by $\bar\chi\colon G\to\ORZ$,
where $\bar\chi(\pi(u))=\chi(u)$ for every $u\in F$.

Such a character exists if $\ORrk F\ge3$. Indeed, if there are
subgroups $K$ as in \eqref{G:kill}, they are all contained in a
single subgroup of rank two by \cite[Lemma 6.4 and Proposition
6.19]{LW}. Let $K_0$ be this subgroup, and put $K_0=\langle w\rangle$
if there are no such $K$. The image of $K_0$ under the abelianization
map $F\to F/[F,F]$ has rank at most two. Hence there is an
epimorphism $F/[F,F]\to\ORZ$ vanishing on this image. Its composition
with the abelianization map has the required properties.

We shall bound the index of $\bar\chi(J)$ in $\ORZ$ for certain subgroups
$J$ of $G$. In Corollary~\ref{G:forced} we use this bound to prove
stability of the HNN splitting associated with $\bar\chi$.
For a group or a complex $L$, denote by $b_i(L)$ its $i$th
Betti number with rational coefficients.

\begin{thm}\label{G:height}
There is a constant $C=C(F,w,\chi)$ such that for every finitely
generated noncyclic freely indecomposable subgroup $J\le G$ with
$\bar\chi(J)=d\ORZ$, $d>0$, we have
\[
                         d\le C\bigl(b_1(J)-1\bigr).
\]
\end{thm}

\begin{proof}
Fix a basis of $F$ and replace $w$ by a cyclically reduced conjugate.
This does not affect \eqref{G:kill}, since we conjugate the subgroups
$K$ by the same element. Let $X$ be the corresponding presentation
complex of $G$. Its $1$-skeleton is the rose on the chosen basis.

For a finite $2$-complex $Y$ denote its $1$-skeleton by $G_Y$, the
disjoint union of its face boundary circles by $S_Y$, and the
attaching map by $\lambda_Y\colon S_Y\to G_Y$. We use complexes
with immersed attaching maps. A \emph{corner} at a vertex $v$ of
$G_Y$ is a vertex of $S_Y$ with image $v$ under $\lambda_Y$.
A morphism $f\colon Y\to Z$ is given by a combinatorial map
$f_G\colon G_Y\to G_Z$ and a combinatorial map
$f_S\colon S_Y\to S_Z$ which restricts on each circle to a
covering of a circle and satisfies $\lambda_Z f_S=f_G\lambda_Y$. We use this notation for all
morphisms below.

Write $w=x_1\cdots x_\ell$ in basis letters and their inverses.
Number the vertices of $S_X$ from $0$ to $\ell-1$ in the order in
which $w$ is read. Define the height $h\colon V(S_X)\to\ORZ$ by
\[
         h(0)=0,\qquad h(j)=\chi(x_1\cdots x_j)
                         \quad(1\le j<\ell).
\]
Since $\chi(w)=0$, the increment on each oriented edge of $S_X$,
including the last, is the value of $\chi$ on its label.
For a morphism $f\colon Y\to X$ define the height of a corner by
\[
 V(S_Y)\longrightarrow\ORZ,\qquad c\longmapsto h(f_S(c)).
\]
Denote by $b(Y)$ the number of vertices of $G_Y$ at which two
corners have different heights. We suppress $f$ in this notation.
We estimate $b(Y)$ using the linear system of Louder and Wilton.

\smallskip
\noindent\emph{The two linear forms.}
Recall that a face immersion for $f\colon Y\to X$ is a factorization
\[
                Y\xrightarrow{p}Z\xrightarrow{q}X
\]
with the following properties \cite[Definitions 2.12--2.20]{ULW}.
The map $p_S\colon S_Y\to S_Z$ is an isomorphism, in which
case $p$ is called a \emph{face-equivalence}. We require $q$
to be a \emph{branched immersion}, that is, $q_G\colon G_Z\to G_X$
is an immersion and the map
\[
    S_Z\longrightarrow G_Z\times_{G_X}S_X,\qquad
    c\longmapsto(\lambda_Z(c),q_S(c))
\]
is injective. The fiber product is taken with respect to $q_G$
and $\lambda_X$. If $C_1,\ldots,C_r$ are the components of $S_Y$,
orient them so that each covering $f_S|_{C_i}\colon C_i\to S_X$
has positive degree $n_i$. A branched immersion is an immersion
if every face degree is one.

We use visibly irreducible complexes $Y$ in the sense of
\cite[Definition 3.1]{ULW}. In terms of vertex links, every vertex of
$G_Y$ has valence at least two, no edge is traversed just once by
the attaching maps, and each link is connected and has no cut vertex.
Here the vertices of the link are the incident directions and its
edges are the corners joining them. An unused edge would give an
isolated vertex of a link. Consequently every edge is traversed
at least twice and every component of $Y$ contains a face.

For a vertex $y$ of $G_Y$ denote by $\operatorname{St}(y)$
its star, consisting of $y$ and the incident half-edges.
Let $\operatorname{Cor}(y)=\lambda_Y^{-1}(y)$ be its set of corners. Use the same notation in $Z$
and $X$. A vertex piece at $z\in V(G_Z)$ consists of its star,
the stars of all $y\in V(G_Y)$ with $p_G(y)=z$, and the maps
\[
 p_G|_{\operatorname{St}(y)}\colon\operatorname{St}(y)\to\operatorname{St}(z),
 \qquad
 q_G|_{\operatorname{St}(z)}\colon\operatorname{St}(z)\to\operatorname{St}(q_G(z))
\]
together with the restrictions of $p_S$ and $q_S$ to the corners,
\[
 \operatorname{Cor}(y)\xrightarrow{p_S}\operatorname{Cor}(z)
 \xrightarrow{q_S}\operatorname{Cor}(q_G(z)).
\]
The data include the links and the induced maps of links
\cite[Definitions 4.1 and 4.4]{ULW}. In particular a piece records
the position on $S_X$ of every corner above $z$.
Let $\mathcal V$ be the finite set of isomorphism
types of vertex pieces over $X$. Write $v(Y)\in\mathbb R^{\mathcal V}$
for the vector counting the pieces of each type in the given
factorization. By \cite[Definitions 4.1 and 4.4, Lemma 4.2 and
Proposition 4.7]{ULW}, these vectors are precisely the integral
points of a rational polyhedral cone
$\mathcal C\subseteq\mathbb R_{\ge0}^{\mathcal V}$ defined by the
equations for gluing matching edge pieces. The realizing complex
may be disconnected.

Write $\chi_{\rm top}$ for Euler characteristic. By
\cite[Lemmas 4.9 and 4.11]{ULW}, the total curvature
\[
                \tau(Y)=\chi_{\rm top}(G_Y)+\sum_{i=1}^r n_i
\]
is the value at $v(Y)$ of a linear form
$\tau\colon\mathbb R^{\mathcal V}\to\mathbb R$.
Likewise $b(Y)$ is the value of a linear form
$b\colon\mathbb R^{\mathcal V}\to\mathbb R$. Indeed, the coefficient
of a piece is the number of preimage stars in it whose centers
have corners of different heights. The map to $S_X$ is part of
the data of the piece, and gluing half-edges does not identify
centers. In particular $b$ is nonnegative on $\mathcal C$.

\smallskip
\noindent\emph{Complexes of zero curvature.}
We prove that $\tau(Y)\le0$ and that equality implies $b(Y)=0$.
Both quantities are additive over components, so we may assume
that $Y$ is connected. Fold the map $f_G\colon G_Y\to G_X$ to
obtain the folded representative of $f$,
\[
                    Y\xrightarrow{\rho}\bar Y
                     \xrightarrow{\eta}X .
\]
By \cite[Definitions 2.17--2.20 and Lemma 2.21]{ULW}, the existence
of the face immersion above implies that
$\rho_S\colon S_Y\to S_{\bar Y}$ is an isomorphism and
$\eta\colon\bar Y\to X$ is a branched immersion.
The folds induce an epimorphism
$(\rho_G)_*\colon\pi_1 G_Y\to\pi_1 G_{\bar Y}$.
Every edge of the folded graph is still traversed at least twice.
Indeed the folds map every old edge to an edge, and distinct
occurrences of that edge on the face circles remain distinct
because $\rho_S$ is an isomorphism. No cancellation is possible
on a face boundary, since its image in $G_X$ is immersed.
Thus there is no free face, and every edge of the folded graph
lies on an immersed circuit. The branched $w$-cycles theorem
\cite[Theorem 3.19]{ULW} now gives
\[
                       \tau(Y)\le\tau(\bar Y)\le0.
\]

Suppose $\tau(Y)=0$. The two graphs have equal rank, so each
fold preserves rank and hence gives a homotopy equivalence. Let $o_i$ be a vertex of $C_i$
over position $0$ of $S_X$, and put
$z_i=\lambda_{\bar Y}(\rho_S(o_i))$.
Use the monomorphism
$(\eta_G)_*\colon\pi_1(G_{\bar Y},z_1)\to\pi_1 G_X=F$
to identify its domain with a subgroup $U\le F$. We have
$\ORrk U=1+\sum_i n_i\ge2$. For each $i$ choose a path in $G_{\bar Y}$
from $z_1$ to $z_i$ and let $g_i\in F$ be the label of its image in
$G_X$, taking $g_1=1$. The attaching classes in $U$ are represented by
\[
                       v_i=g_iw^{n_i}g_i^{-1}.
\]
By \cite[Proposition 3.8]{ULW} there is no nontrivial free splitting
of $U$ in which each $v_i$ is conjugate into a factor. Indeed,
the same holds in $\pi_1 G_Y$ by visible irreducibility, and the
graph homotopy equivalence preserves the attaching classes.

The cyclic subgroups $\langle v_i\rangle$ represent distinct
$U$-conjugacy classes of a malnormal family in $U$. To see this,
identify $G_{\bar Y}$ with the core of the
covering graph of $G_X$ corresponding to $U$. The circles of
$S_{\bar Y}$ give distinct circle components of
$G_{\bar Y}\times_{G_X}S_X$, since $\eta$ is a branched immersion.
Every closed reduced lift of a power of $w$ in the covering graph
lies in the core. Thus the orbits of $Ug_i$ under right multiplication
by $w$ are distinct and have lengths $n_i$. Equivalently, the
double cosets $Ug_i\langle w\rangle$ are distinct and
\[
           U\cap g_i\langle w\rangle g_i^{-1}=\langle v_i\rangle.
\]
As $w$ is not a proper power, $\langle w\rangle$ is malnormal in $F$.
Hence if $u\in U$ and
$\langle v_i\rangle\cap u\langle v_j\rangle u^{-1}\ne1$, then
$g_i^{-1}ug_j\in\langle w\rangle$. It follows that $i=j$ and
$u\in\langle v_i\rangle$, as claimed.

The list $\langle v_1\rangle,\ldots,\langle v_r\rangle$ is
dependent in the sense of \cite[Definition 1.14]{LW},
since a splitting $U=U_0*\langle v_i\rangle$ with every other $v_j$
conjugate into $U_0$ would contradict the preceding free splitting
criterion. To apply the dependence theorem, form the group
\[
 D=\langle U,s,t_2,\ldots,t_r\mid
       v_1=s^{n_1},\quad v_i=t_i s^{n_i}t_i^{-1}\ (2\le i\le r)\rangle.
\]
This is the fundamental group of the graph of groups with vertices
$U,\langle s\rangle$ and $r$ cyclic edges, with the first edge in the
maximal tree. Put $F'=\langle U,w,g_2,\ldots,g_r\rangle\le F$.
The epimorphism $D\to F'$ given by $u\mapsto u$ for $u\in U$,
$s\mapsto w$ and $t_i\mapsto g_i$ is injective on $U$.
By \cite[Theorem 1.16]{LW},
\[
          \ORrk F'-2+\sum_i n_i\le \ORrk U-1=\sum_i n_i .
\]
Since $F'$ contains the nonabelian group $U$, it has rank two.
If $w$ were primitive in $F'$, we could write $F'=\langle w\rangle*B$.
By the Kurosh subgroup theorem the intersections
$U\cap g_i\langle w\rangle g_i^{-1}$ would then occur, up to
conjugacy in $U$, as distinct factors in a free product decomposition
of $U$. This decomposition is nontrivial since $\ORrk U\ge2$ and
each indicated factor is cyclic. This contradicts the free splitting
criterion again. We conclude from \eqref{G:kill} that $\chi(F')=0$.

In particular $\chi$ vanishes both on $U$ and on every $g_i$.
Define $\bar h\colon V(G_{\bar Y})\to\ORZ$ by taking $\bar h(z)$
to be the value of $\chi$ on the label of a path from $z_1$ to $z$.
This is independent of the path since $\chi(U)=0$. For a corner
at $z$ on the $i$th face over position
$j$ of $S_X$, take the path to $z_i$ chosen above and continue
around the face to the corner. Since $\chi(g_i)=\chi(w)=0$, we get
$\bar h(z)=h(j)$. Hence all corners at $z$ have the same height.
Pulling back by $\rho$ gives $b(Y)=0$.

\smallskip
\noindent\emph{The index estimate.}
We now obtain a bound for $b(Y)$ which is uniform in $Y$.
Choose integral generators of the finitely many extreme rays of
$\mathcal C$. Every such generator is realized by a face immersion.
Thus $\tau$ is nonpositive on the generators and $b$ vanishes on
those of curvature zero. Let $C_0$ be the maximum of $b/(-\tau)$
over the generators of negative curvature, or zero if there are
none. Since the cone lies in the nonnegative orthant, its extreme
rays generate it. By linearity,
\[
                          b(Y)\le C_0(-\tau(Y)).
\]

Put $R=\max h-\min h$. Let $\gamma$ be an oriented simple circuit
in $G_Y$ and let $u\in F$ be the label of $f_G(\gamma)$. On each
edge of $\gamma$ choose one occurrence on a face boundary. The
value of $\chi$ on the edge label is the height of the terminal
corner minus that of the initial corner in the direction of traversal.
On summing, the two contributions at each vertex cancel unless
the vertex is counted by $b(Y)$. Since $\gamma$ visits each of
its vertices only once, we obtain
\[
                    |\chi(u)|\le R b(Y)\le R C_0(-\tau(Y)).
\]

Recall the unfolding operation of \cite[Section 3.1]{ULW}.
It reverses an essential fold, which identifies two edges with
a common initial vertex and distinct terminal vertices, preserving
the face circles. In a sequence of such operations the resulting
map $p\colon Y\to Z$ to the initial complex induces an isomorphism
$p_S\colon S_Y\to S_Z$ and a homotopy equivalence
$p_G\colon G_Y\to G_Z$. Thus $p$ is a homotopy equivalence.
A finite complex $Z$ is \emph{irreducible} if it unfolds to a
visibly irreducible complex \cite[Definition 3.5]{ULW}.

We now apply \cite[Lemma 6.2]{ULW} to $J$. Up to conjugating
$J$, there are compact connected irreducible complexes $Y_i$,
immersions $f_i\colon Y_i\to X$ and $p_i\colon Y_i\to Y_{i+1}$
with $f_i=f_{i+1}p_i$, and epimorphisms
$(p_i)_*\colon\pi_1Y_i\to\pi_1Y_{i+1}$ whose direct limit is $J$.
Each $(f_i)_*\colon\pi_1Y_i\to G$ has image $J$.
Rational abelianization commutes with direct limits. The dimensions
$b_1(Y_i)$ are finite and nonincreasing, so they eventually equal
$b_1(J)$.

Fix such an $i$ and choose an unfolding $p\colon Y\to Y_i$
with $Y$ visibly irreducible. The factorization $Y\xrightarrow{p}Y_i
\xrightarrow{f_i}X$ is a face immersion with every face degree
equal to one. Thus
\[
             -\tau(Y)=-\chi_{\rm top}(Y)
               = b_1(J)-1-b_2(Y)\le b_1(J)-1 .
\]
The induced homomorphism $(f_i p)_*\colon\pi_1Y\to G$ has image
$J$. The inclusion $G_Y\hookrightarrow Y$ induces an epimorphism
$\pi_1G_Y\to\pi_1Y$, and simple circuits generate $H_1(G_Y;\ORZ)$.
Consequently some simple circuit has label $u\in F$ with
$0\ne\chi(u)=\bar\chi(\pi(u))\in d\ORZ$. The preceding estimate gives
$d\le R C_0(b_1(J)-1)$, as required.
\end{proof}

\begin{cor}\label{G:forced}
Suppose $G$ has an HNN splitting as in Section~\ref{G:stable} satisfying
(i) and (ii). If the homomorphism $G\to\ORZ$ sending $H$ to $0$
and $t$ to $1$ agrees up to sign with the character $\bar\chi$ above,
then the splitting is stable.
\end{cor}

\begin{proof}
Replacing $\chi$ and $\bar\chi$ by their negatives if necessary,
assume $\bar\chi(t)=1$.
The height map $G/H\to\ORZ$, $gH\mapsto\bar\chi(g)$,
increases by one on each positively oriented edge.
Suppose the splitting is not stable. By Lemma~\ref{G:lem:rank},
there are positive segments of arbitrary length with noncyclic
stabilizer. Fix $N\ge1$. The positive segments of length $N$
starting at $H$ with noncyclic stabilizer form at most $\ORrr(A)$
orbits under $H$. Indeed, $H$ acts transitively on the possible
first edges, and after fixing this edge we apply the rank bound
of the same lemma. Write $g_1H,\ldots,g_sH$ for the terminal
vertices of a set of representatives. Put
$J_N=\langle H,g_1,\ldots,g_s\rangle$. Since $\bar\chi(g_i)=N$,
\[
          \ORrk J_N\le \ORrk H+\ORrr(A),\qquad \bar\chi(J_N)=N\ORZ .
\]

For each $k\ge1$ take a positive segment of length $kN$ starting
at $H$ with noncyclic stabilizer. Divide it into $k$ pieces of
length $N$. Each piece has noncyclic stabilizer. If its initial
vertex is $uH$ with $u\in J_N$, translation by $u^{-1}$ shows
that its terminal vertex is $uhg_iH$ for some $h\in H$ and some
$i$. Thus the last vertex is $u_kH$ for some $u_k\in J_N$.
The stabilizer of the segment fixes both endpoints, whence
\[
       \bar\chi(u_k)=kN,\qquad H\cap u_k H u_k^{-1}\ne1 .
\]

Now choose $N>C(\ORrk H+\ORrr(A))$, where $C$ is the constant of
Theorem~\ref{G:height}. For every noncyclic freely indecomposable
Grushko factor $L$ of $J_N$ we have $\bar\chi(L)=0$. Otherwise
the positive generator of $\bar\chi(L)$ would be at least $N$,
whereas the theorem bounds it by $C(b_1(L)-1)$ and
$b_1(L)\le\ORrk L\le\ORrk J_N$. Changing the basis of the free part
of the Grushko decomposition, we obtain
\[
            J_N=K*\langle s_0\rangle,\qquad
            \bar\chi(K)=0,\qquad \bar\chi(s_0)=N .
\]
Let $V$ be the kernel of $\bar\chi|_{J_N}\colon J_N\to\ORZ$.
By the normal form theorem for free products,
\[
                  V=\mathop{*}_{j\in\ORZ}s_0^jK s_0^{-j}.
\]
Since $H\le V$ is finitely generated, there is a finite interval
$I_0\subset\ORZ$ such that $H$ lies in the free product $V_0$
of the factors indexed by $I_0$. Let $r\colon V\to V_0$ be the
retraction killing all the other factors. For large $k$ the
intervals $I_0$ and $I_0+k$ are disjoint, so
$r(s_0^k Hs_0^{-k})=1$. Since $u_k s_0^{-k}\in V$, we also
have $r(u_kHu_k^{-1})=1$. But $r$ is the identity on $H$,
contrary to $H\cap u_kHu_k^{-1}\ne1$.
\end{proof}

\section{An HNN extension with an elliptic peripheral subgroup}\label{G:localfinite}
We use the notation of Section~\ref{G:stable}. In this section
we assume stability alone, without conditions (i) and (ii).
A subgroup acting on a tree is \emph{elliptic} if it fixes a
vertex. We call the action \emph{acylindrical} if the pointwise
stabilizer of any sufficiently long segment is trivial.
\begin{thm}\label{G:elliptic}
Suppose that the HNN splitting of $G$ is stable, that
$P\le H$ is a finitely generated nonfree subgroup malnormal
in $G$, and that all of the following hold.
\begin{enumerate}
\item $H$ is hyperbolic relative to $P$.
\item Each of $A,B$ is relatively quasiconvex in $H$ and meets
each $H$-conjugate of $P$ in a cyclic or trivial group.
\item Every nonfree two-generated subgroup of $G$ is elliptic
in $T$.
\end{enumerate}
Then the action on $T$ is acylindrical, $G$ is hyperbolic
relative to $P$, and $H$ is relatively quasiconvex in $G$.
For $g\notin H$, the group $H\cap gPg^{-1}$ is cyclic or trivial.
\end{thm}

First we prove acylindricity. It bounds the diameter of the
subtree associated with a conjugate of $P$. This allows us to
enlarge the peripheral structure of the base by finitely many
cyclic groups so that the two peripheral structures induced on the
edge group coincide. We then prove hyperbolicity and fineness, and
construct a retraction to prove relative quasiconvexity of $H$.

\subsection{Acylindricity}
Write
$\ORD=\{gPg^{-1}\mid g\in G\}$. The group $D=gPg^{-1}$ fixes $v_D=gH$. It cannot fix any
other vertex, since $D$ is nonfree and edge stabilizers are free.
If $v\ne v_D$, then $G_v\cap D$ fixes the last edge of
$[v,v_D]$. The second hypothesis at $v_D$ gives
\begin{equation}\label{G:small}
            G_v\cap D\text{ is cyclic or trivial if }v\ne v_D .
\end{equation}
If $A=1$, then $G=H*\langle t\rangle$ and the conclusions follow
from the free product normal form and the free product combination
theorem. Indeed the coned graphs of the copies of $H$ are joined
by single edges along a tree, so each embeds isometrically, and
the resulting graph is fine and hyperbolic. If $P=H$, then
$A=1$ by malnormality. Hence we may assume $A\ne1$ and $P<H$.

Until we enlarge the peripheral structure, we use only $P$ in $H$
and its translates in the other vertex groups. An element of
infinite order is parabolic if it belongs to a conjugate of a
peripheral subgroup, and loxodromic otherwise.
We claim that for each $n\ge1$ there are finitely many $G$-orbits
of oriented segments of length $n$ whose stabilizer contains an
element loxodromic at every interior vertex. For $n=1$ this means
simply that the stabilizer is nontrivial.

First the stabilizer of a nonempty segment is finitely generated
and relatively quasiconvex in its terminal vertex group. This is
true for one edge. When an edge is appended, intersect the previous
stabilizer with the new edge stabilizer in their common vertex
group. This intersection is relatively quasiconvex there. Its
induced peripheral subgroups are cyclic since it is contained in
the new edge group. Thus it is finitely generated, being finitely
generated relative to finitely many cyclic subgroups. In the new
edge group it is an undistorted subgroup of a finitely generated
free group. Consequently it is relatively quasiconvex for the
structure induced from the next vertex group
\cite[Theorem 1.5]{Hr}. Nested relative quasiconvexity now
proves the assertion in that vertex group.

For relatively quasiconvex $U,V$ in the vertex group, only finitely many double
cosets $UhV$ have intersection $U\cap hVh^{-1}$ containing a
loxodromic element. For $U=V$ this is
\cite[Corollary 8.7]{HW}. We give the argument for arbitrary $U,V$.
Take such an element $u$. The relative lengths of $u^k$ tend
to infinity with $k$ since $u$ is loxodromic. Compare
relative geodesics from $1$ to $u^k$ and from $h$ to $u^kh$.
The connecting sides have fixed relative length for this $h$.
An interior vertex far from both ends is within uniformly bounded
ordinary word distance of the opposite geodesic by relative
quadrilateral thinness \cite[Corollary 3.33]{Osin}.
Relative quasiconvexity therefore puts $U$ and $hV$ at uniformly
bounded ordinary distance, independently of $h$. In particular each such double coset contains an element of a
fixed finite ball. To extend a segment, let $U$ be its stabilizer in the
last vertex group. Treat the two types of incident edges separately.
For each type let $V$ be the corresponding subgroup, $A$ or $B$.
The double cosets $UhV$ count the extensions of that type up to $U$,
after excluding a reversal.

This proves the claim by induction on $n$.

Choose $N$ as in the definition of stability and let $b_N$ be the
number of orbits in the claim for $n=N$. Suppose $1\ne c$ fixes
a segment. At most one vertex of the segment can be a vertex at
which $c$ is parabolic. Indeed, any two conjugates of $P$
containing $c$ coincide by malnormality and have the same fixed
vertex. Split the segment there if necessary.

Consider one of the resulting segments. If its length is at least
$N+b_N$, two of its length-$N$ subsegments, read in
the direction of traversal and with different initial edges, lie
in the same orbit. Let $g$ take the earlier one onto the later
one preserving the traversal order. Then $g$ acts by translation
on a line in $T$. In fact, if $p$ is the midpoint of the first
edge of the earlier subsegment, the translates of $[p,gp]$ by
powers of $g$ concatenate without backtracking. Now $c$ and
$gcg^{-1}$ lie in the same cyclic stabilizer of the later
subsegment. Hence $gc^i g^{-1}=c^j$ for some $ij\ne0$.
The group $\langle c,g\rangle$ is noncyclic since $g$ translates
and $c\ne1$ fixes a vertex. It cannot be free, since in a free
group the commensurator of a nontrivial cyclic group is cyclic.
This contradicts the third hypothesis. Thus every segment of
length at least $L=2(N+b_N)$ has trivial stabilizer.

\subsection{The induced peripheral structures}
For $D\in\ORD$ let $T_D$ consist of those vertices and edges $x$
of $T$ for which $D\cap G_x\ne1$. This is a subtree, since it
contains the segment from any of its vertices to $v_D$. Its
diameter is at most $2L$, by acylindricity applied to these
segments.

We show that the nontrivial $D\cap A$ form finitely many
$A$-conjugacy classes. For a given $D$ meeting $A$ nontrivially,
let $1\ne c\in D\cap A$. Start at the end of $e$ farther from
$v_D$ and follow the segment to $v_D$. Its length is at most $L$,
its first edge is $e$, and $c$ fixes it. At every interior vertex
$c$ is loxodromic, so the claim above gives only finitely many
segments up to $A$, allowing the two directions of $e$.
For a fixed segment with stabilizer $U$, the group $D\cap A$
equals $D\cap U$, since every member of $D\cap A$ fixes that
segment. These intersections occur among the induced peripheral
subgroups of $U$ at the last vertex. There are finitely many
up to $U$-conjugacy by \cite[Theorem 9.1]{Hr}.
This proves finiteness. By malnormality each nontrivial $D\cap A$
is root closed in $A$ and hence maximal cyclic.

The nontrivial groups $D\cap H$ also represent finitely many
$H$-classes. If $v_D\ne H$, the group $D\cap H$ fixes the first
edge towards $v_D$ and equals the intersection of $D$ with its
stabilizer. Use the two types of incident edges and the preceding
finiteness assertion. By \eqref{G:small} these extra subgroups are
cyclic, and all their nonidentity elements are loxodromic for the
original structure, by malnormality. Moreover the whole family is
malnormal up to conjugacy in $H$. Indeed, an intersection forces
equality of the two conjugates of $P$ in $G$, and the normalizer
of $D$ in $H$ is $D\cap H$.
Thus adding the extra cyclic groups to the peripheral structure
of $H$ preserves relative hyperbolicity and relative quasiconvexity
of $A,B$ by \cite[Theorems 1.1 and 1.3]{Yang}. Here a cyclic group
generated by a loxodromic element is relatively quasiconvex.
The structures induced on the edge group from the two ends now
coincide. Both consist of the nontrivial intersections $D\cap A$,
up to conjugacy in $A$. In particular both incidences are
quasi-isometric embeddings in the relative metrics by
\cite[Theorem 10.1]{Hr}.

\subsection{Two graphs for the relative metric}
Fix a finite symmetric generating set of $H$, and fix a
basis of $A$, including inverses in the generating set. Write $\mathcal Q$ for the finite
set of representatives of the enlarged peripheral family of $H$
and $\mathcal C_A$ for a set of representatives of the $A$-conjugacy
classes of nontrivial intersections $D\cap A$. For $a\in A$ write
$|a|_{\ORel}$ for its relative length in $A$.
Use the pair $(U,\mathcal U)=(H,\mathcal Q)$ at a vertex and
$(U,\mathcal U)=(A,\mathcal C_A)$ at an edge, keeping the two
roles separate even if $A=H$.
The \emph{ordinary} graph of a coset $gU$ has vertex set $gU$
and edges of length one given by right multiplication by the
chosen generators. We use two further graphs on this coset.
\begin{itemize}
\item In the \emph{relative Cayley graph}, add an edge of length
one from $x$ to $xu$ for each $x\in gU$, $C\in\mathcal U$ and
$1\ne u\in C$. The label of this edge is a peripheral letter
from a separate copy of $C$. In particular an ordinary letter
representing $u$ is distinct from this letter.
\item In the \emph{coned graph}, add to the ordinary graph one
vertex, called a cone, for each left coset $xC\subseteq gU$ of
a member $C\in\mathcal U$. Join the cone to each element of $xC$
by an edge of length $1/2$, called a spoke.
\end{itemize}
We call the elements of $gU$ ordinary vertices. Distances between
ordinary vertices in the two new graphs agree, since a peripheral
letter can be replaced by two spokes and conversely. We call this
distance the \emph{electric distance} and use the same term for
the path metric on the coned graph. For $x,y\in gA$ it equals
$|x^{-1}y|_{\ORel}$. Ordinary distance always refers to the original
word metric.

\subsection{The two incidences of an edge}
For any graph $Z$ let $V(Z)$ be its vertex set and $d_Z$ its
path metric. For a vertex $v=gH$ of $T$ let $X_v$ be the coned graph of $gH$.
For an edge $f=ge$ let $X_f$ be the coned graph of $gA$.
The homomorphisms needed at its two ends are
\[
 \iota_+,\iota_-\colon A\longrightarrow H,
 \qquad \iota_+(p)=p,\quad \iota_-(p)=\varphi(p).
\]
At $gH$ use $(\eta,\iota)=(1,\iota_+)$ and at $gt^{-1}H$
use $(\eta,\iota)=(t^{-1},\iota_-)$.
For each $C\in\mathcal C_A$ and each $\iota\in\{\iota_+,\iota_-\}$
choose $h\in H$ and
$Q\in\mathcal Q$, depending just on $(\iota,C)$, such that
\[
                 \iota(A)\cap hQh^{-1}=\iota(C).
\]
This is possible by the description of the induced peripheral
families in Section~\ref{G:localfinite}. With $v=g\eta H$, define
the incidence on vertices by
\[
 \begin{aligned}
 i_{f,v}\colon V(X_f)&\longrightarrow V(X_v),\\
 gp&\longmapsto g\eta\iota(p),\\
 \text{cone of }gpC&\longmapsto
               \text{cone of }g\eta\iota(p)hQ .
 \end{aligned}
\]
The ordinary images are $gp$ and $gpt^{-1}$. These formulas
are independent of the representatives of $gA$ and $gpC$.
For the former assertion use $a\eta=\eta\iota(a)$ for $a\in A$,
and for the latter use $\iota(C)\le hQh^{-1}$.

Each incidence is injective on vertices. Indeed the stabilizer in $G_f$
of the cone of $g\eta\iota(p)hQ$ is $gpCp^{-1}g^{-1}$, by the
intersection formula. Equality of two image cones therefore
gives conjugate members of $\mathcal C_A$, hence the same $C$.
Since $N_A(C)=C$, the two cosets coincide. This also covers
$C=A$, when $X_f$ has just one cone.

For each ordinary edge of $X_f$ use a fixed word for the image
of its label under $\iota$. For a spoke from $gp$ to the cone
of $gpC$ use a fixed ordinary word for $h$ starting at
$g\eta\iota(p)$, followed by the spoke at $g\eta\iota(p)h$.
We call the ordinary part an \emph{attaching path}. These choices
extend the incidences to maps $i_{f,v}\colon X_f\to X_v$ by
parametrizing the chosen paths at constant speed. The lengths
of these paths are uniformly
bounded. The vertex and edge graphs are uniformly hyperbolic.

The relative quasi-isometric embedding inequalities just proved
apply to the ordinary vertices.
Since each cone lies within $1/2$ of such a vertex, the incidences
are uniform quasi-isometric embeddings for the electric metrics
on the whole graphs. In particular there is $C_{\rm inc}\ge1$ such that
for all $a,b\in X_f$,
\[
 C_{\rm inc}^{-1}d_{X_f}(a,b)-C_{\rm inc}\le d_{X_v}(i_{f,v}(a),i_{f,v}(b))
                       \le C_{\rm inc}d_{X_f}(a,b)+C_{\rm inc}.
\]

\subsection{The total graph}
Start with the disjoint union of the $X_v$. For every edge
$f$ with endpoints $u,v$ and each $a\in V(X_f)$ add one edge
of length one from $i_{f,u}(a)$ to $i_{f,v}(a)$. Call this edge
a \emph{crossing} with parameter $a$. In particular the ordinary
crossings join $x$ to $xt^{-1}$ for $x\in G$. Denote the resulting
graph by $X$. The map $\pi\colon X\to T$ sends each $X_v$ to $v$
and maps each crossing isometrically to the corresponding edge.
It is $1$-Lipschitz and equivariant for left translation by $G$.
The edge graphs supply the parameters of the crossings.

This is the graph realization of a tree of hyperbolic spaces
in \cite[Remark 2.16(3b) and Definition 2.25]{KS}. In fact the
vertices of $X_f$ form a $1$-net, that is, every point of $X_f$
has distance at most one from a vertex. Let $X'$ be the realization
with crossings at all points of all edge graphs.
A crossing added at any other parameter can be
replaced by a crossing at a vertex and two paths of uniformly
bounded length in the incident vertex graphs. For a path with endpoints in $X$ it suffices to do this for
complete crossings, since partial crossings which return to
their initial endpoint can be deleted. Each complete crossing
costs one unit of length. Thus the inclusion
$X\hookrightarrow X'$ is a quasi-isometry, with the same intrinsic
vertex metrics in both realizations. In particular the restriction
to the base vertices of a quasi-isometric section in $X'$ is a
quasi-isometric section in $X$ with uniformly changed constants. One may also
subdivide edges or change the fixed edge lengths by uniformly
bounded factors.

A path in $X$ of length at most $s$ with both ends in $X_v$ gives
a path in $X_v$ with the same ends and length bounded in terms of
$s$ alone. Indeed, if there are crossings, choose two consecutive
crossings over the same edge of $T$ in opposite directions.
Between them the path lies in the vertex graph on the far side.
The lower incidence inequality bounds the distance of the two
parameters in the edge graph. The upper inequality now gives a
replacement path on the near side. Repeat at most $s/2$ times.
We shall use this argument also for subpaths of longer paths.

\subsection{Cone labels}

For each vertex or edge $x$ of $T$
the cones of $X_x$ correspond bijectively to the groups $D$
with $D\cap G_x\ne1$. Indeed the cone of a peripheral coset
has stabilizer in $G_x$ equal to the conjugate peripheral group.
These groups are precisely the nontrivial $D\cap G_x$.
Each determines $D$ by malnormality of $P$ and determines the coset
since it is self-normalizing in $G_x$. We call $D$ the label of
the cone. The incidence formulas preserve labels.

For a given $D$ let $S_D\subset X$ consist of the cones labelled
$D$ and all crossings between them. The restriction
$\pi|_{S_D}\colon S_D\to T_D$ is a graph isomorphism, since over
each vertex and edge of the subtree $T_D$ there is exactly one
such cone or crossing. It is an isometry even for the distance
induced from $X$, since $\pi$ is $1$-Lipschitz. We call $S_D$
a \emph{cone tree}. Distinct cone trees have distance at least
one. Left translation by $g$ sends $S_D$ to $S_{gDg^{-1}}$,
so the stabilizer of $S_D$ is $N_G(D)=D$. There are finitely many
$G$-orbits of cone trees, since each contains a cone and the
vertex graphs together have only finitely many orbits of cones.

\subsection{Hallways}
Let $f_j$ be consecutive edges of a path in $T$, indexed by an
integer interval. A \emph{hallway} consists of an ordered pair of
vertices in each $X_{f_j}$ and a geodesic between them, called
row $j$. It is \emph{essential} if the path in $T$ has no
backtracking. It is $\rho$-\emph{thin} if corresponding endpoints
of consecutive rows have images at distance at most $\rho$ in the
intrinsic metric of the common vertex graph. For indices $[-m,m]$
the \emph{girth} is the length of row zero. Write $L_j$ for the
length of row $j$.

\subsection{A bound on the girth}
For every $m\ge1$ with $2m+1\ge L$ and every $\rho\ge0$ there
is a bound $B(m,\rho)$ on the girth of any essential
$\rho$-thin hallway indexed by $[-m,m]$.
We first compare two consecutive rows.
Fix $m$ and $\rho$. In a $\rho$-thin hallway
on $[-m,m]$, replace every cone endpoint by an adjacent ordinary
vertex and join the resulting endpoints by a geodesic in the
relative Cayley graph of the edge coset. The new length differs
from $L_j$ by at most one. Corresponding endpoints in consecutive
rows still have images at bounded electric distance in their
common vertex graph, by the incidence inequalities.

We describe paths in the relative Cayley graph of that common
vertex coset. In a relative Cayley graph, a \emph{component} of a
path is a maximal nonempty subpath labelled by peripheral letters
from one peripheral subgroup. It lies in a left coset of that
subgroup. A path is \emph{without backtracking} if different
components use different peripheral cosets. Its \emph{phase vertices}
are the vertices outside the interiors of the components.
A relative geodesic is without backtracking and every component
has one edge, since any two distinct vertices of a peripheral
coset have distance one.

Denote the relative Cayley graph of a vertex or edge coset by
$R_v$ or $R_f$, respectively. For an edge $f$ and endpoint $v$
define $i^{\rm rel}_{f,v}\colon R_f\to R_v$ by the incidence on
ordinary vertices and the following paths, parametrized at constant
speed. For a basis letter use its fixed ordinary
word. For a peripheral edge from $gp$ to $gpc$, $1\ne c\in C$,
use the two attaching paths, the second in reverse, with the
single $Q$-letter $h^{-1}\iota(c)h$ between them. Different peripheral edges
on a row use different cosets in the image, by injectivity on
cones. Consequently the image path is without backtracking and
all its vertices are phase vertices. The row images are
uniform quasi-geodesics. Each edge is replaced
by a path of bounded length, and the lower incidence inequality
bounds the number of whole edges between two given endpoints by
a linear function of their electric distance.

The \emph{depth} of a vertex of a relative row is the smaller
of its electric distances to the two ends. We claim that any
vertex of sufficiently large depth in one row can be matched to
a vertex of the other row so that their images are at uniformly
bounded \emph{ordinary} distance in the common vertex group.
Indeed, bounded coset penetration \cite[Theorem 3.23(1)]{Osin}
puts the phase vertices of each image path and those of a relative
geodesic with the same ends within bounded ordinary distance of
one another in both directions. Join corresponding endpoints of
the two geodesics by relative geodesics. Each vertex on one side
of the resulting geodesic quadrilateral lies within bounded
ordinary distance of a vertex on one of the other three sides
\cite[Corollary 3.33]{Osin}. For a vertex of large depth the two
joining sides are excluded by their bounded electric lengths
and the lower incidence inequality. Apply bounded penetration
on the opposite side. Every vertex on the image path there is
within bounded ordinary distance of the image of a row vertex,
by the choices of ordinary words and attaching paths. This proves
the claim.

By the incidence inequalities and the endpoint bounds, the depth
of the matched vertex tends to infinity with the initial depth.
Also a bound on the electric distance to a specified end of one
row gives a bound on the distance of the matched vertex to the
corresponding end of the other row.

We now relate this calculation to the stabilizer of a segment of $T$.
Consider a sequence of essential $\rho$-thin hallways on $[-m,m]$
with $L_0\to\infty$. In the middle relative row choose two vertices,
one at a fixed distance $d$ from the first end and the other at
distance $d$ from the second end. Choose $d$ large enough to
apply the matching argument successively through all $m$ rows on
each side. More explicitly, the incidence inequalities and the
two endpoint bounds give constants $a\ge1$ and $b\ge0$ such
that an endpoint distance $t$ before matching gives a distance
between $a^{-1}t-b$ and $at+b$ from the corresponding endpoint
after matching. The same constants work at both ends and for
both directions. Choose $d$ so that the first $m$ iterates of
$t\mapsto a^{-1}t-b$ at $d$ exceed the depth required for a match.
The upper inequality then bounds the distances at the chosen
ends independently of the hallway. The resulting vertices $x_j,y_j$ in row $j$ stay at
bounded electric distance from the respective ends. Here and below
the additive bounds may depend on $m$ and $\rho$.

Regard $x_j,y_j$ as elements of $G$ with $x_je=y_je=f_j$.
Then $w_j=x_j^{-1}y_j\in A$. For adjacent indices the elements
$x_j^{-1}x_{j+1}$ and $y_j^{-1}y_{j+1}$ range over finite subsets
of $G$. Indeed the images in the common vertex coset have bounded
ordinary distance, and each incidence on ordinary vertices only
multiplies on the right by $1$ or $t^{-1}$. Pass to a subsequence
on which these increments have constant values $a_j,b_j$,
respectively. Thus
\[
       w_j=a_j w_{j+1} b_j^{-1}.
\]
Fix the values $w_j^*$ from one member of this subsequence and
put $d_j=w_j(w_j^*)^{-1}$. Then $d_j=a_jd_{j+1}a_j^{-1}$.
The elements $r_j=x_0^{-1}x_j$ are fixed throughout the subsequence
since $r_0=1$ and $r_{j+1}=r_ja_j$. Hence
\[
     U=(r_je)_{-m\le j\le m},\qquad
     d_0=r_jd_jr_j^{-1}\in r_j A r_j^{-1}
                    \quad(-m\le j\le m)
\]
give a single segment $U$ through $e$ and elements $d_0\in K_U$.
The length $|w_j|_{\ORel}$ differs from $L_j$ by a bounded amount,
and multiplication by $(w_j^*)^{-1}$ changes it by at most
$|w_j^*|_{\ORel}$. Thus
\begin{equation}\label{G:rows}
                  |d_j|_{\ORel}=L_j+O(1).
\end{equation}
The additive bound can depend on the subsequence. In particular
$K_U$ contains elements of unbounded electric length in $A$,
where $U$ has $2m+1$ edges. This contradicts acylindricity and
proves the bound.

\subsection{Hyperbolicity and fineness}\label{G:finegraph}

For a geodesic interval $J$ in $T$ a section over its vertices
is a map $\sigma\colon V(J)\to X$ with $\pi(\sigma(v))=v$
for every $v\in V(J)$. For $\kappa\ge1$ call it a
$\kappa$-quasi-isometric section if
\[
  \kappa^{-1}d_T(v,w)-\kappa
     \le d_X(\sigma(v),\sigma(w))
     \le \kappa d_T(v,w)+\kappa
       \qquad(v,w\in V(J)).
\]
Consider two such sections over vertices $v_{-m},\ldots,v_m$
in order. Write $V_i$ for the distance of the two section points
in $X_{v_i}$. On each section join consecutive points by a path
of length bounded in terms of $\kappa$. Select one crossing of
$f_i=[v_i,v_{i+1}]$ in the direction of traversal on each path.
Write $E_i$ for the distance in $X_{f_i}$ of the two parameters
so obtained.

The path before a selected crossing starts and ends in $X_{v_i}$,
and the path after it starts and ends in $X_{v_{i+1}}$. Removing
pairs of crossings as above bounds the corresponding intrinsic
distances in terms of $\kappa$. Thus the edge rows are
$\rho_\kappa$-thin for some $\rho_\kappa$, and the incidence
inequalities give a constant $b_\kappa$ such that
\[
 C_{\rm inc}^{-1} E_i-b_\kappa\le V_i,V_{i+1}\le C_{\rm inc} E_i+b_\kappa .
\]
Here $C_{\rm inc}$ is the incidence constant, independent of $\kappa$.

Choose $m\ge2$ with $2m-1\ge L$. Apply the girth bound to the
rows $-m,\ldots,m-2$, centered at $-1$. We obtain
\[
 V_0\le C_{\rm inc} B(m-1,\rho_\kappa)+b_\kappa .
\]
Taking the threshold strictly above this bound gives the
Bestvina--Feighn flaring condition with factor two for every
$\kappa$ \cite[Definition 2.58]{KS}. Indeed, no pair of sections
over this interval can have central distance above the threshold.
The same argument applies to sections in $X'$ by the comparison
of sections above, since the vertex distances agree. Therefore
$X'$ is hyperbolic by \cite[Corollary 2.63(3)]{KS}, and $X$ is
hyperbolic as well.

Form $Y$ by collapsing each $S_D$ to one vertex, retaining all
other edges with their lengths. The quotient map $q\colon X\to Y$
is a quasi-isometry. A path in $Y$ lifts at a cost of at most $2L$
per visit to a collapsed vertex, and possibly at its two ends,
since the cone trees have diameter at most $2L$. Successive visits
are separated by distance at least one on a geodesic. Hence $Y$
is hyperbolic. Likewise a simple circuit of $n$ edges lifts to
a circuit of length at most $(2L+1)n$ by joining the two points
over each collapsed vertex within the corresponding cone tree.
For any such vertex the complementary part of the lifted circuit
joins its two ordinary neighbors while avoiding that cone tree.

In a vertex graph $X_v$, suppose two ordinary neighbors of a cone
are joined by a path of length at most $s$ avoiding that cone.
Their ordinary distance in the vertex coset is bounded in terms
of $s$. Indeed for distinct neighbors take a simple such path
and replace each passage through a cone by one peripheral letter.
This gives a relative path without backtracking of length at
most $s$, hence a quasi-geodesic with constants depending only
on $s$. None of its components uses the coset of the omitted cone.
Compare with the single peripheral letter joining the neighbors.
By \cite[Theorem 3.23(2)]{Osin} this letter has bounded ordinary
length, since there is no corresponding component on the path.

Use the chosen generators of $H$ together with $t$ to measure
ordinary distance in $G$. Let $x,y$ be ordinary vertices adjacent
to $S_D$ by spokes. We prove that their ordinary distance in $G$
is bounded in terms of $s$ whenever there is a path of length at
most $s$ between them in $X\setminus S_D$. First replace each
crossing at a cone by an ordinary crossing. Choose any ordinary
vertex joined by a spoke to its parameter in the edge graph.
The two incidence images of that spoke connect the ends of the
old crossing to the ends of the new one at bounded cost. Only
the original cone label is used, so the new path avoids $S_D$.

We next remove backtracking in the projection to $T$. Take two
consecutive crossings of the same edge $f$ in opposite directions,
with ordinary parameters $p,q$. The intervening path in the far
vertex graph bounds $d_{X_f}(p,q)$ by the lower incidence inequality.
Choose a geodesic from $p$ to $q$ in $X_f$. If it avoids the cone
labelled $D$, or if this cone is absent, its image on the near
side avoids $S_D$ and replaces the two crossings and the intervening
path.

Otherwise let $p',q'$ be the ordinary neighbors just before and
after the cone on this geodesic. The part from $p$ to $p'$ and
the part from $q'$ to $q$ avoid that cone. Map both parts to the
far side and add the two attaching paths at the images of $p',q'$.
Together with the original intervening path this gives a path of
bounded length between neighbors of the far cone, avoiding that
cone. By the preceding local argument the two neighbors have
bounded ordinary distance. Undo the bounded attaching paths.

Since ordinary balls in $H$ are finite and the two edge
homomorphisms are injective, there are only finitely many
possibilities for $(p')^{-1}q'$ in $A$. This bounds the
ordinary distance of $p',q'$ in the edge coset. Replace the two
spokes between them by a bounded ordinary path before mapping
the geodesic to the near side. This removes the two crossings
and avoids $S_D$. At each step the new length is bounded in
terms of the old one, and the number of crossings decreases.

The remaining crossings follow the geodesic from $\pi(x)$ to
$\pi(y)$, which lies in $T_D$. We argue by induction on their
number. If there are none, use the local argument. Otherwise
let $p$ be the parameter of the first crossing over $f$.
The initial path from $x$ to the near image of $p$, together
with the spoke at $x$, bounds the distance in $X_f$ from the
cone labelled $D$ to $p$ by the lower incidence inequality.
Join this cone to $p$ by an edge-graph geodesic, and let $c$ be
its first ordinary vertex. The remaining part from $c$ to $p$
avoids the cone. On the near side its image and the attaching
path at the image of $c$, together with the initial path, join
$x$ to a neighbor $x'$ of the near cone without passing through
it. Thus $x,x'$ are at bounded ordinary distance. The ordinary
crossing at $c$ and the two attaching paths give a bounded
ordinary distance in $G$ from $x'$ to a neighbor of the far cone.
From that neighbor take the reverse attaching path, then the far
image of the part from $c$ to $p$, and resume the given path.
This path to $y$ avoids $S_D$ and has one fewer crossing. Both
procedures have at most $s$ steps, so all the bounds depend
only on $s$ and the fixed graphs, as required.

It remains to prove that $Y$ is fine and to determine the infinite vertex stabilizers.
Every ordinary vertex of $Y$ has finite degree, since there are
finitely many ordinary generators and peripheral representatives.
For a simple circuit of $n$ edges entering a collapsed vertex
from a given ordinary vertex, the two preceding arguments bound
the ordinary distance in $G$ to the next vertex in terms of $n$.
An ordinary ball in $G$ is finite, and for a given ordinary
neighbor there is only one spoke to that collapsed vertex.
Thus at every step there are finitely many continuations of a
circuit through a given edge, proving fineness.

The graph $Y$ is connected and has finitely many $G$-orbits
of edges. The action of $G$ is free on ordinary vertices.
The group is torsion-free, since a finite-order element fixes a
vertex of $T$ and the vertex groups are torsion-free. Hence no
edge with ordinary endpoints can be inverted, and a spoke cannot
be inverted since its endpoints have different types. Every
edge stabilizer is therefore trivial. The infinite vertex
stabilizers are precisely the conjugates of $P$. This proves that
$G$ is hyperbolic relative to $P$.

\subsection{Relative quasiconvexity of the base group}
To prove the assertion about $H$ we construct a retraction onto the graph corresponding to $H$.
For each edge $f$, now oriented from $u$ to $v$ in either
direction of traversal, write
\[
 i_{f,u}\colon V(X_f)\to V(X_u),\qquad
 i_{f,v}\colon V(X_f)\to V(X_v)
\]
for its incidences. Choose a map $\rho_f\colon V(X_u)\to V(X_f)$
such that for every $x\in V(X_u)$ the vertex $i_{f,u}(\rho_f(x))$
is nearest to $x$ in $i_{f,u}(V(X_f))$. Such a choice is possible
since distances belong to $\tfrac12\ORN_0$. Put
\[
 p_f=i_{f,v}\circ\rho_f\colon V(X_u)\longrightarrow V(X_v).
\]
The incidence images are uniformly quasiconvex by the
quasi-isometric embedding property. Nearest point projections
to these sets are uniformly coarsely Lipschitz by thin
quadrilaterals. Thus the same is true of the maps $p_f$.
Injectivity of the incidences gives
$p_f(i_{f,u}(a))=i_{f,v}(a)$ for every $a\in V(X_f)$,
including the cones.

Fix an odd integer $s\ge\max\{L,3\}$. If
$f_1,\ldots,f_s$ is a geodesic from $v_0$ to $v_s$ in $T$, put
\[
 p_{[v_0,v_s]}=p_{f_s}\circ\cdots\circ p_{f_1}
       \colon V(X_{v_0})\longrightarrow V(X_{v_s}).
\]
We claim that the diameters of the images of all these maps
are uniformly bounded. Suppose otherwise and choose a sequence
of such segments and pairs of inputs whose images have distance
tending to infinity. For one input $x_0$, put
$a_j=\rho_{f_j}(x_{j-1})$ and $x_j=p_{f_j}(x_{j-1})$,
$1\le j\le s$. For the other input use $a'_j,x'_j$.
Join $a_j$ to $a'_j$ by a geodesic in $X_{f_j}$, called row $j$.
The length of the last row tends to infinity.

Consider two successive rows in the common vertex graph.
Their images are uniform quasi-geodesics. At either end, let $x$
be the endpoint of the earlier image and $p$ the corresponding
endpoint of the later one. For every vertex $z$ of the later row
in vertex coordinates,
\[
                         d(x,p)\le d(x,z).
\]
Here $d$ is the distance in the common coned graph, and $z$ is
the image of an edge-graph vertex. By hyperbolicity, every such $z$
is within a fixed distance $b$ of the earlier image or one of the
two geodesics joining corresponding endpoints. We may enlarge $b$
to use vertices of the earlier image. If $d(z,[x,p])\le b$, then
\[
 d(x,z)+d(z,p)\le d(x,p)+2b,\qquad d(z,p)\le 2b.
\]
Thus a vertex whose distances from both endpoints tend to infinity
must be within $b$ of the earlier image. Moreover
$d(z,p)\le 2d(z,x)$, so the matching vertex is also arbitrarily
far from the two ends. These assertions pass to the edge graphs
by the uniform quasi-isometry inequalities.

For completeness, let $z,z'$ be images of vertices of the
later row, and let $y,y'$ be images of matching vertices of
the earlier row, at distance at most $b$ from $z,z'$ respectively.
For the corresponding endpoints $x,p$ we have
\[
 d(y,x)\ge \tfrac12 d(z,p)-b,\qquad
 d(y,y')\ge d(z,z')-2b .
\]
The first inequality applies at either end. The incidence
inequalities therefore give uniform lower bounds in the earlier
edge graph of the form $a^{-1}t-c$, $a\ge1$, $c\ge0$, for each
of the two endpoint distances and the mutual distance $t$ in
the later edge graph.

Choose two vertices at one third and two thirds of the last
row, up to an error of one edge. All these distances tend to
infinity. Iterating the inequalities at most $s-1$ times shows
that both vertices can be matched all the way back to the first
row and that the mutual distance tends to infinity in every row.
Follow the two chosen vertices separately under matching and
orient each intervening geodesic from the first matched vertex
to the second. These
subsegments give essential $b$-thin hallways with $s$ rows and
unbounded middle length, contrary to $B((s-1)/2,b)$. This proves
the uniform diameter bound.

Take the vertex $o=H$ as root. Using the same composition for
paths of any length, define
\[
 R\colon V(X)\longrightarrow V(X_o),\qquad
 R|_{V(X_v)}=p_{[v,o]},\qquad p_{[o,o]}=\mathrm{id}_{V(X_o)}.
\]
On the vertex set of every vertex graph $R$ is coarsely Lipschitz
with the same constants. For paths shorter than $s$ this follows by composition.
For paths of length at least $s$ the last $s$ projections have
uniformly bounded image. The two endpoints of every crossing have
equal images under $R$. Indeed, orient $f$ from $u$ to $v$
towards $o$. For $a\in V(X_f)$ we have
\[
 R(i_{f,u}(a))=p_{[v,o]}(p_f(i_{f,u}(a)))
              =p_{[v,o]}(i_{f,v}(a))=R(i_{f,v}(a)).
\]

Let $q\colon X\to Y$ be the collapse of the cone trees of
the preceding subsection. Each such tree meets $X_o$ in at most
one vertex, so $q|_{X_o}\colon X_o\to Y$ identifies $X_o$ with
a subgraph of $Y$. Every edge of a cone tree is a crossing, so $R$ is constant on
the vertices of every cone tree.
It therefore induces a retraction
\[
 \overline R\colon V(Y)\longrightarrow V(X_o),\qquad
                      \overline R(q(x))=R(x).
\]
The images of the endpoints of each edge of $Y$ are at uniformly
bounded distance. Summing along paths and using the positive lower
bound on edge lengths gives a quasi-isometric embedding of $X_o$
in $Y$. The subgraph $X_o$ is connected, $H$-invariant and has
finitely many $H$-orbits of edges. Giving each edge length one changes both path
metrics by a factor of at most two. By the fine graph criterion
\cite[Definition 1.3 and Theorem 1.7]{MPW}, $H$ is relatively
quasiconvex in $G$. This completes the proof of
Theorem~\ref{G:elliptic}.\hfill$\square$

\section{Passing relative quasiconvexity to Magnus subgraphs}\label{G:sec:transfer}

The argument in this section follows the method of
\cite[Section 5.4]{OL}, with the estimates made in relative word
metrics.

We first give a length estimate for paths in a tree.
For a finitely generated group $Q$ hyperbolic relative to a finite
family of subgroups, denote by
$d_{\ORel}$ the word metric with respect to a fixed finite generating
set of $Q$ together with all the elements of the peripheral subgroups.

\begin{lemma}\label{G:transferadd}
Let $J$ be a finitely generated free relatively quasiconvex subgroup
of $Q$. Suppose that the intersections of $J$ with conjugates of the
peripheral subgroups are cyclic or trivial. Let $T$ be a simplicial
tree on which $J$ acts freely and cocompactly, and let
$\eta\colon V(T)\to Q$ be a $J$-equivariant map, where $J$ acts on
$Q$ by left multiplication. There is a constant $D$ such that, for
any vertices $x,y$ of $T$ and any vertex $z$ on $[x,y]$,
\[
 d_{\ORel}(\eta(x),\eta(z))+d_{\ORel}(\eta(z),\eta(y))
 \le d_{\ORel}(\eta(x),\eta(y))+D .
\]
\end{lemma}

\begin{proof}
Fix a vertex $o$ of $T$. Take a finite generating set of $J$ and
representatives of the $J$-conjugacy classes of its nontrivial
intersections with conjugates of peripheral subgroups of $Q$.
By \cite[Theorems 9.1 and 10.1]{Hr} there are finitely many such
representatives and the inclusion of $J$ in $Q$ is a quasi-isometric
embedding for the corresponding relative word metrics.
The map $J\to Q$, $j\mapsto\eta(jo)=j\eta(o)$, is at bounded
$d_{\ORel}$-distance from this inclusion.

Let $j_0,\ldots,j_n$ be the successive vertices of a relative
geodesic in $J$. The points $\eta(j_i o)$ lie at uniformly bounded
distance from a relative geodesic in $Q$ between the two end images,
by the Morse lemma. The segments $[j_i o,j_{i+1}o]$ cover
$[j_0o,j_no]$. The image under $\eta$ of the vertices of each of
these segments has uniformly bounded diameter in $d_{\ORel}$.
For an ordinary generator this follows by equivariance and finiteness.
For a letter in a cyclic representative $\langle c\rangle$, translate
the segment to $[o,c^m o]$. Every vertex of this segment is at
bounded tree distance from some $c^i o$, independently of $m$, by
projection to the axis of $c$. The map $\eta$ is Lipschitz since
there are finitely many edge orbits, and $\langle c\rangle$ has
bounded relative diameter in $Q$.

Thus the image of each vertex of $[j_0o,j_no]$ lies at uniformly
bounded distance from the geodesic between the end images.
Every vertex of $T$ is at bounded distance from $Jo$. Replacing $x,y$
by nearby vertices of $Jo$ changes the tree segment by bounded
Hausdorff distance, and the corresponding geodesics in $Q$ are
at bounded Hausdorff distance by hyperbolicity. The triangle
inequality now gives the assertion.
\end{proof}

\subsection{Tree domains}
Let $X_0$ be obtained from a finite connected graph $\Sigma$
by attaching a disc along a nonconstant immersion
$\lambda\colon S^1\to\Sigma$. Let $C$ be a Magnus subgraph of
$\Sigma$ and $v$ a vertex of $C$. By the Freiheitssatz
\cite[Theorem 2.6]{OL}, the homomorphism
$\pi_1(C,v)\to\pi_1(X_0,v)$ induced by inclusion is injective.
This applies also when the omitted edge separates $\Sigma$.

Let $p\colon Y\to X_0$ be an infinite cyclic cover and let
$\tau\colon Y\to Y$ generate its group of deck transformations.
A \emph{tree domain} for $p$ is a connected subcomplex $Z$ of $Y$
whose translates cover $Y$, such that $Z\cap\tau Z$ is connected
and nonempty and, for every open cell $e$ of $Y$, the set
$\{i\in\ORZ:\tau^i e\subset Z\}$ is an interval of integers.
This is a $\ORZ$-domain in the terminology of \cite[Definition 4.1]{OL}.

When $Z$ has one face, the two overlaps $Z_-=Z\cap\tau^{-1}Z$
and $Z_+=Z\cap\tau Z$ are graphs. If both are Magnus subgraphs
of the $1$-skeleton of $Z$, we call the corresponding decomposition
of $\pi_1X_0$ a \emph{Magnus HNN splitting}. Its base group is
$\pi_1Z$. Choose a vertex $v$ of $Z_-$ and paths in $Z$ from
a fixed base point to $v$ and $\tau(v)$. The inclusions and these
paths identify $\pi_1(Z_-,v)$ and $\pi_1(Z_+,\tau(v))$ with subgroups
of $\pi_1Z$. The associated isomorphism is
\[
 (\tau|_{Z_-})_*\colon\pi_1(Z_-,v)\longrightarrow\pi_1(Z_+,\tau(v)),
 \qquad [\gamma]\longmapsto[\tau\circ\gamma],
\]
induced by $\tau|_{Z_-}\colon Z_-\to Z_+$.

\begin{prop}\label{G:pass}
Suppose $p\colon Y\to X_0$ has a finite tree domain $Z$ with one
face giving a Magnus HNN splitting with base group $H=\pi_1 Z$
and ambient group $G=\pi_1 X_0$. Suppose that $G$ is torsion-free and hyperbolic relative to a
subgroup $P\le H$ carried by the image of the attaching circuit in
$Z$. Here this means that, after a change of base point, $P$ is
contained in the image in $H$ of the fundamental group of that graph.
Suppose that $H$ is relatively quasiconvex in $G$ and that
$H\cap gPg^{-1}$ is cyclic or trivial for $g\in G\setminus H$.
Give $H$ the induced peripheral structure. Suppose that the
fundamental group of each Magnus subgraph of $Z^{(1)}$ is relatively
quasiconvex in $H$ and meets each $H$-conjugate of $P$ in a cyclic
or trivial subgroup. Then the fundamental group of each Magnus
subgraph of $\Sigma$ is relatively quasiconvex in $G$ and meets
each $G$-conjugate of $P$ in a cyclic or trivial subgroup.
\end{prop}

\begin{proof}
Fix a connected Magnus subgraph $C$ of $\Sigma$ and an edge $f$
traversed by $\lambda$ and omitted by $C$. The inverse image of
$C$ in $Z$ may be disconnected. We first enlarge the graph so
that for each of the two overlaps there is a connected Magnus
subgraph containing that overlap and all the lifted edges of $C$
in the new domain.

\smallskip
\noindent\emph{Enlargement of the domain.}
Choose a vertex $v_*$ of $C$ as base point and a spanning tree
$T_0$ of $\Sigma$. Number the lifts of $T_0$ by the integers so
that $\tau$ increases the number by one. The lift of a vertex $v$
in the $i$-th tree is denoted by $(v,i)$ and has height $i$.
For a fixed orientation of $f$, denote by $f_i$ the lift whose
initial vertex has height $i$. Let $m$ and $M$ be the least and
greatest indices of the lifts of $f$ traversed in either direction
by the attaching circuit of the face of $Z$. Remove from $Z$ just
the open edges $f_i$ with $i\notin[m,M]$, keeping all vertices.

Adjoin to $X_0$ a parallel copy of each edge of $T_0$ and a loop
at $v_*$. Call the resulting complex $X'$ and put
$G'=\pi_1(X',v_*)$. Collapsing $T_0$ gives
$G'=G*F(\mathcal Y)$, where $\mathcal Y$ consists of the new
edges with chosen orientations. Extend the cover to $p'\colon Y'\to X'$ by adding
a copy of the new tree at each height $i$ and a lift of the new
loop from $(v_*,i)$ to $(v_*,i+1)$. Denote the extended deck
transformation by $\tau'\colon Y'\to Y'$.

Choose a finite interval $\mathcal I$ of integers containing all
heights of vertices of $Z$ in its interior. Complete the trimmed subcomplex
to a subcomplex $Z'$ of $Y'$ by taking the new trees at every
height in $\mathcal I$ and all the new loop edges between consecutive
heights in $\mathcal I$.
For every cell the set of indices of its occurrences is still
an interval. The new edges connect $Z'$ and each of the overlaps
\[
 E_-=Z'\cap(\tau')^{-1}Z',\qquad E_+=Z'\cap\tau' Z'.
\]
In particular $Z'$ is a tree domain for $p'$. Both overlaps
are graphs since $Z'$ has just one face. The graph $E_-$
omits $f_M$ and $E_+$ omits $f_m$. Put
\[
 R_-=(Z')^{(1)}\setminus\mathring f_M,\qquad
 R_+=(Z')^{(1)}\setminus\mathring f_m .
\]
Then $E_-\subset R_-$ and $E_+\subset R_+$. These two connected
Magnus subgraphs $R_-$ and $R_+$ of $Z'$ coincide if $m=M$.
Both contain all the lifts in $Z'$ of individual edges of $C$.

The deck transformation restricts to an isomorphism $\tau'|_{E_-}\colon E_-\to E_+$.
Form $W$ from $Z'$ and $E_-\times[0,1]$ by the attaching maps
$\iota_-,\iota_+\colon E_-\to Z'$ given by
$\iota_-(x)=x$ and $\iota_+(x)=\tau'(x)$ at $0$ and $1$,
respectively. For a vertex $v$ of $E_-$ the homomorphisms
$(\iota_\pm)_*\colon\pi_1(E_-,v)\to\pi_1(Z',\iota_\pm(v))$
are injective by the Freiheitssatz applied to $R_\pm$.
The map $q\colon W\to X'$ given by $p'$ on $Z'$ and by
$q(x,t)=p'(x)$ on the cylinder is a homotopy equivalence
by \cite[Definition 4.1 and Proposition 4.3]{OL}. We use the HNN
splitting of $G'$ thus obtained. Call the edges of $Z'$ horizontal
and the edges $\{x\}\times[0,1]$ over vertices $x$ of $E_-$ vertical.

\smallskip
\noindent\emph{A length estimate for horizontal paths.}
For a vertex $v$ of $\Sigma$ let $s_v$ be the path in $T_0$
from $v_*$ to $v$. Let $\operatorname{Path}(W)$ be the set of finite
edge paths of $W$, including constant paths at vertices. Define
$\ell\colon\operatorname{Path}(W)\to G'$ by
\[
 \ell(\alpha)=[s_{q(x)}\,q(\alpha)\,s_{q(y)}^{-1}]
 \quad\text{if $\alpha$ goes from $x$ to $y$.}
\]
Labels multiply under concatenation. Vertical edges have label $1$,
and a path in $E_-$ and its image under $\tau'$ have the same
label.

Choose a finite symmetric generating set $S$ of $G$. For $G$ and
$G'$ use the word metrics given by $S\cup P$ and
$S\cup P\cup\mathcal Y\cup\mathcal Y^{-1}$, respectively. The
first is the restriction of the second by the free product normal
form. Write $|g|_{\ORel}$ for the resulting length and define
$\|\cdot\|\colon\operatorname{Path}(W)\to\ORN\cup\{0\}$ by
$\|\alpha\|=|\ell(\alpha)|_{\ORel}$.

We claim that there is a constant $D$ such that, if $\rho\alpha$
is a reduced path in $R_-$ or in $R_+$, then
\begin{equation}\label{G:transferpath}
                  \|\rho\|+\|\alpha\|\le\|\rho\alpha\|+D .
\end{equation}
In either graph each connected component formed by the old edges and
their endpoints is a Magnus subgraph of $Z^{(1)}$. Its fundamental
group, identified with a subgroup of $G$ by the labels of loops at
a fixed vertex, is relatively quasiconvex in $G$ by transitivity.
Its intersections with conjugates of $P$ are cyclic or trivial by
the two intersection hypotheses, after conjugating the group into
$H$. Apply Lemma~\ref{G:transferadd} with $Q=G$ to the universal
covering tree of each component. For $\eta$ take the map from the
vertices of this tree to $G$ assigning to a vertex the label of
the projection of the path from a fixed lift of the base vertex
to that vertex. This is equivariant for the deck action. Lifting
a reduced old path to the tree gives \eqref{G:transferpath} for
that path, with a common constant for all the components.

Write a reduced path in either graph as a product of old paths
separated by single new edges. If two successive new letters are
inverses and the intervening old path has label $1$, its endpoints
project to the same vertex of $\Sigma$ and have the same height,
since the projected loop is null-homotopic in $X_0$. Thus the old
path is a loop. By injectivity it is empty, and the two new edges
cancel, a contradiction. By the free product normal form the norm
of the whole path is the number of new edges plus the sum of the
norms of all the old paths. At most one old path is divided into
two parts at the junction of $\rho$ and $\alpha$. This proves
\eqref{G:transferpath}.

\smallskip
\noindent\emph{Reduction of paths.}
Choose a vertex $z_*$ of $Z'$ over $v_*$.
We recall Britton's lemma in the form we need. A vertical edge
traversed from $E_-$ to $E_+$ has sign $+$ and the reverse
traversal has sign $-$. For a crossing of sign $\epsilon$ call
$E_{-\epsilon}$ the departure graph and $E_\epsilon$ the arrival
graph. A \emph{pinch} consists of two successive vertical crossings
of opposite signs with an intervening horizontal path homotopic
in $Z'$ relative to its endpoints to a path in the arrival graph
of the first crossing. Replace the intervening path by such a path
and move it across the cylinder. This removes the two crossings.
A null-homotopic edge loop with at least one vertical edge has a
pinch. Indeed, fix a vertex $u$ in $E_-$ and join it to each
vertex $x$ of $E_-$ by a path $a_x$ in $E_-$. The positive
vertical edge $v_x$ over $x$ is homotopic relative to its endpoints
to $a_x^{-1}v_u\tau'(a_x)$. Using these expressions and fixed
paths in $Z'$ from $z_*$ to $u$ and $\tau'(u)$ gives the ordinary
HNN word, for which Britton's lemma gives exactly the stated pinch.

Put $F=\pi_1(C,v_*)\le G$. For each vertex $v$ of $C$ fix a
path $d_v$ in $C$ from $v_*$ to $v$, taking $d_{v_*}$ constant.
For each connected component $J$ of $(p|_{Z^{(1)}})^{-1}(C)$
choose a vertex $b_J$ and denote by $F_J\le F$ the image of
\[
 \pi_1(J,b_J)\longrightarrow F,\qquad
 [\sigma]\longmapsto[d_{p(b_J)}\,p(\sigma)\,d_{p(b_J)}^{-1}].
\]
Each $J$ is a Magnus subgraph of $Z^{(1)}$. As above, each $F_J$
is relatively quasiconvex in $G$ and meets every conjugate of $P$
in a cyclic or trivial subgroup.

\smallskip
\noindent\emph{Intersections with conjugates of $P$.} Use the
Bass--Serre tree of the splitting of $G'$ given by $W$, viewed
as the tree obtained from the universal cover of $W$ by collapsing
the lifts of the vertex space and projecting the lifted cylinders
onto edges. Let $o$ be the vertex corresponding to a chosen lift
of $z_*$. The subgroup $P$ fixes a vertex, since the whole image
of the attaching circuit is retained in $Z'$. For $g\in G$,
the subgroup $F\cap gPg^{-1}$ fixes the projection of a vertex
fixed by $gPg^{-1}$ onto the convex hull of $Fo$.

Every vertex of this hull is reached from $o$ by lifting a path
$\mu$ starting at $z_*$ all of whose horizontal edges project into
$C$. Indeed, each loop in $C$ at $v_*$ can be represented in $W$
by taking lifts of its edges in $Z'$ and inserting vertical edges
between occurrences of the same vertex, including at the ends.
This uses the interval condition for vertices. The projected paths
in the tree contain all the segments from $o$ to $Fo$.

Fix such a path $\mu$, with terminal vertex $b$ in $W$. If $k\in F$
fixes the corresponding tree vertex, let $\gamma_k$ be a loop in
$W$ representing $k$ obtained as above. The path
$\mu^{-1}\gamma_k\mu$ has both ends over the same tree vertex
when lifted from the end of the chosen lift of $\mu$. Hence all
its crossings can be removed by pinches, since any nonconstant
closed path in a tree backtracks. In fact two successive crossings
that backtrack use the same lifted cylinder. The horizontal path
between them is homotopic with endpoints fixed to a path along
its boundary, since the lifted vertex space is simply connected.
At each step tighten the
intervening horizontal path. It lies in $R_\epsilon$, where
$\epsilon$ is the sign of the first crossing of the pinch.
It coincides with the reduced path in $E_\epsilon$ homotopic
to it in $Z'$, by injectivity of $\pi_1R_\epsilon$ in $\pi_1 Z'$.
Thus moving it across the cylinder preserves its projection into
$C$. The final horizontal loop lies in the component $J$ containing
$b$ if it has an edge. If there is no such component the stabilizer
is trivial. Otherwise choose a fixed path $c$ in $J$ from $b$ to $b_J$
and put $a=[q(\mu)p(c)d_{p(b_J)}^{-1}]\in F$. The stabilizer
in $F$ of the chosen tree vertex is contained in $aF_Ja^{-1}$.
In particular the same conjugator works for every $k$ in this
stabilizer. Applying this
to the projected fixed vertex proves the intersection assertion.

\smallskip
\noindent\emph{Relative quasiconvexity.}
Let $\gamma$ be a reduced loop in $C$ based at $v_*$. Represent
it by an edge loop in $W$ based at $z_*$, taking the edges of
$\gamma$ in order and inserting vertical edges between occurrences
of the same vertex as needed. This is possible since every edge
of $C$ has a lift in $Z'$ and the occurrences of each vertex form
an interval. Among such loops take one with the least number of
vertical edges and, subject to this, with the least sum over these
edges of the numbers of horizontal edges following them. Write it as
\[
             \alpha=\alpha_0 r_1\alpha_1\cdots r_l\alpha_l ,
\]
where $r_1,\ldots,r_l$ are the vertical edges. Each horizontal
piece $\alpha_i$ is reduced and belongs to both $R_-$ and $R_+$.
For $i\ge1$, if $\alpha_i$ is nonempty its first edge lies outside
the arrival graph of $r_i$. Otherwise one can move this edge across
the cylinder to precede $r_i$, decreasing the second minimum.

We claim that $\alpha$ has no pinch. If $r_i\alpha_i r_{i+1}$
were a pinch, choose a reduced path in the arrival graph $E_\epsilon$
of $r_i$ homotopic to $\alpha_i$ relative to its endpoints in $Z'$.
Both paths lie in $R_\epsilon$. By injectivity of its fundamental
group they are homotopic there and, being reduced, coincide.
For a nonempty $\alpha_i$ this contradicts the preceding paragraph.
If $\alpha_i$ is empty the crossings cancel, contrary to minimality.

Put $n=|\ell(\alpha)|_{\ORel}$. There is a loop at $z_*$ representing
$\ell(\alpha)$ with the number of crossings plus the sum of the
norms of its horizontal pieces bounded by a constant times $n$.
Indeed, represent the finitely many generators in $S$ by fixed
loops using the isomorphism $q_*\colon\pi_1(W,z_*)\to G'$.
Each letter of $P$ can be represented by a fixed path from $z_*$
to the attaching circuit, a horizontal loop on its image and the
inverse fixed path, since $P$ is carried by that image. The norm
of the horizontal loop is bounded independently of the letter by
the triangle inequality, as the letter has length at most one.
Concatenate these representatives along a shortest relative word.
Remove pinches from this loop until none remains. This does not increase the sum
of the norms $\|\cdot\|$ of the horizontal pieces. Indeed, moving
an overlap path across the cylinder preserves its label, and joining
horizontal pieces can only decrease the sum of the norms. Write
the resulting loop as
\[
              \beta=\beta_0 t_1\beta_1\cdots t_k\beta_k ,
 \qquad k+\sum_{i=0}^k\|\beta_i\|=O(n),
\]
where the $t_i$ are vertical edges.

Apply Britton's lemma to $\beta^{-1}\alpha$. If at least one
crossing remains, then, since neither word has a pinch, the
only possible first pinch is at
$t_1^{-1}\beta_0^{-1}\alpha_0 r_1$. Thus $t_1$ and $r_1$ have
the same sign and $\beta_0^{-1}\alpha_0$ can be replaced by a
reduced path in their common departure graph. Moving it across
the cylinder gives a reduced path $\delta_1$ in their common
arrival graph, from the endpoint of $t_1$ to that of $r_1$.
At each subsequent pinch replace the intervening path
$\beta_i^{-1}\delta_i\alpha_i$ by a reduced path in the common
departure graph and denote its copy in the arrival graph by
$\delta_{i+1}$. Continuing, we get $k=l$,
since otherwise one word would have crossings left and no pinch
would be possible. Corresponding crossings have the same sign.
With $\delta_0$ and $\delta_{l+1}$ the constant paths at $z_*$,
we obtain
\[
        \ell(\delta_i)\ell(\alpha_i)
              =\ell(\beta_i)\ell(\delta_{i+1})
                 \qquad(0\le i\le l).
\]
For the last equality the remaining horizontal loop is trivial
in the vertex group. This also gives the equality when $l=0$.

For $i\ge1$ the path $\delta_i\alpha_i$ is reduced in the graph
$R_\epsilon$ corresponding to the sign $\epsilon$ of $r_i$.
Indeed, $\delta_i$ lies in $E_\epsilon$ and the first edge of
$\alpha_i$, if any, lies outside $E_\epsilon$. By \eqref{G:transferpath},
\[
 \|\delta_i\|+\|\alpha_i\|
 \le \|\delta_i\alpha_i\|+D
 \le \|\beta_i\|+\|\delta_{i+1}\|+D .
\]
For $i=0$ the triangle inequality suffices. On summing, the
terms $\|\delta_i\|$ cancel and we get
\[
 \sum_{i=0}^l\|\alpha_i\|\le
 \sum_{i=0}^l\|\beta_i\|+D(l+1)=O(n+1).
\]
It remains to estimate length in $F$. For each $J$ take representatives
of the $F_J$-conjugacy classes of nontrivial subgroups
$F_J\cap hPh^{-1}$, $h\in G$. There are finitely many by
\cite[Theorem 9.1]{Hr}. For every representative replace it
by $F\cap hPh^{-1}$, and from the resulting list retain one
member of each $F$-conjugacy class. Denote the resulting family
by $\mathcal L$. Fix a finite generating set of $F$ and write
$|\cdot|_{\mathcal L}$ for the word length obtained by adjoining
all elements of the groups in $\mathcal L$.

For a horizontal piece $\alpha_i$ with initial and terminal
vertices $b,b'$ respectively, put
\[
 u_i=[d_{q(b)}\,q(\alpha_i)\,d_{q(b')}^{-1}]\in F .
\]
We claim that $|u_i|_{\mathcal L}\le K(\|\alpha_i\|+1)$ with
a uniform constant $K$. This is immediate for an empty piece.
Otherwise $\alpha_i$ lies in a component $J$ as above. Close
it to a loop at $b_J$ by fixed paths in $J$ from $b_J$ to
$b$ and $b'$. The corresponding element of $F_J$ has relative
length in $G$ at most $\|\alpha_i\|+O(1)$ since there are only
finitely many closing paths and changes of base point. By
\cite[Theorem 10.1]{Hr}, its relative length in $F_J$ with
respect to a finite generating set and the representatives chosen
for $F_J$ is $O(\|\alpha_i\|+1)$. Every such relative letter
has bounded $|\cdot|_{\mathcal L}$-length, since each of the
finitely many representatives lies in a fixed $F$-conjugate
of a member of $\mathcal L$. Removing the closing paths and
changing to $d_{q(b)},d_{q(b')}$ multiplies on the two sides
by elements of fixed finite subsets of $F$. This proves the claim.

Since vertical edges project to points, $[\gamma]=u_0\cdots u_l$.
Consequently
\[
 |[\gamma]|_{\mathcal L}
 \le K\sum_{i=0}^l(\|\alpha_i\|+1)
 =O(n+1).
\]
Conversely every letter for this relative metric of $F$ has
bounded relative length in $G$. The inclusion $F\to G$ is
therefore a quasi-isometric embedding for these metrics.
Each member of $\mathcal L$ is a full intersection of $F$ with
a conjugate of $P$, and the members are pairwise nonconjugate
in $F$. By Lemma~\ref{G:criterion}, $F$ is relatively
quasiconvex in $G$.
\end{proof}

\section{The cyclic cover and the proof at primitivity rank two}\label{G:sec:domain}
We now prove Theorem~\ref{G:geo-main}.
Let $\Sigma$ be a finite connected graph and let
$\lambda\colon S^1\to\Sigma$ be a nonconstant immersed circuit.
Write $X_0=\Sigma\cup_\lambda D^2$. Take the base point at a
marked vertex on the circuit and write $w=[\lambda]\in F=\pi_1\Sigma$.
We assume $\pi(w)=2$. As before, $K\le F$ is the maximal rank-two
subgroup containing $w$ as a nonprimitive element, and $P$ is its
image in $G=\pi_1X_0$. We prove both assertions simultaneously.
Let $S_\lambda$ be the subgraph traversed by $\lambda$, let
$V(S_\lambda)$ be its vertex set and let $|\lambda|$ count the
edges traversed with multiplicities. We induct lexicographically on
\[
              (|\lambda|-|V(S_\lambda)|,\ \ORrk F).
\]
The first coordinate is nonnegative.

When $\ORrk F=2$ we have $P=G$. Every Magnus subgroup is cyclic
or trivial, and relative quasiconvexity is immediate. Henceforth
$\ORrk F\ge3$.
\subsection{The choice of a tree domain}
Choose an epimorphism $\chi\colon F\to\ORZ$ with $\chi(w)=0$,
satisfying also \eqref{G:kill}. It induces an
epimorphism $\bar\chi\colon G\to\ORZ$, $u\langle\!\langle w\rangle\!\rangle\mapsto\chi(u)$. Let $p\colon Y\to X_0$ be
the cover corresponding to $\ker\bar\chi$ and
$\widetilde\Sigma=p^{-1}(\Sigma)$. Denote by $\tau\colon Y\to Y$
the deck transformation corresponding to $1\in\ORZ$. A lift
$\widetilde\lambda\colon S^1\to\widetilde\Sigma$ exists since
$\chi(w)=0$. We may translate this lift when choosing a domain.

We recall the argument of \cite[Lemmas 8.2 and 8.3]{OAI} for the
prescribed $\chi$. First choose a finite tree domain $D$ for
$p|_{\widetilde\Sigma}\colon\widetilde\Sigma\to\Sigma$ such that
$D\cap\tau D$ is a tree. To justify existence, number the lifts
of a spanning tree of $\Sigma$ by $\ORZ$ so that $\tau$ raises the
number by one. Start with all vertices at levels $0,\ldots,n$
and all edges between these levels. For $n$ sufficiently large
the lifts of each cell type occur on a nonempty interval, and
both this subgraph and its overlap with its translate are connected.
Indeed, translates of a fixed path raising the level by one
connect successive levels away from the ends. Copies of a fixed
oriented edge of positive increment, joined by paths in the lifted
trees, reach the interior from below. The inverse edge does the
same from above. The overlap is described by levels $1,\ldots,n$,
so the same argument applies there.

Minimize the number of edges among all finite connected domains
with the interval property and connected nonempty overlap, allowing
arbitrary intervals for the different cell types. If the
overlap has a simple circuit, translate it upwards until some
edge on it has no next translate in the domain. At the last
position the circuit still lies in the overlap. Deleting that
open edge from the domain deletes just that edge from the overlap,
preserving connectivity and all interval conditions. In fact the
deleted edge has a preceding translate in the domain, and its
next translate is absent. Its deletion therefore preserves the
covering property as well. This contradicts minimality.

Let $\widetilde S$ be the image of $\widetilde\lambda$.
In each case below we construct a subgraph $U$ of $\widetilde\Sigma$
containing a translate of $\widetilde S$. For such a subgraph put
$U_-=U\cap\tau^{-1}U$ and $U_+=U\cap\tau U$.
If $|V(\widetilde S)|>|V(S_\lambda)|$, take
\[
                    U=\bigcup_{i=0}^{k}\tau^iD
\]
where $k\ge0$ is least such that a translate of
$\widetilde\lambda$ lies in $U$. Fix this translate as our lift.
Such a $k$ exists since $D$ and its translates cover the graph.
The length is unchanged, so the first coordinate decreases.
If $k=0$, both overlaps are trees. For $k\ge1$ they
are the unions of $\tau^iD$ for $i$ in $[0,k-1]$ and $[1,k]$,
respectively, by the interval property.
Neither overlap contains the lifted circuit, by minimality of $k$
and the fact that for $k=0$ both overlaps are trees. For $k=1$
their intersection is $D\cap\tau D$. For $k\ge 2$ it is
$\bigcup_{i=1}^{k-1}\tau^iD$. Thus for $k\ge1$ the intersection is
nonempty and connected. For $k=0$ both associated subgroups are
trivial and we do not need a common base point in the overlaps.

Otherwise the restriction $p|_{\widetilde S}\colon\widetilde S
\to S_\lambda$ is an isomorphism. Indeed it is bijective on
vertices and the lift of an oriented edge at a given vertex is
unique. Hence $\chi$ vanishes on $\pi_1S_\lambda$. Collapse
$S_\lambda$ to a point and collapse each lift to a point upstairs.
The resulting graph cover is still infinite cyclic. Carry out
the construction of $D$ in this cover. Fix one spanning tree
of $S_\lambda$ and replace every occurrence of the collapsed
vertex by the corresponding lift of this same tree. At one
occurrence add all the remaining edges of that copy of
$S_\lambda$ and choose the lift of $\lambda$ in this copy.
Every cell of the spanning tree occurs on the interval of the
collapsed vertex. Each additional edge occurs just once.
Thus the interval condition holds and the overlaps are obtained
from trees by replacing vertices by trees. In particular both
overlaps are trees. Here the first coordinate is unchanged. In general,
counting each cell interval of $U$ against its overlap gives
\[
 \chi_{\rm top}(U)-\chi_{\rm top}(U\cap\tau U)=\chi_{\rm top}(\Sigma).
\]
Thus in this case $\ORrk\pi_1U=\ORrk F-1$ and the second coordinate
decreases.

\subsection{The splitting}
In both cases let $Z=U\cup_{\widetilde\lambda}D^2\subset Y$
and $H=\pi_1Z$. The overlaps $U_-,U_+$ are Magnus subgraphs
of $U$ for the lifted relator. Choose a vertex $v$ of $U_-$.
When the overlap groups are nontrivial, take the base point
in $U_-\cap U_+$, which is connected, and choose paths from
it to $v$ in $U_-$ and to $\tau(v)$ in $U_+$. In the trivial
case take any base point and paths in $U$. These choices ensure
that in the nontrivial case both subgroups are based at the
same point of the intersection.
The inclusions and these paths give monomorphisms
\[
 j_-\colon\pi_1(U_-,v)\to H,\qquad j_+\colon\pi_1(U_+,\tau(v))\to H
\]
by the Freiheitssatz. Put $A=\operatorname{im}j_-$ and
$B=\operatorname{im}j_+$. The isomorphism $\tau|_{U_-}\colon U_-\to U_+$
induces the isomorphism
\[
 \varphi\colon A\longrightarrow B,\qquad
 j_-([\gamma])\longmapsto j_+([\tau\circ\gamma]).
\]
Gluing the overlaps gives the
HNN splitting of $G$ with base $H$ and associated isomorphism
$\varphi$ by \cite[Section 4]{OL}. Indeed the translates of $Z$
cover $Y$, and the translates containing any given cell form
an interval. The homomorphism $G\to\ORZ$ killing $H$ and sending
the stable letter to $1$ is $\bar\chi$ up to sign.

The lifted relator is still a non-power, by projection. When
the overlap groups are nontrivial, choose a spanning tree of
$U_-\cap U_+$, extend it to spanning trees of both overlaps and
then extend their union to a spanning tree of $U$. The union is
a tree since the two trees intersect in the original tree.
With common base point in the intersection, $A,B$ are simultaneous
Magnus subgroups for this basis. Thus (i), (ii) follow from
\cite[Theorems 1 and 2]{Collins} and \cite[Lemma 2.10]{OL}
applied in both orders. Indeed, the inequality for $I=A\cap B$
in $B$ gives the inequality for $J=\varphi^{-1}(I)$ in $A$ under
$\varphi^{-1}\colon B\to A$. For trivial edge groups the conditions
hold immediately.

\subsection{The induction}
We verify that the same $w$-subgroup occurs at the next step.
Use the graph $\iota\colon\Lambda\to\Sigma$ and circuit
$\lambda_K$ of Section~\ref{G:sec:w-subgroup}. Since $\chi(K)=0$,
the map $\iota$ lifts to $\widetilde\Sigma$ with the marked vertex
over the starting point of $\widetilde\lambda$. Every edge of
$\Lambda$ occurs on $\lambda_K$. The image of this lift is
therefore precisely $\widetilde S$ and lies in $U$.
The homomorphism $\pi_1U\to F$ induced by projection is injective,
since $U$ is a subgraph of a covering graph. With these base
points we have
\[
                  K\le\pi_1 U\le F .
\]
The lifted word is nonprimitive in $K$ and is not a proper power
in $\pi_1 U$. Its primitivity rank there is two. Maximality and
uniqueness show that $K$ is again its $w$-subgroup. The inclusion
$H\to G$ identifies the corresponding quotient subgroup with $P$.
This also proves that $P$ is carried by the image of the attaching
circuit in $Z$. If the base point chosen for the overlaps differs
from the marked point, use a fixed path in $U$ between them to
transport these based inclusions. This changes the subgroups
simultaneously by the same change of base point.

By induction $H$ is hyperbolic relative to $P$, and every Magnus
subgraph of $U$ gives a relatively quasiconvex subgroup of $H$
with cyclic or trivial intersections with the $H$-conjugates of
$P$. This applies in particular to $A$ and $B$.
Corollary~\ref{G:forced} gives stability. By
Proposition~\ref{G:prop:w-malnormal}, $P$ is malnormal in $G$.
By Corollary~\ref{G:cor:w-conjugacy} every nonfree two-generated
subgroup of $G$ lies in a conjugate of $P$, hence is elliptic.
Theorem~\ref{G:elliptic} now shows that $G$ is hyperbolic relative
to $P$ and that $H$ is relatively quasiconvex in $G$.

The peripheral structure on $H$ induced from $G$ is the enlargement
by the cyclic groups described in Section~\ref{G:localfinite}.
By \cite[Theorem 1.3]{Yang} the Magnus subgroups of $H$ remain
relatively quasiconvex for this enlarged structure. Together with
\eqref{G:small}, or with triviality of the intersections outside $H$
in the free product case, this verifies the remaining hypotheses
of Proposition~\ref{G:pass}. The proposition gives precisely the
assertions about the groups of the Magnus subgraphs of $\Sigma$.
This completes the induction.\hfill$\square$

\clearpage
\part{Intersections with vertex and edge groups}\label{part:int}

\section{Intersections with the base of a Magnus splitting}\label{H:sec:alg}

We now study the intersections of a member of $\mathcal M(G)$
with the vertex and edge groups of a Magnus splitting. We first
bound the sum of the reduced ranks of its edge intersections,
allowing all members of the family simultaneously. This bound
will be used at successive levels of a hierarchy. To pass from
the edges to the vertices one has to account also for the
noncyclic subgroups whose first homology over the division ring
introduced below vanishes.

Let $H$ be a finitely generated torsion-free one-relator group,
$A,B$ Magnus subgroups of $H$ and $\varphi\colon A\to B$ an
isomorphism. For the homology calculation we choose the
stable letter $t$ so that
\begin{equation}\label{H:hnn}
 G=\langle H,t\mid tat^{-1}=\varphi(a),\ a\in A\rangle.
\end{equation}
Denote the Bass--Serre tree by $T$. Its vertices are the cosets
$gH$, and its edge $gA$ joins $gt^{-1}H$ to $gH$. Write $G_x$
for the stabilizer of a vertex or edge $x$ and $G_I$ for the
pointwise stabilizer of a segment $I$. Thus a convention with
$t^{-1}at=\varphi(a)$ amounts to inverting the stable letter.

We assume that $G$ itself is a one-relator group, as in a Magnus
splitting coming from a one-relator complex. It is torsion-free
by the fixed point theorem for finite groups acting on trees.
The proof of the rank bound uses a one-relator presentation
of $G$ as well as one of $H$.

For $J\le G$ put
\[
 \mathcal Q_J=\{D\cap J:D\in\mathcal M(G),\ D\cap J\ne1\}.
\]
A nontrivial intersection determines $D$ uniquely. We write
$\mathcal Q_J/J$ for a set of representatives of the $J$-conjugacy
classes in this family. For a free group $E$ write
$\ORrr E=\max(0,\ORrk E-1)$, with value infinity in infinite rank.
The strong Atiyah theorem for torsion-free one-relator groups
\cite[Corollary 1.3]{JZLA} gives the Linnell division ring $K$
of $\mathbb QG$, the division closure of $\mathbb QG$ in the ring
of operators affiliated with its group von Neumann algebra.
For $U\le G$ put
\[
                     \beta(U)=\dim_K H_1(U,K),
\]
where the right action of $U$ is by multiplication and dimension
is taken on the left. Thus $\beta(E)=\ORrr E$ for a free subgroup $E$,
by the free resolution given by a rose.

\begin{thm}\label{H:main}
For the splitting \eqref{H:hnn} we have
\begin{equation}\label{H:eq:rank}
 \sum_{C\in\mathcal Q_H/H}\beta(C)
   =\sum_{E\in\mathcal Q_A/A}\ORrr E
   \ \le\ \ORrr A .
\end{equation}
All members of $\mathcal Q_A$ and $\mathcal Q_B$ are finitely
generated. For every $C\in\mathcal Q_H$, each of the two maps
\begin{equation}\label{H:eq:sides}
 \bigoplus_{ChU\in C\backslash H/U}
 H_1(C\cap hUh^{-1},K)\longrightarrow H_1(C,K),
                   \qquad U=A,B ,
\end{equation}
induced by inclusions is an isomorphism. The inclusions also give
an injection
\[
         \bigoplus_{C\in\mathcal Q_H/H}H_1(C,K)
                       \longrightarrow H_1(H,K).
\]
\end{thm}

Theorem~\ref{H:main} requires neither stability nor relative
hyperbolicity. For the vertex intersections we assume the
conclusion of the induction at $H$.

\begin{thm}\label{H:fg:main}
Suppose $H$ is hyperbolic relative to $\mathcal M(H)$ and
$\mathcal M(H)$ has finitely many $H$-conjugacy classes.
Then $D\cap H$ is finitely generated for every $D\in\mathcal M(G)$.
The noncyclic intersections have only finitely many $H$-conjugacy classes.
In particular, for any ascending sequence $(D_i)_{i\ge1}$ with union $D$,
\[
                     D_i\cap H=D\cap H
                         \quad\text{for all sufficiently large }i.
\]
\end{thm}

Let $H=F/\langle\!\langle w\rangle\!\rangle$, with $F$ free
of finite rank. If $\pi(w)=2$, denote by $P$ the $w$-subgroup
of $H$ defined in Section~\ref{G:sec:w-subgroup}.

\begin{thm}\label{H:g:main}
Under the hypotheses of Theorem~\ref{H:fg:main} the following hold.
\begin{enumerate}
\item For every $D\in\mathcal M(G)$ the subgroup $D\cap H$ is
undistorted in $H$ and relatively quasiconvex in $(H,\mathcal M(H))$.
\item If $\pi(w)=2$, then $D\cap P$ is undistorted in $P$ for
every $D\in\mathcal M(G)$.
\item Every Magnus subgroup of $H$ is relatively quasiconvex
in $(H,\mathcal M(H))$.
\end{enumerate}
\end{thm}

For Theorem~\ref{H:fg:main} we use the hierarchy of
Section~\ref{H:fg:hier}. First we pass the injectivity assertion of
Theorem~\ref{H:main} to the successive bases. This gives finite
generation at the free edge groups. We then proceed from the last
group of the hierarchy to $H$. To deal with the parts of the tree
on which the vertex stabilizers in the subgroup are cyclic we use
the original peripheral subgroups of $H$.

Theorem~\ref{H:fg:ind} gives relative quasiconvexity of $D\cap H$
with respect to $\{P\}$ when $\pi(w)=2$. If $P=H$ this assertion
is automatic. To prove Theorem~\ref{H:g:main} we first establish
a word length estimate for a subgroup of a relatively hyperbolic
group. We then show how to pass to the next two-generator subgroup
in the hierarchy with the peripheral structure induced on it.
The resulting induction proves \textup{(2)} of Theorem~\ref{H:g:main}.
A second application of the length estimate gives \textup{(1)} and
\textup{(3)}. Neither Theorem~\ref{H:fg:main} nor Theorem~\ref{H:g:main}
requires stability of \eqref{H:hnn}.

\section{Coefficients and homology of the associated subgroups}\label{H:sec:alex}

For a discrete group $J$ let $\mathcal N(J)$ be its group von
Neumann algebra on $\ell^2(J)$ and $\mathcal U(J)$ the ring of
affiliated operators. We recall the facts about these rings used
below \cite[Chapters 1 and 8]{Luck}. For $U\le J$ we use the
natural inclusions of the corresponding rings, obtained by
decomposing $\ell^2(J)$ over the cosets $Ux$. A bounded element
of $\mathcal N(J)$ belongs to $\mathcal N(U)$ precisely when its
Fourier coefficients vanish outside $U$. For $E\le G$ let $K_E$
be the division closure of $\mathbb QE$ in $\mathcal U(E)$.
By the strong Atiyah theorem \cite[Corollary 1.3]{JZLA} these
are division rings, with $K_E\subseteq K=K_G$. They are closed
under taking adjoints.

We use the following elementary consequence of the coset decomposition.
For $V\le J\le G$, representatives $h_i$ of distinct cosets $Vh_i$
are left linearly independent over $K_V$ in $K_J$. Indeed, given
a finite relation $\sum_i m_i h_i=0$ with $m_i\in K_V$, multiply it
on the left by
\[
                 p=\left(1+\sum_i m_i m_i^*\right)^{-1/2}.
\]
The element $p$ is invertible in $\mathcal U(V)$ and each $pm_i$
is bounded, since $p m_i m_i^* p\le1$. The Fourier supports of
$pm_i h_i$ belong to disjoint cosets. Hence $pm_i=0$ and $m_i=0$
for every $i$. Taking adjoints gives the corresponding assertion
on the right.

\subsection{Permutation coefficients}
Let $\Omega=\mathcal M(G)$ with right action $D\cdot g=g^{-1}Dg$.
For a right $J$-set $\Lambda$, $J\le G$, write $K[\Lambda]$ for
the left $K$-space with basis $e_\lambda$, $\lambda\in\Lambda$,
with right $J$-action
\[
        (c e_\lambda)g=cg e_{\lambda\cdot g}\qquad
             (c\in K,\ g\in J).
\]
We only use sums of finite support. Write $J_\lambda$ for the stabilizer
of $\lambda$ in $J$. Denote by
$\epsilon\colon K[\Lambda]\to K$ the sum of the coefficients.
This homomorphism commutes with the right action. The summand
of an orbit with representative $\lambda$ and stabilizer $U$
is isomorphic to $K\otimes_{\mathbb QU}\mathbb QJ$ via
$c\otimes g\mapsto cg e_{\lambda\cdot g}$. Hence by Shapiro's
lemma
\[
 H_i(J,K[\Lambda])\ \cong\
        \bigoplus_{\lambda\in\Lambda/J} H_i(J_\lambda,K).
\]
Here $\Lambda/J$ denotes a choice of orbit representatives.
The homomorphism on homology induced by $\epsilon$ is the sum of the
homomorphisms induced by inclusion. This follows at once by using
the same free resolution for $J$ and its subgroups.

For $\Omega$ the stabilizer in $J$ of $D$ is $J\cap D$, by
malnormality. Moreover the $J$-orbits with nontrivial stabilizer
are in bijection with $\mathcal Q_J/J$. Indeed two different
members of $\Omega$ cannot have the same nontrivial intersection
with $J$.

\begin{lemma}\label{H:mag}
Let $H$ be a one-relator subgroup of $G$, possibly infinitely
generated. Let $U$ be a Magnus subgroup of $H$ and $\Lambda$
a right $H$-set. Then the homomorphism induced by inclusion
\[
           H_1(U,K[\Lambda])\longrightarrow H_1(H,K[\Lambda])
\]
is injective. Right multiplication by any nonzero element of
$\mathbb QH$ on $K[\Lambda]$ is injective as well.
\end{lemma}
\begin{proof}
We use the homological argument of
Jaikin-Zapirain and Linton \cite[first proof of Theorem 6.6]{JZL}.
Let $0\ne q\in\mathbb QH$. Consider first an orbit in $\Lambda$
with stabilizer $V$. The multiplication map
\[
 K_V\otimes_{\mathbb QV}\mathbb QH\longrightarrow K_H,\qquad
 a\otimes h\longmapsto ah
\]
is injective by the linear independence of representatives of distinct
cosets $Vh$ over $K_V$. Indeed, every element of the tensor product
is a finite sum of tensors $a\otimes h$ with $h$ in a fixed set of
coset representatives. Under this map right multiplication by $q$
is the restriction of right multiplication by a unit of $K_H$.
Extending scalars from $K_V$ to $K$ and taking the direct sum over
the orbits proves injectivity on $K[\Lambda]$.

For a free factor of a free group the homology assertion follows
from the cellular chains of a rose with basis adapted to the factor.
Otherwise choose a presentation $H=\langle X\mid r\rangle$ for
which $U$ is a Magnus subgroup, with $r$ cyclically reduced.
Let $X_0$ be the finite set of letters occurring in $r$ up to
inversion. Since
\[
              H=\langle X_0\mid r\rangle * F(X\setminus X_0),
\]
where $F(X\setminus X_0)$ is free on $X\setminus X_0$, the
Weinbaum subword theorem \cite{LS} applied in the first factor
shows that distinct proper prefixes of $r$ represent distinct
elements of $H$. Choose $x\in X_0$ omitted by the generating set
of $U$. The image in $\mathbb QH$ of the Fox derivative of $r$
with respect to $x$ is nonzero, since the signed contributions
have distinct prefix positions modulo the length of $r$ by cyclic
reduction.

All cellular chains have finite support even when $X$ is infinite.
A cycle on the subrose for $U$ which becomes a boundary in $H$
is the boundary of a two-chain with zero $x$-coordinate in its
boundary. By the preceding injectivity the two-chain vanishes.
This proves the lemma, including the case of a conjugate by
transport of coefficients.
\end{proof}

For later use we deduce the strong inertia inequality of
Jaikin-Zapirain and Linton \cite[remark after the first proof of
Theorem 6.6]{JZL}. If $U$ is a Magnus subgroup of $H$ and $S$
is a finitely generated free subgroup of $H$, then
\begin{equation}\label{H:inertia}
   \sum_{ShU\in S\backslash H/U}\ORrr(S\cap hUh^{-1})\le\ORrr(S).
\end{equation}
Indeed, take $\Lambda=S\backslash H$ in Lemma~\ref{H:mag}. By
Shapiro's lemma the target has dimension $\ORrr(S)$. The $U$-orbits
are indexed by $ShU$ and the stabilizer of $Sh$ in $U$ is
$U\cap h^{-1}Sh$. Applying Shapiro's lemma to the source gives
the left hand side of \eqref{H:inertia}. Hence all these
intersections are finitely generated. For any
finitely generated torsion-free one-relator group $H$ we obtain
\eqref{H:inertia} by taking $G=H$ and using the division ring
of $H$ itself in Lemma~\ref{H:mag}.

\subsection{Vanishing of first homology}
For an arbitrary one-relator subgroup $J\le G$ we can also
consider $\mathcal M(J)$. The following argument uses the
minimality in its definition.

\begin{lemma}\label{H:alex:affine}
For $D\in\mathcal M(J)$ one has $H_1(D,K)=0$. In particular
$H_1(J,K[\mathcal M(J)])=0$ for the right action by conjugation.
\end{lemma}
\begin{proof}
We first prove $H^1(D,K)=0$ for the action by left multiplication.
Let $\delta\colon D\to K$ be a derivation, so that
$\delta(xy)=\delta(x)+x\delta(y)$ for $x,y\in D$. The map
\[
 D\times K\longrightarrow K,\qquad (x,v)\longmapsto xv+\delta(x)
\]
defines an action in which every nonidentity element $d$ fixes
exactly one point, since $1-d$ is a unit of $K$.
In each Baumslag--Solitar subgroup of $D$ take generators $a,u$
with $u a^m u^{-1}=a^n$ and $mn\ne0$. The fixed points of
$a,a^m,a^n$ coincide, whence $u$ fixes this same point.

The nontrivial point stabilizers form a malnormal family in $D$.
Replace the conjugacy class of $D$ in $\mathcal M(J)$ by all
$J$-conjugates of these stabilizers. A nontrivial intersection
between two new groups first identifies the conjugates of $D$
containing them. Since $N_J(D)=D$, it then identifies the point
stabilizers inside this conjugate of $D$. The resulting family
is malnormal and carries every Baumslag--Solitar subgroup of $J$.
By minimality $D$ is contained in one of its members. That member
must lie in $D$, so $D$ fixes a point $v$. Thus
$\delta(x)=(1-x)v$ for $x\in D$.

For a free left $\mathbb QD$-resolution $C_*$ of $\mathbb Q$,
adjunction identifies the $K$-dual of
$K\otimes_{\mathbb QD} C_*$ with
$\operatorname{Hom}_{\mathbb QD}(C_*,K)$. Duality over the
division ring $K$ now gives $H_1(D,K)=0$. Use the orbit
decomposition and $N_J(D)=D$ to obtain the last assertion.
\end{proof}

\section{Twisting by a homomorphism to the integers}\label{H:section:twist}

For the action on $\mathcal M(G)$ the first homology with
permutation coefficients vanishes. Its restriction to a subgroup
need no longer have this property. We prove a statement about the
augmentation homomorphism that applies both at $G$ and after
restriction to successive bases.

Let $J\le G$ be a finitely generated torsion-free one-relator
group. Let $\Lambda$ be a right $J$-set.
We assume that
\begin{equation}\label{H:fg:pair}
       J_\lambda\cap J_\mu=1\qquad(\lambda\ne\mu).
\end{equation}
For an epimorphism $\xi\colon J\to\mathbb Z$ put
$R_J=K_J[s^{\pm1}]$, where $s$ is central. On the free left
$R_J$-module $R_J[\Lambda]$ use the right action
\[
             (a e_\lambda)g=ag s^{\xi(g)}e_{\lambda g}
             \qquad(g\in J).
\]
On $R_J$ use the same rule with one point. On $K_J[\Lambda]$
and $K_J$ use the actions obtained by setting $s=1$.
In each case augmentation is the map to the coefficient ring
which sums the coefficients. All vectors have finite support.

\begin{prop}\label{H:fg:twist}
Suppose that augmentation induces an injection
\begin{equation}\label{H:fg:ordinary}
      H_1(J,K_J[\Lambda])\longrightarrow H_1(J,K_J).
\end{equation}
Then augmentation induces an injection
\begin{equation}\label{H:fg:twisted}
      H_1(J,R_J[\Lambda])\longrightarrow H_1(J,R_J).
\end{equation}
\end{prop}

\subsection{Leading terms}

A left order on a group is called Conradian if for any two
positive elements $f,g$ there exists $n\ge1$ such that $fg^n>g$.
A group is locally indicable if each of its nontrivial finitely
generated subgroups maps onto $\mathbb Z$. Such a group admits a
Conradian left order \cite[Section 2.3]{JZL}. Torsion-free
one-relator groups are locally indicable.

\begin{lemma}\label{H:fg:leading}
There is a map $\nu\colon K_J\setminus\{0\}\to J$ and an order
on $J$ refining the order of the values of $\xi$ with the following
properties.
\begin{enumerate}
\item If a nonempty finite sum of nonzero elements of $K_J$ vanishes,
the least value of $\nu$ occurs at least twice. For a nonzero sum
its value is at least the minimum of the values of the summands.
\item If $a\in K_J\setminus\{0\}$ and $g\in J$, then
$\nu(ag)=\nu(a)g$. For $U\le J$ and $0\ne b\in K_U$ we have
$\nu(ab)\in\nu(a)U$.
\item If $V\subseteq K_J$ is a right $K_U$-vector space of
dimension $l$, then the elements $\nu(a)$, $0\ne a\in V$, lie
in at most $l$ cosets $gU$.
\end{enumerate}
\end{lemma}
\begin{proof}
Put $N=\ker\xi$. Choose a Conradian left order on $N$, and
order $J$ first by $-\xi$, using the chosen order on $N$ to
break ties by left translation. This is a Conradian left order.
Indeed for positive $f,g$ the defining inequality follows
from the heights for $n\ge2$ if either height is nonzero, and
otherwise holds in $N$. Use the order transported by inversion
from this left order in the statement of the lemma.

Let $\mathbb Q((J))$ be the vector space of formal sums over $J$
with well-ordered support in the left order, and let
$v\colon\mathbb Q((J))\setminus\{0\}\to J$ take the least element
of the support. Write $\delta_g$ for the vector supported at $g$
with coefficient one. We use Gr\"ater's representation
\[
 \theta\colon K_J\longrightarrow
               \operatorname{End}_{\mathbb Q}(\mathbb Q((J)))
\]
extending the action by left translation. Nonzero elements act
by automorphisms preserving comparisons of least terms, in
particular equality of least terms
\cite[Proposition 5.6, Theorem 8.1 and Lemma 8.6(5)]{Gr}.
The hypothesis on the division ring follows from independence
of representatives of distinct cosets over the division ring of
the subgroup on the corresponding side, proved in Section~\ref{H:sec:alex}.
In the terminology of \cite{Gr}, $K_J$ is strongly Hughes-free.
Also $\theta(b)\delta_g$ is supported in $Ug$ for $b\in K_U$.
Indeed coordinate projections onto $Ug$ commute with left
multiplication by $\mathbb QU$, hence also with the operators
representing its division closure.

Taking adjoints gives an anti-automorphism
$K_J\to K_J$, $a\mapsto a^*$, preserving $K_U$ and taking
$g$ to $g^{-1}$. Put
\[
 \nu\colon K_J\setminus\{0\}\longrightarrow J,\qquad
                \nu(a)=v(\theta(a^*)\delta_1)^{-1}.
\]
Additivity gives (1). Since $\theta(b^*)$ preserves equality of
least terms, we have for $b\ne0$
\[
      \nu(ab)^{-1}=v\big(\theta(b^*)\delta_{\nu(a)^{-1}}\big).
\]
This proves (2). Elements with values in distinct cosets $gU$
are right linearly independent over $K_U$ by (1) and (2),
which proves (3).
\end{proof}

\subsection{The coefficients of a two-chain}

\begin{proof}[Proof of Proposition~\ref{H:fg:twist}]
Let $N=\ker\xi$ and let $K_J(s)$ be the division ring of fractions of $R_J$.
The homomorphism on $\mathbb QJ$ taking $g$ to $g s^{\xi(g)}$
extends to an embedding $\rho_\xi\colon K_J\to K_J(s)$.
Indeed choose $u\in J$ with $\xi(u)=1$. The ring $K_J$ is the
division ring of fractions of the skew Laurent polynomial ring
over $K_N$ in $u$, with $ua=(uau^{-1})u$ for $a\in K_N$.
The powers of $u$ are independent over $K_N$ by
Lemma~\ref{H:fg:leading}, and the division ring generated contains
$\mathbb QJ$. The substitution fixing $K_N$ and sending $u$ to
$us$ is injective on the skew Laurent polynomial ring by comparison
of powers of $s$. It therefore extends to its division ring of
fractions. Extension of scalars along $\rho_\xi$ takes
\eqref{H:fg:ordinary} to the homomorphism over $K_J(s)$.
It preserves injectivity.

Use the cellular chains of the universal cover of a presentation
complex $\langle X\mid r\rangle$ of $J$, with $r$ nontrivial and
cyclically reduced. For a free group one may adjoin a generator
and take that generator for the relator. These chains over
$\mathbb Q$ give a free left $\mathbb QJ$-resolution of $\mathbb Q$
by the one-relator torsion theorem and Lyndon's asphericity
theorem \cite{LS}. Write
$p_x\in\mathbb QJ$ for the image of the Fox derivative of $r$
with respect to $x\in X$. Fix a nonzero $p_x$, as in
Lemma~\ref{H:mag}. Denote the twisted right action by a dot.
If a one-cycle $z=(z_y)_{y\in X}$ over $R_J[\Lambda]$ represents
a class in the kernel of \eqref{H:fg:twisted}, the preceding paragraph
gives a two-chain $f\in K_J(s)[\Lambda]$ such that
\[
                         f\cdot p_y=z_y\qquad(y\in X).
\]
The augmentation of $f$ belongs to $R_J$. Indeed the augmentation
of $z$ bounds over $R_J$ by hypothesis, and its primitive over
$K_J(s)$ is unique since $\rho_\xi(p_x)\ne0$.

We show that $f$ belongs to $R_J[\Lambda]$. We may assume
$f\ne0$. Let $S\subseteq\Lambda$ be its finite support. Expand
at $s=0$ in the Laurent series division ring $K_J((s))$ and write
\[
 f=\sum_{n\ge n_0}s^n f_n,\qquad
 f_n=\sum_{\lambda\in S} a_{n,\lambda}e_\lambda,\quad
 a_{n,\lambda}\in K_J .
\]
Multiply $p_x$ on the right by a group element to make its least
height zero. The product $q$ still satisfies $f\cdot q\in R_J[\Lambda]$.
Write $q=\sum_{j=0}^d q_j$, where the terms in $q_j$ have height
$j$ and $q_0\ne0$. In the next display the products use the
ordinary action at $s=1$. For all sufficiently large $n$ we have
\begin{equation}\label{H:fg:rec}
          f_n q_0=-\sum_{j=1}^d f_{n-j}q_j,\qquad
          \sum_{\lambda\in S}a_{n,\lambda}=0 .
\end{equation}
We use the first equality twice, in different coordinates.

Let $S'$ be the union of $S$ and the sets $Sg$ for $g$ in the
support of $q$. The matrix of multiplication by $q_0$ on rows
supported in $S$, with columns in $S'$, has entries in $\mathbb QN$.
It has full row rank by the injectivity of multiplication by a
nonzero group ring element in Lemma~\ref{H:mag}. Hence it has a right
inverse over $K_N$. Define $h\colon K_J\to\mathbb Z\cup\{+\infty\}$
by $h(a)=\xi(\nu(a))$ for $a\ne0$ and $h(0)=+\infty$.
Right multiplication by a nonzero element of $K_N$ preserves $h$,
and a group element of height $j$ increases it by $j$.
Multiplying the first equality in \eqref{H:fg:rec} by the right
inverse and using Lemma~\ref{H:fg:leading}(1), we get
\begin{equation}\label{H:fg:height}
                   h(a_{n,\lambda})\ge n-c
                     \qquad(n\ge n_0,\ \lambda\in S)
\end{equation}
for some $c$. In fact choose $c$ for the finitely many initial
rows and use induction. If $d=0$, all sufficiently late rows
vanish already.

In each $J$-orbit meeting $S'$ fix a point $o$, put $U=J_o$
and choose $g_\lambda\in J$ with $og_\lambda=\lambda$ for each
point in that orbit in $S'$. Change the coordinate at $\lambda$
by the map $K_J\to K_J$, $a\mapsto ag_\lambda^{-1}$. A group element $g$ taking
$\lambda$ to $\mu$ now contributes the entry
$g_\lambda g g_\mu^{-1}\in U$. Thus all matrices in the first
equality of \eqref{H:fg:rec} on this orbit have entries in
$\mathbb QU$, and the matrix for $q_0$ again has a right inverse,
now over $K_U$. It follows by induction that all the new
coordinates in the orbit lie in the right $K_U$-span of the
finitely many initial coordinates. Changing back, we see that for
each $\lambda\in S$ all $a_{n,\lambda}$ belong to a fixed
finite-dimensional right $K_{J_\lambda}$-subspace of $K_J$,
since $J_\lambda=g_\lambda^{-1}Ug_\lambda$.

By Lemma~\ref{H:fg:leading}(3) the possible leading terms at
$\lambda$ belong to finitely many cosets of $J_\lambda$.
For $\lambda\ne\mu$ a coset of $J_\lambda$ and one of $J_\mu$
have at most one common element by \eqref{H:fg:pair}. Consequently
there is a fixed finite set of possible common leading terms
at distinct coordinates. If a sufficiently late row is nonzero,
the second equality of \eqref{H:fg:rec} requires such a common
leading term by Lemma~\ref{H:fg:leading}(1). This is impossible
by \eqref{H:fg:height}. Thus $f$ is a Laurent polynomial, proving
\eqref{H:fg:twisted}.
\end{proof}

\section{The homology bound and its restriction to subgroups}\label{H:sec:bound}

Take the height homomorphism $\chi\colon G\to\mathbb Z$ of
\eqref{H:hnn}, with $\chi(t)=1$ and $\chi(H)=0$. Write
$R=K[s^{\pm1}]$, $s$ central, and let $K(s)$ be its division ring
of fractions. Use the twisted action given by $\chi$ on $R$
and $R[\Omega]$. Write $\epsilon\colon R[\Omega]\to R$ for
the sum of the coefficients.

\begin{cor}\label{H:alex:injection}
The map $H_1(G,R[\Omega])\to H_1(G,R)$ induced by $\epsilon$ is
injective and its domain is torsion, that is, every element
has a nonzero left annihilator in $R$.
\end{cor}
\begin{proof}
The stabilizers of distinct points of $\Omega$ meet trivially by
malnormality. Lemma~\ref{H:alex:affine} gives
$H_1(G,K[\Omega])=0$. Hence the hypothesis \eqref{H:fg:ordinary}
holds and Proposition~\ref{H:fg:twist} gives injectivity. Extension of
scalars along $\rho_\chi\colon K\to K(s)$ from the proof of that
proposition identifies
\[
     H_1(G,K(s)[\Omega])=K(s)\otimes_{K,\rho_\chi}H_1(G,K[\Omega])=0.
\]
On the other hand this group is the localization
$K(s)\otimes_R H_1(G,R[\Omega])$, since the central Laurent
polynomial ring over a division ring admits exact Ore localization.
This proves the second assertion.
\end{proof}

\begin{proof}[Proof of Theorem~\ref{H:main}]
Put
\[
       V=H_1(H,K[\Omega]),\qquad W=H_1(A,K[\Omega]).
\]
Let $i\colon W\to V$ be induced by inclusion, and let
$j\colon W\to V$ be induced by $\varphi$ followed by inclusion,
with the coefficient isomorphism given by right multiplication
by $t^{-1}$ on $K[\Omega]$. Indeed
$(m a)t^{-1}=(m t^{-1})\varphi(a)$ for $m\in K[\Omega]$ and
$a\in A$. Both $i$ and $j$ are injective by Lemma~\ref{H:mag}.

The homology sequence of the action on $T$ with coefficients
in $R[\Omega]$ has the following exact part \cite[Chapter VII]{Brown}
\begin{equation}\label{H:pencil}
 R\otimes_K W\xrightarrow{\,i-s^{-1}j\,}
 R\otimes_K V\longrightarrow H_1(G,R[\Omega]).
\end{equation}
Here $i,j$ are extended $R$-linearly. The two endpoints of $A$
in the tree are $H$ and $t^{-1}H$, and the second change of
vertex representative contributes the coefficient $t^{-1}s^{-1}$.
This gives the indicated sign and exponent. The stabilizers $A,H$
have height zero, so the ordinary scalar extensions in
\eqref{H:pencil} suffice.

By Corollary~\ref{H:alex:injection} the last module in
\eqref{H:pencil} is torsion. Consequently over $K(s)$
the first map is onto. Write $z=s^{-1}$. For $v\in V$ choose
a preimage of $1\otimes v$ over $K(s)$, and expand at $z=0$.
Such a preimage uses only finitely many basis vectors of $W$.
A term of negative least degree would have nonzero image in that
degree by injectivity of $i$. Thus the constant coefficient
gives $v\in i(W)$. Expanding at $z=\infty$ instead, the greatest
exponent of a nonzero preimage is at most $-1$ by injectivity
of $j$. Its term of degree $-1$ gives $v\in j(W)$. This proves
that $i$ and $j$ are isomorphisms, even if $V,W$ are infinite
dimensional. For $j$ first remove the coefficient isomorphism
$H_1(A,K[\Omega])\to H_1(B,K[\Omega])$ coming from $t^{-1}$.
Thus the two \emph{inclusions} from $A$ and $B$ induce isomorphisms.
These inclusions preserve the decomposition into $H$-orbits.
Restricting to the $H$-orbit of $D$ gives
\eqref{H:eq:sides}. In detail, the $U$-orbits on $C\backslash H$
correspond to $ChU$, and transport by $h$ identifies the
stabilizers in $U$ with $C\cap hUh^{-1}$. This is the usual
change of base point in Shapiro's lemma.

The constants $1\otimes V$ inject into $H_1(G,R[\Omega])$.
Indeed, the image of a nonzero Laurent polynomial with least and
greatest exponents $a,b$ in $z$ under $i-zj$ has nonzero terms
of degrees $a$ and $b+1$, which are distinct. It cannot be constant.
Apply $\epsilon$ to \eqref{H:pencil} and to its last term.
By Corollary~\ref{H:alex:injection} the map on that last term to
$H_1(G,R)$ is injective. Hence
\[
                     V\longrightarrow H_1(H,K)
\]
is injective as well, by naturality. Composing with $i$ shows
that $W\to H_1(A,K)$ is injective. Now
$\dim_K H_1(A,K)=\ORrr A$. The orbit decompositions of $V,W$
give \eqref{H:eq:rank}, and the assertion on finite generation follows
since all the edge intersections are free. Conjugation by $t$
gives the corresponding assertion for $B$.
\end{proof}

\begin{cor}\label{H:fg:descent}
Let $J\le G$ be a finitely generated one-relator group and let
$\Lambda$ be a right $J$-set satisfying \eqref{H:fg:pair} and
\eqref{H:fg:ordinary}. Suppose that $J$ has an HNN splitting
with one-relator base $J'$ and associated subgroups $M,M'$
which are Magnus subgroups of $J'$. Then augmentation induces
an injection
\[
                  H_1(V,K[\Lambda])\longrightarrow H_1(V,K)
                     \qquad(V=J',M,M').
\]
In particular $\sum_{\lambda\in\Lambda/V}\beta(V_\lambda)
\le\beta(V)$, with one representative per orbit.
\end{cor}
\begin{proof}
Apply Proposition~\ref{H:fg:twist} to the height of this splitting.
We may extend scalars to $K[s^{\pm1}]$, which is free as a
right $R_J$-module. In the homology sequence for the tree, put
$W=H_1(M,K[\Lambda])$ and $V'=H_1(J',K[\Lambda])$.
The two incidence maps $i,j\colon W\to V'$ are injective by
Lemma~\ref{H:mag} applied to $J'$, with transport by the inverse
stable letter for the second map. Here we do not need finite
generation of $J'$. As in the proof of Theorem~\ref{H:main}, the
image of $i-s^{-1}j$ on Laurent polynomials contains no nonzero
constant. Indeed the least and greatest powers of a nonzero
input give nonzero extremal coefficients of the output at
distinct degrees. Thus the constants $V'$ inject into the twisted
homology of $J$. Naturality under augmentation and
\eqref{H:fg:twisted} prove the assertion for $J'$. Apply
Lemma~\ref{H:mag} again for $M,M'$. The inequality follows
by Shapiro's lemma.
\end{proof}

By faithful extension of scalars the injection for $J'$ over $K$
is equivalent to the one over $K_{J'}$. Condition
\eqref{H:fg:pair} is inherited by restriction of the action.
Thus, if $J'$ is finitely generated, we can apply
Proposition~\ref{H:fg:twist} at the next splitting. In particular
we can iterate the corollary along the hierarchy below.

\section{A hierarchy starting at the base group}\label{H:fg:hier}

Throughout the proof of Theorems~\ref{H:fg:main} and~\ref{H:g:main}
suppose that $H$ is hyperbolic relative to $\mathcal M(H)$ with
finitely many conjugacy classes. We do not assume stability
of \eqref{H:hnn} in either proof.

A finite hierarchy here is a sequence
\[
                       H=J_0\ge J_1\ge\cdots\ge J_d
\]
ending in a finitely generated free group. For $i<d$ the group
$J_i$ has a Magnus HNN splitting with base $J_{i+1}$. We choose
the hierarchy below. We will use two relative structures which
must be distinguished. The original peripheral subgroups of $H$
are the members of $\mathcal M(H)$. The structure used locally
to count double cosets comes from the defining word of the
group at the given level.

\subsection{Choice of splittings}
Write a one-relator complex as a finite connected graph
$\Sigma$ with a disc attached along a nonempty cyclically reduced
circuit $\lambda$. Denote by $w$ the element represented by the
circuit in $F=\pi_1\Sigma$, up to conjugation. When $\pi(w)=2$
write $P$ for the
$w$-subgroup of $J=F/\langle\!\langle w\rangle\!\rangle$.

For a group $J$ with its given complex, use the following
peripheral structure, denoted by $\mathcal P_J$ up to conjugacy.
\begin{enumerate}
\item For a free group take the empty structure and end the hierarchy.
\item If $J$ is not free and $\pi(w)>2$, take the empty structure.
\item If $\pi(w)=2$, take $\mathcal P_J=\{P\}$. In particular
if $\ORrk F=2$, then $P=J$.
\end{enumerate}
A nonfree group in the hierarchy has a nonprimitive defining word
which is not a proper power. In the last case $\ORrk F=2$ means that every subgroup is relatively quasiconvex
for the chosen structure.

We need the following properties.
\begin{enumerate}
\item[(a)] $J$ is hyperbolic relative to $\mathcal P_J$.
If $J=J_i$ with $i\ge1$, each associated subgroup
from the splitting of $J_{i-1}$ is relatively
quasiconvex in $J$ for this structure and intersects each
peripheral conjugate cyclically or trivially.
\item[(b)] Let $J=J_i$ with $i<d$ and $\mathcal P_J\ne\{J\}$.
In the chosen splitting the peripheral subgroup, if present,
fixes the base vertex.
The base is relatively quasiconvex in $J$. Each subgroup relatively
quasiconvex in the base for its chosen structure remains relatively
quasiconvex in $J$.
\end{enumerate}

Here are details of the choice. When $\pi(w)>2$ take Linton's
one-relator hierarchy \cite[Theorem 4.13]{OL}, stopping at the
first free group. At each step we lift the relator to a cover
and take a subgraph containing the lift. Thus the new relator
represents the same word in a subgroup of the preceding free
group. Its primitivity rank cannot decrease.
By \cite[Theorem 1.3]{LW} and \cite[Theorem 7.2]{OL}
each $J_i$ is hyperbolic and the hierarchy starting at $J_i$
is quasiconvex. For $i<d$ apply the last assertion of
\cite[Theorem 7.1]{OL} to this hierarchy, taking as connected
subcomplex the whole complex at level $i+1$. It follows that
$J_{i+1}$ is quasiconvex in $J_i$.

One can also see the last assertion directly. Take a finite
generating set of $J_{i+1}$ and adjoin the stable letter to
generate $J_i$. Project a geodesic in the Cayley graph of $J_i$
with endpoints in $J_{i+1}$ to the Bass--Serre tree. Each excursion
from the base vertex returns through the same edge. Its endpoints
in $J_{i+1}$ therefore lie in a common left coset of an associated
subgroup. Both associated subgroups are undistorted in $J_i$
by \cite[Definition 5.8]{OL}. Hence an excursion of length $l$
can be replaced by a path in the base of length at most $C(l+1)$
for a fixed $C$. Summing over the disjoint excursions proves
undistortion of $J_{i+1}$ in $J_i$, hence quasiconvexity.

By \cite[Theorem 4.7]{LinHyp} the connected Magnus subgraphs
give quasiconvex subgroups. This proves (a) and (b) in this case
by transitivity of quasiconvexity.

For $\pi(w)=2$ and $\ORrk F>2$ take the splitting in the proof
of Theorem~\ref{G:geo-main} in Section~\ref{G:sec:domain}, using a
character vanishing on the rank-two subgroup defining $P$. The
same subgroup $P$ occurs at the next level up to conjugation.
Part (a) follows from Theorem~\ref{G:geo-main} for connected Magnus
subgraphs. By Theorem~\ref{G:elliptic} the base
is relatively quasiconvex and its induced structure contains
the chosen structure, with possible additional cyclic peripheral
groups. Relative quasiconvexity persists under this enlargement
\cite[Theorem 1.3]{Yang}, and transitivity
\cite[Corollary 9.3]{Hr} gives (b). If the base is itself $P$,
the induced structure already contains the whole base.

When $\pi(w)=2$ and $\ORrk F=2$, we still take a Magnus splitting.
Choose an epimorphism $\chi\colon F\to\mathbb Z$ killing $w$ and use the
tree domain construction of Section~\ref{G:sec:domain}. Only the
construction of the domain and the decrease of complexity are
used at this step. To recall why this works, write $S_\lambda$
for the graph traversed by the circuit, and order the pairs
\[
                (|\lambda|-|V(S_\lambda)|,\ \ORrk F)
\]
lexicographically. The restriction of $\chi$ to $\pi_1 S_\lambda$ is nonzero. Indeed $S_\lambda$ gives a free
factor containing $w$, necessarily of rank two since $w$ is
neither primitive nor a proper power. Hence the lift of the
circuit visits more vertices than $\lambda$ does. Otherwise the
lift of its image would project isomorphically to $S_\lambda$,
contrary to the choice of character. Starting with a finite
tree domain in the covering graph whose overlap is a tree,
take the least number of consecutive translates containing a
lift of $\lambda$. The overlaps of their union with its two
neighbouring translates are connected and omit edges of the
lifted circuit by minimality, or are trees for a single domain.
Attaching the lifted disc gives the required splitting, with
strictly smaller first coordinate. The construction for
$\ORrk F>2$ in Section~\ref{G:sec:domain} decreases the same pair.
This proves termination, even if a new two-generator group is
encountered. At a two-generator step we use (a) and make no
geometric assertion about its splitting.

The assertion about connected Magnus subgraphs follows by
extending a spanning tree of the subgraph as in the proof of
the identification with Magnus subgroups before
Theorem~\ref{G:geo-main}. At a free terminal group
(a) follows from finite generation of the associated subgroups.

\subsection{Two applications of the homology bound}
Take as right $H$-sets, with action by conjugation on the right,
\[
                    \Lambda=\mathcal M(G),\quad
                    \Lambda=\mathcal M(H)
\]
in turn. Both satisfy \eqref{H:fg:pair}. For the first, the
ordinary augmentation at $H$ is injective on first homology by
Theorem~\ref{H:main}. For the second action the domain of this
map is zero by Lemma~\ref{H:alex:affine}.
Corollary~\ref{H:fg:descent} therefore gives
\begin{equation}\label{H:fg:budget}
 \sum_{D\in\mathcal M(G)/V}\beta(D\cap V)\le\beta(V),
 \qquad
 \sum_{Q\in\mathcal M(H)/V}\beta(Q\cap V)\le\beta(V)
\end{equation}
for every group $V$ in the hierarchy and every associated
subgroup. In each sum the slash denotes a choice of representatives
under conjugation by $V$. Each nontrivial intersection determines
its containing member of the family uniquely. In particular all
intersections with associated subgroups are finitely generated,
since these subgroups are free.

\section{Intersections of the original peripheral subgroups with the bases}
\label{H:sec:olddescend}

Suppose that $H$ is hyperbolic relative to $\mathcal M(H)$ and
that $\mathcal M(H)$ has finitely many $H$-conjugacy classes.
For $J\le H$ put
\[
 \mathcal R_J=\{Q\cap J:Q\in\mathcal M(H),\ Q\cap J\ne1\}.
\]
Recall that $\mathcal Q_J$ is defined using $\mathcal M(G)$.
If $D\in\mathcal M(G)$ and $Q\in\mathcal M(H)$, then
\begin{equation}\label{H:old-carry}
                    Q\cap D\ne1\quad\Longrightarrow\quad Q\le D.
\end{equation}
Indeed, $\mathcal Q_H$ is malnormal in $H$ and carries all the
Baumslag--Solitar subgroups of $H$. Hence it carries $\mathcal M(H)$.
A nonidentity element of $Q\cap D$ determines $D$ uniquely.

Consider a finite sequence of Magnus splittings starting with $H$,
where at each step we pass from the current group $J$ to the base
of its splitting. We include $H$ among the groups of the sequence.

\begin{prop}\label{H:old-descent}
Suppose that at every step, for an associated subgroup $U$ of $J$,
\[
                 \sum_{V\in\mathcal R_U/U}\beta(V)<\infty ,
\]
where the sum is over representatives of the $U$-conjugacy classes.
Then for every group $J$ of the sequence the following hold.
\begin{enumerate}
\item Every member of $\mathcal R_J$ is finitely generated, and
the noncyclic members have finitely many $J$-conjugacy classes.
\item Let $D\in\mathcal M(G)$ and $C=D\cap J$. If $C$ commensurates
an infinite cyclic subgroup of $H$, then $C$ is cyclic or belongs
to $\mathcal R_J$.
\end{enumerate}
\end{prop}
\begin{proof}
We prove \textup{(1)} by induction on the number of splittings
from $H$ to $J$. For $H$ the assertion follows from the hypotheses
and finite generation of peripheral subgroups
\cite[Proposition 2.29]{Osin}.

Suppose \textup{(1)} holds for $J$. Let $T$ be the Bass--Serre tree
of the splitting of $J$ with associated subgroup $U$. Write $J_x$
for the stabilizer in $J$ of a vertex or an edge $x$. Since $U$ is
free, $\beta(V)=\ORrr V$ for $V\in\mathcal R_U$. Hence every such
$V$ is finitely generated and only finitely many noncyclic ones
occur up to conjugacy in $U$.

Fix $Q\in\mathcal M(H)$ and put $L=Q\cap J$. We may assume that
$L$ is noncyclic. For each $x$ put $L_x=L\cap J_x$. All edge
stabilizers $L_e$ are finitely generated. Moreover the edges $e$
with noncyclic $L_e$ have finitely many $L$-orbits. In fact,
writing $e=gU$, $g\in J$, associate to $e$ the $U$-conjugacy class
of
\[
                    g^{-1}L_e g=g^{-1}Qg\cap U .
\]
This defines a map from the set of these $L$-orbits to the set of
noncyclic classes in $\mathcal R_U/U$. If two images agree, choose
representatives $gU,hU$ so that the displayed intersections agree.
Then $g^{-1}Qg=h^{-1}Qh$ by malnormality of the family in $H$.
Thus $hg^{-1}\in N_H(Q)\cap J=L$, proving injectivity.

By induction $L$ is finitely generated. There is a nonempty
$L$-invariant subtree $S$ of $T$ with finite quotient. Take the
$L$-translates of the paths joining a fixed vertex to its images
under a finite generating set of $L$, including the vertex itself.
The vertex stabilizers in $S$ are finitely generated. Indeed, in
the finite graph of groups $L\backslash S$ take in each vertex
group the subgroup generated by the incident edge images and the
vertex letters in expressions for the generators of $L$. By the
normal form theorem the resulting graph of groups gives a subgroup
of $L$ meeting each vertex group in the chosen subgroup. Since it
contains all the generators, each chosen subgroup is the full
vertex group.

For a vertex $v$ outside $S$ let $e$ be the first edge of the
path from $v$ to $S$. Each element of $L_v$ fixes the nearest
vertex of $S$ to $v$, so $L_v=L_e$. This proves finite generation
also outside $S$. Distinct $L$-orbits of such vertices give
distinct $L$-orbits of first edges, since the vertex is the endpoint
farther from $S$. Thus there are only finitely many $L$-orbits of
vertices with noncyclic stabilizer in $L$.

Let $o$ be a vertex for which $J_o$ is the chosen base. Every
noncyclic member of $\mathcal R_{J_o}$ has the form $g^{-1}L_v g$,
where $v=go$ and $L$ runs over representatives of the noncyclic
classes in $\mathcal R_J/J$. Replacing $g$ by an element of
$LgJ_o$ changes this subgroup only by conjugation in $J_o$.
The finiteness just proved for each $L$ and the induction
hypothesis prove \textup{(1)} for $J_o$.

For \textup{(2)} suppose that $C$ is noncyclic and that
$I\le H$ is infinite cyclic with $I\cap cIc^{-1}\ne1$ for every
$c\in C$. If a generator of $I$ is loxodromic in $H$, then its
cyclic subgroup has virtually cyclic commensurator \cite{OE}.
Since $H$ is torsion-free, this commensurator is cyclic, a
contradiction. Thus $I\le Q$ for some $Q\in\mathcal M(H)$.
For every $c\in C$ we have $Q\cap cQc^{-1}\ne1$, whence $c\in Q$.
Now $1\ne C\le Q\cap D$, so \eqref{H:old-carry} gives $Q\le D$.
Consequently $C=Q\cap J$, as required.
\end{proof}

\subsection{Relative quasiconvexity for an action on a tree}

We include the passage from quasiconvexity at the vertices to
quasiconvexity of the subgroup. We allow the empty peripheral
structure in the following lemma, in which case all references
to $P$ and its cone vertices are omitted.

\begin{lemma}\label{H:treeprojection}
Let $J$ be a finitely generated group hyperbolic relative to a
subgroup $P$ or with empty peripheral structure.
Suppose that $J$ acts without inversions on a tree $T$, that $P$
fixes a vertex when present and that the stabilizers of edges are relatively
quasiconvex in $J$. Let $U\le J$ preserve a nonempty subtree $S$
with $U\backslash S$ finite. If $U_v=U\cap J_v$ is relatively
quasiconvex in $J$ for every vertex $v$ of $S$, then $U$ is
relatively quasiconvex in $J$.
\end{lemma}
\begin{proof}
If $U=1$ or $P=J$ the assertion is immediate.
Fix a finite symmetric generating set $X$ of $J$. Denote the word
metric by $d_X$ and the relative word metric by $d$. Let $\Gamma$
be the coned Cayley graph of $J$ obtained by joining each element
of a left coset of $P$ to its cone vertex by an edge of length
$1/2$, in addition to the ordinary generator edges. Subdivide
each ordinary edge labelled by an involution into two edges of
length $1/2$ so that the action is without inversions. The metric
on $J$ is still $d$. We use the fine graph criterion
\cite[Definition 1.3 and Theorems 1.4 and 1.7]{MPW}.

Choose one vertex in each $U$-orbit in $S$. For a chosen vertex $v$
put $Y_v=U_v$. By the criterion there is a connected
$U_v$-invariant subgraph $X_v$ of $\Gamma$ which is quasi-isometrically
embedded and has finitely many edge orbits under $U_v$. We may
require $1\in X_v$, by adding translates of a fixed finite path
to $1$. This preserves quasi-isometric embedding since each added
point is within bounded intrinsic distance of the original subgraph.
For the trivial subgroup take just the vertex $1$. Extend these
choices by
\[
                Y_{uv}=uY_v,\qquad X_{uv}=uX_v\qquad(u\in U).
\]
They are well defined, and $Y_v\subseteq X_v$ for all $v$.
All the $Y_v$ are uniformly relatively quasiconvex left cosets.
For each $v$ choose a nearest point map $p_v\colon J\to Y_v$
for $d$. There is a common constant $L$ such that
\begin{equation}\label{H:vertexprojection}
    d_{X_v}(p_v(x),p_v(y))\le L(d(x,y)+1)\qquad(x,y\in J),
\end{equation}
where $d_{X_v}$ is the intrinsic metric. This follows from
quasi-isometric embedding and the coarse Lipschitz property of
nearest point projections to quasiconvex subsets of a hyperbolic
space. We also use the fact that projections with a bounded
additive error have uniformly bounded diameter. Both facts follow
by applying thinness to a quadrilateral with vertices $x,y$ and
their projections. A vertex on the side joining the projections
sufficiently far from both ends cannot be close to either side
joining a point to its projection, by quasiconvexity and minimality
up to the given error. Thus the middle of this side is close to
$[x,y]$. For the second fact take $y=x$.

Take a set of representatives of the $U$-orbits of edges in $S$.
For such an edge $e$ with endpoints $v,w$ choose $a\in Y_v$ and
$b\in Y_w$ and a fixed path in $\Gamma$ from $a$ to $b$.
Adjoin these paths and all their $U$-translates to the union of
the $X_v$. The resulting subgraph $Z$ is connected and
$U$-invariant, with finitely many edge orbits. We claim that for
every chosen $e$
\begin{equation}\label{H:edgeprojection}
                      d_Z(p_v(z),p_w(z))=O(1)\qquad(z\in J_e).
\end{equation}
Here and below the constants are uniform over the finitely many
choices.

Put $q=p_v(z)$ and $U_e=U\cap J_e$. We show that $q$ is at bounded
$d$-distance from $U_e$. Consider a relative geodesic quadrilateral
with vertices $q,a,1,z$. Every vertex on $[q,a]$ lies within a
fixed $d_X$-distance $D$ of one of the other three sides
\cite[Corollary 3.33]{Osin}. Let $k$ be a bound on the
$d_X$-distance from $[q,a]$ to $Y_v$ and from $[1,z]$ to $J_e$.
Choose an integer $r>2D+k$. If $d(q,a)\le r$, the assertion
follows from $1\in U_e$. Otherwise take the vertex $t$ of $[q,a]$
at distance $r$ from $q$. It cannot be within $D$ of $[q,z]$
even for $d$, since then
\[
                d(z,Y_v)\le d(z,q)-r+2D+k<d(z,q).
\]
If it is within $D$ of $[a,1]$, then $d(q,1)$ is bounded. In the
remaining case $t$ is within bounded $d_X$-distance of both $Y_v$
and $J_e$. Since $Y_v=U_v a$, this puts $t$ within bounded
$d_X$-distance of $U_v\cap J_e=U_e$. Indeed for fixed subgroups
$M,N\le J$, pairs $m\in M,n\in N$ at bounded $d_X$-distance
have only finitely many values of $m^{-1}n$. Pairs with the same
value differ by simultaneous left multiplication by an element
of $M\cap N$. This proves the assertion about $q$.

The group $U_e$ is relatively quasiconvex by the intersection
theorem \cite[Corollary 9.5]{Hr}. Since $U_e a\subseteq Y_v$,
any point of $U_e$ at the bounded distance just obtained from $q$
is a nearest point of $z$ in $U_e$ up to a bounded error.
Consequently for a nearest point $c\in U_e$ of $z$ we have
$d(q,ca)=O(1)$. At the other endpoint the same argument gives
$d(p_w(z),cb)=O(1)$ with the same $c$. Quasi-isometric embedding
of $X_v,X_w$ and the translate by $c$ of the path from $a$ to $b$
give \eqref{H:edgeprojection}. The estimate holds also for points
at a fixed bounded $d$-distance from $J_e$, by
\eqref{H:vertexprojection}. Translating by $u\in U$ gives the
corresponding estimate at $ue$ near $uJ_e$. The choice among
nearest points makes only a bounded difference.

Choose $o$ fixed by $P$ if present, and arbitrary otherwise.
Let $v_0$ be its nearest vertex in $S$. Choose $v_0$ as representative of its orbit. Define a map from the relative
Cayley graph of $J$ to $T$ by sending $x$ to $xo$ and an edge
from $x$ to $xs$ to the translate by $x$ of $[o,so]$. Peripheral
edges map to points. For $u\in U$ take a relative geodesic from
$1$ to $u$ of length $n$. Its image traverses the edges of
$[v_0,uv_0]$ in order, possibly with detours, since for distinct
projections this segment lies in $[o,uo]$. Choose successive
crossings of these edges in this order. There are $O(n)$ of
them since $X$ is finite. If a crossing of $u'e$, $u'\in U$,
occurs in the step from $x$ to $xs$, then $x$ is at uniformly
bounded $d_X$-distance from $u'J_e$. Indeed $x^{-1}u'e$ is one of
the finitely many edges of $[o,so]$, $s\in X$. For each possible
image of $e$ fix one element taking $e$ to that image.

Project the vertices of the geodesic up to the first such step
to $Y_{v_0}$. At each chosen crossing change projections at the
initial vertex of its step, passing from the first endpoint of
the tree edge to the second. Several changes may occur at the same
vertex. End with the projection to $Y_{uv_0}$. The cost of each
change in $Z$ is bounded by \eqref{H:edgeprojection}, and the cost
between changes is bounded by \eqref{H:vertexprojection}. Since the
initial and final projections are $1$ and $u$, this proves
$d_Z(1,u)=O(n+1)$. As $U\backslash Z$ is finite and $1\in Z$,
the inclusion of $Z$ in $\Gamma$ is a quasi-isometric embedding.
The fine graph criterion proves the lemma.
\end{proof}

\section{Finite generation}\label{H:fg:up}

We prove finite generation by induction from the last group
of the hierarchy to the first. Proposition~\ref{H:old-descent}
will be used for the intersections with the original peripheral
subgroups. Its hypothesis holds by \eqref{H:fg:budget}.

We use the following observation first with the peripheral
structure $\mathcal P_V$ of Section~\ref{H:fg:hier} and then with a
different structure in Section~\ref{H:g:action}. For a relatively
hyperbolic group we call a nonidentity element parabolic if it
lies in a peripheral conjugate, and loxodromic otherwise.

\begin{lemma}\label{H:fg:local}
Let $V$ be a finitely generated torsion-free group hyperbolic
relative to a finite family of subgroups. Let $U,M\le V$ be
relatively quasiconvex. Suppose that $U$ is malnormal and that
$M$ intersects each peripheral conjugate cyclically or trivially.
Then there are only finitely many double cosets $UhM$ in $V$
with $U\cap hMh^{-1}\ne1$.
\end{lemma}
\begin{proof}
If $x\in U\cap hMh^{-1}$ is loxodromic, compare the relative
geodesics $[1,x^n]$ and $[h,x^nh]$. For large $n$ there is a
vertex on the first side farther from both endpoints than the
relative length of $h$ plus the quadrilateral constant. By
\cite[Corollary 3.33]{Osin} it is at uniformly bounded ordinary
distance from the second side. Hence $UhM$ meets a fixed finite
ordinary ball by relative quasiconvexity of both groups.

Otherwise choose a nonidentity element of the intersection.
Its conjugate in $M$ belongs to a peripheral conjugate.
By hypothesis and \cite[Theorem 9.1]{Hr} the nontrivial intersections
of $M$ with peripheral conjugates are cyclic and have finitely
many $M$-conjugacy classes. If $V$ itself is peripheral, $M$
is cyclic or trivial and the same assertion holds directly.
Changing $h$ on the right by an element of $M$, we may thus
assume $U$ meets $hLh^{-1}$ nontrivially for one of finitely
many fixed infinite cyclic groups $L\le M$. For two choices
$h_1,h_2$ with the same $L$, some common nonidentity power of
a generator of $L$ is carried into $U$ by both. Malnormality
gives $h_2h_1^{-1}\in U$. This proves the lemma.
\end{proof}

\begin{thm}\label{H:fg:ind}
Let $J$ be any group of the hierarchy of Section~\ref{H:fg:hier}.
Then the following assertions hold.
\begin{enumerate}
\item The noncyclic members of $\mathcal Q_J$ have finitely many
$J$-conjugacy classes.
\item For every $D\in\mathcal M(G)$ the group $D\cap J$ is
finitely generated and relatively quasiconvex for $\mathcal P_J$.
\end{enumerate}
\end{thm}
\begin{proof}
If $J$ is free, \eqref{H:fg:budget} proves the finiteness assertions,
since $\beta$ is reduced rank. Finitely generated subgroups of a
free group are quasiconvex.

Let $J$ have base $J'$ and let $T$ be the tree of this splitting.
Assume both assertions for $J'$. For $D\in\mathcal M(G)$ put
$C=D\cap J$ and $C_x=C\cap J_x$ at every vertex and edge of $T$.
We may suppose $C\ne1$.

\smallskip
\noindent\emph{Vertices with noncyclic stabilizer.}
There are finitely many $J$-orbits of pairs $(D,v)$ with
$C_v$ noncyclic, where $J$ acts by conjugation on the first
coordinate. Indeed move $v$ to the base vertex. By induction
there are finitely many classes for the intersection in $J'$,
and a nontrivial intersection determines $D$. For a fixed $D$
we therefore have finitely many $C$-orbits of such vertices,
since $N_J(D)=C$. The groups $C_v$ are finitely generated by
induction. At each such $v$ there are only finitely many
$C_v$-orbits of incident edges $e$ with $C_e\ne1$. Indeed for
each of the two incidence types the orbits correspond to the
double cosets in Lemma~\ref{H:fg:local}. For the associated subgroup
use (a) of Section~\ref{H:fg:hier}, and for $C_v$ use the relative
quasiconvexity assertion of the induction hypothesis in $J_v$.
Here $C_v$ is malnormal in $J_v$.

\smallskip
\noindent\emph{Edges with trivial stabilizer.}
Take the subforest consisting of the vertices and edges $x$
with $C_x\ne1$. For a component $\Delta$ let $C_\Delta$ be its
setwise stabilizer in $C$. Collapsing the components gives a tree
with trivial edge stabilizers. Consequently
\begin{equation}\label{H:fg:free}
  C=F_0\ast\mathop{\mbox{\Large $*$}}_\Delta C_\Delta,\qquad
  1+\beta(C)=\ORrk F_0+\sum_\Delta(1+\beta(C_\Delta)),
\end{equation}
where $F_0$ is free and $\Delta$ runs over representatives of
the $C$-orbits. For the dimension formula take a graph of groups
with a central trivial group, a loop for each free generator and
one edge to each factor $C_\Delta$. Every $C_\Delta$ contains a
nontrivial vertex stabilizer. Thus $H_0(C_\Delta,K)=0$ and the
zeroth homology map in the tree sequence is a surjection from
one copy of $K$ per edge onto $K$. Its kernel is the quotient
of $H_1(C,K)$ by the sum of the $H_1(C_\Delta,K)$. Since
$\beta(C)<\infty$ by \eqref{H:fg:budget}, the number of edges is
finite and the displayed formula follows.

This also proves (1) for $J$. The members with positive $\beta$
give finitely many classes by \eqref{H:fg:budget}. Those with
some noncyclic $C_v$ give finitely many classes by the count of
pairs above. Suppose $C$ is noncyclic, $\beta(C)=0$, and every
$C_v$ is cyclic or trivial. By \eqref{H:fg:free} there is a
component $\Delta$ with $C=C_\Delta$. All its vertex groups are
infinite cyclic and commensurable, since consecutive ones share
a nontrivial edge group. Hence $C$ commensurates one of these
cyclic groups. Proposition~\ref{H:old-descent} gives
$C\in\mathcal R_J$, and there are finitely many classes of such
noncyclic groups.

\smallskip
\noindent\emph{Components with cyclic vertex groups.}
In the original tree $T$ take the subforest whose vertices have
nontrivial cyclic stabilizer in $C$ and whose edges join two
such vertices and have nontrivial stabilizer in $C$. Include
isolated vertices of this kind. Collapse each component $X$ of
this subforest to a vertex, obtaining a $C$-tree $\bar T$.
Put $C_X=\{c\in C:cX=X\}$. We claim that $C_X$ is finitely
generated.

Fix a vertex $v\in X$ and put $I=C_v$. The vertex stabilizers
in $X$ are commensurable, so $C_X$ commensurates $I$. If $I$
is loxodromic in $H$ for the original structure $\mathcal M(H)$,
its commensurator in $H$ is cyclic. Otherwise $I\le Q$ for some
$Q\in\mathcal M(H)$. Malnormality of $Q$ implies $C_X\le Q$.
Since $I\le D$, \eqref{H:old-carry} gives $Q\le D$. It follows
that
\begin{equation}\label{H:fg:exact}
                Q\cap J\le C,\qquad
                C_X=\operatorname{Stab}_{Q\cap J}(\bar X),
\end{equation}
where $\bar X$ is the vertex of $\bar T$ corresponding to $X$.
By Proposition~\ref{H:old-descent}, $Q\cap J$ is finitely generated.
Every edge of $\bar T$ comes from a unique uncollapsed edge $e$
of $T$, so its stabilizer in $Q\cap J$ is $Q\cap J_e$, finitely
generated by \eqref{H:fg:budget}. The normal form and projection
argument in the proof of Proposition~\ref{H:old-descent} now
applies to the action of $Q\cap J$ on $\bar T$. By
\eqref{H:fg:exact} it gives finite generation of $C_X$.

\smallskip
\noindent\emph{The quotient after the collapse.}
Consider the image $\bar\Delta$ of $\Delta$ in $\bar T$.
Each remaining edge in $\bar\Delta$ has at least one endpoint
coming from a vertex with noncyclic stabilizer in $C$.
The first paragraph therefore gives finitely many edge orbits
in $\bar\Delta$ under $C_\Delta$. Indeed an element of $C$
taking an edge of $\Delta$ to another edge of $\Delta$ preserves
$\Delta$. Thus $C_\Delta\backslash\bar\Delta$ is finite,
including the case of a single vertex. The vertex stabilizers
in $C_\Delta$ are precisely the groups $C_v$ at the noncyclic
vertices and the groups $C_X$ just considered, since preserving
such a vertex or component preserves $\Delta$. All are finitely
generated. The normal form theorem gives finite generation of
$C_\Delta$ and \eqref{H:fg:free} gives finite generation of $C$.

\smallskip
\noindent\emph{Relative quasiconvexity.}
If $\mathcal P_J=\{J\}$ there is nothing left to prove. Otherwise
$C$ preserves a nonempty subtree of $T$ with finite quotient by
finite generation. By the induction hypothesis and (a), (b) of
Section~\ref{H:fg:hier}, all $C_v$ and all $J_e$ are relatively
quasiconvex in $J$ for $\mathcal P_J$. The peripheral subgroup,
if present, fixes a vertex of $T$. Apply Lemma~\ref{H:treeprojection}
to obtain relative quasiconvexity of $C$. This completes the induction.
\end{proof}

\begin{proof}[Proof of Theorem~\ref{H:fg:main}]
Both finiteness assertions follow from Theorem~\ref{H:fg:ind}
applied to $J=H$. Let
$D_1\le D_2\le\cdots$ be any ascending sequence of subgroups
with union $D$. A finite generating set of $D\cap H$ is contained
in some $D_i$. Hence $D_j\cap H=D\cap H$ for every $j\ge i$.
\end{proof}

\section{Relative word length and undistortion}\label{H:g:lengthsec}

We turn to the proof of Theorem~\ref{H:g:main}. We first give two
lemmas on word length. In the first lemma we allow certain elements
of a subgroup to have length one, and compare the resulting length
with ordinary word length in the ambient group. The second lemma
allows us to change the peripheral structure.

Let $L$ be a finitely generated torsion-free group hyperbolic relative
to a finite family $\mathcal Q$ of representatives of conjugacy
classes of infinite peripheral subgroups. Write $d_L$ for an ordinary
word metric, $|x|_L=d_L(1,x)$, and $\widehat\Gamma_L$ for the
relative Cayley graph. We keep the ordinary and peripheral alphabets
disjoint. We use analogous notation for other groups. We say that
$U\le L$ is \emph{full} if for every $Q\in\mathcal Q$ and $f\in L$
\[
              U\cap fQf^{-1}\ne1\quad\Longrightarrow\quad fQf^{-1}\le U .
\]
For a relatively quasiconvex subgroup $U$ the nontrivial intersections
$U\cap fQf^{-1}$ have finitely many $U$-conjugacy classes. The group
$U$ is hyperbolic relative to a set of representatives of these classes
\cite[Theorem 9.1]{Hr}. This is the induced peripheral structure on $U$.

\begin{lemma}\label{H:g:length}
Let $U\le L$ be finitely generated. Choose finitely many nontrivial
subgroups
\[
             U_i=U\cap f_iQ_i f_i^{-1},\qquad
             f_i\in L,\quad Q_i\in\mathcal Q,
\]
no two conjugate in $U$. Let $\|u\|$ denote word length with respect
to a finite generating set of $U$ together with all nonidentity
elements of the $U_i$. Suppose that for some $C$ we have
\begin{equation}\label{H:g:mixed}
                  \|u\|\le C(|u|_L+1)\qquad (u\in U).
\end{equation}
Then $U$ is relatively quasiconvex in $L$. If $U$ is full, it is
undistorted in $L$.
\end{lemma}

\begin{proof}
We may choose the ordinary generating set as in \cite[Section 3.1]{Osin}.
Indeed \eqref{H:g:mixed} is preserved up to a change of $C$ and
relative quasiconvexity is independent of this choice
\cite[Proposition 4.10]{Osin}. There is a constant $\Delta\ge1$
such that in any geodesic triangle or quadrilateral in
$\widehat\Gamma_L$ each vertex on one side is at \emph{ordinary}
distance at most $\Delta$ from a vertex on one of the other sides
\cite[Theorem 3.26 and Corollary 3.33]{Osin}. The same holds for
bigons, by subdividing one side if its length is at least two.
For the empty structure use ordinary hyperbolicity. If
$\mathcal Q=\{L\}$ the conclusions of the lemma are immediate.
In this case estimate \eqref{H:g:charges} below also holds. Indeed,
either the list of subgroups is empty or its only member is $U_i=U$.
In the latter case a shortest word from $a$ to $b$ in $U$ has at
most one letter. If it is a peripheral letter $f_iqf_i^{-1}$, then
$q=f_i^{-1}a^{-1}bf_i$.

Let $a,b$ be distinct elements of $U$. Take a shortest word from
$a$ to $b$ in the generating set defining $\|\cdot\|$, with successive
vertices
\[
                        a=x_0,x_1,\ldots,x_n=b.
\]
For $0\le i<j\le n$ choose a geodesic $\gamma_{ij}$ from $x_i$
to $x_j$ in $\widehat\Gamma_L$. Fix any vertex $z$ of $\gamma_{0n}$.

There is a constant $B$, independent of the word and the choices
of the geodesics, such that every vertex of $\gamma_{i-1,i}$ is at
ordinary distance at most $B$ from one of its endpoints. For a
generator in the finite set compare $\gamma_{i-1,i}$ with a translate
of a fixed relative geodesic for that generator. For a letter
$f_j q f_j^{-1}\in U_j$ compare it with two translates of a fixed
geodesic for $f_j$ and its reverse, joined by a single $Q_j$-edge.
Apply the quadrilateral estimate. The vertices on the two translates
are at bounded ordinary distance from $x_{i-1}$ and $x_i$, respectively.
If $f_j\in Q_j$ the step itself is a relative edge.

Choose $0<\rho<1$ with $\rho^{-\Delta}\le2$. Put
\[
  b_{ij}=\rho^{\min\{d_L(z,y):\,y\text{ a vertex of }\gamma_{ij}\}},
  \qquad w_k=b_{k-1,k}\quad(1\le k\le n).
\]
We claim that
\begin{equation}\label{H:g:weights}
                        b_{ij}\le2\sum_{k=i+1}^j w_k .
\end{equation}
This is clear for $j=i+1$. Otherwise write $s=\sum_{k=i+1}^j w_k$
and choose $k$ so that the sums strictly before and strictly after
$w_k$ in this interval are each at most $s/2$. By induction
$b_{i,k-1}$ and $b_{k,j}$, when defined, are at most $s$.
Apply the quadrilateral estimate to $\gamma_{ij}$ and
$\gamma_{i,k-1},\gamma_{k-1,k},\gamma_{k,j}$, omitting a side of
length zero. At a vertex of $\gamma_{ij}$ nearest to $z$ in $d_L$
this gives $b_{ij}\le\rho^{-\Delta}s\le2s$.

Put $r=\min_i d_L(z,x_i)$. Between the first and last vertices
$x_i$ in the ordinary ball of radius $m$ about $z$ there are at
most $C(2m+1)$ steps. Indeed, the intervening word is shortest
for its endpoints, so \eqref{H:g:mixed} applies. At most two further
steps have an endpoint in this ball. If the nearer endpoint of
step $k$ is at distance $m$, then $w_k\le\rho^{m-B}$. Hence
\eqref{H:g:weights} gives
\[
       1=b_{0n}\le2\sum_{k=1}^n w_k
           \le2\rho^{-B}\sum_{m\ge r}\bigl(C(2m+1)+2\bigr)\rho^m .
\]
The last sum tends to zero as $r$ tends to infinity. Thus $r$ is
uniformly bounded. This proves relative quasiconvexity.

We record a further estimate before using fullness. For each
$Q\in\mathcal Q$ fix a finite generating set
\cite[Proposition 2.29]{Osin}. Replace each $U_i$-letter by
$f_i q f_i^{-1}$ with the connecting words written in ordinary
letters of $L$ and $q$ a single $Q_i$-letter. Write the other
generators in ordinary letters and close the path by an ordinary
geodesic from $b$ to $a$. The length of this loop in the relative
graph is $O(d_L(a,b)+1)$.

All the peripheral edges are isolated. Indeed, if the peripheral
edges corresponding to two letters starting at $x_s,x_t$, $s<t$,
were connected, they would have the same type and
$x_s f_i Q_i=x_t f_j Q_j$. Intersect the stabilizer of this coset
with $U$. We get $x_s U_i x_s^{-1}=x_t U_j x_t^{-1}$. Thus $i=j$
and $x_s^{-1}x_t\in U_i$. The subword from $x_s$ to $x_{t+1}$
could be replaced by at most one letter, contrary to minimality.

By \cite[Lemma 2.27]{Osin}, applied to each peripheral type,
and the linear relative isoperimetric inequality we have
\begin{equation}\label{H:g:charges}
          \sum_{\text{peripheral letters }q\in Q_i}|q|_{Q_i}
                         \le C_1\bigl(d_L(a,b)+1\bigr),
\end{equation}
where the sum counts occurrences. If $U$ is full, then
$U_i=f_i Q_i f_i^{-1}$. Conjugating the chosen generators of $Q_i$
by $f_i$ gives a finite set of elements of $U$. Now
\eqref{H:g:mixed} and \eqref{H:g:charges} give the required bound for
ordinary word length in $U$.
\end{proof}

\begin{lemma}\label{H:g:change}
Let $V$ be a finitely generated torsion-free group hyperbolic
relative to each of two finite families $\mathcal W$ and
$\mathcal B$. Let $Z\le V$ be finitely generated and relatively
quasiconvex for $\mathcal W$. Suppose that for each $g\in V$ and
$W\in\mathcal W$ the nontrivial intersection $Z\cap gWg^{-1}$,
if any, satisfies at least one of the following conditions.
\begin{enumerate}
\item It is undistorted in $gWg^{-1}$.
\item It is contained in a conjugate of a member of $\mathcal B$.
\end{enumerate}
Then $Z$ is relatively quasiconvex for $\mathcal B$. If \textup{(1)}
holds for every such intersection, $Z$ is undistorted in $V$.
\end{lemma}

\begin{proof}
Choose representatives $I_j=Z\cap g_jW_jg_j^{-1}$ of the
$Z$-conjugacy classes of nontrivial intersections for $\mathcal W$.
There are finitely many. By \cite[Theorem 10.1]{Hr}, the inclusion
$Z\to V$ is a quasi-isometric embedding for the relative word
metrics given by the $I_j$ and by $\mathcal W$, respectively.
In particular a shortest word for $z\in Z$ in a finite generating
set of $Z$ together with all elements of the $I_j$ has length
$O(|z|_V+1)$. Thus \eqref{H:g:charges} applies to this word with
$U=Z$ and $L=V$.

For each $I_j$ satisfying \textup{(1)} fix a finite generating
set. For $g_j q g_j^{-1}\in I_j$ we have
\[
 |g_j q g_j^{-1}|_Z\le C_j |g_j q g_j^{-1}|_{I_j}
                  \le C'_j (|q|_{W_j}+1).
\]
The first inequality follows from finite generation, the second
from undistortion. By \eqref{H:g:charges} the total ordinary
$Z$-length of all such letters is $O(|z|_V+1)$. If every $I_j$
satisfies \textup{(1)}, this proves undistortion of $Z$ in $V$.

For each remaining $I_j$ choose a conjugate $B_j$ of a member of
$\mathcal B$ containing $I_j$. Adjoin the elements of
$Z\cap B_j$ to the generators of $Z$, keeping one subgroup per
$Z$-conjugacy class. An element of a discarded conjugate has
bounded length in these generators since only finitely many
fixed conjugators are needed. We have obtained \eqref{H:g:mixed}
for the structure $\mathcal B$. Lemma~\ref{H:g:length} proves the
first assertion, including the case when no additional letters
are needed.
\end{proof}

We call an infinite cyclic group parabolic or loxodromic according
as a generator is parabolic or loxodromic.
If all the intersections in Lemma~\ref{H:g:change}
are cyclic or trivial, $Z$ is relatively quasiconvex for
$\mathcal B$. Indeed, an infinite cyclic group which is parabolic
for $\mathcal B$ satisfies \textup{(2)}. Otherwise it is
undistorted in $V$ by \cite[Theorem 1.14]{Osin}, hence in the
finitely generated group $gWg^{-1}$ containing it.

\section{Projection to an edge of an HNN extension}\label{H:g:ladder}

Let $L$ be as in Section~\ref{H:g:lengthsec}. Suppose that $L$
has an HNN splitting with finitely generated base $V$, finitely
generated free edge group $M$ and embeddings $i_-,i_+\colon M\to V$.
Choose the stable letter $s$ so that $s i_-(z)s^{-1}=i_+(z)$
for $z\in M$. Suppose that $V$ is hyperbolic relative to a finite
family $\mathcal W$, that both images of $M$ are relatively
quasiconvex in $(V,\mathcal W)$ and that their intersections with
conjugates of members of $\mathcal W$ are cyclic or trivial.
We make no assumption on the relation between $\mathcal W$ and
$\mathcal Q$ in this section.

Let $T$ be the Bass--Serre tree of this splitting, and $L_x$
the stabilizer in $L$ of a vertex or edge $x$. Let $\Gamma$ be the
ordinary Cayley graph of $L$ for a finite generating set of $V$
together with $s$. We use the same generators, with the peripheral
letters adjoined, for $\widehat\Gamma_L$.
The map $\Gamma\to T$ sends $g$ to $gV$, collapses the
edges labelled by generators of $V$ and sends each stable letter
edge onto the corresponding edge of $T$. Write $\Gamma_v$ for the
inverse image of a vertex $v$. This is a copy of the ordinary
Cayley graph of $V$ on a coset.

Fix a free basis of $M$ and use the corresponding Cayley tree.
At an edge $e=g i_-(M)$ joining $v=gV$ and $w=gs^{-1}V$ choose
the representative $g$. Define the attaching maps
$m_v\colon M\to\Gamma_v^{(0)}$, $m_w\colon M\to\Gamma_w^{(0)}$
and the isomorphism $\delta_e\colon M\to L_e$ by
\[
 m_v(z)=g i_-(z),\qquad m_w(z)=gs^{-1} i_+(z),\qquad
 \delta_e(z)=g i_-(z)g^{-1}.
\]
Here $\Gamma_v^{(0)}$ denotes the vertex set. The edges of $\Gamma$
over $e$ join $m_v(z)$ to $m_w(z)$, $z\in M$. At either endpoint
$u$ we have $m_u(z)=\delta_e(z)m_u(1)$. We suppress $e$ in the
notation for the maps when the edge is fixed.

\begin{lemma}\label{H:g:exterior}
Delete the interior of an edge $e$ of $T$. Let $v$ be one of its
endpoints and $E$ the inverse image of the component containing $v$,
with its intrinsic path metric $d_E$. Let $I\le M$ be infinite
cyclic and suppose its image in the stabilizer of $e$ is loxodromic
in $(L,\mathcal Q)$. For nearest point projection $\pi_I\colon M\to I$
in the free tree there is a constant $K_I$ such that
\[
 d_I(\pi_I(x),\pi_I(y))\le K_I\bigl(d_E(m_v(x),m_v(y))+1\bigr),
 \qquad x,y\in M ,
\]
where $d_I$ is the word metric for a generator of $I$.
\end{lemma}

\begin{proof}
Write $Y=\widehat\Gamma_L$. For each peripheral coset $F$ in a
vertex graph take a separate copy of $Y$ and join each $x\in F$
by one edge to the vertex $x$ of this copy. Denote the resulting
graph at $v$ by $X_v$. It has a $1$-Lipschitz map
$\eta_v\colon X_v\to Y$ given by inclusion on group vertices,
the identity on each copy, and collapse on the joining edges.
The graphs $X_v$ are uniformly hyperbolic. Indeed, let each
$W\in\mathcal W$ act by left translation on $Y$ in coordinates with
vertex origin $1$. This is an action on a hyperbolic graph, free
on its vertex set. The induced graph of \cite[Definition 3.20]{AHO}
is obtained by identifying the vertices $x$ with the corresponding
vertices of the copies instead of joining them by single edges.
For a coset $gW$ identify the abstract copy of $Y$ with ours by
left translation by $g$, taking the initial orbit point $1$ to $g$.
Thus the gluing is exactly the prescribed one. Collapsing the joining
edges is a uniform quasi-isometry, since the sets of vertices
identified have diameter at most two. More precisely, a path of
$k$ edges in the quotient lifts, with prescribed endpoints in the
corresponding fibers, to a path of length at most $3k+2$. Apply
\cite[Corollary 4.11(a)]{AHO}.
If $\mathcal W$ is empty take the ordinary vertex graph. If $\mathcal W=\{V\}$
take $X_v=Y$ and $\eta_v=\operatorname{id}_Y$, using the inclusion
$\Gamma_v\to Y$. In this case $M$ is cyclic or trivial.

\smallskip
\noindent\emph{The free tree in a modified vertex graph.}
For each incidence we claim that $m_v(M)$ is uniformly quasiconvex
in $X_v$ and that
\begin{equation}\label{H:g:median}
   b\in[a,c]_M\quad\Longrightarrow\quad
   d_{X_v}(m_v(b),[m_v(a),m_v(c)]_{X_v})\le B .
\end{equation}
Here $[a,c]_M$ is the ordinary free tree segment. We use $m_v$
also for the map into $X_v$. The claim is immediate for $\mathcal W=\{V\}$
since an infinite cyclic orbit in $Y$ is bounded or quasi-isometrically
embedded \cite[Theorem 1.14]{Osin}.

Translate so the incident subgroup is $M\le V$ and the vertex
origin is $1$. Let $k$ bound the ordinary distance from vertices
of a relative $V$-geodesic between points of $M$ to $M$.
For $|a|_V\le k$ and $W\in\mathcal W$ put $K_{a,W}=M\cap aWa^{-1}$.
In $M$ add as generators all elements of the nontrivial $K_{a,W}$
with bounded orbits in $Y$. There are finitely many groups in this
list, all cyclic. We prove that this relative Cayley graph of $M$
embeds quasi-isometrically on vertices in $X_v$. The upper bound
follows by using the copy of $Y$ at $aW$ for a step in $K_{a,W}$
and bounded connecting paths at its ends.

For the lower bound take a path of length $n$ in $X_v$ between
two points of $M$. Replace each excursion into a copy of $Y$
by a peripheral step in $V$. The resulting path $\nu$ has relative
length at most $n$, and the sum of the $Y$-distances between the
endpoints of its peripheral steps is at most $n$. Let $\lambda$ be
a relative $V$-geodesic with the same endpoints. Then
\begin{equation}\label{H:g:sum}
 \sum_{\text{peripheral steps }[p,q]\text{ of }\lambda}
                            d_Y(p,q)=O(n+1).
\end{equation}
To see this, for every peripheral coset $F$ in which $\lambda$
has a peripheral step denote that step by $[p_F,q_F]$. It is
unique since $\lambda$ is geodesic. We keep track of the peripheral
type of the edge. Define a function $\omega$ from the oriented edges
of the relative Cayley graph of $V$ to $\mathbb R$ by putting
\[
               \omega(x,y)=d_Y(p_F,y)-d_Y(p_F,x)
\]
on peripheral edges of that type in $F$ and zero on all other
edges, including ordinary edges. Extend $\omega$ by addition along
paths. We have
\[
        \omega(\lambda)=\sum_F d_Y(p_F,q_F),\qquad
        |\omega(\nu)|\le n .
\]
Fill $\lambda\nu^{-1}$ over a finite relative presentation of $V$.
The sum of $\omega$ around each peripheral cell is zero. On each
cell for one of the finitely many defining relators its absolute
value is uniformly bounded by left invariance of $d_Y$. Interior
edges cancel in pairs. Since $|\lambda|\le|\nu|\le n$, the linear
relative isoperimetric inequality gives $O(n+1)$ cells of the
latter kind. This proves \eqref{H:g:sum}, allowing arbitrarily many
visits of $\nu$ to the same peripheral coset.

Write every successive vertex of $\lambda$ as $ma$, $m\in M$,
$|a|_V\le k$, with $a=1$ at the endpoints. An ordinary step costs
bounded $M$-length between the corresponding approximations.
For a $W$-step from $ma$ to $m'b=maw$, choose once and for all
$s_{a,b,W}\in M\cap aWb^{-1}$ whenever this set is nonempty.
Then
\[
      m^{-1}m'=l s_{a,b,W},\qquad l\in K_{a,W},\qquad
      d_Y(1,l)\le d_Y(1,w)+O(1).
\]
If this cyclic group acts loxodromically on $Y$, the absolute
exponent of $l$ is bounded linearly by $d_Y(1,w)+1$. Otherwise
$l$ costs at most one added letter. Equation \eqref{H:g:sum} proves
the lower bound.

A relative $M$-geodesic therefore maps, after connecting consecutive
images, to a uniform quasigeodesic in $X_v$. Replacing an added
cyclic step by the corresponding free tree path gives a set of
bounded diameter in the relative metric of $M$, since there are
only finitely many cyclic groups and their powers follow translates
of their axes. The expanded path contains the ordinary tree segment.
Stability of quasigeodesics proves both the claim and \eqref{H:g:median}.
This argument is separate at the two ends of the edge. The cyclic
subgroups used at the two ends may differ.

\smallskip
\noindent\emph{Projections of finite segments.}
In a hyperbolic graph nearest point projections to geodesic
segments are uniformly coarsely Lipschitz. A point at uniformly
bounded distance from all sides of a triangle is at bounded
distance from the projection of the opposite vertex to each side.
These facts follow from thin triangles. Thus for $a,b,z\in M$ the
median of $a,b,z$, that is, the common vertex of the three
segments joining them in pairs in the free tree, maps within bounded distance
of any nearest projection of $m_v(z)$ onto
$[m_v(a),m_v(b)]_{X_v}$, by \eqref{H:g:median} applied three times.

Fix any finite geodesic segment $\mu_v$ in $X_v$. Choose a nearest
point map from the vertices of $\Gamma_v$ to the vertices of $\mu_v$
in the metric of $X_v$ and compose it with $\eta_v$. We extend the
resulting map to a map $E^{(0)}\to Y^{(0)}$ taking endpoints of
each edge to points at bounded distance, independently of $\mu_v$. Proceed away from $v$ in the tree. Suppose the segment
$\mu_u$ has been chosen and $f=[u,w]$ is an outgoing edge in this
induction. Project the attaching set of $f$ to $\mu_u$. If the
diameter is bounded by a fixed sufficiently large constant,
send the whole branch at $w$ to the image under $\eta_u$ of one
such projection.

Otherwise let $p,q$ be the two extreme projections on $\mu_u$,
using vertex projections. Both are a uniformly bounded distance
from the attaching set. In fact, join preimages of $p,q$ in the
attaching set by a geodesic. The middle of $[p,q]$, after deletion
of bounded end intervals, is close to that geodesic by thinness
of the quadrilateral and minimality of the projections. Use uniform
quasiconvexity of the attaching set. Choose $a,b\in M$ in the
coordinates of $f$ whose images at $u$ are close to $p,q$,
respectively. Choose at $w$ the segment
\[
                        \mu_w=[m_w(a),m_w(b)]_{X_w}.
\]
For $z\in M$, its projection at $u$ belongs to $[p,q]$ and hence
is also a nearest point there. The segment with endpoints $m_u(a)$
and $m_u(b)$ is a bounded Hausdorff distance from $[p,q]$. The
projections to the two segments differ by a bounded amount, by
the bounded diameter of approximate nearest projections. Thus the
images of the same median of $a,b,z$ are within a uniform
distance $C$ of the projections at the two ends of $f$.
Since the two images of the median in $Y$ are joined by a stable
letter edge, the distance between the projected images in $Y$ is
at most $2C+1$. Within each
vertex graph it follows from coarse Lipschitz continuity of
projection. The constants are independent of the number of steps
of the induction, since the comparison is made afresh on each edge.

\smallskip
\noindent\emph{The initial edge.}
For $x,y\in M$, project them in the free tree to the axis of a
generator of $I$, obtaining $a,b$. Start the construction with
$\mu_v=[m_v(a),m_v(b)]_{X_v}$. The medians of $x,a,b$ and $y,a,b$
are $a$ and $b$. The map just constructed sends $m_v(x),m_v(y)$
within bounded $Y$-distance of $m_v(a),m_v(b)$ respectively.
In the free tree $a,b$ are within bounded distance, depending on
$I$, of $\pi_I(x),\pi_I(y)$. Since the $I$-orbit in $Y$ is
quasi-isometrically embedded, the desired inequality follows.
The map on $E^{(0)}$ was allowed to depend on $x,y$. Its edge bound
was uniform.
\end{proof}

\subsection{Peripheral subgroups of the base}
We first give an elementary observation concerning projections
to a peripheral coset of $V$. In the coned Cayley graph join
all points of each peripheral coset to its cone vertex by edges
of length $1/2$. The distance on group vertices is the relative
word distance. For a peripheral coset $F$ with cone vertex $o_F$,
define $p_F\colon V\to F$ by taking for $p_F(x)$ the last group
vertex of a chosen geodesic from $x$ to $o_F$. In particular
$p_F(x)=x$ on $F$. We write $\ORStab_V(F)$ for the stabilizer under
left translation. On $F=gW$ we use the translate of a fixed
ordinary word metric on $W$.

\begin{lemma}\label{H:g:entry}
The map $p_F$ is coarsely Lipschitz for ordinary word metrics on
$V$ and on the coset $F$. Let $i\colon M\to V$ be either incident
embedding and put $N=i(M)$. For $g\in V$ put
$I=gNg^{-1}\cap\ORStab_V(F)$.
\begin{enumerate}
\item If $I=1$, then $p_F(gN)$ has uniformly bounded ordinary
diameter.
\item Suppose $I\ne1$. With the representative $g$ fixed, choose
$b\in F$ and define
\[
             j\colon M\to gN,\qquad j(z)=g i(z),
             \qquad I'=j^{-1}(Ig).
\]
Let $\pi_{I'}\colon M\to I'$ be a nearest point projection in the
free tree. There is a constant $C=C(F,i,g,b)$ such that
\[
        d_V\bigl(p_F(j(z)),\,j(\pi_{I'}(z))g^{-1}b\bigr)
                     \le C \qquad(z\in M).
\]
For fixed $F$ and $i$ the cosets $gN$ with $I\ne1$ form finitely
many $\ORStab_V(F)$-orbits. A uniform bound holds on each orbit
when $g$ and $b$ are translated together.
\end{enumerate}
\end{lemma}

\begin{proof}
We give the details about ordinary distances. In the coned graph
two neighbors of $o_F$ joined by a path of bounded length avoiding
$o_F$ are a bounded ordinary distance apart. Indeed the path can
be made simple, and adjoining the two cone edges gives a simple
circuit through one of them. Apply fineness and translation, using
the finitely many types of cone edges \cite[Proposition 4.3]{MPW}.
A uniform bound also holds intrinsically in $F$ by finite generation and a finite ball
argument.

Two geodesics from $o_F$ to $x,y$ have first neighbors joined by
such a path whenever a uniform quasigeodesic from $x$ to $y$ avoids
$o_F$. To check this, let $D$ bound thinness of the triangle with
this quasigeodesic as third side. On each of the first two sides
take the point at distance $2D+3$ from $o_F$, or the endpoint if
the side is shorter. Treat a short endpoint as a point of the third side.
If a point chosen at distance $2D+3$ is close to the other radial
side, a short connecting path and bounded initial portions give
the required path. Otherwise both are close to the third side,
where the two nearby points cobound a subpath of bounded length by
quasigeodesicity. Use the endpoint itself for a short side.
All connectors from points at distance $2D+3$ avoid the cone.
Likewise if a uniform quasigeodesic ends at $o_F$ and avoids it
until its last edge, its last group vertex is a bounded ordinary
distance from the geodesic entry. This follows by the same argument
for a bigon, using the Morse bound and the bounded length of the
final portion. In particular $p_F$ is coarsely Lipschitz for ordinary
edges.

For each peripheral coset $F'$ such that $N\cap\ORStab_V(F')$
is infinite, take the axis of $i^{-1}(\ORStab_V(F'))$ in the
free tree of $M$. There are finitely many $M$-orbits of these axes
by relative quasiconvexity \cite[Theorem 9.1]{Hr}. Distinct cosets
give distinct lines since a common nonzero power identifies a
peripheral coset by malnormality. Distinct lines have uniformly
bounded overlap. Indeed there are finitely many such lines through
a fixed tree vertex, by periodicity and the finite orbit count,
and two periodic lines sharing a ray agree, by taking translations
of a common length along that ray.

Cone off these lines in the free tree. The resulting graph maps
quasi-isometrically onto its image in the coned graph of $V$.
On group vertices use $i$ and on line cones use the corresponding
peripheral cones. Map basis edges to translates of fixed ordinary
words for their images under $i$, and each spoke to a bounded
ordinary path to the coset followed by its final spoke. Such paths have a uniform bound
by periodicity and the finite orbit count. The quasi-isometric
embedding on group vertices is \cite[Theorem 10.1]{Hr}, since coning
these lines gives the induced relative word metric up to uniform
quasi-isometry. Indeed, choose representatives $F_j$ of the finitely
many $N$-orbits of the indicated cosets. Put
$C_j=i^{-1}(\ORStab_V(F_j))$ and let $\ell_j$ be its axis.
For $m\in M$ the Hausdorff distance in the tree satisfies
\[
         d_{\rm Haus}(mC_j,m\ell_j)=d_{\rm Haus}(C_j,\ell_j)<\infty .
\]
Thus the comparison is uniform over all translates of these cosets.
All cone vertices are at bounded distance from group vertices.
Translate the map into the coned graph of $V$ by $g$.

In case (1), images of geodesics between ordinary vertices avoid
$o_F$, which proves the assertion by the preceding triangle
argument. In case (2), let $\ell$ be the line corresponding to
$F$ in the translated construction. A geodesic from $z$ to its
cone has last ordinary vertex within bounded tree distance of the
nearest vertex of $\ell$ to $z$. Indeed expand all earlier cone
steps along their lines. The first point on $\ell$ is its nearest
vertex to $z$. If reached on an ordinary step, the final spoke
must follow at once. If reached during a step through another
cone, that step could end at the first point of intersection and
then go directly to the terminal cone. Hence the step actually
ends on $\ell$ and is followed by the final spoke. The overlap
bound gives the assertion. For our choice of $g$ the axis $\ell$
of $I'$ is at finite Hausdorff distance $E_0$ from $I'$. The
projection of $z$ to $I'$ lies within $3E_0$ of its projection to
$\ell$. Indeed, project a nearest point of $I'$ back to $\ell$
and use the distance formula in a tree. The bigon argument
therefore puts $p_F(j(z))$ a bounded ordinary distance from
$j(\pi_{I'}(z))$. Right multiplication by $g^{-1}b$ costs
$|g^{-1}b|_V$. This proves the stated bound for fixed $g,b$.

The finiteness assertion follows by inverting the double cosets
in the finite orbit count above. For $u\in\ORStab_V(F)$ replace
$g,b$ by $ug,ub$. Then $I$ is replaced by $uIu^{-1}$ and $I'$
is unchanged. The comparison point $j(\pi_{I'}(z))g^{-1}b$
is translated by $u$. Moreover,
\[
             d_V\bigl(p_F(ux),u p_F(x)\bigr)=O(1)
                \qquad(x\in V,\ u\in\ORStab_V(F)),
\]
since the two entries are obtained from geodesics from $ux$ to
$o_F$. The bigon argument gives a bound independent of $x,u$,
which proves the required uniformity.
\end{proof}

The dependence on the representative $g$ in (2) is essential.
Indeed, take $1\ne a\in I$ and replace $g$ by $a^kg$ while
keeping $b$ fixed. The coset $gN$ is unchanged. At $z=1$ the
comparison point is still $b$, whereas $p_F(a^kg)$ is at a
bounded distance from $a^kb$, independently of $k$, since
$d_V(a^kg,a^kb)=d_V(g,b)$. As $|k|\to\infty$ the points $a^kb$
leave every finite ball.

\begin{prop}\label{H:g:peripheral}
Every $W\in\mathcal W$ is relatively quasiconvex in $(L,\mathcal Q)$.
\end{prop}
\begin{proof}
The subgroup $W$ is finitely generated \cite[Proposition 2.29]{Osin}.
Take the base vertex $o$ of $T$. In its vertex graph use the
map $p_W\colon V\to W$. If $W=V$, use the identity. In this
case each incident edge group is cyclic or trivial, there is
one incident orbit per type, and the conclusion of
Lemma~\ref{H:g:entry}(2) for a nontrivial edge is immediate.
We prove \eqref{H:g:mixed} for $U=W$. By Lemma~\ref{H:g:entry}(2)
there are finitely many $W$-orbits of incident edges $e$ with
$I=W\cap L_e\ne1$. For each orbit choose one edge and fix its
attaching maps at both ends as in Section~\ref{H:g:ladder}.
For each representative for which $I$ is parabolic in $L$ take
the intersection of $W$ with the conjugate of a member of
$\mathcal Q$ containing $I$. Retain one subgroup per $W$-conjugacy class
and use them in the length $\|\cdot\|$ of Lemma~\ref{H:g:length}.
If $J$ is one of the chosen subgroups, the diameter of $uJu^{-1}$
for this metric is at most $2\|u\|+1$ for each fixed $u\in W$.
There are only finitely many conjugators to consider.

Take an ordinary geodesic in $L$ from $1$ to $w\in W$. On its
visits to the base vertex graph apply $p_W$. Steps within that
graph cost a bounded amount. Every excursion from it returns
through the same tree edge $e$. If $W\cap L_e=1$,
Lemma~\ref{H:g:entry}(1) bounds the cost. Otherwise translate
the whole excursion by an element $u\in W$ taking $e$ to the
chosen representative. At either endpoint $x$, the points
$p_W(ux)$ and $u p_W(x)$ are a bounded ordinary distance apart
in $W$ by the bigon argument. Denote the representative
again by $e$ and put $I=W\cap L_e$. In its fixed coordinates
apply Lemma~\ref{H:g:entry}(2) with $b=1$. The two projections
are within bounded ordinary distance in $W$ of the elements of
$I$ given by free tree projection. In the parabolic case this
gives a uniform bound. In the loxodromic case let $h$
generate $I$ and put $I'=\delta_e^{-1}(I)$. An excursion of length
$r$ has a portion of length $r-2$ on the other side of $e$.
Its endpoints have the same edge coordinates as the two attachment
points on the near side. Lemma~\ref{H:g:exterior} bounds the difference
of the projected exponents by $K_{I'}(r-1)$. Thus the distance of
the projections in the metric defining $\|\cdot\|$ is at most
$2C+\|h\|K_{I'}(r-1)$, where $C$ bounds the errors at either end. There are only finitely
many choices of the cyclic group and incident coordinates after
translation. Summing and using $p_W(1)=1$, $p_W(w)=w$ proves
\eqref{H:g:mixed}. Apply Lemma~\ref{H:g:length}.
\end{proof}

\section{Relative quasiconvexity in an HNN extension}\label{H:g:action}

Keep the hypotheses of Section~\ref{H:g:ladder} and assume in addition
that each member of $\mathcal W$ is contained in a conjugate of a member of
$\mathcal Q$. For $U\le L$ and a vertex or edge $x$ of $T$ put
$U_x=U\cap L_x$. The structure on a vertex stabilizer is obtained
by conjugating $\mathcal W$.

\begin{prop}\label{H:g:pass}
Let $U$ be a finitely generated malnormal subgroup of $L$. Suppose
\begin{enumerate}
\item at every vertex $v$ the group $U_v$ is finitely generated and
relatively quasiconvex in $L_v$ for the indicated structure,
\item the noncyclic $U_e$ are finitely generated and the edges $e$
with $U_e$ noncyclic have finitely many $U$-orbits.
\end{enumerate}
Then $U$ is relatively quasiconvex in $(L,\mathcal Q)$. If $U$ is full,
it is undistorted in $L$.
\end{prop}

\begin{proof}
Choose a nonempty $U$-invariant subtree $S$ with finite quotient
containing the base vertex $o$ and all edges with noncyclic
stabilizer in $U$. Take the union of the $U$-translates of $o$
and the paths from $o$ to its images under a finite generating
set of $U$. Add the translates of paths from $o$ to representatives
of the indicated edges and the translates of the edges themselves.

For each representative $v$ of a vertex orbit in $S$ choose an
origin $b_v$ in its vertex graph, with $b_o=1$. Put
$Y_v=U_v b_v$ and $Y_{uv}=uY_v$ for $u\in U$. Define
$\sigma_v\colon Y_v\to U$ at representatives by $\sigma_v(hb_v)=h$
for $h\in U_v$ and extend by $\sigma_{uv}(uy)=u\sigma_v(y)$.
Both choices are well defined since changing a translating element
on the right by $U_v$ does not change the resulting orbit or map.
For each $v\in S$ choose a nearest point map
$p_v\colon\Gamma_v^{(0)}\to Y_v$ in the relative metric of the
vertex graph. Let $\Gamma_S$ be the inverse image of $S$ in
$\Gamma$. Define $\sigma\colon\Gamma_S^{(0)}\to U$ by
$\sigma(x)=\sigma_v(p_v(x))$ for $x\in\Gamma_v^{(0)}$.
If $x\in U$, then $x\in Y_{xo}$ since $b_o=1$, and $\sigma(x)=x$.

For each representative $v$ choose representatives of the
nontrivial induced peripheral groups of $U_v$ in $L_v$. They
are finite in number by \cite[Theorem 9.1]{Hr}. Each is contained
in an intersection of $U$ with a conjugate of some $Q\in\mathcal Q$ by
our extra assumption on $\mathcal W$. Use these latter intersections
for the length $\|\cdot\|$ of Lemma~\ref{H:g:length}, keeping one
per $U$-conjugacy class. We will add finitely many more below.
For each fixed bound on the relative vertex distance between two
points of $Y_v$, the distance of their $\sigma_v$-images in this
metric on $U$ is uniformly bounded. Indeed apply
\cite[Theorem 10.1]{Hr} in vertex coordinates to $U_v$ and use
the finite number of representative choices. Each fixed conjugate
inside $U$ of a group in the list has bounded diameter.
When a vertex group is peripheral the entire $U_v$ is included
in a group on the list if nontrivial. Nearest projections are
coarsely Lipschitz, so ordinary steps in one vertex graph have
bounded cost. Different choices of nearest points also have bounded
cost, uniformly under translation.

We check the estimates on an incident edge. Use coordinates in
one vertex group, writing $d$ for its relative metric and $d_X$
for its ordinary one. The attaching coset is $gN$, where $N$ is
a copy of $M$. The left stabilizers of $Y_v$ and $gN$ intersect
in $U_e$ in these coordinates. Both sets are uniformly relatively
quasiconvex.

\smallskip
\noindent\emph{Trivial intersection.}
Suppose $U_e=1$. We show that the $d$-diameter of $p_v(gN)$
is uniformly bounded as the edge varies. Choose an integer $k$
bounding the ordinary distances to $Y_v$ and $gN$ along relative
geodesics joining points of the respective sets. Choose the
generating set and the quadrilateral constant $\Delta$ in the
vertex group as in Lemma~\ref{H:g:length}. These choices are uniform
by translation and the finiteness of $U\backslash S$.

Let $x,x'\in gN$, $q=p_v(x)$ and $q'=p_v(x')$. Suppose a vertex $r$
of $[q,q']$ is at ordinary distance at most $\Delta$ from a vertex
$t$ of $[q,x]$. By nearestness of $q$ we have
\[
            d(x,q)\le d(x,t)+\Delta+k,\qquad
            d(q,r)\le2\Delta+k .
\]
The same argument applies at the other end. Hence every vertex $r$
farther than $2\Delta+k$ from both ends is within ordinary distance
$\Delta$ of $[x,x']$. There are $y\in Y_v$, $c\in gN$ such that
\[
           d_X(r,y)\le k,\qquad d_X(1,y^{-1}c)\le 2k+\Delta .
\]
Pairs with the same difference $y^{-1}c$ form a single $U_e$-orbit,
since the common left translation preserves both cosets. As
$U_e=1$, each difference determines one pair, accounting for at
most $2k+1$ vertices of $[q,q']$. The ordinary ball of radius
$2k+\Delta$ is finite. This proves the uniform bound.

\smallskip
\noindent\emph{Nontrivial intersections.}
At a fixed vertex $v$ there are only finitely many $U_v$-orbits
of incident edges $e$ with $U_e\ne1$. Indeed $U_v$ is malnormal
in $L_v$ by restriction, and for each of the two types of edges
Lemma~\ref{H:fg:local} applies to $U_v$ and $N$ in vertex coordinates.

For each chosen edge $e$ fix the attaching maps at its two ends
using a single representative of the edge coset. Identify
$U_e$ with $I=\delta_e^{-1}(U_e)$ in the free edge group.
Let $\pi_I\colon M\to I$ be ordinary free tree projection.
For $z\in M$ put $h_z=\delta_e(\pi_I(z))\in U_e$. We claim that
\begin{equation}\label{H:g:agreement}
          d\bigl(p_v(m_v(z)),h_z b\bigr)=O(1)
                         \qquad (b\in Y_v\ \text{fixed}).
\end{equation}
The bound is uniform in $z$ for the chosen coordinates and $b$.
We give the argument also for noncyclic $I$.

Put $x=m_v(z)$, $q=p_v(x)$ and $a=m_v(1)$. We first find
$h\in U_e$ with $d(q,ha)\le A_0$ for a constant $A_0$ independent
of $z$. In the relative quadrilateral $q,b,a,x$ take a vertex of
$[q,b]$ at a fixed distance greater than $2\Delta+k$ from $q$.
If the side is shorter, $d(q,a)$ is bounded. As above the chosen
vertex cannot be within $\Delta$ of $[q,x]$. Proximity to $[b,a]$
again bounds $d(q,a)$. Otherwise we obtain a pair in $Y_v\times gN$
with difference in the same finite ball as before. For each
difference choose one pair realizing it. All other pairs with this
difference are its $U_e$-translates. The distances from the second
coordinates of the chosen pairs to $a$ are bounded. This proves
the assertion.

The nearest point of $z$ in the convex hull of $I$ in the free
tree lies on $[z,\delta_e^{-1}(h)]_M$ and is within a bounded
distance of $\pi_I(z)$. Indeed $I$ is finitely generated, so its
convex hull is covered by $I$-translates of the finite tree spanned
by $1$ and a finite generating set. In the relative vertex graph
the analogue of \eqref{H:g:median} gives
\[
                          d(h_z a,[x,ha])\le B_0 .
\]
To see this, use \cite[Theorem 10.1]{Hr} for $N$ and cone off the
cosets of representatives of all its induced peripheral subgroups.
They are cyclic. Expanding their steps in the free tree gives the
same argument as in the proof of \eqref{H:g:median}. The bounded
distance from the projection to the hull to $\pi_I(z)$ changes
only the constant $B_0$.

Since $h_z b\in Y_v$, we have $d(x,h_z a)\ge d(x,q)-d(a,b)$.
Consequently
\[
 d(h_z a,ha)\le d(x,ha)-d(x,h_z a)+2B_0
                \le A_0+d(a,b)+2B_0 .
\]
This gives \eqref{H:g:agreement} with bound $2A_0+2d(a,b)+2B_0$.
If the whole vertex group is peripheral, \eqref{H:g:agreement} is
immediate since the relative diameter is bounded.

For a representative edge $e=[v,w]$ of $S$ with $U_e\ne1$ fix
$b\in Y_v$ and $b'\in Y_w$. At $ue$, $u\in U$, translate both
attaching maps and both points by the same $u$. The translate
of a nearest point is a nearest point, and the choice among
nearest points changes the projection by a bounded relative
distance. Thus by \eqref{H:g:agreement} the images under $\sigma$
of the two points with coordinate $z$ are at bounded distance
from $u h_z\sigma_v(b)$ and $u h_z\sigma_w(b')$, respectively.
The common left multiplier $u h_z$ cancels in computing the
distance. Thus the bound is independent of $u$ and $z$.
For the finitely many edge representatives of $S$ with $U_e=1$
use the diameter estimate at both ends and compare one fixed pair
of corresponding points. This proves the bound for all steps
above $S$ by translation.

\smallskip
\noindent\emph{Excursions outside $S$.}
For each edge leaving $S$ the intersection $U_e$ is trivial or
cyclic. There are only finitely many $U$-orbits with $U_e\ne1$
by the incident edge count and finiteness of $U\backslash S$.
For each representative for which $U_e$ is parabolic in $L$ include
in our list the intersection of $U$ with the peripheral conjugate
containing $U_e$, again keeping one per $U$-conjugacy class. Consider an ordinary geodesic
from $1$ to $u\in U$. Each excursion outside $S$ returns through
the same edge. For $U_e=1$ its projected endpoints have bounded
distance. Otherwise translate the whole excursion to the fixed
edge representative and use its coordinates at both ends. By
\eqref{H:g:agreement} the distance of the projected endpoints, with
edge coordinates $z,z'$, is at most
\[
            O(1)+2\|\sigma_v(b)\|+\|h_z^{-1}h_{z'}\| .
\]
In the parabolic case the last term is bounded by the choice of
the additional subgroups. In the loxodromic case apply
Lemma~\ref{H:g:exterior} on the other side of the edge to bound
the difference of the two exponents in the cyclic group $U_e$.
Thus the projected distance is bounded by a fixed multiple of
the length of the excursion. Summing proves \eqref{H:g:mixed}, and Lemma~\ref{H:g:length}
proves the proposition.
\end{proof}

\section{Undistortion and quasiconvexity of the intersections}\label{H:g:application}

We return to the hierarchy
$H=J_0\ge J_1\ge\cdots\ge J_d$ of Section~\ref{H:fg:hier}.
Recall that the peripheral structure $\mathcal P_J$ at a level $J$
is either empty or consists of the two-generator subgroup determined
by the defining word of $J$. In the latter case this subgroup
occurs, up to conjugacy, as a level of the hierarchy, possibly $J$
itself. Indeed, as long as the presenting free group has rank
greater than two, the same two-generator subgroup is retained at
the next level by the construction in Section~\ref{H:fg:hier}.
The complexity decreases. The $w$-subgroup is nonfree by
Section~\ref{G:sec:w-subgroup}, so it cannot lie in a terminal free group.

If the presenting free group has rank two and $J$ is not free,
then $\mathcal P_J=\{J\}$. We need a conclusion at such a level
for a different peripheral structure. The following proposition
allows us to use the structure induced from a preceding group.

\begin{prop}\label{H:g:induction}
Let $L$ be a two-generator level of the hierarchy. Suppose $L$
is hyperbolic relative to a finite family $\mathcal Q$ with the
following property for all $D\in\mathcal M(G)$, $Q\in\mathcal Q$
and $l\in L$,
\begin{equation}\label{H:g:carrying}
             D\cap lQl^{-1}\ne1\quad\Longrightarrow\quad
             lQl^{-1}\le D .
\end{equation}
Then for every $D\in\mathcal M(G)$ the group $D\cap L$ is
undistorted in $L$ and relatively quasiconvex in $(L,\mathcal Q)$.
\end{prop}

\begin{proof}
We induct on the number of splittings from $L$ to the terminal
free group, allowing every family $\mathcal Q$ satisfying the
hypotheses. If $L$ is free, the intersections are finitely
generated by Theorem~\ref{H:fg:ind}, hence undistorted in $L$ and
relatively quasiconvex by \cite[Theorem 1.5]{Hr}. If
$\mathcal Q=\{L\}$, then \eqref{H:g:carrying} gives $D\cap L=1$
or $D\cap L=L$.

Let $V$ be the base of the splitting of $L$ and let $M$ be its
free edge group. By (a) of Section~\ref{H:fg:hier} both images of
$M$ are relatively quasiconvex in $(V,\mathcal P_V)$ and their
intersections with peripheral conjugates are cyclic or trivial.
By Theorem~\ref{H:fg:ind} every $D\cap V$ is finitely generated
and relatively quasiconvex for $\mathcal P_V$.

We choose a peripheral structure on $V$ for which
Proposition~\ref{H:g:pass} applies. If $\mathcal P_V$ is empty,
use this structure. Suppose now that $\mathcal P_V=\{R\}$.
By Proposition~\ref{H:g:peripheral} the subgroup $R$ is relatively
quasiconvex in $(L,\mathcal Q)$. At this point we need no
assumption that $R$ lies in a peripheral conjugate of $L$.

Let $\mathcal B$ be a set of representatives of the $R$-conjugacy
classes of nontrivial intersections
\[
                   R\cap lQl^{-1},\qquad l\in L,\quad Q\in\mathcal Q .
\]
By \cite[Theorem 9.1]{Hr} the family $\mathcal B$ is finite and
$R$ is hyperbolic relative to $\mathcal B$. If $D$ meets any of
these intersections nontrivially, \eqref{H:g:carrying} gives
$lQl^{-1}\le D$. Thus \eqref{H:g:carrying} holds in $R$ for the
induced structure. The group $R$ occurs strictly below $L$, even
when $R=V$. If necessary, conjugate the lower levels and their
peripheral subgroups simultaneously. This does not change the
assertion since $\mathcal M(G)$ is invariant under conjugation.
Induction now gives undistortion of $D\cap R$ in $R$ for every
$D\in\mathcal M(G)$.

Since $V$ is hyperbolic relative to $R$, it is hyperbolic
relative to $\mathcal B$ by \cite[Corollary 1.14]{DS}. If
$R=V$, this has already been proved. We apply Lemma~\ref{H:g:change}
in $V$ with the two families $\{R\}$ and $\mathcal B$. For
$Z=D\cap V$ and $g\in V$ we have
\[
               Z\cap gRg^{-1}=g\bigl(g^{-1}Dg\cap R\bigr)g^{-1}.
\]
The group on the right is undistorted in $gRg^{-1}$ by induction
applied to $g^{-1}Dg$. For either image of $M$ all intersections
with conjugates of $R$ are cyclic or trivial. Thus $Z$ and both
images of $M$ are relatively quasiconvex for $\mathcal B$.
The intersections of the latter images with conjugates of the
members of $\mathcal B$ are still cyclic or trivial since each
member of $\mathcal B$ is contained in $R$. Moreover each lies in
a conjugate of a member of $\mathcal Q$. These arguments include
the cases $\mathcal B=\varnothing$ and $\mathcal B=\{R\}$.

Put $U=D\cap L$. By Theorem~\ref{H:fg:ind} this group is finitely
generated. It is malnormal in $L$ and full by \eqref{H:g:carrying}.
The assertions just proved at $V$ hold at each vertex by conjugation.
It remains to check the condition on edge stabilizers in
Proposition~\ref{H:g:pass}.

Identify $M$ with one of its images in $V$. For the edge $e=xM$
the stabilizer $U_e$ is conjugate by $x$ to $x^{-1}Dx\cap M$.
These intersections are finitely generated by \eqref{H:fg:budget}.
For a subgroup $C\le M$ write $[C]_M$ for its $M$-conjugacy class.
The map from the $U$-orbits of edges with noncyclic $U_e$ to the
$M$-conjugacy classes of subgroups of $M$ given by
\[
                  UxM\longmapsto [x^{-1}Dx\cap M]_M
\]
is well defined since $U\le D$. It is injective. Indeed if two
classes agree, change the representatives $x,y$ on the right
by elements of $M$ so that the intersections coincide. Then
$x^{-1}Dx=y^{-1}Dy$ by malnormality of the family. Hence
$yx^{-1}\in N_G(D)\cap L=U$. Since $M$ is free, each noncyclic
intersection contributes at least one to the first sum in
\eqref{H:fg:budget} at $M$. Thus there are only finitely many such
orbits. Proposition~\ref{H:g:pass} proves the assertion.
\end{proof}

\begin{proof}[Proof of Theorem~\ref{H:g:main}]
Suppose first that $\pi(w)=2$. By Theorem~\ref{G:geo-main} the
group $H$ is hyperbolic relative to its $w$-subgroup $P$. For
$P<H$ the group $P$ is finitely generated and undistorted in $H$
by \cite[Proposition 2.29 and Lemma 5.4]{Osin}. It is therefore
relatively quasiconvex in $(H,\mathcal M(H))$ by
\cite[Theorem 1.5]{Hr}. This is immediate if $P=H$.

Take on $P$ the structure induced by $\mathcal M(H)$. There are
only finitely many peripheral conjugacy classes in $P$, and $P$
is hyperbolic relative to this structure \cite[Theorem 9.1]{Hr}.
If $D\in\mathcal M(G)$ meets $P\cap Q$ nontrivially for
$Q\in\mathcal M(H)$, then $Q\le D$ by \eqref{H:old-carry}. Thus
\eqref{H:g:carrying} holds. Proposition~\ref{H:g:induction} applied at
the level $P$ proves \textup{(2)}.

Put $Z=D\cap H$. By Theorem~\ref{H:fg:ind}, $Z$ is finitely
generated and relatively quasiconvex with respect to $\{P\}$.
For every $g\in H$ we have
\[
                Z\cap gPg^{-1}=g\bigl(g^{-1}Dg\cap P\bigr)g^{-1}.
\]
By \textup{(2)} this group is undistorted in $gPg^{-1}$. Apply
Lemma~\ref{H:g:change} with $\mathcal W=\{P\}$ and with
$\mathcal B$ a set of representatives of the $H$-conjugacy
classes in $\mathcal M(H)$. This proves \textup{(1)}. If $P=H$,
both conclusions of \textup{(1)} already follow from
Proposition~\ref{H:g:induction}.

If $H$ is free or $\pi(w)>2$, Theorem~\ref{H:fg:ind} gives ordinary
quasiconvexity of $D\cap H$ in the hyperbolic group $H$.
It follows that $D\cap H$ is undistorted in $H$ and relatively
quasiconvex in $(H,\mathcal M(H))$ by \cite[Theorem 1.5]{Hr}.
These cases exhaust the possibilities since a nontrivial proper
power cannot be a defining relator of a torsion-free one-relator
group.

Finally let $U$ be a Magnus subgroup of $H$ and use the presentation
in which it is a Magnus subgroup. If the defining word $w$ has
primitivity rank two, let $P$ be the $w$-subgroup of $H$ for this
presentation. By Theorem~\ref{G:geo-main}, $U$ is relatively
quasiconvex in $(H,\{P\})$ and its intersections with the conjugates
of $P$ are cyclic or trivial.
Apply the cyclic case of Lemma~\ref{H:g:change} to obtain \textup{(3)}.
In larger primitivity rank $U$ is quasiconvex by the results
cited in Section~\ref{H:fg:hier}. For a free base this follows from
finite generation. In either case use \cite[Theorem 1.5]{Hr}.
\end{proof}

\clearpage
\part{Finiteness of the peripheral family up to conjugacy}\label{part:fin}

\section{The subtrees associated with the peripheral subgroups}\label{R:marked}
From now on we choose the stable letter so that the edge $gA$
goes from $gH$ to $gtH$. This amounts to replacing the stable
letter in \eqref{H:hnn} by its inverse and orienting the edges
accordingly. Thus our Magnus splitting is
\begin{equation}\label{R:split}
 G=\langle H,t\mid t^{-1}at=\sigma(a),\ a\in A\rangle,\qquad
                  \sigma\colon A\longrightarrow B ,
\end{equation}
where $\sigma$ is an isomorphism between Magnus subgroups of
$H$. We allow free factors at a free base. Throughout this section
$G,H$ are finitely generated torsion-free one-relator groups,
allowing free groups, and $H$ is hyperbolic relative to $\ORM(H)$
with finitely many peripheral conjugacy classes.

Write $T$ for the Bass--Serre tree and $G_y$ for the stabilizer
of a vertex or an edge $y$. For $D\in\ORM(G)$ put
\[
        D_y=D\cap G_y,\qquad T_D=\{y\in T\mid D_y\ne1\}.
\]
The graph $T_D$ is $D$-invariant. The map
\[
 \coprod_{[D]_G} E(D\backslash T_D)\longrightarrow
 \{[D'\cap A]_A\mid D'\in\ORM(G),\ D'\cap A\ne1\},\qquad
 DgA\longmapsto [g^{-1}Dg\cap A]_A
\]
is a bijection. Here $E$ denotes the edge set, brackets indicate conjugacy classes under
the indicated group and the disjoint union uses one representative
of each $G$-class. Surjectivity and well-definedness follow from
the formula. If two images agree, change the representatives on
the right by elements of $A$ so that the intersections coincide.
A nontrivial intersection determines the member of $\ORM(G)$
uniquely. Thus the conjugates of $D$ coincide and injectivity
follows from $N_G(D)=D$.

Mark the image of a vertex $v$ in $D\backslash T_D$
if $D_v$ is noncyclic or if there are two distinct edges of $T_D$
both entering or both leaving $v$. The latter condition is tested
in the tree, even if the two edges have the same image in the
quotient. We first justify the use of a connected graph of groups.

\begin{lemma}\label{R:tree}
For every $D\in\ORM(G)$ the subgraph $T_D$ is a nonempty subtree.
\end{lemma}
\begin{proof}
Every $D$ contains a Baumslag--Solitar subgroup by construction.
Each such subgroup $S=\langle b,c\rangle\le D$ preserves a
component of $T_D$. If $b$ is elliptic, use the connected union
of the fixed subtrees of its nonzero powers since any two such subtrees are contained in the fixed subtree of a common power and $S$ commensurates $\langle b\rangle$.
If $b$ translates, $S$ preserves its axis. The kernel of the action
on this line is nontrivial, since $S$ is torsion-free and noncyclic.
A nonidentity element of the kernel fixes the entire axis. Thus
the axis lies in $T_D$, which suffices here without any restriction
on the kernel.

For each component $U$ of $T_D$ take its setwise stabilizer in $D$.
It contains $D_v$ for every vertex $v$ of $U$. Two different
components have stabilizers with trivial intersection, since a
common nonidentity element would fix the unique segment joining
them and put it in $T_D$. Also $gT_D=T_{gDg^{-1}}$. Therefore
all these component stabilizers, for all $D$, form a malnormal
family. Indeed a nontrivial intersection first identifies the
ambient members of $\ORM(G)$ and then the components. An element
conjugating a component stabilizer to meet itself thus belongs
to $D$ and preserves that component.

This family carries all Baumslag--Solitar subgroups. By minimality
$D$ equals one of its component stabilizers. Since all the others
for this $D$ would be nontrivial subgroups of $D$ intersecting
it trivially, there is only one component.
\end{proof}

\begin{thm}\label{R:positive}
Every
$D\in\ORM(G)$ is finitely generated. More precisely,
$D\backslash T_D$ is obtained from a finite connected graph by
attaching finitely many rays, possibly none. The finite subgraph
can be chosen to contain all marked vertices and to have $D$
as the fundamental group of its induced graph of groups.

Only finitely many $G$-conjugacy classes of $D$ have a marked
vertex in $D\backslash T_D$. In all other cases $T_D$ is a line,
$D\backslash T_D$ is a directed circuit and $D$ is isomorphic
to $\ORZ^2$ or $\ORBS(1,-1)$.
\end{thm}
\begin{proof}
We use Theorems~\ref{H:fg:main}, \ref{H:g:main} and \ref{H:fg:ind}. For each vertex $v$
write $V=G_v$. The nontrivial groups $D\cap V$, $D\in\ORM(G)$,
form a malnormal family carrying $\ORM(V)$, by restricting the
family to $V$ and using minimality in $V$. In particular
\begin{equation}\label{R:carry}
 P\in\ORM(V),\quad P\cap D\ne1\quad\Longrightarrow\quad P\le D_v.
\end{equation}
We call a nonidentity element of $V$ loxodromic if it is in
no member of $\ORM(V)$.

\smallskip
\noindent\emph{Incident edges.}
Fix $v\in T_D$. Put $X=D_v$ and let $U\le V$ be one of the two
associated subgroups in vertex coordinates. By Theorem~\ref{H:g:main}, $X$ and $U$ are relatively quasiconvex in
$(V,\ORM(V))$. The $X$-orbits of edges of this type incident to $v$
in $T_D$ correspond to the double cosets
\[
                  XhU,\qquad X\cap hUh^{-1}\ne1.
\]
Only finitely many have intersection containing a loxodromic
element, by the first paragraph of the proof of Lemma~\ref{H:fg:local}. This part of the argument uses only relative
quasiconvexity of the two subgroups.

For the others take representatives $U\cap P$, $P\in\ORM(V)$,
of the finitely many $U$-conjugacy classes of nontrivial peripheral
intersections of $U$ \cite[Theorem 9.1]{Hr}. Changing $h$ on the
right by an element of $U$, we may assume $X$ meets
$h(U\cap P)h^{-1}$ nontrivially for one of these representatives.
Then $hPh^{-1}\le X$ by \eqref{R:carry}. If $h_1,h_2$ occur for
the same $P$, then $h_2h_1^{-1}\in X$ by malnormality of $X$
in $V$. This proves local finiteness of the quotient.

\smallskip
\noindent\emph{Marked vertices.}
We count pairs $(D,v)$ up to the action of $G$ by conjugation
and translation. For fixed $D$ this counts vertices modulo $D$
since $N_G(D)=D$. By Theorem~\ref{H:fg:main} at the level $H$,
there are only finitely many orbits with $D_v$ noncyclic. Indeed,
move $v$ to $H$ and use the fact that a nontrivial intersection
determines $D$ uniquely.

Suppose that $D_v$ is cyclic and that two distinct edges $e,f$
of the same type at $v$ belong to $T_D$. The subgroups $D_e,D_f$
of $D_v$ have a common nonidentity element. This element is
loxodromic in $V$ by \eqref{R:carry}, since every member of $\ORM(V)$
is noncyclic. In vertex coordinates the two edges are represented,
after translation in $V$, by $U$ and $hU$ with $h\notin U$.
The preceding loxodromic double coset argument applied to $U,U$
gives only finitely many possibilities for $UhU$.
In \eqref{H:inertia} take $S=U$. The term for $U$ exhausts
the sum, and $h\notin U$. Hence the nontrivial group
\[
                    G_e\cap G_f=U\cap hUh^{-1}
\]
in these coordinates is infinite cyclic. Since it meets $D$
nontrivially, it is contained in $D$. Indeed a malnormal subgroup
contains every root of each of its nonidentity elements. Thus the
pair of edges determines $D$. There are only finitely many orbits
of marked vertices over the entire family.

\smallskip
\noindent\emph{The graph of groups.}
At an unmarked vertex $v$ there is at most one edge of each
type in $T_D$. The group $D_v$ preserves the types, so it
stabilizes every such edge. Thus $D_e=D_v$ for each incident
edge $e$ and the corresponding homomorphism of the edge group
into the vertex group is onto.

If no vertex is marked, the connected graph $D\backslash T_D$
has degree at most two. If it were a tree, all its edge maps
would be isomorphisms of infinite cyclic groups and its fundamental
group would be cyclic, even for an infinite tree. This is impossible
since $D$ contains a Baumslag--Solitar subgroup. Hence the quotient
is a directed circuit. Each vertex upstairs has one incoming
and one outgoing edge, so $T_D$ is a line. Contracting a maximal
tree in the circuit gives $\ORZ\rtimes\ORZ$, with the second factor
acting on the first by the identity or inversion.

Otherwise remove the marked vertices from the quotient.
There are only finitely many components left, since the marked
vertices are finite in number and have finite degree. Each component
is a finite path or a ray, allowing a single vertex as a path.
Indeed, it is attached to a marked vertex, so it has a vertex of
degree at most one after removal. Retain the marked vertices,
the edges joining them and all the finite paths with their attaching
edges. This gives a finite connected subgraph. Each omitted ray
attaches at one end, and along it each edge group maps onto the
next vertex group, including at the first step. Adjoining any
finite initial part of the ray therefore leaves the fundamental
group unchanged by the amalgam normal form theorem. Every word
uses only a finite subgraph, so the same holds for all the rays.

The vertex groups of the finite subgraph are finitely generated
by Theorem~\ref{H:fg:main}. By Bass--Serre theory its fundamental
group is $D$, which proves the assertion.
\end{proof}

The remaining finiteness question concerns the circuits without
marked vertices. Before counting them we explain why the rays
in Theorem~\ref{R:positive} cannot in general be removed from the
description of the quotient.

\section{A splitting with infinitely many cyclic intersections}\label{R:rays}
Fix an integer $m\ge2$. In the free group on $a,t$ put
\[
 a_i=t^{-i}at^i,\qquad u=a_0^m,\qquad v=a_1^m,\qquad x=uvu.
\]
Consider the one-relator groups
\begin{equation}\label{R:groups}
 G=\langle a,t\mid x^2=a_2^m\rangle,\qquad
 H=\langle a_0,a_1,a_2\mid x^2=a_2^m\rangle.
\end{equation}
In $H$ put $A=\langle a_0,a_1\rangle$ and $B=\langle a_1,a_2\rangle$.
Both groups are free on the indicated generators by the
Freiheitssatz. Taking $\sigma(a_i)=a_{i+1}$ for $i=0,1$, where $\sigma\colon A\to B$, in
\eqref{R:split} gives $G$ by elimination of $a_1,a_2$. In particular
$H$ embeds in $G$. The intersection $A\cap B$ is \emph{exceptional},
that is, it properly contains the subgroup generated by the common
basis letters. Indeed,
\[
 x^2=a_2^m\in A\cap B,\qquad x^2\notin\langle a_1\rangle.
\]
Let $F=\langle u,v\rangle\le A$, free on $u,v$, and define
\[
 \phi\colon F\longrightarrow F,\qquad
 \phi(u)=v,\quad \phi(v)=(uvu)^2.
\]
Put $D=\langle x,a_2\rangle$ and $D_n=t^{-n}Dt^n$ for $n\ge0$.

\begin{thm}\label{R:negative}
The groups in \eqref{R:groups} have the following properties.
\begin{enumerate}
\item Both $H$ and $G$ are torsion-free and hyperbolic relative to $D$.
The families $\ORM(H)$ and $\ORM(G)$ consist of the conjugates of $D$
in the respective groups. For $m=2$ we have $D\cong\ORBS(1,-1)$.
\item The edges $t^nA$, $n\ge0$, form a ray fixed pointwise by
$F$. Its image in $D\backslash T_D$ is a simple infinite ray.
\item We have
\[
 D_n\cap A=\langle\phi^n(x)\rangle\quad(n\ge0),\qquad
 D_n\cap H=\langle\phi^n(x)\rangle\quad(n\ge1).
\]
The subgroups $\langle\phi^n(x)\rangle$, $n\ge0$, are pairwise
nonconjugate even in $H$.
\item The subgroup $H$ is distorted in $G$ and is not relatively
quasiconvex in $(G,\{D\})$.
\end{enumerate}
\end{thm}

This example shows also that the base group can be distorted
even when it is hyperbolic relative to precisely the same
peripheral subgroup as the HNN extension.

\subsection{An ascending HNN extension}
The images of $u,v,u^{-1},v^{-1}$ under $\phi$ begin with four
different letters. Thus substitution preserves reduced words and
cyclically reduced words. In particular $\phi$ is injective. Put
\[
 J=\langle u,v,t\mid t^{-1}ut=v,\ t^{-1}vt=(uvu)^2\rangle.
\]
By the normal form theorem $F$ embeds in $J$.

\begin{lemma}\label{R:mapping}
The group $J$ is torsion-free hyperbolic, and $x$ is not a
proper power in either $A$ or $J$.
\end{lemma}
\begin{proof}
Torsion-freeness follows from the action on the Bass--Serre tree
with free vertex stabilizers. For a nontrivial cyclically reduced
word $w$ in $F$ let $c(w)$ be the column vector counting
occurrences of $u^{\pm1}$ and $v^{\pm1}$, respectively, with
both signs counted positively. Then
\[
 c(\phi(w))=L c(w),\qquad
 L=\begin{pmatrix}0&4\\1&2\end{pmatrix}.
\]
If $\phi^k(w)$ were conjugate to $w^d$ for $k\ge1$ and $d\ne0$,
we would have $L^k c(w)=|d|c(w)$. The eigenvalues
$(1+\sqrt5)^k,(1-\sqrt5)^k$ of $L^k$ are algebraic conjugates
of different absolute values. Neither is rational. This proves
that the immersion of the rose with two petals defining $\phi$
has no invariant loop. By Mutanguha's theorem
\cite[Theorem 6.7]{Mut}, $J$ is hyperbolic.

In $A$ the word $x$ is conjugate to $a_0^{2m}a_1^m$.
The cyclic word has a single block of each letter, so it cannot
be a proper power. The same argument applies to $x=uvu$ in $F$.

We claim that $\phi$ takes every positive word involving both
letters which is not a proper power to a word with the same
properties. Write such a word cyclically as
\[
       u^{r_1}v^{s_1}\cdots u^{r_l}v^{s_l},\qquad r_i,s_i>0.
\]
Its image written cyclically is
\[
       v^{r_1}(uvu)^{2s_1}\cdots v^{r_l}(uvu)^{2s_l}.
\]
The maximal blocks of $v$ flanked on both sides by blocks of $u$
of length one are exactly the displayed $v^{r_i}$. Indeed, each
$v$ inside $(uvu)^{2s_i}$ has a block of two $u$'s on at least
one side. A nonidentity rotation preserving the image must
therefore permute the beginnings of the displayed $v^{r_i}$.
It fixes none of them. The block lengths and the intervening
lengths recover the pairs $(r_i,s_i)$, so the cyclic sequence
of pairs would have a nonidentity rotational symmetry. This would
make the original word a proper power. The claim follows.

Thus $\phi^n(x)$ is not a proper power in $F$ for any $n\ge0$.
The kernel of the homomorphism $J\to\ORZ$ sending $t$ to $1$
and $u,v$ to zero is the increasing union of the subgroups
$t^nFt^{-n}$, $n\ge0$, by the ascending HNN normal form.
If $x=y^d$ in $J$ with $|d|>1$, then $y$ belongs to this
kernel. For some $n\ge0$ we obtain
\[
        \phi^n(x)=t^{-n}xt^n=(t^{-n}yt^n)^d
\]
in $F$, a contradiction.
\end{proof}

\subsection{The peripheral subgroup}
The two decompositions we need are
\begin{equation}\label{R:amalg}
 H=A*_{\langle x\rangle}D,\qquad
 G=J*_{\langle x\rangle}D,\qquad
 D=\langle x,a_2\mid x^2=a_2^m\rangle .
\end{equation}
To check them, first take the displayed presentation of $D$ as
an abstract amalgam of two infinite cyclic groups. In particular
$x$ has infinite order. The first decomposition follows by
substitution. In the second amalgam we have
\[
       t^{-1}ut=v,\qquad t^{-1}vt=x^2=a_2^m .
\]
Put $a=t^2a_2t^{-2}$. Eliminating $u,v,x,a_2$ gives precisely
the presentation of $G$ in \eqref{R:groups}, with $u=a^m$ and
$v=t^{-1}a^mt$. Thus the indicated factors embed. The groups
in \eqref{R:amalg} are torsion-free by the normal form theorem.

Let $V$ be either $A$ or $J$. By Lemma~\ref{R:mapping} the subgroup
$\langle x\rangle$ is maximal cyclic in the torsion-free
hyperbolic group $V$. Hence it is quasiconvex and malnormal.
By \cite[Theorem 7.11]{Bow}, $V$ is hyperbolic relative to
$\langle x\rangle$. Take $D$ peripheral to itself. Since the
amalgamating subgroup is the whole peripheral subgroup on the
$V$ side, \cite[Corollary 1.7(1)]{BW} gives hyperbolicity of
$V*_{\langle x\rangle}D$ relative to $D$.

We check the asserted minimality directly. In the tree of either
amalgam in \eqref{R:amalg}, two different edges at a vertex of type
$V$ have trivially intersecting stabilizers. Thus distinct vertices
of type $D$ have trivially intersecting stabilizers and $D$ is
malnormal. Every segment of length three has trivial stabilizer.
A Baumslag--Solitar subgroup $S=\langle b,s\rangle$ as in the
introduction must fix a vertex. Indeed, if $b$ translates, $S$
preserves its axis and acts faithfully on it. A torsion-free
subgroup of the isometry group of a simplicial line is cyclic,
which is impossible. If $b$ is elliptic, the union of the fixed
subtrees of $b^j$, $j\ge1$, is $S$-invariant since $S$
commensurates $\langle b\rangle$. Any two vertices of this union
are fixed by a common power. Hence the union is a bounded subtree
and $S$ fixes a vertex. A torsion-free hyperbolic group contains
no Baumslag--Solitar subgroup, since the commensurator of each
infinite cyclic subgroup is cyclic. Thus $S$ is conjugate into $D$.

Conversely $z=x^2=a_2^m$ is central in $D$, and
$D/\langle z\rangle$ is the free product of cyclic groups of
orders $2,m$. The image of $xa_2$ has infinite order. Hence
$\langle z,xa_2\rangle\cong\ORZ^2$. Any malnormal subgroup
containing this copy of $\ORZ^2$ contains the centralizer of $z$
and therefore contains $D$. This proves the assertion about
both least families. When $m=2$, putting $b=xa_2^{-1}$ gives
$D=\langle b,a_2\mid a_2ba_2^{-1}=b^{-1}\rangle$.

\subsection{The ray and the intersections}
Return to the tree $T$ of \eqref{R:split}. The homomorphism
$\chi\colon G\to\ORZ$ given by $\chi(a)=0$, $\chi(t)=1$
induces the height function
\[
             T^{(0)}\longrightarrow\ORZ,\qquad gH\longmapsto\chi(g).
\]
It is constant on $D$-orbits since $D\le H$. The successive
edges $t^nA$, $n\ge0$, join $t^nH$ to $t^{n+1}H$. For every
$f\in F$ we have
\[
              t^{-n}ft^n=\phi^n(f)\in F\le A .
\]
Thus $F$ fixes the whole ray. In particular the splitting is
not stable. Since $1\ne x\in F\cap D$, the ray lies in $T_D$,
and its vertices have distinct heights. Its image in
$D\backslash T_D$ is therefore a simple infinite ray.

By the first amalgam in \eqref{R:amalg}, $D\cap A=\langle x\rangle$.
An element of $D$ fixing $t^nH$ for $n\ge1$ fixes the segment
from $H$ to $t^nH$, hence fixes the first edge $A$. The same is
true of an element of $D$ fixing any $t^nA$, $n\ge0$.
Conversely $x$ fixes them all. Conjugating by $t^{-n}$ proves
both intersection formulas in Theorem~\ref{R:negative}.

Suppose $h\in H$ conjugates $\langle\phi^i(x)\rangle$ to
$\langle\phi^j(x)\rangle$. Then $hD_i h^{-1}$ and $D_j$ have
nontrivial intersection. Malnormality gives $t^j h t^{-i}\in D$.
Taking heights gives $i=j$.

The intersections with $H$ for $n\ge1$ contradict the finiteness
of the induced peripheral structure of a relatively quasiconvex
subgroup \cite[Theorem 9.1]{Hr}. To see the distortion directly,
define $\eta\colon H\to\ORZ$ by $\eta(a_0)=\eta(a_1)=1$ and
$\eta(a_2)=6$. The relation is respected since $\eta(x)=3m$.
The two positive words $\phi^2(u),\phi^2(v)$ have length at least
six in $u,v$. For word lengths in the generators of \eqref{R:groups}
we get
\[
 |\phi^n(x)|_H\ \ge\ \frac{|\eta(\phi^n(x))|}{6}
 \ \ge\ \frac{m}{2}\,6^{\lfloor n/2\rfloor},
 \qquad |\phi^n(x)|_G\le 2n+|x|_G .
\]
This completes the proof of Theorem~\ref{R:negative}.\hfill$\square$

In this example $D$ fixes the vertex $H$. Every edge of the
displayed ray has stabilizer $\langle x\rangle$ in $D$, and the
same holds for every vertex of the ray except $H$. Thus the
entire ray beyond its initial vertex contributes no new generator
to $D$.

\section{Unmarked circuits in a Magnus splitting}\label{U:sec:unmarked}

Let $H$ be a finitely generated torsion-free one-relator group and
let $A,B$ be Magnus subgroups of $H$. They may be given by
different presentations. We also allow a free base with free
factors as associated subgroups. Fix an isomorphism
$\sigma\colon A\to B$ and put
\begin{equation}\label{U:eq:split}
 G=\langle H,t\mid t^{-1}at=\sigma(a),\ a\in A\rangle .
\end{equation}
In the Bass--Serre tree $T$ orient the edge $gA$ from $gH$ to
$gtH$ and put $e=A$. Write $G_y$ for the stabilizer of a vertex
or an edge $y$. Two edges incident to a vertex are of the same
type there if both enter it or both leave it. A line is a
bi-infinite geodesic. It is directed if it can be traversed
following the orientation of every edge.

Let $\ORD$ be a conjugation-invariant malnormal family of nontrivial
subgroups of $G$. For $D\in\ORD$ put
\[
 D_y=D\cap G_y,\qquad T_D=\{y\in T:D_y\ne1\}.
\]
Mark the image of a vertex $u$ in $D\backslash T_D$ if $D_u$ is
noncyclic or if two distinct edges of $T_D$ have the same type
at $u$. This last condition is tested in the tree, even if the
two edges have the same image in the quotient. We say that $D$
gives an \emph{unmarked circuit} if $T_D$ is a line and
$D\backslash T_D$ is a circuit with no marked vertex. A loop
is allowed.

Given a relatively hyperbolic structure on $H$, transport it by
conjugation to each vertex group $gHg^{-1}$. A nonidentity
element of a vertex group is called loxodromic there if it does
not belong to any conjugate of a peripheral subgroup in that
vertex group.

\begin{thm}\label{U:thm:local}
Suppose that $H$ is relatively hyperbolic and $A,B$ are relatively
quasiconvex in $H$. There are only finitely many $G$-conjugacy
classes of members $D$ of $\ORD$ giving unmarked circuits for which
every nonidentity element of $D_u$ is loxodromic in $G_u$ at
every vertex $u$ of $T_D$.
\end{thm}

We first study the cyclic subgroup fixing the line pointwise.
The main difficulty is to bound, independently of the line, the
least length of a segment with cyclic stabilizer in $G$ whenever
such a segment exists. The bound uses no relative hyperbolicity
assumption. For lines on which every finite segment has noncyclic
stabilizer, we use an automorphism of a finitely generated free
group. Relative quasiconvexity enters only in the final count.

\subsection{Cyclic subgroups fixing a line}
Recall that the commensurator of an infinite cyclic group $C$
is the subgroup $\operatorname{Comm}_G(C)$ of elements $g\in G$ with $C\cap gCg^{-1}\ne1$.
If $D$ is malnormal and $C\le D$, then the commensurator of $C$
lies in $D$. Also $x^j\in D\setminus\{1\}$ implies $x\in D$.
These assertions follow by intersecting $D$ with its conjugate.

For an infinite cyclic subgroup $C=\langle c\rangle$ fixing a
vertex of $T$ put
\[
 X(C)=\bigcup_{j\ge1}\operatorname{Fix}_T(c^j).
\]
This is a subtree since any two of the fixed subtrees lie in the
fixed subtree of a common power. Commensurable cyclic subgroups
give the same subtree, so the commensurator of $C$ preserves $X(C)$.

\begin{lemma}\label{U:lem:normalize}
Suppose $X(C)$ is a directed line. There is a unique largest cyclic
subgroup containing $C$ in each of the edge stabilizers on this
line, and it is the same subgroup for all these edges. Denote it
by $\widehat C$. Then $X(\widehat C)=X(C)$, every nonidentity
element of $\widehat C$ fixes precisely this line, and the
commensurator of $C$ normalizes $\widehat C$.
\end{lemma}
\begin{proof}
An element preserving a directed line acts on it by a translation,
possibly trivial. If it fixes a vertex of $T$, it fixes the nearest
vertex of the line and hence the entire line. This applies to $c$.
In the free stabilizer of any edge of the line take the unique
maximal cyclic subgroup containing $C$. Each of its elements
commensurates $C$ and fixes the edge. Consequently it fixes all
edges of the line. Maximality in each free edge group now gives
equality of these cyclic subgroups. The remaining assertions follow
from commensurability and uniqueness.
\end{proof}

Let $\ORCC$ be the set of infinite cyclic subgroups $C$ such that
$W_C=X(C)$ is a directed line, $C=\widehat C$, and some element of
the commensurator of $C$ acts by a nonzero translation on $W_C$.

\begin{lemma}\label{U:lem:reduce}
If $D$ gives an unmarked circuit, then $D$ contains a group
$C\in\ORCC$ such that $W_C=T_D$ and $D_y=C$ for all $y\in T_D$.
Moreover $D$ is isomorphic to $\ORZ^2$ or to $\ORBS(1,-1)$.
\end{lemma}
\begin{proof}
Every vertex of $T_D$ has precisely one incoming and one outgoing
edge. Its stabilizer in $D$ fixes each of them. Hence all vertex
and edge stabilizers in $D$ coincide with an infinite cyclic
group $C$. Now $T_D\subseteq X(C)\subseteq T_D$. The group
$\widehat C$ lies in $D$ by malnormality and fixes every edge,
so $\widehat C=C$. The group $D$ normalizes $C$, the kernel of
its action on $T_D$. The image of this action is infinite cyclic,
since the quotient is a circuit. A lift
of a generator acts on $C$ by the identity or inversion.
\end{proof}

For a nonempty segment $U$ of edges of $T$ let $K_U$ be its full
pointwise stabilizer in $G$. For $C\in\ORCC$ define
\[
 \ell(C)=\min\{|U|:U\subseteq W_C,\ |U|\ge1,\ K_U\text{ is cyclic}\},
\]
where $|U|$ is the number of edges and the minimum of the empty
set is $\infty$. This is a conjugacy invariant. The stabilizers
in this definition contain $C$.

\begin{thm}\label{U:thm:bound}
For the splitting \eqref{U:eq:split} the finite values of $\ell(C)$,
$C\in\ORCC$, are bounded.
\end{thm}

\section{Stabilizers of segments and their Stallings graphs}

We use the argument on segment stabilizers and finite graphs of
\cite[Sections~3 and~4]{OAI}. Here the rank estimate will be
obtained directly from strong inertia. In Section~\ref{U:sec:rational}
we must also consider elements conjugating powers of a given
element to powers of different absolute exponent.

A path is positive if it follows the orientation of the edges.
It is centered if its edge of index zero is $e$. Its shape, when
finite, is the pair of numbers of edges before and after $e$.
Write $W[i,j]$ for the segment consisting of the edges of indices
$i,\ldots,j$ of an indexed path $W$. For a free group $S$ write
$\ORrr(S)=\max\{\ORrk S-1,0\}$ for its reduced rank, with value
$\infty$ in infinite rank.

\begin{lemma}\label{U:lem:rank}
Every finite segment containing an edge has finitely generated
free stabilizer. For positive centered segments of a fixed shape
\begin{equation}\label{U:eq:ranks}
                 \sum_{[U]}\ORrr(K_U)\le\ORrr(A),
\end{equation}
where $[U]$ runs over $A$-orbits. Two distinct edges both entering
or both leaving a vertex have at most cyclic common stabilizer.
The same holds for distinct positive centered segments of the
same shape. In particular, a segment with noncyclic stabilizer
can be oriented positively.
\end{lemma}
\begin{proof}
Apply the strong inertia inequality \eqref{H:inertia} in $H$.
In extending a segment by one edge, take vertex
coordinates at that end and let $S$ be the stabilizer of the
segment. The choices of the prescribed type modulo $S$ are
represented by double cosets $ShV$, where $V=A$ or $B$. The new
stabilizer is $S\cap hVh^{-1}$. Starting with one edge proves
finite generation by induction. For positive segments extend
from $e$ in a fixed order at the two ends and sum the inequality
over all previous orbits at each step. This gives \eqref{U:eq:ranks}.

For $S=V$ the diagonal term exhausts the bound. Thus two distinct
edges of the same type have at most cyclic common stabilizer.
Apply this at the first divergence of two centered segments.
A change of direction along a segment also gives two distinct
edges of the same type at a vertex.
\end{proof}

\subsection{Stallings graphs of segment stabilizers}\label{U:sec:inverse}
Fix a basis of $A$ and let $\ORT$ be its Cayley tree. We label the
directed edge from $x$ to $xa$ by $a$, where $a$ is a basis letter
or its inverse. For a subgroup $K\le A$ let $\Lambda K$ be its
limit set in $\partial\ORT$, with $\Lambda\{1\}=\varnothing$. For
nontrivial finitely generated $K$ put
\[
 Y(K)=\ORHull_{\ORT}(\Lambda K),\qquad C(K)=K\backslash Y(K).
\]
The graph $C(K)$ is the finite unbased Stallings core of $K$.
Every vertex has degree at least two.

For finitely generated subgroups $K,L\le A$ we have
\[
 \Lambda K\cap\Lambda L=\Lambda(K\cap L).
\]
Indeed, a ray to a common limit point stays a bounded distance
from both groups. Choose $k_j\in K$ and $l_j\in L$ uniformly close
to its $j$th vertex. Since $k_j^{-1}l_j$ ranges over a finite set,
we may pass to a subsequence on which it is constant. Then
$k_jk_1^{-1}=l_jl_1^{-1}$ lies in $K\cap L$ and tends to the given
point. The reverse inclusion is immediate. A point of $\partial\ORT$
is \emph{rational} if some $1\ne a\in A$ fixes it, and
\emph{irrational} otherwise. If a fixed point of $a$ belongs to
$\Lambda K$, applying the identity with $L=\langle a\rangle$ shows
that some nonzero power of $a$ belongs to $K$.

Here and below we identify $\partial Y$ for a subtree $Y$ of
$\ORT$ with the set of endpoints of rays in $Y$. We use the path
metric with unit edge lengths on every graph under consideration.

For $n\ge1$ let $\Gamma_n$ be the disjoint union of $C(K_U)$ over
one representative $U$ of each $A$-orbit of positive centered
segments with edge indices $-n,\ldots,n$ and noncyclic stabilizer.
Put $r=\ORrr(A)$. Each summand contributes at least one to
\eqref{U:eq:ranks}, so $\Gamma_n$ is finite. By the Euler characteristic
formula,
\[
 \sum_{x\in V(\Gamma_n)}(\deg x-2)
      =2\sum_{[U]}\ORrr(K_U)\le2r.
\]
In particular $\Gamma_n$ has at most $2r$ vertices of degree at
least three. We call these \emph{branch vertices}.

\subsection{The inverse limit}
For each representative $U$ the rule
\[
 V(C(K_U))\longrightarrow A\cdot U,\qquad K_Ux\longmapsto x^{-1}U
\]
is injective, since two translates agree precisely when the cosets
agree. Also $Y(K_{x^{-1}U})=x^{-1}Y(K_U)$. Thus we can identify the
vertices of $\Gamma_n$ with the actual segments $U$ of the given
kind for which $1\in Y(K_U)$. There is an edge labelled $a$ from
$U$ to $a^{-1}U$ precisely when $[1,a]\subseteq Y(K_U)$. Its reverse
has label $a^{-1}$. This rule includes loops and multiple edges.

Deleting the two extreme edges of a segment enlarges its stabilizer
and hence its hull. We therefore have a graph map
\[
 q_n\colon\Gamma_{n+1}\longrightarrow\Gamma_n,\qquad
 U\longmapsto U[-n,n]
\]
preserving the edge labels. It is an immersion, since at each vertex
there is at most one outgoing edge with a given label. Form the
inverse limit graph $\ORG$ by taking compatible sequences of vertices
and of directed edges, with incidence and reversal defined
coordinatewise. Write $\pi_n\colon\ORG\to\Gamma_n$ for the projection
to the $n$th coordinate. In $\ORG$ two vertices belong to the same
component if they are joined by a finite edge path. We do not
require the maps $q_n$ to be onto.

A compatible sequence of vertices determines by union a positive
bi-infinite path $W=(e_j)_{j\in\ORZ}$ with $e_0=e$. For any such path
with noncyclic stabilizer on each finite segment put
\[
 U_n=W[-n,n],\qquad K_W=\bigcap_{n\ge1}K_{U_n},
 \qquad Y_W=\bigcap_{n\ge1}Y(K_{U_n}).
\]
When $Y_W\ne\varnothing$ put $\Delta_W=K_W\backslash Y_W$ and
denote the quotient map by $\rho_W\colon Y_W\to\Delta_W$.
The path $W$ represents a vertex of $\ORG$ precisely when $1\in Y_W$.

\begin{lemma}\label{U:lem:component}
The graph $\ORG$ is locally finite, each vertex has degree at least
two, and there are at most $2r$ branch vertices. For every finite
subgraph of $\ORG$ the restrictions of $\pi_n$ to that subgraph are
embeddings for all sufficiently large $n$. If $W$ represents a
vertex of $\ORG$, its component is isomorphic to $\Delta_W$.
\end{lemma}

\begin{proof}
At a vertex of $\ORG$ the sets of outgoing labels at its successive
projections are nested finite sets of cardinality at least two.
Their intersection is exactly the set of outgoing labels at the
vertex. Any finite collection of distinct vertices and edges becomes
distinct at some common level and stays distinct thereafter. This
proves the assertion about finite subgraphs. More than $2r$ branch
vertices would therefore give more than $2r$ at some finite level.

Let $\mathcal K$ be the component containing $W$. Define
\[
 \Delta_W\longrightarrow\mathcal K,\qquad K_W x\longmapsto x^{-1}W,
\]
preserving edge labels. A path from $1$ to $x$ in $Y_W$ gives a
path from $W$ to $x^{-1}W$ by the edge rule at every level.
Conversely the label of any finite path starting at $W$ can be
read from $1$ in every $Y(K_{U_n})$, hence in $Y_W$. Thus the
map is onto. It is injective on vertices because an element of $A$
preserving the indexed path $W$ fixes it pointwise, and injective
on edges by uniqueness of outgoing labels.
\end{proof}

Consequently the components of $\ORG$ correspond to $A$-orbits of
the above paths with $Y_W\ne\varnothing$. Indeed, one can translate
any vertex of $Y_W$ to $1$. When $Y_W$ is nonempty, it has no leaves by the
nested-label argument, and
\begin{equation}\label{U:eq:limit}
 \partial Y_W=\bigcap_{n\ge1}\Lambda K_{U_n}.
\end{equation}
For a point on the right the ray from any vertex of $Y_W$ to this
point lies in every hull. Conversely a ray in $Y_W$ lies in each
hull and hence has endpoint in every limit set. Two distinct common
endpoints already ensure that $Y_W\ne\varnothing$, since the line
joining them lies in every hull.

Call a component \emph{branching} if it has a branch vertex. Such
a component consists of a finite connected subgraph $C$ containing
all branch vertices and circuits, together with finitely many
infinite rays attached to $C$. Indeed, starting along each edge
incident to a branch vertex, follow the vertices of degree two to
the next branch vertex or indefinitely. There are finitely many
initial choices. The finite paths so obtained, together with the
branch vertices, form $C$.

\subsection{Returns on the infinite rays}
For $v\in G$ put $S_v=A\cap vAv^{-1}$. Then $S_{v^{-1}}=v^{-1}Av\cap A$.
Conjugation gives the isomorphism
\[
 \theta_v\colon S_v\longrightarrow S_{v^{-1}},\qquad x\longmapsto v^{-1}xv.
\]
The group $S_v$ is the stabilizer of the segment spanned by $e$
and $ve$, and so is finitely generated by Lemma~\ref{U:lem:rank}.
Both subgroups are quasi-isometrically embedded in $A$. Thus $\theta_v$ induces a homeomorphism
$\partial\theta_v\colon\Lambda S_v\to\Lambda S_{v^{-1}}$.

\begin{lemma}\label{U:lem:return}
Suppose that $\Delta_W$ is branching and a ray in $Y_W$ with endpoint
$\xi$ projects under $\rho_W$ eventually onto an attached infinite ray.
There exist $p>0$ and $v\in G$ such that $ve_j=e_{j+p}$ for all $j$,
the groups $S_v,S_{v^{-1}}$ are finitely generated, and
$\xi\in\Lambda S_v$ with $\partial\theta_v(\xi)=\xi$.
\end{lemma}

\begin{proof}
As $K_W$ acts freely on $Y_W$, the projection $\rho_W$ is a covering.
In a locally finite tree without leaves, an end is isolated precisely
when the vertices of a ray to it eventually all have degree two.
Moreover the tree has a branch vertex precisely when it has at least
three ends. Hence $\Delta_W$ is branching if and only if
$|\partial Y_W|\ge3$. In a branching component the projection of a
tail of degree two cannot repeat a vertex, since it would then give
a whole circle component. Thus such a tail eventually follows an
attached ray. Conversely every lift of an attached ray gives an
isolated end, and all lifts of the same ray differ by elements of
$K_W$. The attached rays therefore correspond to the $K_W$-orbits
of isolated points of $\partial Y_W$.

We now shift the distinguished edge of $W$ one step forward.
Choose $h\in G$ with $he=e_1$ and set $W'=(h^{-1}e_{j+1})_{j\in\ORZ}$.
The group $S_h=K_{W[0,1]}$ is finitely generated by
Lemma~\ref{U:lem:rank}. For $n\ge1$ the isomorphism $\theta_h$
takes $K_{U_n}$ onto the stabilizer of $W'[-n-1,n-1]$. These intervals
are cofinal with the centered intervals, so $\partial\theta_h$
takes the intersection in \eqref{U:eq:limit} onto the corresponding
intersection for $W'$. In particular $Y_{W'}$ is nonempty, since the
latter intersection contains at least three points. We obtain a
homeomorphism
\[
 \partial\theta_h|_{\partial Y_W}\colon
       \partial Y_W\longrightarrow\partial Y_{W'}
\]
equivariant under the isomorphism
$\theta_h|_{K_W}\colon K_W\to K_{W'}$. It preserves the orbits of
isolated ends in the sense that it induces a bijection of the two
sets of orbits.

Let $\mathcal E$ be the set of $A$-orbits of pairs $(W,\xi)$ with
$\Delta_W$ branching and $\xi$ an isolated end of $Y_W$, where $A$
acts on both entries by left translation. The stabilizer in $A$
of the indexed path $W$ is $K_W$. By Lemma~\ref{U:lem:component}
and the preceding description of isolated ends, $\mathcal E$ is
finite. The shift gives a map
\[
 \mathcal E\longrightarrow\mathcal E,\qquad
 [(W,\xi)]\longmapsto[(W',\partial\theta_h(\xi))].
\]
Indeed, replacing $h$ by $hb$ with $b\in A$ translates both new
entries by $b^{-1}$, since conjugation by $b^{-1}$ induces left
translation by $b^{-1}$ on $\partial\ORT$. For $(aW,a\xi)$ with
$a\in A$ we may choose $ah$ and obtain the same pair in the target.
The backward shift gives the inverse map. Forgetting
the end, the same construction permutes the branching components
themselves, including those having no attached rays.
Indeed the homeomorphism on ends above preserves the property
of having at least three ends, and the two changes of distinguished
edge are inverse modulo the action of $A$.

Choose a positive period $p$ of $[(W,\xi)]$ under this permutation.
Composing the $p$ shifts and adjusting the last representative by
an element of $A$ gives $v\in G$ with $ve_j=e_{j+p}$ for every $j$
and with the composite boundary map fixing $\xi$. To identify this
map, observe that
\[
 S_v=K_{W[0,p]},
\]
since fixing the first and last edges of a segment fixes the whole
segment. At every intermediate step the conjugation is defined on
the image of $S_v$ under all preceding steps. Their composite on
$S_v$ is therefore $\theta_v$. By Lemma~\ref{U:lem:rank} the group
$S_v$ is finitely generated, and it contains $K_{U_n}$ whenever
$n\ge p$. Hence $\xi\in\Lambda S_v$ by \eqref{U:eq:limit}, and the
composite boundary map agrees there with $\partial\theta_v$.
\end{proof}

\section{Limits of pairs of lines}

Suppose Theorem~\ref{U:thm:bound} is false. Choose $C_i\in\ORCC$
with strictly increasing finite values $\ell(C_i)>2$ tending to
infinity. Put
\[
       \ORCC_i=\{gC_i g^{-1}: g\in G,\ e\subset gW_{C_i}\}.
\]
For $E\in\ORCC_i$ index $W_E$ positively with edge zero equal to $e$.
Choose a generator $c_E$ of $E$ and let $\lambda_E=\ORax_{\ORT}(c_E)$
be its unoriented axis in the Cayley tree of $A$. We shall consider
the pairs $(W_E,\lambda_E)$ of lines in the two trees.

\begin{lemma}\label{U:lem:finite}
For each $i$ and each vertex $z$ of $\ORT$ only finitely many
$E\in\ORCC_i$ satisfy $z\in\lambda_E$. If $he\subset W_E$ for
$h\in G$, then $E\le S_h$ and $h^{-1}Eh=\theta_h(E)\in\ORCC_i$.
\end{lemma}
\begin{proof}
There are finitely many $A$-orbits in $\ORCC_i$. Indeed, $g^{-1}e$
lies on $W_{C_i}$ and there are only finitely many choices for this
edge modulo the normalizer of $C_i$, since the normalizer contains
a translation. Fixing $g^{-1}e$ determines $g$ up to multiplication
on the left by an element of $A$. In each orbit fix one $E$.
If $z\in x\lambda_E$, $x\in A$, then $x^{-1}z$ lies in one of
finitely many $E$-orbits of vertices of $\lambda_E$. Two choices
giving the same orbit differ by right multiplication by an element
of $E$, since $A$ acts freely on vertices. They give the same
conjugate of $E$. The second assertion follows since $E$ fixes
both $e$ and $he$ and $W_{h^{-1}Eh}=h^{-1}W_E$.
\end{proof}

\begin{lemma}\label{U:lem:compare}
Fix $h\in G$ and $b\ge0$. There exists $b'\ge0$ such that for
all $i$, $E\in\ORCC_i$ with $he\subset W_E$, and $s\in S_h$,
\[
 d_{\ORT}(s,\lambda_E)\le b \quad\Longrightarrow\quad
 d_{\ORT}(\theta_h(s),\lambda_{h^{-1}Eh})\le b'.
\]
\end{lemma}
\begin{proof}
If $S_h=1$, there are no such $E$. Otherwise $S_h$ is a nontrivial
finitely generated free group by Lemma~\ref{U:lem:rank}.
Fix a basis of $S_h$. The embeddings
\[
 \iota_1,\iota_2\colon S_h\longrightarrow A,\qquad
 \iota_1(x)=x,\qquad \iota_2(x)=\theta_h(x)
\]
are quasi-isometric, since their images are finitely generated
subgroups of a free group. By stability of quasi-geodesics in a
tree the two images of the axis of $c_E$ in the Cayley tree of
$S_h$ are at uniformly bounded Hausdorff distance from
$\lambda_E$ and $\lambda_{h^{-1}Eh}$, respectively. The endpoints
are those of the corresponding elements by equivariance.
The lower bound for $\iota_1$ puts $s$ at bounded distance from
the axis in $S_h$. The upper bound for $\iota_2$ proves the
assertion. The bounds depend only on $h,b$ and the chosen bases.
\end{proof}

Call $(W,\lambda)$ a \emph{limit pair} if there are indices
$i\to\infty$ and groups $E\in\ORCC_i$ along this sequence such that
$W_E[-n,n]=W[-n,n]$ eventually for each fixed $n$, and all lines
$\lambda_E$ pass through a common vertex $z$ of $\ORT$ and eventually
agree with $\lambda$ on each fixed ball about $z$. We may pass to
subsequences and translate both lines of each pair by the same
element $x\in A$, since this amounts to replacing $E$ by $xEx^{-1}$.

\begin{lemma}\label{U:lem:compact}
Every sequence of pairs $(W_E,\lambda_E)$ with $E\in\ORCC_i$,
$i\to\infty$, and all $\lambda_E$ through a fixed vertex of $\ORT$
has a convergent subsequence. In a limit pair $(W,\lambda)$ every
finite segment of $W$ has noncyclic stabilizer and
$\lambda\subseteq Y_W$. If $(W,\lambda)$ and $(W',\lambda')$ are
limit pairs and $\partial Y_W\cap\partial Y_{W'}$ contains an
irrational point, then $W=W'$.
\end{lemma}

\begin{proof}
Let $z$ be the fixed vertex. For each $n$ and all sufficiently
large $i$ we have $2n+1<\ell(C_i)$. The segment $U=W_E[-n,n]$
then has noncyclic stabilizer, and $\lambda_E\subseteq Y(K_U)$
since $c_E\in K_U$. There are only finitely many choices for $U$,
because $z^{-1}U$ is a vertex of $\Gamma_n$. Local finiteness of
$\ORT$ and a diagonal subsequence give both limits. At each level
the limiting line lies in the corresponding hull, proving the
containment. If $W\ne W'$, their centered segments differ at some
level. By Lemma~\ref{U:lem:rank} their stabilizers have at most cyclic
intersection. The limit set intersection identity then excludes
a common irrational point.
\end{proof}

\section{Excluding limits on the attached rays}\label{U:sec:rational}

\subsection{Rational endpoints}
If the endpoint of a lifted ray is fixed by a nonidentity element
$a\in A$, a return along $W$ may take one power of $a$ to another.
We use the lengths of intersections with the axis of $a$ to
exclude this possibility.

\begin{lemma}\label{U:lem:rational}
Suppose $(W,\lambda)$ is a limit pair, $\Delta_W$ is branching
and a half-line of $\lambda$ projects eventually onto an attached
infinite ray of $\Delta_W$. Its endpoint $\xi$ is irrational.
\end{lemma}
\begin{proof}
Suppose that $1\ne a\in A$ fixes $\xi$. Let $L=\ORax_{\ORT}(a)$ and
let $\tau$ be the translation length of $a$ on $L$. By
\eqref{U:eq:limit}, each $K_{W[-n,n]}$ contains a nonzero power of
$a$. In particular $L\subseteq Y_W$. Choose $v$ from
Lemma~\ref{U:lem:return}. Some nonzero power of $a$ lies in $S_v$.
Its image under $\theta_v$ fixes $\xi$ by equivariance of the
boundary map. Two nonidentity elements of a free group fixing
the same end generate a cyclic group. Taking powers we obtain
\[
                   v^{-1}a^d v=a^b,\qquad d>0,\quad b\ne0.
\]
If $|b|=d$, then $v^2$ centralizes $a^d$. Hence $a^d$ fixes all
edges $v^{2j}e$ for $j\in\ORZ$ and therefore the whole of $W$.
But a ray to $\xi$ eventually follows $L$ and its image modulo
$K_W$ would be eventually periodic. This contradicts the choice
of the ray. Replacing $v$ by $v^{-1}$ and changing the exponents
if necessary, we have
\begin{equation}\label{U:eq:ratio}
                    \theta_v(a^d)=a^b,\qquad |b|>d>0.
\end{equation}
Let $p>0$ denote the absolute value of the shift of $v$ along $W$.

\smallskip
\noindent\emph{The choices of a centered segment.}
For $n\ge1$ let $\mathcal U_n$ be the set of $\langle a\rangle$-orbits
of positive centered segments $U$ of indices $-n,\ldots,n$ such
that $K_U$ is noncyclic and contains a nonzero power of $a$.
For an eligible $U$ write $[U]_a$ for its orbit. We claim that
\begin{equation}\label{U:eq:width}
                         |\mathcal U_n|\le 2r\tau .
\end{equation}
Indeed, $L$ projects to a periodic immersed path in $C(K_U)$.
This path meets a branch vertex, since otherwise the connected
core would be a circle. Equivalently some vertex of $L$ has degree
at least three in $Y(K_U)$. Fix a set $Z$ of $\tau$ consecutive
vertices of $L$. Translating $U$ and that vertex by a power of $a$
we may assume the vertex is $z\in Z$. Then $z^{-1}U$ is a branch
vertex of $\Gamma_n$. There are at most $2r$ such vertices, and
$z$ and $z^{-1}U$ determine $U$. This proves \eqref{U:eq:width}.

Truncation gives maps $\mathcal U_{n+1}\to\mathcal U_n$ taking
$[U]_a$ to $[U[-n,n]]_a$. There are at most $2r\tau$ compatible
sequences of these orbits. Indeed, any finite collection of
distinct sequences is separated at some common level. Fix $R\ge1$
which separates all of them. In particular two compatible
sequences agreeing at $R$ agree at $R+p$. This only asserts
agreement of the orbits at each level. A single power of $a$
working at every level is unnecessary.

\smallskip
\noindent\emph{A longest intersection.}
For each $i$ consider the groups $E\in\ORCC_i$ satisfying
\begin{equation}\label{U:eq:restrict}
              W_E[-R,R]\in\langle a\rangle\cdot W[-R,R].
\end{equation}
Along a subsequence the lengths $|\lambda_E\cap L|$ available
under this restriction tend to infinity. Indeed $\lambda$ and
$L$ share a half-line and the approximating pairs agree on
arbitrary fixed segments. If an intersection is infinite, $E$ and
$\langle a\rangle$ are commensurable in $A$. Since $E$ is maximal
cyclic in $A$, this determines $E$ and hence $i$ uniquely. Discard
this index if it occurs.

For each remaining index of the subsequence with a positive
intersection length, the maximum $M_i$ of these lengths is
attained. In fact conjugation by powers of $a$ preserves
\eqref{U:eq:restrict} and the length. It moves a vertex nearest
the midpoint into $Z$, after which there are finitely many
choices by Lemma~\ref{U:lem:finite}. Choose maximizing groups $E_i$
in this position with $M_i\to\infty$. Passing to a subsequence,
the chosen midpoint vertex is fixed and Lemma~\ref{U:lem:compact}
gives a limit pair $(W',L)$.

Since $L\subseteq Y_{W'}$, every $K_{W'[-n,n]}$ contains a
nonzero power of $a$. Thus $W'$ and $W$ give compatible sequences
of orbits. They agree at $R$ by \eqref{U:eq:restrict}, so they
agree at $R+p$. By convergence, after conjugating $E_i$ by a
power of $a$ we may therefore assume that
\[
                 W_{E_i}[-R-p,R+p]=W[-R-p,R+p]
\]
for all sufficiently large $i$. This preserves maximality.
In particular $ve\subset W_{E_i}$ and $E_i'=v^{-1}E_i v$ belongs
to $\ORCC_i$. Moving the distinguished edge by the shift of $v$
shows that $W_{E_i'}[-R,R]=W[-R,R]$. Hence $E_i'$ is another
competitor for $M_i$.

\smallskip
\noindent\emph{Effect of the return.}
Fix $z\in L$. On the segment $\lambda_{E_i}\cap L$ choose the
first and last vertices of the form $a^{dj}z$, say with indices
$j_1,j_2$. Their distance is at least $M_i-2d\tau$.
For $j=j_1,j_2$ the element $a^{dj}\in S_v$ lies within
$d_{\ORT}(1,z)$ of $\lambda_{E_i}$. By Lemma~\ref{U:lem:compare}
and \eqref{U:eq:ratio}, both vertices $a^{bj}z$ of $L$ are at
distance at most a constant $B_0$ from $\lambda_{E_i'}$,
independently of $i$ and $j$. Their distance from one another
is $|b|/d$ times the preceding distance. In a tree a geodesic
line passing within $B_0$ of both ends of a segment contains
the segment after deleting at most $\lceil B_0\rceil$ edges
at each end, provided the segment is sufficiently long. Thus
\[
 M_i\ \ge\ |\lambda_{E_i'}\cap L|\
 \ge\ \frac{|b|}{d}(M_i-2d\tau)-2\lceil B_0\rceil .
\]
This is impossible for $M_i\to\infty$ since $|b|>d$.
\end{proof}

\subsection{Displacement along a lifted ray}\label{U:sec:displacement}
We return to the setting of Lemma~\ref{U:lem:return}. Choose consecutive
vertices $r_0,r_1,\ldots$ on the ray in $Y_W$, starting far enough out
that the projected vertices all have degree two on the attached ray. Then
\begin{equation}\label{U:eq:distance}
 d_{\Delta_W}(K_Wr_j,K_Wr_k)=|j-k|.
\end{equation}
Let $v$ be as in that lemma.

\begin{lemma}\label{U:lem:expand}
Suppose that $\xi$ is irrational. After replacing $v$ by $v^{-1}$
and $\theta_v$ by its inverse $\theta_{v^{-1}}$ if
necessary, there exist a constant $C_0$, an integer $j_0\ge1$,
elements $s_j\in S_v$ for $j\ge j_0$ and a function
$f\colon\{j\in\ORZ:j\ge j_0\}\to\ORN$ such that
\begin{equation}\label{U:eq:drift}
 d_{\ORT}(s_j,r_j)\le C_0,\qquad
 d_{\ORT}(\theta_v(s_j),r_{f(j)})\le C_0,\qquad
 f(j)-j\longrightarrow+\infty.
\end{equation}
\end{lemma}

\begin{proof}
Choose $s_j\in S_v$ uniformly close to $r_j$ by quasiconvexity of $S_v$.
The sequence $\theta_v(s_j)$ is a quasi-geodesic ray with endpoint
$\partial\theta_v(\xi)=\xi$, so it stays uniformly close to the given
ray. Choose $f(j)$ to satisfy the second distance bound in
\eqref{U:eq:drift}, increasing $C_0$ if necessary. Then $f(j)$ tends
to infinity and its successive differences are bounded.

Suppose $|f(j)-j|$ is bounded on an infinite subsequence. The
elements $s_j^{-1}\theta_v(s_j)$ then lie in a finite ball of $A$.
Choose arbitrarily far apart $j,k$ with the same value. Then
\[
 \theta_v(s_js_k^{-1})=s_js_k^{-1}.
\]
The element $s_js_k^{-1}$ fixes $e$ and commutes with $v$, so it
belongs to $K_W$. As it takes $s_k$ to $s_j$, it takes $r_k$
within $2C_0$ of $r_j$, contradicting \eqref{U:eq:distance}.

Thus $|f(j)-j|\to\infty$. The bounded successive differences imply
that $f(j)-j$ eventually has constant sign. If it is negative, for
each sufficiently large $m$ let $j(m)$ be the first index with
$f(j(m))\ge m$. Then $f(j(m))=m+O(1)$ and $j(m)-m\to\infty$.
For the inverse isomorphism use the element $\theta_v(s_{j(m)})$
near $r_m$ and the index $j(m)$ in place of $f(m)$. After increasing
$C_0$ this gives \eqref{U:eq:drift} in the inverse direction.
\end{proof}

\subsection{Exclusion of the attached rays}
\begin{lemma}\label{U:lem:exclude}
Let $(W,\lambda)$ be a limit pair with $\Delta_W$ branching.
Then $\rho_W(\lambda)$ contains no edge of an attached infinite ray.
\end{lemma}

\begin{proof}
Suppose that the projection contains such an edge. Since $\rho_W$
is locally injective on $\lambda$, in one direction $\lambda$ must
follow a lift $r_0,r_1,\ldots$ of the ray. Let $\xi$ be its endpoint.
By Lemma~\ref{U:lem:rational} this endpoint is irrational.
Take $v$ and the data in \eqref{U:eq:drift} from
Lemma~\ref{U:lem:expand}. Increase $j_0$ if necessary so that every
$r_j$ with $j\ge j_0$ projects to a vertex of degree two.

For each $s>j_0$ there are integers $i_0(s)$ and $N_0(s)>s$ such
that for all $i\ge i_0(s)$, $N\ge N_0(s)$ and $E\in\ORCC_i$ we have
\begin{equation}\label{U:eq:uniform}
 [r_s,r_N]\subseteq\lambda_E
 \quad\Longrightarrow\quad
 ve\subset W_E\quad\text{and}\quad
 [r_{j_0},r_N]\subseteq\lambda_E .
\end{equation}
Otherwise, for some fixed $s$ we could choose counterexamples with
both $i,N\to\infty$. By Lemma~\ref{U:lem:compact} with $z=r_s$,
a subsequence converges to $(W',\lambda')$ with
$[r_s,\xi)\subseteq\lambda'$. Since $\xi$ is irrational and belongs
to both $\partial Y_W$ and $\partial Y_{W'}$, the same lemma gives
$W'=W$. Now $\lambda'\subseteq Y_W$, so the degree-two condition
forces its continuation backwards as far as $r_{j_0}$. Consequently
$ve\subset W_E$ and $[r_{j_0},r_s]\subseteq\lambda_E$ eventually.
This proves \eqref{U:eq:uniform}.

There is a constant $B_0$, depending only on the fixed isomorphism
$\theta_v$ with its two embeddings in $A$ and on $C_0$, such that
whenever the conclusions of \eqref{U:eq:uniform} hold, $E'=v^{-1}Ev$
satisfies
\begin{equation}\label{U:eq:images}
 d_{\ORT}(r_{f(j)},\lambda_{E'})\le B_0\qquad (j\in\{j_0,N\}).
\end{equation}
Indeed $c_E\in S_v$ and the two points $s_{j_0},s_N$ in
\eqref{U:eq:drift} lie within $C_0$ of $\lambda_E$. Apply
Lemma~\ref{U:lem:compare} and then \eqref{U:eq:drift}.

Choose an integer $b>B_0$ and then choose $s,N$ with
\[
 s>\max\{j_0,f(j_0)+b\},\qquad
 N>\max\{s,N_0(s)\},\qquad f(N)-N>b .
\]
The last choice is possible by \eqref{U:eq:drift}. A line in a tree
coming within $B_0$ of both endpoints of
$[r_{f(j_0)},r_{f(N)}]$ contains that segment with $b$ edges removed
at each end. In particular it contains $[r_s,r_N]$.

For these fixed $s,N$ choose $i\ge i_0(s)$ such that
\[
 \mathcal F_i=\{E\in\ORCC_i:[r_s,r_N]\subseteq\lambda_E\}
\]
is nonempty. Such $i$ exist arbitrarily far out since $(W,\lambda)$
is a limit pair. The set $\mathcal F_i$ is finite by
Lemma~\ref{U:lem:finite} with $z=r_s$. By \eqref{U:eq:uniform} and
\eqref{U:eq:images}, conjugation defines an injection
\[
 \mathcal F_i\longrightarrow\mathcal F_i,\qquad E\longmapsto v^{-1}Ev.
\]
It is therefore a permutation. Some positive power $v^k$ normalizes
a member $E$ of $\mathcal F_i$ and hence preserves $W_E$. But $v^k$
acts by a nontrivial translation on $W$, so its unique invariant
line is $W$. Thus $W_E=W$, contradicting $\ell(E)<\infty$ since
every finite segment of $W$ has noncyclic stabilizer.
\end{proof}

\subsection{The first exit}
\begin{proof}[Proof of Theorem~\ref{U:thm:bound}]
Choose $n_i\to\infty$ with $2n_i+1<\ell(C_i)$. For each $i$ choose
$E\in\ORCC_i$ and put $U=W_E[-n_i,n_i]$. A period of $\lambda_E$ for
$c_E$ projects to an immersed closed path in $C(K_U)$ because
$c_E\in K_U$. This path meets a branch vertex. Otherwise all vertices
traversed would have degree two and the image would be a whole circle
component. This is impossible since $C(K_U)$ is connected and $K_U$
is noncyclic.

Choose $x\in\lambda_E$ above such a branch vertex and put
$E_i=x^{-1}Ex\in\ORCC_i$. Then $1\in\lambda_{E_i}$ and the segment
$W_{E_i}[-n_i,n_i]=x^{-1}U$ is a branch vertex of $\Gamma_{n_i}$.
Its projection to every lower level is a branch vertex since the
bonding maps are immersions. Take a limit pair $(W,\lambda)$ by
Lemma~\ref{U:lem:compact}. The vertex $u$ of $\ORG$ represented by $W$
has degree at least three, since the nested finite sets of outgoing
labels at its projections all have at least three members.

Let $C\subseteq\Delta_W$ be the finite connected subgraph containing
all branch vertices and circuits, with only the attached infinite
rays remaining. In particular $u\in C$. By Lemma~\ref{U:lem:component}
the projections $\pi_m$ embed $C$ for all sufficiently large $m$.
Convergence at each fixed level allows a diagonal choice of
$m_i\le n_i$ with $m_i\to\infty$ such that, after passage to a
subsequence,
\[
 W_{E_i}[-m_i,m_i]=W[-m_i,m_i]=\pi_{m_i}(u).
\]
Indeed, for each successive $m$ we choose a later index $i$ with
$n_i\ge m$ at which equality already holds at level $m$.

Read the reduced word for $c_{E_i}$ from $1$ to $c_{E_i}$ in $\ORT$.
Since $1$ lies on its axis, this is a complete period. At level
$m_i$ it gives a closed path based at $\pi_{m_i}(u)$ because
$c_{E_i}$ fixes the centered segment. Passing to a subsequence,
we distinguish two cases.

\medskip
\noindent\emph{The path leaves $\pi_{m_i}(C)$.}
Let $x_i\in A$ be the prefix read before the first edge outside
$\pi_{m_i}(C)$. Its initial vertex is $\pi_{m_i}(y_i)$ with
$y_i\in C$. Since $C$ and the alphabet are finite, pass to a
subsequence on which $y_i=y$ and the label $a$ of this edge are
fixed. There is no outgoing $a$-edge in $C$ at $y$, by preservation
of labels and uniqueness of outgoing edges with a given label.

Set $E'_i=x_i^{-1}E_i x_i$. The axis $\lambda_{E'_i}$ contains
$[1,a]$. By the vertex rule,
\[
 W_{E'_i}[-m_i,m_i]=x_i^{-1}W_{E_i}[-m_i,m_i]=\pi_{m_i}(y).
\]
Thus at every fixed lower level $m$ the centered segment is eventually
$\pi_m(y)$. Lemma~\ref{U:lem:compact} now gives a limit pair whose path
represents $y$ in the same component and whose line projects across
the outgoing $a$-edge there. This edge lies on an attached infinite
ray, contrary to Lemma~\ref{U:lem:exclude}.

\medskip
\noindent\emph{The path stays in $\pi_{m_i}(C)$.}
The embedding of $C$ lifts the whole period to a closed path at $u$.
By the description of the component its label $c_{E_i}$ belongs to
$K_W$. But $\operatorname{Fix}_T(c_{E_i})=W_{E_i}$, by
Lemma~\ref{U:lem:normalize}. Hence $W\subseteq W_{E_i}$, and the
two lines are equal. This contradicts $\ell(E_i)<\infty$ by
Lemma~\ref{U:lem:compact}.
\end{proof}
\section{Counting conjugacy classes}

We first consider the case $\ell(C)=\infty$. For a group $K$ and
$m\in K$, denote by $i_m\colon K\to K$ the automorphism given by
$i_m(x)=mxm^{-1}$. An element of a free group is root-free if it is
nontrivial and is not a proper power.

\begin{lemma}\label{U:lem:FH}
Let $K$ be a free group of finite rank at least two and let
$\alpha\colon K\to K$ be an automorphism. There exist $q\ge1$ and
a finite subset $M\subseteq K$ with the following property.
If $c\in K$ is root-free and $\alpha^j(c)$ is conjugate in $K$ to
$c$ for some $j>0$, there are $k\in K$ and $m\in M$ such that
\[
                 (i_m\circ\alpha^q)(kck^{-1})=kck^{-1}.
\]
\end{lemma}
\begin{proof}
By Corollary~3.14 and Lemma~9.6(2) of Feighn and Handel
\cite{FH} there is a power $\alpha^q$ whose outer class is
rotationless and which fixes every periodic conjugacy class.
By Corollary~11.1(2a) of \cite{FH}, each root-free $c$ in the
statement belongs to the fixed subgroup of a principal
representative of this outer class. By part~(1) of that
corollary the fixed subgroups of these representatives form
only finitely many conjugacy classes in $K$. Choose one representative subgroup
in each class and write the corresponding automorphism as
$i_m\circ\alpha^q$. The finite set of the resulting elements $m$
has the required property.
\end{proof}

\begin{prop}\label{U:prop:infty}
Let $\ORD$ be any malnormal family in $G$. Only finitely many
$G$-conjugacy classes of members of $\ORD$ contain some $C\in\ORCC$
with $\ell(C)=\infty$.
\end{prop}
\begin{proof}
After conjugation take $W=W_C$ centered at $e$. The axis of a
generator $c$ of $C$ in $\ORT$ lies in $Y_W$. Fix a period for $c$ on this axis. For each $n$
some vertex of the period projects to a branch vertex of
$C(K_{W[-n,n]})$. Indeed that core is connected and noncyclic,
and the period projects to an immersed closed path. Some vertex
of this fixed period works for arbitrarily large $n$. The nested
sets of outgoing labels show that this vertex has degree at least
three in $Y_W$. Thus $\Delta_W$ is branching.

By Lemma~\ref{U:lem:component} there are only finitely many such
$W$ up to $A$. Fix one of them. The group $K_W$ is finitely
generated free, since it acts freely on the tree $Y_W$ and
$\Delta_W$ is a finite graph with finitely many rays attached.
Its rank is positive since $C\le K_W$. If the rank is one,
every member of $\ORD$ containing such a $C$ contains $K_W$ by
malnormality, so there is at most one.

Suppose that $\ORrk K_W\ge2$. The setwise stabilizer of $W$ acts
by translations and has nontrivial image with kernel $K_W$.
Choose $s$ inducing the least positive translation. Thus
\[
 \operatorname{Stab}_G(W)=K_W\rtimes\langle s\rangle,\qquad
 \alpha\colon K_W\to K_W,\quad \alpha(x)=sxs^{-1}.
\]
For every $C$ under consideration its generator $c$ is root-free
in $K_W$ since $C$ is maximal cyclic in $A$. A nonzero translation
normalizing $C$ has a square centralizing $c$. Reversing the
translation if necessary, write this square as $us^j$ with
$u\in K_W$, $j>0$. Then $\alpha^j(c)=u^{-1}cu$.

Apply Lemma~\ref{U:lem:FH} to $K_W,\alpha$. For $C\le D\in\ORD$
choose $k,m$ as in the lemma. The element $ms^q$ centralizes
$kck^{-1}$, so
\[
                    ms^q\in kDk^{-1}.
\]
It translates $W$ and hence is nontrivial. Each of the finitely
many elements $ms^q$ belongs to at most one member of $\ORD$.
This proves the assertion even when $\alpha$ has infinitely many
periodic conjugacy classes.
\end{proof}

\subsection{Segments with a loxodromic element in their stabilizer}
We now assume the relative hyperbolicity and relative
quasiconvexity hypotheses of Theorem~\ref{U:thm:local}.

\begin{lemma}\label{U:lem:cosets}
If $S,V$ are relatively quasiconvex in $H$, there are finitely
many double cosets $ShV$ for which $S\cap hVh^{-1}$ contains
a loxodromic element.
\end{lemma}
\begin{proof}
Let $x$ be such an element. In the relative Cayley graph compare
geodesics $[1,x^n]$ and $[h,x^nh]$. Since $x$ is loxodromic,
the length of the first tends to infinity by
\cite[Theorem 1.14]{Osin}. Take a vertex on it farther from
its endpoints than the relative length of $h$ plus the
quadrilateral constant of
\cite[Corollary 3.33]{Osin}. It is at uniformly bounded ordinary
distance from the opposite side, since the other two sides have
relative length equal to that of $h$. The first side has vertices
at bounded ordinary distance from $S$, and the opposite side from
$hV$. Thus there are $s\in S$ and $v\in V$ for which the ordinary
length of $s^{-1}hv$ is bounded independently of $h$. The ordinary
ball of this radius is finite.
\end{proof}

\begin{lemma}\label{U:lem:length}
For fixed $n\ge1$ there are only finitely many $G$-orbits of
positive segments $U$ of length $n$ for which $K_U$ contains
an element loxodromic in every interior vertex group of $U$.
\end{lemma}
\begin{proof}
There is one edge orbit. If $H$ itself is peripheral no longer
segment qualifies. Otherwise suppose we have chosen a representative
for a shorter segment and wish to extend it at its terminal
vertex. In vertex coordinates its stabilizer $S$ is a finitely
generated subgroup of the incoming free edge group $B$ by
Lemma~\ref{U:lem:rank}. It is undistorted in that free group and
hence relatively quasiconvex there for the induced peripheral
structure. The incoming edge group is relatively quasiconvex in
$H$, so $S$ is relatively quasiconvex in $H$
\cite[Theorems 1.5 and 9.1, Corollary 9.3]{Hr}. If the induced
structure contains the whole incoming edge group, relative quasiconvexity
there is automatic. For the outgoing edge group $A$, the choices
modulo $S$ correspond to double cosets $ShA$. Apply
Lemma~\ref{U:lem:cosets} at the new interior vertex. Every eligible
extension has an eligible initial segment, proving the induction.
\end{proof}

\begin{prop}\label{U:prop:count}
Only finitely many $G$-conjugacy classes of $D\in\ORD$ contain
some $C\in\ORCC$ whose nonidentity elements are loxodromic in
every vertex group along $W_C$.
\end{prop}
\begin{proof}
Proposition~\ref{U:prop:infty} handles $\ell(C)=\infty$. Otherwise
choose a segment $U$ of length $\ell(C)$ with cyclic stabilizer.
By Theorem~\ref{U:thm:bound} and Lemma~\ref{U:lem:length} there are
finitely many such $U$ up to translation. Since $C\le K_U$ and
$K_U$ is cyclic, $K_U\le D$ by malnormality. Thus the segment
determines $D$ uniquely.
\end{proof}

\begin{proof}[Proof of Theorem~\ref{U:thm:local}]
By Lemma~\ref{U:lem:reduce} the common stabilizer of the edges of
$T_D$ in $D$ belongs to $\ORCC$. Its nonidentity elements are
loxodromic at every vertex on that line. The assertion follows
from Proposition~\ref{U:prop:count}.
\end{proof}

\begin{cor}\label{U:cor:F}
Suppose that $H$ is hyperbolic relative to representatives of the
finitely many $H$-conjugacy classes in $\ORM(H)$ and that $A,B$ are
relatively quasiconvex for this structure. Then the members of
$\ORM(G)$ giving unmarked circuits form finitely many $G$-conjugacy
classes. In particular, the lengths of these circuits are bounded.
\end{cor}
\begin{proof}
Let $V$ be a vertex group. The nontrivial intersections $D\cap V$,
$D\in\ORM(G)$, form a malnormal family in $V$ carrying every
Baumslag--Solitar subgroup of $V$. By minimality they carry
$\ORM(V)$. Consequently, if $D\cap V$ meets a member of $\ORM(V)$
nontrivially, it contains that member and is noncyclic.
On an unmarked circuit all vertex stabilizers in $D$ are cyclic.
Thus Theorem~\ref{U:thm:local} applies with $\ORD=\ORM(G)$. Conjugating
$D$ does not change the length of the quotient circuit.
\end{proof}

\clearpage
\part{The length estimate for cyclic annuli}\label{part:ann}

\section{Relative lengths of cyclic annuli}\label{A:sec:annuli}
We return to the splitting
\[
 G=\langle H,t\mid t^{-1}at=\sigma(a),\ a\in A\rangle,\qquad
 \sigma\colon A\longrightarrow B ,
\]
where $H$ is a finitely generated torsion-free one-relator group
and $\sigma$ is an isomorphism between Magnus subgroups. At a
free base we also allow free factors. Recall that the edge $gA$
of the Bass--Serre tree $T$ goes from $gH$ to $gtH$. We put $e=A$
and denote the pointwise stabilizer of a path $U$ by $K_U$.
For $D\in\ORM(G)$ write $D_y=D\cap G_y$ at a vertex or an edge
$y$, and put $T_D=\{y\in T:D_y\ne1\}$. We will use the fact that
$D$ contains the roots of its nonidentity elements and the
commensurator of each of its nontrivial cyclic subgroups.
Both assertions follow from malnormality.

\subsection{Choice of the peripheral subgroups in the edge group}
We use the following hypotheses.
\begin{enumerate}
\item[(i)] $H$ is hyperbolic relative to $\ORM(H)$, the family $\ORM(H)$
has finitely many conjugacy classes, and $A,B$ are relatively quasiconvex for
this structure.
\item[(ii)] $\ORM(G)$ has finitely many conjugacy classes. Each
$T_D$ is a nonempty subtree. Its quotient by $D$ consists of a
finite connected graph and finitely many rays attached to it.
The finite graph carries $D$, that is, the induced graph of groups
has fundamental group $D$. It contains the images of all vertices
of $T_D$ whose stabilizer in $D$ is noncyclic and of all vertices
at which two distinct edges of $T_D$ both enter or both leave.
\item[(iii)] Every $D\cap A$ is finitely generated.
\end{enumerate}

We use no assumption of stability or relative hyperbolicity of $G$.

For each representative $D$ choose a finite connected subgraph of
$D\backslash T_D$ which carries $D$ and contains all vertices with
noncyclic stabilizer in $D$. We call its edges and vertices
\emph{retained}. For instance one can take the graph in (ii),
without adding any edges of the attached rays. Denote the full
inverse image of the chosen subgraph by $Z_D$. This is a connected
subtree since the subgraph carries $D$. Extend the choices by
$Z_{gDg^{-1}}=gZ_D$, which is well defined since $N_G(D)=D$.

For a vertex $u$ of $T_D$ outside $Z_D$, its stabilizer $D_u$ fixes
the nearest vertex in $Z_D$ and hence every edge of the path to
that vertex. In particular $D_u$ equals the stabilizer in $D$
of the first edge of this path and is infinite cyclic. Enlarge the
finite graph in (ii), if necessary, to contain the retained
subgraph. This only adds finite initial intervals of rays and
does not change $Z_D$. The complement of the retained subgraph
may have finite branches inside this enlarged graph.
At each vertex outside the full inverse image of the enlarged
graph there is at most one incident edge of each type in $T_D$.
Its stabilizer in $D$ fixes both incident edges if there are two.
Thus on each lifted ray outside this graph the edge stabilizers
in $D$ are all equal, including the stabilizer of its first edge.

Let $\ORPP$ consist of one representative of each $A$-conjugacy
class in
\begin{equation}\label{A:ret}
                    \{D\cap A:e\subset Z_D\}.
\end{equation}
This is a finite list. Indeed moving a retained edge to $e$
identifies its $D$-orbit with a choice of the corresponding
subgroup up to $A$-conjugacy. Conversely a nontrivial intersection
determines the member of $\ORM(G)$. The family of conjugates in
\eqref{A:ret} is malnormal in $A$. Enlarge a fixed basis of $A$
by the nonidentity elements of the groups in $\ORPP$. Denote
word length for this generating set by $|\cdot|_{\ORPP}$ and set
\[
 \tau_{\ORPP}\colon A\to\mathbb R_{\ge0},\qquad
 \tau_{\ORPP}(a)=\lim_{k\to\infty}\frac{|a^k|_{\ORPP}}{k}.
\]
The limit exists by subadditivity and is conjugacy invariant.
Different choices of basis and representatives give comparable
lengths, since the list is finite. The constant in the following
theorem may depend on the chosen finite graphs.

\subsection{The estimate}
A cyclic annulus is a geodesic segment $V=(E_0,\ldots,E_q)$ of
edges in $T$ together with $1\ne c\in K_V$. Choose $g_j\in G$
with $E_j=g_je$. By a row we mean the corresponding edge with
its element in edge coordinates. The coordinate map in row $j$ is
the injection $K_V\to A$ given by $x\mapsto g_j^{-1}xg_j$. Write
$c_j=g_j^{-1}cg_j$. A different choice of $g_j$ conjugates $c_j$
in $A$.

\begin{thm}[Cyclic annuli]\label{A:area}
Under \textup{(i)--(iii)} there is $C>1$ such that every cyclic
annulus satisfies
\begin{equation}\label{A:main}
 \sum_{j=0}^q\tau_{\ORPP}(c_j)
       \le C\bigl(\tau_{\ORPP}(c_0)+\tau_{\ORPP}(c_q)\bigr).
\end{equation}
\end{thm}

The proof adapts the argument with stationary currents and return
automorphisms in \cite[Sections~3--5]{OAI}. We count vertices on
axes in the Cayley tree of $A$ for which a fixed centered segment
is carried by none of the retained subgroups. If \eqref{A:main} fails,
normalization by this count gives a stationary measure on pairs
consisting of a path in $T$ and a line in the Cayley tree of $A$.
We use the inverse limit of Stallings graphs to find a finitely
generated free subgroup on which the measure induces a nonzero
relative current invariant under an automorphism.

Two difficulties arise in passing to relative lengths.
An end of a limiting tree may belong to the limit set of a
noncyclic group in \eqref{A:ret}, or it may be fixed by an element
having two conjugate powers with different absolute exponents. In both cases it is
important to exclude certain limits even when the limiting line
has relative length zero. We do this in Section~\ref{A:escape}.
In Section~\ref{A:expansion} we allow the return automorphism to
preserve a larger family than its maximal polynomial subgroups.
Proposition~\ref{A:relativeQ} gives relative hyperbolicity of the
corresponding mapping torus. We then use the linear relative
isoperimetric inequality in this group to bound the sum of the
stable relative lengths of consecutive iterates by a constant
times the sum of the two end lengths. This estimate, proved in
Proposition~\ref{A:iterates}, contradicts invariance of the current
constructed in Section~\ref{A:return}.

\section{Relative length in a free group}\label{A:defect}

Let $M$ be a free group of finite rank with a basis, $X$ its
Cayley tree, and $\ORA$ a finite list of nontrivial finitely generated
subgroups whose conjugates form a malnormal family, with one
representative per class. We allow the empty list. Denote by
$|\cdot|_{\ORel}$ and $\tau_{\ORel}$ the corresponding relative word
length and stable length on $M$. For $P\le M$ write $\Lambda P$
for its limit set in the space of ends $\partial X$, and put
$Y(P)=\ORHull_X(\Lambda P)$ if $P\ne1$. For nontrivial finitely
generated $P$ the quotient $P\backslash Y(P)$ is the finite unbased Stallings
core. For a set of ends $L$ write $\ORbd L$ for its unordered pairs
of distinct points, identified with the corresponding unoriented
geodesic lines.

For finitely generated subgroups $P,Q$ we have
\begin{equation}\label{A:limits}
             \Lambda P\cap\Lambda Q=\Lambda(P\cap Q).
\end{equation}
Indeed a ray to a common endpoint stays at bounded distance from
both subgroups by cocompactness on the hulls. Choose $p_i\in P$
and $q_i\in Q$ at bounded distance from successive vertices.
Pass to a subsequence with $p_i^{-1}q_i$ constant. Then
$p_ip_1^{-1}=q_iq_1^{-1}$ tends to the common endpoint.

Consider the subtrees $Y(P)$ for all conjugates $P$ of the
members of $\ORA$. Each is the translate of the hull for a
representative. Only finitely many pass through a given vertex,
by cocompactness and the finite list. Their pairwise overlaps
have uniformly bounded diameter. Otherwise move a common vertex
to $1$ and use local finiteness and \eqref{A:limits} to obtain
two distinct groups with nontrivial intersection.
Fix an integer $R\ge1$ strictly greater than this bound.
A vertex of a line is \emph{marked} if its centered segment of
$2R$ edges lies in none of these subtrees. Consecutive unmarked
vertices use the same subtree since the segments overlap in
$2R-1$ edges. A line has no marks precisely when both its ends
belong to one $\Lambda P$. A half-line has only finitely many
marks precisely when its endpoint belongs to some $\Lambda P$.

For $1\ne a\in M$ let $\ORlen_M(a)$ be the number of marks in
one period of its axis under $\langle a\rangle$, counted with
multiplicity for powers. These marks on lines in a free group are distinct
from the marks on vertices of $D\backslash T_D$. We obtain a
conjugacy invariant function $\ORlen_M\colon M\setminus\{1\}\to\ORZ_{\ge0}$.

\begin{lemma}\label{A:marking}
There is $C_*\ge1$ such that
\begin{equation}\label{A:compare}
 C_*^{-1}\ORlen_M(a)\le\tau_{\ORel}(a)\le C_*\ORlen_M(a)
                       \qquad(a\ne1).
\end{equation}
These numbers vanish exactly when $a$ belongs to a conjugate
of a member of $\ORA$.
\end{lemma}
\begin{proof}
For a segment $[x,y]$ of $X$ let $b([x,y])$ count the marks
whose defining segments lie in $[x,y]$. Each hull has bounded
relative diameter, uniformly over translates, since its vertices
are within a bounded ordinary distance of a left coset of the
representative. Splitting into strings of unmarked vertices and
allowing $R$ edges at both ends gives
$1+|x^{-1}y|_{\ORel}\le C_1(1+b([x,y]))$.

Conversely, a geodesic between two elements of any representative
$P$ lies in $Y(P)$ except for initial and terminal portions
of length at most $d_X(1,Y(P))$, or has length at most twice
that bound. Expand a shortest relative word into ordinary reduced
words for its letters. After free reduction at most one interval
of each word remains. Only bounded neighborhoods of the joins
and the ends of the surviving intervals can contribute marks.
Thus $1+b([x,y])\le C_2(1+|x^{-1}y|_{\ORel})$.
Take $x$ on the axis and $y=a^kx$, divide by $k$ and pass to
the limit. If the whole axis is in $Y(P)$, \eqref{A:limits} gives
$a^d\in P$ for some $d\ne0$ and hence $a\in P$ by malnormality.
The converse is immediate.
\end{proof}

\section{Reduction to segments with a loxodromic element in the stabilizer}\label{A:inputs}

Apply Section~\ref{A:defect} with $M=A$, $\ORA=\ORPP$ and write
$\ORT$ for the tree $X$ and $\ORlen$ for $\ORlen_A$. If $A=1$ there
are no annuli. In each vertex group use the translate of the
peripheral structure $\ORM(H)$. Call a nonidentity element
parabolic there if it belongs to a member of that structure,
and loxodromic otherwise.
Restriction of $\ORM(G)$ to any vertex group $V$ and removal of
trivial intersections gives a malnormal family carrying $\ORM(V)$.
In particular, if $D\cap V$ contains a parabolic element, then
it contains an entire member of $\ORM(V)$ and is noncyclic.

Call a segment $U$ containing an edge admissible if some nonidentity
element of $K_U$ is loxodromic in all the interior vertex groups.
Every subsegment containing an edge is then admissible.

\begin{lemma}\label{A:admiss}
It suffices to prove, for cyclic annuli on admissible segments,
\begin{equation}\label{A:estimate}
            \sum_{j=0}^q\ORlen(c_j)
                \le C_0\bigl(\ORlen(c_0)+\ORlen(c_q)\bigr).
\end{equation}
\end{lemma}
\begin{proof}
If $c$ lies outside all $D\in\ORM(G)$ it is loxodromic in every
vertex group containing it. Otherwise let $D$ contain $c$. Then
$V\subset T_D$ and by Lemma~\ref{A:marking}
\[
                   \ORlen(c_j)=0\quad\Longleftrightarrow\quad
                   E_j\subset Z_D .
\]
Indeed a retained label whose intersection contains $c_j$ must
be $g_j^{-1}Dg_j$. If $V$ misses $Z_D$ even on vertices,
$c$ is loxodromic at each interior vertex since the corresponding
stabilizer in $D$ is cyclic. Thus $V$ is admissible.

Otherwise $V\cap Z_D$ is an interval, possibly a single vertex.
The remaining edges form at most two paths, each going from
$Z_D$ to an end of $V$. Each such path is admissible by the same
argument, since its interior vertices are outside $Z_D$. We claim
that on each path the number of marks in the first row is at most
a fixed multiple of the number in the last row.

Denote the last edge by $f$ and take a generator $a$ of $D_f$.
It suffices to prove the claim for $a$, since $a$ fixes the path
from $f$ to $Z_D$ and $c$ is a nonzero power of $a$. The number
of marks for $a$ in the last row is at least one. In the first
row it is bounded above uniformly. In fact, if $f$ projects into
the enlarged finite graph in (ii), there are finitely many choices
of $f$ up to the action of $D$ and $f$ determines the path.
Otherwise replace $f$ by the first edge on that path outside
the inverse image of this finite graph. This preserves $D_f$ and
the first row, and again there are finitely many choices modulo
$D$. There are only finitely many $D$ up to conjugacy. This proves
the claim.

Apply \eqref{A:estimate} to the two paths when present, using the
claim to bound each sum by a uniform multiple of the number at
the corresponding end of $V$. All other rows have zero cost.
Now \eqref{A:compare} gives \eqref{A:main}.
\end{proof}

\begin{lemma}\label{A:segments}
Every finite segment containing an edge has finitely generated free stabilizer.
There are finitely many $G$-orbits of admissible segments of
each fixed length. A segment with noncyclic stabilizer is directed,
that is, all edges are traversed with the same sign. For centered positive segments $U$ of fixed shape,
meaning fixed numbers of edges before and after $e$ with $e$ at
index zero, we have
\begin{equation}\label{A:rank}
        \sum_{[U]}\ORrr(K_U)\le\ORrr(A),\qquad
        \ORrr(S)=\max\{\ORrk S-1,0\},
\end{equation}
summing over $A$-orbits. Distinct positive centered segments
of the same shape have at most cyclic common stabilizer.
\end{lemma}
\begin{proof}
The first assertion and \eqref{A:rank} are Lemma~\ref{U:lem:rank}.
The assertion about the traversal sign follows by applying that
lemma to the two incident edges at a change of sign. Two distinct
positive centered segments of the same shape have at most cyclic
common stabilizer by the same argument at their first divergence.

The proof of Lemma~\ref{U:lem:length} applies also to segments of
arbitrary traversal signs. Indeed, in the coordinates of the end
vertex, the preceding stabilizer $S$ is finitely generated in
the last free edge group, so it is undistorted there. By (i) and
\cite[Theorems 1.5, 9.1 and Corollary 9.3]{Hr} it is relatively
quasiconvex in $H$. For a prescribed next sign the choices
modulo $S$ are given by double cosets $ShV$ for $V=A$ or $B$.
For an admissible extension, $S\cap hVh^{-1}$ contains an
element loxodromic in $H$. Lemma~\ref{U:lem:cosets} leaves only
finitely many choices. Start with a single edge and proceed by
induction, discarding any backtracking choice.
\end{proof}

\begin{lemma}\label{A:comm}
Let $1\ne a$ fix an edge of $T$. If a translation $v$ of $T$
in $G$ commensurates $\langle a\rangle$, some $D\in\ORM(G)$
contains both $a$ and $v$.
\end{lemma}
\begin{proof}
The union of the fixed subtrees of the nonzero powers of $a$ is
a subtree, by taking common powers. It is $v$-invariant and
contains the axis of $v$. At an edge $f$ of this axis replace
$a$ temporarily by the generator $b$ of the maximal cyclic
subgroup of $G_f$ containing a nonzero power of $a$. The subgroups
$\langle a\rangle$ and $\langle b\rangle$ are commensurable.
If $\operatorname{Fix}_T(b)$ meets the axis in an unbounded
interval, invert $v$ if necessary to have $b$ fix $vf$. Then
$v^{-1}bv=b^k$ for $k\ne0$ by commensurability in $G_f$.
These elements generate $\ORBS(1,k)$. Indeed every word in the
abstract group with $yby^{-1}=b^k$ has the form $y^{-p}b^q y^r$
with $p,r\ge0$. If it maps to $1$ for $y=v^{-1}$ then
$b^q=y^{p-r}$, so $p=r$ and $q=0$ by the action on $T$.

Otherwise a sufficiently distant translate of
$\operatorname{Fix}_T(b)$ by $v^j$ is disjoint from it, by
projection to the axis. Put $b'=v^jbv^{-j}$. Then $bb'$ is a
translation and $b,b'$ have a common nonzero power $z$. Hence
$\langle z,bb'\rangle\cong\ORZ^2$. In either case some member contains
a nonzero power of $a$ and therefore $a$ and its commensurator.
\end{proof}

\section{The stationary measure}\label{A:sec:measure}
Suppose \eqref{A:estimate} fails on admissible segments.
We normalize by the total number of marked vertices in the
annulus. Only the mass of pairs with a mark at the distinguished
vertex will be prescribed. This allows the relative length in
an individual row to be zero.

\subsection{Paths and lines}
A \emph{centered path} $W=(E_j)_{j\in J_W}$ is a geodesic edge
path in $T$ with $E_0=e$. Its index set $J_W$ is an interval in
$\ORZ$ containing zero. Either end may be finite or infinite.
Write $W_j=E_j$ and retain the sign of the traversal of each
edge, positive for the given orientation and negative for its
reverse. A path with $J_W=\ORZ$ is called \emph{bilateral}.
Let $\Omega$ consist of the pairs $(W,\ell)$ in which $W$ is
a centered path all of whose nonempty finite subsegments are
admissible, and $\ell$ is an unoriented line of $\ORT$ satisfying
\[
             \ell\in\ORbd\Lambda K_U
\]
for every finite subpath $U$ of $W$ containing $e$. Thus both
endpoints of $\ell$ belong to $\Lambda K_U$. Give the paths the
product topology, taking the signed actual edges and a symbol for
missing indices to be discrete. Give the lines the topology of
agreement on finite segments and $\Omega$ the induced product
space topology.

\subsection{Changes of coordinates}
Call $h\in G$ a frame in row $j$ if $W_j=he$ as underlying edges.
For $j\in\ORZ$ and $h\in G$ put
\[
 \Omega_{j,h}=\{(W,\ell)\in\Omega:j\in J_W,\ W_j=he\},
 \qquad S_h=A\cap hAh^{-1}.
\]
The equality $W_j=he$ refers to the underlying edge, irrespective
of the sign of traversal. The group $S_h$ is the full pointwise
stabilizer of the segment between $e$ and $he$. Thus
$S_h$ and $S_{h^{-1}}$ are finitely generated by the segment
argument of Section~\ref{A:inputs}. The isomorphism
\[
 \theta_h\colon S_h\longrightarrow S_{h^{-1}},\qquad
 x\longmapsto h^{-1}xh
\]
induces a homeomorphism
$\partial\theta_h\colon\Lambda S_h\to\Lambda S_{h^{-1}}$.
Write $\ORbd\theta_h\colon\ORbd\Lambda S_h
\to\ORbd\Lambda S_{h^{-1}}$ for the induced map on unordered
pairs of distinct points, given by
$\{\xi,\eta\}\mapsto\{\partial\theta_h(\xi),\partial\theta_h(\eta)\}$.
Define
\[
\begin{aligned}
 \Phi_{j,h}\colon\Omega_{j,h}&\longrightarrow\Omega_{-j,h^{-1}},\\
 (W,\ell)&\longmapsto
 \left((h^{-1}E_{j+k})_{k\in J_W-j},\ \ORbd\theta_h(\ell)\right).
\end{aligned}
\]
The line in the image is the line in the coordinates of row $j$.
Indeed $\ell\in\ORbd\Lambda S_h$. To check the defining condition
on any finite interval in the image, enlarge the corresponding
interval in $W$ to include $0$ and $j$. The conjugation on its
stabilizer is the restriction of $\theta_h$. This also proves
compatibility of successive changes of coordinates. Each
$\Phi_{j,h}$ is a homeomorphism between open and closed subsets
with inverse $\Phi_{-j,h^{-1}}$. For $p\in A$ the map
$\Phi_{0,p^{-1}}$ is the action $(W,\ell)\mapsto(pW,p\ell)$
of $p$ on $\Omega$.

Call the image line at the distinguished edge after applying
$\Phi_{j,h}$ the line in row $j$ in the frame $h$.
Whether it has a mark is independent of that frame. Let $\ORX$
be the subset of $\Omega$ in which at least one row has a mark.
It is open and invariant under the changes of coordinates.
Put $\ORX_{j,h}=\ORX\cap\Omega_{j,h}$ and
\[
 \ORB=\{(W,\ell)\in\ORX:1\in\ell\text{ and }1\text{ is marked on }\ell\}.
\]
For any vertex $z$ of $\ORT$ the set of pairs in $\Omega$ with
$z\in\ell$ is compact. Indeed, on every fixed index interval
there are finitely many choices of the occupied interval and
signs. The corresponding centered segments $U$ belong to
finitely many $A$-orbits by Lemma~\ref{A:segments}. For each orbit
only finitely many actual segments have $z\in Y(K_U)$, since
$z\in xY(K_U)$ is equivalent to $x^{-1}z\in Y(K_U)$ and the
vertices modulo $K_U$ form a finite set. Here $x\in A$ and
$xU$ is determined by $K_Ux^{-1}z$. Take a diagonal subsequence
and use the closed limit-set condition on each finite interval.
Thus $\ORB$ is compact and open. Every point of $\ORX$ can be
taken into $\ORB$ by a change of frame and row. In particular
$\ORX$ is locally compact and second countable, and each compact
subset is covered by finitely many inverse images of $\ORB$.

\subsection{Construction of the measure}
For a measurable map $f\colon X_1\to X_2$ and a measure $\rho$
on $X_1$, its pushforward $f_*\rho$ on $X_2$ is given by
$(f_*\rho)(E)=\rho(f^{-1}(E))$. We call a Radon measure $\rho$
on $\ORX$ \emph{stationary} if for every $j\in\ORZ$ and every $h\in G$,
\[
 (\Phi_{j,h})_*(\rho|_{\ORX_{j,h}})=\rho|_{\ORX_{-j,h^{-1}}}.
\]
Here $\rho|_U$ denotes restriction to the indicated subspace $U$.
The changes of coordinates form a countable collection. We may
therefore make a conull set invariant by removing the saturation
of its complement.

Since \eqref{A:estimate} fails, we can choose a sequence of
annuli $(V,c)$ on admissible segments, indexed by $i$, such that
\[
 B_i=\sum_{j=0}^q\ORlen(c_j)>0,\qquad
 \frac{\ORlen(c_0)+\ORlen(c_q)}{B_i}\longrightarrow0.
\]
Here we have suppressed $i$ on the individual rows and elements.
For each $j$ put $\mathcal F_j=\langle c\rangle\backslash
\{g\in G:ge=E_j\}$. Here $\langle c\rangle$ acts by left
multiplication, since $c$ fixes each edge of $V$. Write $[g]$ for the orbit of
the frame $g$. Define
\[
\begin{aligned}
 F_j\colon\mathcal F_j&\longrightarrow\ORX,\\
 [g]&\longmapsto
 \left((g^{-1}E_{j+k})_{-j\le k\le q-j},\
       \ORax_{\ORT}(g^{-1}cg)\right).
\end{aligned}
\]
The pair is independent of the representative since $c$ fixes $V$
pointwise. Its line satisfies the limit set condition for the same
reason. A pair outside $\ORX$ would give $\ORlen(c_j)=0$ at every row, contrary
to $B_i>0$. For $x\in\ORX$ let $\delta_x$ denote the unit point
mass at $x$. Define
\[
 \mu_i=\frac{1}{B_i}\sum_{j=0}^q\ \sum_{[g]\in\mathcal F_j}
                        \delta_{F_j([g])}.
\]
We count distinct frame orbits with their full multiplicity even
when they give the same pair.

Exactly $\ORlen(c_j)$ orbits at row $j$ give pairs in $\ORB$.
Indeed, writing $g=g_jp$, we can identify these orbits with the
marked vertices $p$ on the axis of $c_j$ modulo $\langle c_j\rangle$.
Thus $\mu_i(\ORB)=1$. For a change of coordinates $\Phi_{k,h}$,
right multiplication by $h$ gives a bijection
\[
 F_j^{-1}(\ORX_{k,h})\longrightarrow
 F_{j+k}^{-1}(\ORX_{-k,h^{-1}}),\qquad [g]\longmapsto[gh]
\]
whenever $0\le j+k\le q$. Otherwise the domain is empty.
This proves invariance of $\mu_i$ under all the partial maps.
The finite covers by inverse images of $\ORB$ now give uniform
bounds on every compact set. In particular each $\mu_i$ is Radon.

By passing to a subsequence we obtain a stationary Radon measure
$\mu$ with $\mu(\ORB)=1$. Indeed, one may diagonalize on a
countable basis of compact open sets and their finite unions.
The limiting values are finitely additive, and a disjoint cover
of a compact open set by compact open sets has only finitely many
nonempty members. The measure extension theorem therefore gives
a locally finite Borel measure on $\ORX$, which is Radon since
$\ORX$ is locally compact and second countable. Invariance passes
to the limit on compact open sets and hence on all Borel sets.
The event that the central row is first or last is open and
closed. Its intersection with $\ORB$ has $\mu_i$-mass at most
$(\ORlen(c_0)+\ORlen(c_q))/B_i$. It follows that
\begin{equation}\label{A:end}
 \mu\{(W,\ell)\in\ORB:0\text{ is an endpoint of }J_W\}=0 .
\end{equation}

\subsection{Rational lines and endpoints}
Call a point of $\partial\ORT$ rational if it is fixed by a nonidentity
element of $A$. Call a line rational if it is the axis of such an
element. A line with just one rational endpoint is allowed among
the irrational lines. For a rational point or line the stabilizer
in $A$ is a maximal cyclic subgroup. If $\xi\in\Lambda K_U$
is rational, \eqref{A:limits} implies that some nonzero power of a
generator of its stabilizer fixes $U$. Under a change of frame
the stabilizers of a rational endpoint, transported to the original
tree coordinates, are therefore commensurable. In particular
rationality of points and of lines is preserved in both directions.

Here is another consequence of \eqref{A:limits} used several times.
If $\xi\in\Lambda(D\cap A)$ for $D\in\ORM(G)$ and $\xi\in\Lambda K_U$,
then $\xi\in\Lambda(D\cap K_U)$. This last group is noncyclic
if $\xi$ is irrational. Thus for any frame $h$ at a row of $U$,
provided $e$ is also in $U$, the image of $\xi$ belongs to
$\Lambda(h^{-1}Dh\cap A)$. This follows by conjugating $D\cap K_U$
in $S_h$. We call $D$ the label of the endpoint in the original
coordinates. It is unique by \eqref{A:limits}, (iii) and malnormality.
If $\xi$ is irrational all edges of $U$ belong to $Z_D$, since
they have noncyclic stabilizer in $D$. The same conclusion holds
when a whole irrational line belongs to $\ORbd\Lambda(D\cap A)$,
since $D\cap K_U$ then carries the line and cannot be cyclic.

\begin{lemma}\label{A:rational}
For $\mu$-almost every pair the path is bilateral, the line is
irrational and every finite subpath has noncyclic stabilizer.
In each row the line has a mark.
\end{lemma}
\begin{proof}
By \eqref{A:end} and the countably many changes of coordinates,
almost surely every finite endpoint row has no mark. If the line is
irrational and has no mark in some row, it is carried there by
a retained subgroup. The preceding observation puts the line
in a retained hull in every row, contrary to membership in $\ORX$.
This proves the assertion for irrational lines.

Fix a rational line with root subgroup $\langle a\rangle$ in $A$.
In each row take the $A$-conjugacy class of its root subgroup
in that frame. This class is independent of the choice of frame.
If $a\in D$ for some $D\in\ORM(G)$, then $W\subset T_D$ and a row
has no mark precisely when its edge lies in $Z_D$. Indeed every
edge is fixed by a power of $a$ and all the root groups transported
back to $G$ are commensurable with $\langle a\rangle$. Thus the
unmarked rows form an interval. Since at least one row has a mark
and every finite endpoint row is unmarked, there is an infinite
tail whose distance from $Z_D$ increases at each step. Indeed a
geodesic starting with a step away from a subtree continues to
increase its distance from the subtree. From a marked edge take
the direction away from $Z_D$. The path cannot end in that
direction. All sufficiently distant edges on this tail are outside
the inverse image of the enlarged finite graph in (ii), since
the distance to $Z_D$ is bounded on that inverse image. Fix a
finite path from the distinguished edge through one such outward
edge. The continuation in this direction is unique.
The root classes along that tail are distinct. Each root group,
transported back to $G$, is the full cyclic stabilizer of the
corresponding edge in $D$, by root closure. If two classes agree,
choose frames $g_j,g_k$ giving the same subgroup in $A$. Then
$g_kg_j^{-1}$ takes $E_j$ to $E_k$ and conjugates $D_{E_j}$ to
$D_{E_k}$. Thus $g_kg_j^{-1}\in D$ by malnormality, which is
impossible since the edges have different distances from $Z_D$.
For each fixed initial choice move the successive rows of the tail
to zero and one of their marks to $1$. These are fixed changes of
coordinates on the set of all extensions of that choice. The
images are disjoint in $\ORB$ by the distinct root classes and have
equal measure. Thus this set is null. There are only countably
many choices of the rational line and the finite path.

Suppose $a$ belongs to no member of $\ORM(G)$. All rows have a mark,
so the path is bilateral. No root class can occur twice with the
same traversal sign. Otherwise choose frames $g_j,g_k$ with
$j<k$ giving the same root subgroup in $A$. The element
$g_kg_j^{-1}$ commensurates $\langle a\rangle$. It is a translation
since the segment between the two edge midpoints concatenates
without backtracking with its translates, by equality of signs.
This contradicts Lemma~\ref{A:comm}.

There are only countably many such paths for our fixed rational
line. We give the details since the tree need not be locally
finite. At a pair of consecutive edges with cyclic stabilizer
the incoming root class is among finitely many by
Lemma~\ref{A:segments}. Hence in each direction only finitely many
such turns occur. After them the traversal sign is constant.
Suppose at the current edge $f$ there are two distinct choices
$f',f''$ of this prescribed next sign compatible with the root.
A common nonzero power of $a$ fixes the three edges. The path
from $f'$ to $f''$ through their common vertex is admissible,
since that power is outside every member of $\ORM(G)$. Its
stabilizer is cyclic by the same-type assertion in the proof of
Lemma~\ref{A:segments}. There are finitely many orbits of such
pairs. Fix the pair and denote its stabilizer by $L$. The
possibilities for $f$ modulo $L$ are finite by the double coset
argument of Lemma~\ref{A:segments}, applied to $L$ and the edge
group of the type of $f$. Indeed $L$ is finitely generated in
a free edge group and the common element is loxodromic. The
triple determines the incoming root class by taking the maximal
cyclic overgroup of its stabilizer in $G_f$. Thus only finitely
many root classes allow this ambiguity. By nonrepetition,
beyond a finite interval the extension is unique in each direction,
once the signs are prescribed. This proves countability. Every
atom would again give infinitely many distinct atoms of equal
mass in $\ORB$ by changing rows and centering marks. This proves
the lemma, since a cyclic stabilizer carries only a rational line.
\end{proof}

\begin{lemma}\label{A:good}
Almost surely in every row the line has infinitely many marks
in both directions. In particular neither endpoint belongs to
the limit set of a retained subgroup in that row.
\end{lemma}
\begin{proof}
Give each line its two orientations, counting the measure once
on each orientation. Extend the changes of coordinates to oriented
lines by their boundary maps. We may always remove all translates
of a null set under the countably many changes of coordinates.

First, a line with a first mark and infinitely many subsequent
marks has measure zero. Center the first mark at $1$. The
successive operations of moving the origin to the next mark and
translating it to $1$ are injective, piecewise given by
$A$-translations, with inverse obtained from the preceding mark.
They give disjoint images of equal measure in the oriented copy
of $\ORB$, according to the number of preceding marks. This also
excludes the reverse case. More explicitly, these assertions for
arbitrary origins follow by a countable union of translates.

A rational endpoint outside the limit sets of the retained
subgroups likewise occurs on a null set. Fix this endpoint and
the axis of its root subgroup. By Lemma~\ref{A:rational} the other
endpoint does not complete that axis. Fix also the vertex where
the common half-line of the axis and the line begins. There are
infinitely many marks on that half-line, determined by the axis
away from its starting vertex. Translate successive such marks
to $1$. The resulting sets have equal measure and are disjoint
in the oriented copy of $\ORB$. Indeed any translation relating
two choices must fix the given end and hence preserve its axis.
It must then fix the specified starting vertex and be trivial.
All the fixed data here range over countable sets.

It remains to consider a line with finitely many marks in total.
Its two endpoints belong to limit sets with distinct retained
labels $D_1,D_2$, since the line has a mark. By the endpoint
observation above an irrational carried endpoint stays in a
retained hull at every row. A rational one does so almost surely
by the preceding paragraph, applied in each row. Thus in the
frame $h$ the ordered endpoint labels are always
$h^{-1}D_1h,h^{-1}D_2h$ on a conull subset.

Fix $D_1,D_2$. For each $j\in\ORZ$ choose a frame $h$ at row $j$
which centers a mark at $1$, using the first possible choice in
a fixed enumeration of $G$. The maps so obtained, for all $j$
together, are injective on the disjoint union of these copies of
the set with fixed labels. In fact, equality of outputs for frames
$h,h'$ implies $h'h^{-1}\in N_G(D_1)\cap N_G(D_2)=1$.
With $h=h'$ the original distinguished edge is located uniquely
in the image path as $h^{-1}e$, at index $-j$, so $j$ and the
original pair are recovered. By stationarity these countably
piecewise changes preserve measure. Infinitely many disjoint
copies in the oriented copy of $\ORB$ force measure zero. There
are countably many choices of labels by (ii). This proves the
assertion.
\end{proof}

\section{The support and the inverse limit of Stallings graphs}\label{A:concentration}
Recall the construction in Lemma~\ref{U:lem:component}. For
$n\ge1$, $\Gamma_n$ is the disjoint union of the finite unbased
cores $C(K_U)$ over representatives of the $A$-orbits of
positive centered segments $U$ indexed by $[-n,n]$ with
noncyclic stabilizer. By \eqref{A:rank} the number of vertices
of degree at least three in $\Gamma_n$ is at most $2\ORrr(A)$.
Truncation induces immersions
$q_n\colon\Gamma_{n+1}\to\Gamma_n$. Denote the inverse limit
by $\ORG$ and the projections by $\pi_n\colon\ORG\to\Gamma_n$.

For a positive bilateral path $W$ with $W_0=e$ and with all
finite segment stabilizers noncyclic, put
\[
 K_W=\bigcap_{n\ge1}K_{W[-n,n]},\qquad
 Y_W=\bigcap_{n\ge1}Y(K_{W[-n,n]}).
\]
If $Y_W\ne\varnothing$, then $\partial Y_W$ is the intersection
of the corresponding limit sets by (\ref{U:eq:limit}).
The component of $\ORG$ determined by the $A$-orbit of $W$ is
$\Delta_W=K_W\backslash Y_W$. The projection of $K_W x$ at
level $n$ is the actual segment $x^{-1}W[-n,n]$. Recall that
every finite subgraph of $\ORG$ embeds under $\pi_n$ for all
sufficiently large $n$. Only finitely many components have a
branch vertex. Each such component consists of a finite graph
and finitely many attached rays. By the proof of
Lemma~\ref{U:lem:return}, shifting the distinguished edge by
one place permutes these components.

\subsection{The support}

By Lemmas~\ref{A:rational} and~\ref{A:segments}, almost every path
is bilateral and has constant traversal sign. Reversal of the
indexing, with reversal of the traversal signs, defines an
involution $\jmath\colon\ORX\to\ORX$ that leaves the line fixed and
interchanges $\Phi_{j,h}$ and
$\Phi_{-j,h}$ by conjugation. After pushing $\mu$ forward by
this involution if necessary, restrict it to the positive
bilateral paths. This gives a nonzero stationary measure, which
we still denote by $\mu$.

We call a pair \emph{supported} if each of its neighborhoods
in $\ORX$ has positive $\mu$-measure. We use the terms supported
path and supported line for the two entries of such a pair.
The partial homeomorphisms $\Phi_{j,h}$ preserve the support
on their domains, by stationarity. Every supported path is positive and bilateral
and has noncyclic stabilizer on every finite interval. Indeed,
failure of any of these properties would be witnessed on a finite
interval and thus on an open set of measure zero.

For a supported pair $(W,\ell)$ we have $\ell\subseteq Y_W$.
Thus the quotient map $\rho_W\colon Y_W\to\Delta_W$,
$x\mapsto K_Wx$, projects $\ell$ to an immersed path in
a component of $\ORG$.

Any sequence of supported pairs whose lines pass through a fixed
vertex of $\ORT$ has a subsequence converging in $\Omega$. This
follows by the diagonal argument of Section~\ref{A:sec:measure},
using the rank bound and the finite cores at each level.
The limiting path still has the properties above and the
limiting line lies in its tree $Y_W$. If the pair lies
in $\ORX$, it still belongs to the support.

Write $\mathcal S_\mu$ for the closure in $\Omega$ of the support
of $\mu$. A pair $(W,\ell)\in\mathcal S_\mu$ still has $\ell\subseteq Y_W$,
even when the pair is outside $\ORX$. In the next section we prove
that for every such pair the projection of $\ell$ avoids the
attached rays. We need the assertion on the whole of $\mathcal S_\mu$
when changing the origin on a sequence of lines.

\section{Exclusion of the attached rays}\label{A:escape}

\subsection{A finite measure on a transversal}
Work with oriented lines as in Lemma~\ref{A:good}, retaining both
orientations of the support. For measure calculations restrict
to the invariant conull subset given by that lemma. Call its
members good pairs. Any neighborhood in $\Omega$ of a pair in $\mathcal S_\mu$
has positive measure on good supported pairs. This follows from
the definition of closure, even at points of
$\mathcal S_\mu\setminus\ORX$.

Let $P=D\cap A$ for $e\subset Z_D$ and let $R$ be the marking
radius in $\ORT$. For a good pair the segment $\ell\cap Y(P)$
is bounded when nonempty. If it contains at least $R$ edges,
its last vertex in the chosen orientation is marked. Indeed the
preceding $R$ edges lie in $Y(P)$ and no different hull contains
them. The next edge leaves $Y(P)$. Fix a finite set $F$ of
representatives of the $P$-orbits of vertices in $Y(P)$.
Let $\Sigma_P$ consist of the good supported pairs for which the
intersection has at least $R$ edges and its last vertex belongs
to $F$. Each such $P$-orbit has a unique representative in
$\Sigma_P$ since $P$ acts freely on vertices of $\ORT$. Moreover
\begin{equation}\label{A:transmass}
                  \mu(\Sigma_P)\le 2|F|\mu(\ORB)<\infty ,
\end{equation}
where the right hand side uses the unoriented measure on $\ORB$.
Indeed one can translate each of the possible last vertices
separately to $1$. We use the oriented measure on the left
and in what follows.

\begin{lemma}\label{A:transversal}
Suppose $v\in D$ and $p\in\ORZ$. Let $U_N$ be decreasing Borel
sets of good supported pairs, for all sufficiently large integers
$N$, with $|\ell\cap Y(P)|$ tending to infinity uniformly on
$U_N$. Suppose that for each pair in $U_N$ some translate by
$P$ is in the domain of $\Phi_{p,v}$ and has image in $U_{N+1}$.
Then $\mu(U_N)=0$ for all sufficiently large $N$.
\end{lemma}
\begin{proof}
Consider $V_N=\Sigma_P\cap P U_N$, where $P U_N$ is the union
of the $P$-translates. These sets decrease to the empty set,
since intersection length is $P$-invariant and finite on good
pairs. From each pair in $V_N$ choose a translate satisfying
the hypothesis, apply $\Phi_{p,v}$ and return to $\Sigma_P$.
This defines a map $V_N\to V_{N+1}$. Make all choices by taking
the first possible element of an enumeration of $P$. The map
is Borel and countably piecewise a composition of measure
preserving changes of coordinates.

It is injective. If two outputs before the last normalization
differ by $b\in P$, the two aligned inputs differ by $vbv^{-1}$.
Indeed both output paths have edge $v^{-1}e$ at $-p$, so $b$
fixes this edge. Thus $vbv^{-1}\in A$, and conjugating back gives
the same translation on lines by equivariance of the boundary
map. Since $v\in D$, we have $vbv^{-1}\in D\cap A=P$.
The original representatives in $\Sigma_P$ therefore coincide.
Consequently $\mu(V_N)\le\mu(V_{N+1})$. By \eqref{A:transmass}
and continuity from above these measures are zero. The claim
follows since $U_N\subset P V_N$ and $P$ is countable.
\end{proof}

We will use two consequences of the return described in
Lemma~\ref{U:lem:return}. First, suppose that the isolated end $\xi$
belongs to $\Lambda P$ for a retained $P=D\cap A$. If $v$ gives
the return fixing $\xi$, then $v\in D$. In fact the endpoint
observation preceding Lemma~\ref{A:rational} puts the returned
endpoint in $\Lambda(v^{-1}Dv\cap A)$. By uniqueness of the label
$v^{-1}Dv=D$, as required. This argument also applies to pairs in $\mathcal S_\mu\setminus\ORX$.

Second, given $b\ge0$ there is $b'\ge0$ such that for every
line $\ell'\in\ORbd\Lambda S_v$ and $s\in S_v$,
\begin{equation}\label{A:near}
 d_{\ORT}(s,\ell')\le b\quad\Longrightarrow\quad
 d_{\ORT}(\theta_v(s),\ORbd\theta_v(\ell'))\le b'.
\end{equation}
Indeed in a basis tree of $S_v$ take the line corresponding
to $\ell'$. The embeddings of $S_v$ in $A$ given by inclusion
and by $\theta_v$ are quasi-isometric by finite generation.
The two images of the line lie at uniformly bounded Hausdorff
distance from the geodesics joining their endpoints. The lower
bound for the first embedding and the upper bound for the second
give \eqref{A:near}.

\subsection{Irrational ends}
\begin{lemma}\label{A:irrational}
Let $(W,\ell)$ be a pair in $\mathcal S_\mu$ with $\Delta_W$ branching.
No half-line of $\ell$ can project eventually along an attached
infinite ray with irrational lifted endpoint.
\end{lemma}
\begin{proof}
Suppose there is such a half-line. Let $\xi$ be its endpoint
and take the lift $r_0,r_1,\ldots$ and the return $v$ from
Lemmas~\ref{U:lem:return} and~\ref{U:lem:expand}, including the
possible inversion. Write $p$ for the signed shift of $v$ on
$W$. Use the indices $j\ge j_0$, vertices $s_j\in S_v$ and
function $f\colon\{j\in\ORZ:j\ge j_0\}\to\ORN$ in
(\ref{U:eq:drift}). Thus $s_j$ and $\theta_v(s_j)$ are uniformly
close to $r_j$ and $r_{f(j)}$, respectively, and
$f(j)-j\to+\infty$. Increase $j_0$ so the vertices $r_j$ with
$j\ge j_0$ have degree two in $Y_W$.

Fix $s>j_0$. For all sufficiently large $N$ depending on $s$,
every supported pair $(W',\ell')$ with
$[r_s,r_N]\subseteq\ell'$ satisfies
\begin{equation}\label{A:extension}
 W'_p=ve,\qquad [r_{j_0},r_N]\subseteq\ell'.
\end{equation}
If not, a subsequence with $N\to\infty$ gives a limit through
$r_s$ sharing the endpoint $\xi$. At any fixed level two distinct
positive segments would have at most cyclic common stabilizer.
Their limit sets cannot share the irrational point $\xi$, by the
limit set intersection identity for finitely generated subgroups of
a free group. The limiting path is therefore $W$. Its line lies in
$Y_W$ and degree two forces continuation back to $r_{j_0}$.
Both required finite conditions now hold eventually, a contradiction.

By \eqref{A:near} and (\ref{U:eq:drift}), the image of $\ell'$ under
the return comes within a fixed distance $b_0$ of both
$r_{f(j_0)}$ and $r_{f(N)}$, independently of $s$ and $N$.
Choose an integer $b>b_0$, then $s>\max\{j_0,f(j_0)+b\}$.
Let $U_N$ be the good supported pairs whose lines contain $[r_s,r_N]$.
For every sufficiently large $N$, $f(N)-N>b+1$. The geodesic
joining the two indicated neighborhoods contains $[r_s,r_{N+1}]$.
Consequently $U_N\subseteq\ORX_{p,v}$ and
\[
                \Phi_{p,v}(U_N)\subseteq U_{N+1}\subseteq U_N.
\]

Each $U_N$ has positive measure since the segment condition is
an open condition in $\Omega$ satisfied by $(W,\ell)$.

If the ray has infinitely many marks, for all large $N$ the
segment $[r_s,r_N]$ contains a fixed mark with its defining
neighborhood. Translate that mark to $1$. Thus $\mu(U_N)<\infty$.
Stationarity and the inclusions give equal measures. Hence the
intersection has positive measure and every line in it contains
the entire ray from $r_s$. Translate this intersection by
$r_j^{-1}$ for infinitely many marked vertices far out on the
ray. The resulting sets have the same positive mass in the
oriented copy of $\ORB$. Their prescribed endpoints $r_j^{-1}\xi$
are distinct by irrationality. Each line can occur at most twice,
a contradiction.

If there are only finitely many marks on the ray, a tail lies
in $Y(P)$ for a retained $P=D\cap A$. We have $v\in D$ by the
observation above. The intersection lengths with $Y(P)$ tend
uniformly to infinity on $U_N$. Lemma~\ref{A:transversal} gives
the contradiction also in this case.
\end{proof}

\subsection{Rational ends}
\begin{lemma}\label{A:rationalend}
Let $(W,\ell)$ be a pair in $\mathcal S_\mu$ with $\Delta_W$ branching.
No half-line of $\ell$ can project eventually along an attached
infinite ray with rational lifted endpoint.
\end{lemma}
\begin{proof}
Suppose the endpoint $\xi$ is fixed by $1\ne a\in A$. Write
$L=\ORax_{\ORT}(a)$ and let $\tau$ be the translation length of $a$.
Every $K_{W[-n,n]}$ contains a power $a^{d_n}$, $d_n\ne0$, by
\eqref{A:limits}. In particular $L\subseteq Y_W$.
Take $v$ as in Lemma~\ref{U:lem:return}. For some $d>0$,
$a^d\in S_v$ and $\theta_v(a^d)=a^b$ for some $b\ne0$,
after taking powers, since two nontrivial elements of a free
group fixing the same end are commensurable. If $|b|=d$,
$v^2$ centralizes $a^d$, which then fixes all $v^{2j}e$ and
belongs to $K_W$. The projection of a ray to $\xi$ would be
eventually periodic. Thus after inverting $v$ if necessary we have
\[
                     \theta_v(a^d)=a^b,\qquad |b|>d>0.
\]
Write $p$ for the signed shift on $W$. Lemma~\ref{A:comm} gives a
$D$ containing $a,v$. Since the nonempty invariant subtree $Z_D$
contains the axis of $v$, $W\subset Z_D$. Thus $P=D\cap A$
is retained and $L\subset Y(P)$.

The orbit bound in the proof of Lemma~\ref{U:lem:rational}
uses only the rank estimate. We recall the argument here.
Let $\mathcal U_n$ be the set of $\langle a\rangle$-orbits of
centered positive segments $U$ indexed by $[-n,n]$ with noncyclic
stabilizer containing a nonzero power of $a$. Then
\begin{equation}\label{A:width}
                       |\mathcal U_n|\le 2\ORrr(A)\tau .
\end{equation}
In fact $L$ projects to a periodic immersed path in $C(K_U)$.
It visits a branch vertex, since otherwise the whole connected
core would be a circle. Translate $U$ and a lift of that vertex
on $L$ by a power of $a$ so that the vertex belongs to a fixed
set $F_0$ of $\tau$ consecutive vertices of $L$. For this vertex
$x\in F_0$ the segment $x^{-1}U$ is a branch vertex of $\Gamma_n$.
The two choices determine $U$, proving \eqref{A:width}.
Truncation induces maps $\mathcal U_{n+1}\to\mathcal U_n$.
There are at most $2\ORrr(A)\tau$ compatible sequences of orbits,
since any finite collection of distinct sequences separates at
some common level. Choose $r$ separating all of them.

Let $U_N$ now consist of the good supported pairs $(W',\ell')$
satisfying
\[
         W'[-r,r]\in\langle a\rangle\cdot W[-r,r],
                  \qquad |\ell'\cap L|\ge N .
\]
Each set has positive measure. Indeed $\ell$ and $L$ share a
half-line and the two finite conditions give an open neighborhood
of the given pair in $\mathcal S_\mu$ before restriction to good supported pairs.
For large $N$ each such $W'$ agrees with $W$ on
$[-r-|p|,r+|p|]$ after translation by a power of $a$.
Otherwise move a midpoint vertex of the intersection into $F_0$
by powers of $a$ and take a limit in $\Omega$ as $N\to\infty$.
The intersection is finite for good pairs, and the limit has the
form $(W'',L)$. Since $L\subset Y_{W''}$, the path $W''$ gives
a compatible sequence of orbits by \eqref{A:limits}. It agrees with
the sequence for $W$ at $r$ and hence at $r+|p|$. This contradicts
convergence on the latter interval. Only agreement at this one
larger level is needed.

Make the indicated translation. It preserves the overlap and
belongs to $P$. Now $W'_p=ve$, and after $\Phi_{p,v}$ the
centered block at level $r$ is precisely $W[-r,r]$. Fix a vertex
$z\in L$ and take the first and last points of the form $a^{dj}z$
in the overlap. Their distance is at least $N-2d\tau$. For each of
these points $a^{dj}\in S_v$ is within $d_{\ORT}(1,z)$ of $\ell'$.
By \eqref{A:near} the two vertices $a^{bj}z$ are within a fixed
distance $B_0$ of the image line. Both lie on $L$, and their
distance is $|b|/d$ times that of the original vertices. In a
tree the part between them after removing $\lceil B_0\rceil$
edges at both ends belongs to the image line. Hence its overlap
with $L$ has length at least
\[
              \frac{|b|}{d}(N-2d\tau)-2\lceil B_0\rceil
                    \ \ge\ N+1
\]
for all large $N$. Thus the image belongs to $U_{N+1}$.
Lemma~\ref{A:transversal} gives a contradiction. In particular
the different exponents $b,d$ introduce no factor in the measure
calculation, since the injection is on representatives modulo $P$.
\end{proof}

\subsection{Concentration on the finite subgraphs}

In each branching component choose a finite connected subgraph
containing all the circuits and branch vertices, with just the
attached rays remaining. We call this subgraph the \emph{finite
part} of the component.

\begin{lemma}\label{A:finite}
Every supported line projects entirely into the finite part of a
branching component.
\end{lemma}

\begin{proof}
Let $C$ be the union of the finite parts. There are only finitely
many branching components, so $C$ is finite and $\pi_n$ embeds $C$
for all sufficiently large $n$. No projected supported line can
leave $\pi_n(C)$ for arbitrarily large $n$. Otherwise orient each
such line to traverse an edge outside $\pi_n(C)$ starting at a
vertex of $\pi_n(C)$. If $x\in\ORT$ lies over the initial vertex
of this edge on the line, translate the pair by $x^{-1}$. We
call this operation rebasing at $x$. Pass to a subsequence with
the same vertex of $C$ and the same exiting letter. At each
fixed lower level the new vertex is the
projection of that fixed vertex of $C$. The limiting line uses the
exiting edge, which is outside $C$ by uniqueness of outgoing labels.
It enters an attached ray. This contradicts Lemmas~\ref{A:irrational}
and~\ref{A:rationalend}, which apply in $\Omega$ even if the limit
is outside $\ORX$.

Suppose a supported line based at $1$ projects outside $C$ at
some fixed level $n$ large enough for the preceding conclusion,
where $C$ denotes its embedded image. Its entire projection there
misses $C$.
At each $k>n$ the projected line in $\Gamma_k$ must meet a branch
vertex. Indeed an immersed infinite path avoiding branches in a
finite graph of minimum degree two would lie in a circle component,
whereas all the cores at this level are noncyclic and connected
individually. Rebase at such a branch and let $k\to\infty$.
The resulting inverse-limit vertex is branching by immersion,
nested outgoing labels and compactness. Yet at level $n$ it projects
outside $C$, which is impossible. This last contradiction concerns
vertices alone, even if the limiting pair lies outside $\ORX$.

Thus every sufficiently high projection of the line lies in the
image of $C$. Injectivity on $C$ and compatibility now give the
claim in $\ORG$.
\end{proof}

\section{Relative currents and the return automorphism}\label{A:return}
In this section we obtain a nonzero invariant measure on a space
of lines of a finitely generated free group. In Section~\ref{A:expansion}
we use the estimate for the relative lengths of iterates to
show that such a measure cannot exist.

By Lemma~\ref{A:finite} there is a positive bilateral path
$W$ for which
\[
              \ORX_W=\{(W',\ell)\in\ORX:W'=W\}
\]
has positive measure. Indeed, the support has full measure, there
are only finitely many branching components, and each represents
only countably many paths, the translates of one path by $A$.

The pointwise stabilizer $K_W$ is free of finite rank,
since it is the fundamental group of $\Delta_W$. The inverse
image in $Y_W$ of the finite part of $\Delta_W$ is a connected
tree on which $K_W$ acts cocompactly. Indeed, removing the attached
rays induces an isomorphism of fundamental groups. Thus every
supported line with path $W$ has both endpoints in $\Lambda K_W$.
A positive period $p$ of the component under change of distinguished
edge gives an element $v\in G$ translating $W$ by $p$ edges.
Since $v$ normalizes $K_W$, we obtain the \emph{return automorphism}
\[
                 \alpha\colon K_W\longrightarrow K_W,\qquad
                 x\longmapsto v^{-1}xv.
\]

By Lemma~\ref{A:rational}, $K_W$ has rank at least two. The
trivial group has empty limit set, and a cyclic group carries
only a rational line.

\subsection{The induced subgroups}
In $K_W$ put
\begin{equation}\label{A:induced}
 \ORPP_W=\{K_W\cap D:D\in\ORM(G),\ W\subset Z_D,\ K_W\cap D\ne1\}.
\end{equation}
It is malnormal, invariant under $\alpha$ and has finitely many
$K_W$-conjugacy classes of finitely generated subgroups.
Indeed $K_W$ fixes $W$ pointwise and $v$ preserves $W$, giving
the two invariances. For finiteness, every intersection in
\eqref{A:induced} is the intersection of $K_W$ with a conjugate
in $A$ of a member of $\ORPP$. The pullback of their two finite
Stallings cores over the basis rose has finitely many components.
The components containing circuits give the nontrivial
intersections up to conjugacy in $K_W$. Indeed vertices in the
product of the two coset graphs have the form $(K_W x,P y)$
for $P\in\ORPP$.
Their components are determined by $K_Wxy^{-1}P$ and their
based loop groups by $x^{-1}K_Wx\cap y^{-1}P y$. Every reduced
circuit lies in the product of the cores and paths joining
circuits can be taken in that product. This proves the assertions.

For a free group $M$ with a family as in Section~\ref{A:defect}
let $Y$ be $\ORbd\partial M$ with the sets $\ORbd\Lambda P$ removed
for every conjugate $P$ of a member of the list. Here $\partial M$
denotes the boundary of its basis tree. This is an open space of
lines since every remaining line has a mark. A relative current
is an $M$-invariant Radon measure on $Y$. An automorphism
$\gamma\colon M\to M$ preserving the family up to conjugacy induces
a homeomorphism $\gamma_Y\colon Y\to Y$ by applying its boundary
map to both ends.

Apply this definition to $M=K_W$ with representatives of $\ORPP_W$.
The inclusion of $K_W$ in $A$ induces a homeomorphism
$\iota\colon\ORbd\partial K_W\to\ORbd\Lambda K_W$.
We claim that
\[
               i\colon Y\longrightarrow\ORX_W,\qquad
                     L\longmapsto(W,\iota(L))
\]
is a homeomorphism onto the subset with both endpoints in
$\Lambda K_W$. In fact, if $L$ belongs to the excluded set
for $K_W\cap D$, the condition $W\subset Z_D$ puts its line
in a retained hull at every row. Conversely, if every row has
no mark, choose the label $D$ at $e$. Equation~\eqref{A:limits}
puts the line in $\ORbd\Lambda(K_W\cap D)$. At every other row
this same subgroup, in the corresponding frame, carries the line.
By uniqueness of the label it must be the label there as well,
so $W\subset Z_D$. This proves the claim, including for rational
lines.

The image of $i$ is relatively closed in $\ORX_W$ and has full
measure there by Lemma~\ref{A:finite}. Returning to unoriented lines, define
$\nu(E)=\mu(i(E))$ for Borel $E\subset Y$. This is a nonzero
Radon measure. The changes of coordinates $\Phi_{0,k^{-1}}$,
$k\in K_W$, give $K_W$-invariance and
$\Phi_{p,v}\circ i=i\circ\alpha_Y$ gives
$(\alpha_Y)_*\nu=\nu$. Moreover, by Lemma~\ref{A:good} almost no
line for $\nu$ has even one endpoint in a limit set of a member
of $\ORPP_W$, since its image would have an endpoint in a retained
limit set at $e$. In particular $\ORPP_W$ does not contain $K_W$.

\subsection{Counting currents}
For $M,\ORA$ as in Section~\ref{A:defect} call $g\in M$ nonperipheral
if it is nonidentity and belongs to none of the conjugates of
members of $\ORA$. Write $g=h^d$ where $d>0$ and $h$ is not a
proper power. The counting current $\eta_g$ on $Y$ gives mass
$d$ to each distinct translate of the axis of $h$ and is zero
off these lines. It is Radon, since only finitely many such
translates pass through any vertex. Let $\ORB_M$ be the compact
open set of lines with a mark at $1$ in the basis tree of $M$.
Then $\eta_g(\ORB_M)=\ORlen_M(g)$. Every line of $Y$ lies in some
translate of $\ORB_M$.

We prove directly that a finite collection of tests on this
relative current can be matched exactly by a finite sum of
weighted counting currents. This also applies in rank two.

\begin{prop}\label{A:match}
Let $\nu$ be a nonzero relative current for $(M,\ORA)$ with
infinitely many marks in both directions on almost every line.
For every finite list of compact open subsets $D_1,\ldots,D_s$
of $Y$ there is a finite positive linear combination $\eta$
of counting currents of nonperipheral elements with
$\eta(D_i)=\nu(D_i)$ for $1\le i\le s$.
\end{prop}
\begin{proof}

Let $Y_1$ consist of the lines in $Y$ through $1$, and let
$\widetilde Y_1$ be their oriented versions. Let
$\pi\colon\widetilde Y_1\to Y_1$ forget the orientation. Give
both orientations the full mass of the underlying line by putting
\[
 \lambda(E)=\int_{Y_1}\#(E\cap\pi^{-1}(L))\,d\nu(L)
 \qquad(E\subseteq\widetilde Y_1\text{ Borel}).
\]
Reading an oriented line with origin $1$ gives a bi-infinite
reduced word. The shift $S\colon\widetilde Y_1\to\widetilde Y_1$
moves to the next vertex and translates that vertex to $1$.
It is invertible and preserves $\lambda$, as one sees by
partitioning according to the first letter and using $M$-invariance.

Put $K=\pi^{-1}(\ORB_M)$. Then $0<\lambda(K)=2\nu(\ORB_M)<\infty$.
Let $K_+$ and $K_-$ consist of the points of $K$ with a later
mark and with an earlier mark, respectively. Define the return
time $r\colon K_+\to\ORZ_{>0}$ by $r(x)=\min\{j>0:S^jx\in K\}$.
The first return map is
\[
 \mathcal R\colon K_+\longrightarrow K_-,\qquad
 \mathcal R(x)=S^{r(x)}x.
\]
Its inverse $\mathcal R^{-1}\colon K_-\to K_+$ moves to the
previous mark. Partitioning by the
return time shows that $\mathcal R$ preserves measure. By hypothesis almost every point of $K$ has
infinitely many marks in both directions. Thus $\mathcal R$ is
invertible on an invariant conull subset of $K$. We have used no finiteness of the measure
of the entire space of lines through $1$.

It suffices to consider compact open subsets of $\ORB_M$.
Cover each $D_i$ by finitely many translates of $\ORB_M$. Partition it
into disjoint compact open pieces subordinate to that cover and
translate the pieces separately into $\ORB_M$. Equality of the two
measures on these translated pieces suffices by invariance, even if
the translated pieces overlap. On $\ORB_M$ every compact open condition
is determined by a sufficiently long finite centered segment. Choose
a single $n\ge R$ valid for all pieces. We need only match the masses
of oriented words of length $2n$ centered at a mark, with the two
orientations then counted as above.

We reduce the problem to a system of linear equations on a finite graph.
Take the directed graph with the reduced $(2n-1)$-letter words as
vertices. Each reduced $2n$-letter word $w$ gives an edge from
its prefix to its suffix of length $2n-1$. Declare this edge marked
if the central $2R$ letters give a mark. Almost every point of $K$ determines
a directed path starting with a marked edge. Read up to, but
excluding, the next marked edge. The terminal vertex is the source
of the edge at the next return.

Keep the first edge and erase loops only in the remaining unmarked
part of this path, preserving its endpoints. For example, successively
erase the loop ending at the first repeated vertex of this part.
This operation is measurable by partitioning into finite words.
The shortened path has bounded length, at most one plus the number
of vertices of the graph. Integrate the number of traversals of each
edge in this path against $\lambda|_K$, obtaining a finite nonnegative
weight $f(w)$. Thus $f$ is a function from the edge set to
$\mathbb R_{\ge0}$. At each vertex the excess of outgoing over incoming
weight is the mass of paths starting there minus the mass of paths
ending there, which is zero by $\mathcal R$-invariance. Such a weight
function is called a circulation. For every marked
edge $w$ we have exactly
\[
      f(w)=\lambda\{\text{the centered word is }w\}.
\]
Indeed the initial edge is the only marked edge in the path.
Erasing loops avoids any assumption of integrability of the return
time.

Decompose $f$ into a finite sum of weighted directed circuits by
subtracting the smallest weight along a positive circuit at each
step. Discard circuits without marked edges. Every remaining circuit
reads a cyclically reduced word $g_i$ whose periodic line contains
a mark. It is nonperipheral. The overlap rule gives the same
statement for circuits shorter than $2n$, by periodic repetition.
If the circuit coefficients are $t_i$, put
\[
                        \eta=\tfrac12\sum_i t_i\eta_{g_i}.
\]
In the oriented lift, the mass on a marked word $w$ is
$\tfrac12(f(w)+f(w^{-1}))=f(w)$, since the original oriented
measure is symmetric. Here $w^{-1}$ denotes reversal with inversion
of the letters. Counting a full period, including multiplicity for
powers, is necessary for this equality. The reduction of the tests
now proves the proposition.
\end{proof}

\section{Relative expansion in the mapping torus}\label{A:expansion}

\subsection{Suspensions}
Fix representatives $P_1,\ldots,P_s$ of the conjugacy classes
in \eqref{A:induced}. Choose $k>0$ such that the automorphism
$\beta=\alpha^k\colon K_W\to K_W$ fixes these classes. Put $z=v^{-k}$ and
\[
                  Q=\langle K_W,z\rangle
                    =K_W\rtimes_\beta\langle z\rangle,
        \qquad zxz^{-1}=\beta(x)\quad(x\in K_W).
\]
The semidirect product embeds in $G$ because $z$ translates $W$
and $K_W$ acts trivially there. Denote by
$h\colon Q\to\ORZ$ the homomorphism $h(xz^j)=j$.
For each $i$ let $D_i$ be the unique member of $\ORM(G)$ containing
$P_i$. Choose $m_i\in K_W$ such that $y_i=m_i z$ normalizes
$P_i$. Then $y_i\in D_i$ by malnormality and
\begin{equation}\label{A:sus}
                 Q_i=Q\cap D_i=P_i\rtimes\langle y_i\rangle .
\end{equation}
Indeed $\ker(h|_{Q\cap D_i})=K_W\cap D_i=P_i$ and
$h(y_i)=1$. The groups $Q_i$ represent distinct $Q$-conjugacy
classes of a malnormal family in $Q$. Indeed, if
$Q_i\cap qQ_jq^{-1}\ne1$ for $q\in Q$, then
$D_i=qD_jq^{-1}$. Intersecting with $K_W$ gives
$P_i=qP_jq^{-1}$. Since $q y_j^{-h(q)}\in K_W$ also conjugates
$P_j$ to $P_i$, we get $i=j$. Now $q\in D_i\cap Q=Q_i$ by
malnormality. Each $Q_i$ is proper since $P_i\ne K_W$.

\smallskip
\noindent\emph{Polynomial growth in a free group.}
To apply the results of Cashen and Levitt \cite[Section 5]{CL}
we shall need a bound for ordinary word length. Let $U$ be a
free group of finite rank with a fixed basis. Denote by $|x|_U$
and $\ell_U(x)$ the word length and the cyclically reduced length
of $x\in U$, respectively.

\smallskip
\noindent\emph{Let $\delta\colon U\to U$ be an automorphism.
If for each $x\in U$ the sequence $\ell_U(\delta^n(x))$ is
bounded above by a polynomial in $n$, then so is
$|\delta^n(x)|_U$.}

\begin{proof}
We may assume that $U$ has a basis $x_1,\ldots,x_m$ with $m\ge2$,
since the assertion is immediate in ranks zero and one.
Let $d$ be the distance in the Cayley tree of this basis. For
$1\ne a\in U$ denote its axis by $\ORax(a)$. Recall that
\[
            d(p,ap)=\ell_U(a)+2d(p,\ORax(a))
\]
for every vertex $p$. Put $a_{i,n}=\delta^n(x_i)$ and
$A_{i,n}=\ORax(a_{i,n})$. The finitely many sequences
$\ell_U(a_{i,n})$ and $\ell_U(a_{i,n}a_{j,n})$ have a common
polynomial bound. If $A_{i,n}$ and $A_{j,n}$ are disjoint, then
\[
 \ell_U(a_{i,n}a_{j,n})
 =\ell_U(a_{i,n})+\ell_U(a_{j,n})+2d(A_{i,n},A_{j,n}).
\]
Indeed, let $[p,q]$ be the shortest path joining $A_{i,n}$ to
$A_{j,n}$, with $p\in A_{i,n}$ and $q\in A_{j,n}$. In the product
\[
 p^{-1}a_{i,n}a_{j,n}p
  =(p^{-1}a_{i,n}p)(p^{-1}q)(q^{-1}a_{j,n}q)(q^{-1}p)
\]
the reduced words for the four factors concatenate to a cyclically
reduced word, since $[p,q]$ meets each axis only at its endpoint.

It follows that the pairwise distances between the axes are
polynomially bounded in $n$. Take closed neighbourhoods of the
axes of radius equal to the largest of these distances. They
intersect pairwise and hence have a common vertex $p_n$ by the
Helly property of subtrees. By the displacement formula there is
a polynomial $P$ such that
\[
              d(p_n,a_{i,n}p_n)\le P(n)\qquad(1\le i\le m).
\]
Put $L=\max_i|\delta(x_i)|_U$. Since
$a_{i,n+1}=\delta^n(\delta(x_i))$, we have
$d(p_n,a_{i,n+1}p_n)\le LP(n)$. Thus $p_n$ and $p_{n+1}$ are
both within $R_n=LP(n)+P(n+1)$ of each of the axes
$A_{1,n+1}$ and $A_{2,n+1}$.

Two noncommuting elements of $U$ of translation lengths $l_1,l_2$
cannot have a common segment of length $2(l_1+l_2)$ on their
axes. Otherwise their commutator fixes the middle vertex of this
segment, since the four successive translations stay on the
segment and have sum zero there. This contradicts freeness of
the action. The part of $[p_n,p_{n+1}]$ at distance greater
than $R_n$ from both ends lies on both axes. As $a_{1,n+1}$
and $a_{2,n+1}$ do not commute, we obtain
\[
 d(p_n,p_{n+1})\le 2(R_n+1)
      +2\bigl(\ell_U(a_{1,n+1})+\ell_U(a_{2,n+1})\bigr).
\]
Summation gives a polynomial bound for $d(1,p_n)$. Now
$|a_{i,n}|_U\le 2d(1,p_n)+P(n)$, which proves the assertion
on the basis and hence on every fixed word.
\end{proof}

\begin{proof}[Another proof]
Suppose $\ORrk U\ge2$. Apply \cite[Theorem 3.2]{DK} to $\delta$
using cyclically reduced length. Take representatives of the
nontrivial members of the resulting malnormal family up to
conjugacy. They are quasiconvex, hence finitely generated.
Every nonidentity element of $U$ is conjugate into one of them,
by the second assertion of that theorem.

Use the marks of Section~\ref{A:defect} for this family. No axis
of a nonidentity element has a mark. Every finite segment of positive
length lies on such an axis. Indeed, append to its label a letter
different from the inverses of the first and last letters and
repeat the resulting cyclically reduced word in both directions.
Since a mark is determined by a finite segment, no line has a mark.

Fix an end $\xi$ of the tree. Every line with endpoint $\xi$
lies in the hull of the limit set of a member of the family.
All these members coincide by \eqref{A:limits} and malnormality,
since their limit sets contain $\xi$. The lines with endpoint
$\xi$ cover the tree. Thus this subgroup acts cocompactly on the
whole tree and has finite index in $U$. By malnormality it equals
$U$. The third assertion of \cite[Theorem 3.2]{DK} now applies
to the invariant subgroup $U$ itself.
\end{proof}

\begin{prop}\label{A:relativeQ}
The group $Q$ is hyperbolic relative to $Q_1,\ldots,Q_s$.
\end{prop}
\begin{proof}
We first consider the peripheral structure of Dahmani and Krishna
\cite[Theorems 1.1 and 4.1, Section 3.4]{DK}. For the automorphism
$\beta$ of the free group $K_W$ it consists of suspensions of
maximal nontrivial polynomially growing subgroups. More explicitly
such a subgroup $U$ is finitely generated, its conjugacy class is
periodic, and the suspension is
$U\rtimes\langle w\rangle$, where $w\in Q$ normalizes $U$ and
its height is the least positive period. The conjugacy class
of each element of $U$ has polynomial growth under $\beta$.
Put $r=h(w)$ and define
\[
                 \delta\colon U\to U,\qquad \delta(x)=wxw^{-1}.
\]
For $n\ge1$ write $w^n=u_nz^{rn}$ with $u_n\in K_W$. Thus
$\delta^n(x)$ and $\beta^{rn}(x)$ are conjugate in $K_W$.
Since $U$ is finitely generated, it is undistorted in the free
group $K_W$. Fix bases of $U$ and $K_W$. For $a\in U$ apply
the inequality $|a^j|_U\le C|a^j|_{K_W}+C$ to positive powers
of $a$, divide by $j$ and let $j\to\infty$. This gives
$\ell_U(a)\le C\ell_{K_W}(a)$. In particular, for every $x\in U$,
\[
 \ell_U(\delta^n(x))\le C\ell_{K_W}(\delta^n(x))
                      = C\ell_{K_W}(\beta^{rn}(x)).
\]
For each fixed $x$ the right hand side is polynomially bounded
in $n$. By the preceding observation the same holds for
$|\delta^n(x)|_U$. Thus $\delta$ is a polynomially growing
automorphism of $U$.

We claim that each such suspension lies in a member $D$ of
$\ORM(G)$. In rank one the square of $w$ centralizes $U$ and
the claim follows from $\ORZ^2$ and root closure. In higher rank
use Cashen and Levitt \cite[Lemmas 5.7 and 5.10]{CL}.
For some $d>0$ the group $U\rtimes\langle w^d\rangle$ admits
a finite hierarchy of amalgamated products and HNN extensions
over infinite cyclic subgroups, with terminal groups $\ORZ^2$.
Each terminal group is carried. In an amalgam the two labels
coincide since they contain the common nontrivial edge group.
In an HNN extension the stable letter conjugates a nontrivial
subgroup of the base into the base and must lie in its label
by malnormality. This proves the claim by induction, since the
label containing $w^d$ also contains $w$.

Now $w$ translates $W$, so $W\subset Z_D$ and
$1\ne U\le K_W\cap D\in\ORPP_W$. After conjugation by an element
of $K_W$ this intersection is some $P_i$ and the label is
$D_i$. The suspension is therefore conjugate into $Q_i$. In
particular the case of a polynomially growing automorphism of
all of $K_W$ is excluded, since it would give $K_W\in\ORPP_W$.

It remains to check relative quasiconvexity of $Q_i$ in this
initial structure. We prove ordinary undistortion. Fix $i$ and
use a basis of $K_W$ and $y_i$ as generators of $Q$. The
automorphism $\gamma\colon K_W\to K_W$ given by
$\gamma(x)=y_i x y_i^{-1}$ preserves $P_i$. Choose
$p_i\colon K_W\to P_i$ by nearest-point projection in the
basis tree, with ties resolved arbitrarily. Denote the corresponding
ordinary word metric of $K_W$ by $d$. This map is coarsely Lipschitz
and there exists $b$ such that
\[
             d(p_i(\gamma^{\pm1}x),\gamma^{\pm1}p_i(x))\le b .
\]
To see this, let $\ORHull(P_i)$ be the convex hull of the vertices
in $P_i$. It is at bounded Hausdorff distance from $P_i$ by
finite generation. The nearest-point projection
$\pi_i\colon K_W\to\ORHull(P_i)$ is $1$-Lipschitz and within a
uniform distance of $p_i$. The vertex $\pi_i(x)$ lies on
every segment from $x$ to a point of $P_i$. Under the fixed
quasi-isometry $\gamma^{\pm1}$ its image stays at bounded
distance from $P_i$ and, by stability of quasi-geodesics in the
tree, from every segment joining $\gamma^{\pm1}x$ to $P_i$.
A point with these two properties lies within a bounded distance
of the projection of $\gamma^{\pm1}x$. Indeed choose an endpoint
in $P_i$ uniformly close to that projection. The initial segment
up to the projection has distance to the hull equal to the
remaining distance to the projection.

In the unique coordinates $y_i^j x$ define
\[
                   Q\longrightarrow Q_i,\qquad
                   y_i^j x\longmapsto y_i^j p_i(x).
\]
This map restricts to the identity on $Q_i$.
Images of horizontal neighbors are at bounded
ordinary distance in $Q$. The same holds for vertical neighbors,
since $y_i^j x y_i=y_i^{j+1}\gamma^{-1}(x)$ and the projection
inequality applies. The differences of the images lie in a fixed
finite subset of $Q_i$, so their lengths in a finite generating
set of $Q_i$ are bounded. This proves undistortion and hence
relative quasiconvexity by \cite[Theorem 1.5]{Hr}.

Choose each representative of the original peripheral structure
inside a containing $Q_i$, as is possible by the first part of
the proof. The family \eqref{A:sus} is malnormal and relatively
quasiconvex in the original structure. The peripheral extension
theorem \cite[Theorem 1.1]{Yang} proves the
proposition. For the empty list the original family is already
empty.
\end{proof}

\subsection{Relative lengths of iterates}\label{A:relativearea}

We deduce the estimate needed for the return automorphism from
the linear relative isoperimetric inequality in its mapping torus.
The key point is that each peripheral coset meets every
level of the mapping torus in a subset of relative diameter at
most one. This permits us to assign weights to the peripheral
letters by differences of a function on the levels. The weights
then sum to zero around every relation inside a peripheral group.
We give the argument for an arbitrary free group of finite rank.

\begin{prop}\label{A:iterates}
Let $M$ be a free group with a finite basis $X$, let
$\beta\colon M\to M$ be an automorphism and put
\[
 Q=M\rtimes_\beta\langle z\rangle,\qquad
 zxz^{-1}=\beta(x)\quad(x\in M).
\]
Let $P_1,\ldots,P_s$ be finitely generated subgroups of $M$.
Suppose that for each $i$ there exists $m_i\in M$ such that
$y_i=m_i z$ normalizes $P_i$, and that $Q$ is hyperbolic
relative to the subgroups $Q_i=P_i\rtimes\langle y_i\rangle$,
$1\le i\le s$. Denote by $|\cdot|_{\ORel}$ the word length in
$M$ relative to $X$ and $P_1,\ldots,P_s$, and by
$\tau_{\ORel}\colon M\to\mathbb R_{\ge0}$ the corresponding stable
length. There exists $L\ge1$ such that for every $g\in M$ and
all integers $a\le b$,
\begin{equation}\label{A:iteratebound}
 \sum_{j=a}^b\tau_{\ORel}(\beta^j(g))
 \le L\bigl(\tau_{\ORel}(\beta^a(g))+\tau_{\ORel}(\beta^b(g))\bigr).
\end{equation}
\end{prop}

\begin{proof}
Let $h\colon Q\to\ORZ$ be the homomorphism given by $h(xz^j)=j$
for $x\in M$. We may assume that the $Q_i$ are pairwise
nonconjugate in $Q$. Indeed, if $Q_j=qQ_iq^{-1}$, then
$u=q y_i^{-h(q)}\in M$ and $Q_j=uQ_i u^{-1}$. Intersecting with
$M$ gives $P_j=uP_i u^{-1}$. Keep one $Q_i$ from each conjugacy
class and fix one such $u$ for each discarded $Q_j$, with
$Q_i$ the retained representative. Every letter in the
corresponding $P_j$ has length at most
$2|u|_X+1$ relative to $X$ and the remaining subgroups, where
$|u|_X$ is the word length in the basis $X$. Since the list is
finite, the two relative word lengths, and hence the stable
lengths, are comparable up to a fixed multiplicative constant.
It suffices to prove \eqref{A:iteratebound} for the reduced list.

Choose a finite generating set $B_i\subseteq P_i\setminus\{1\}$
of each $P_i$. Denote by $[u]_i$ the letter corresponding to
$1\ne u\in Q_i$ in the $i$th peripheral alphabet. We take these
alphabets and the ordinary alphabet $(X\cup\{z\})^{\pm1}$ disjoint,
even when letters represent the same group element. In words over
this alphabet an element of $M$ without brackets denotes its
freely reduced word in $X^{\pm1}$.

A finite relative presentation of $Q$ with free generators
$X\cup\{z\}$ and factors $Q_1,\ldots,Q_s$ is given by the relators
\begin{equation}\label{A:relators}
 \begin{aligned}
  zxz^{-1}\beta(x)^{-1} &\qquad (x\in X),\\
  {[p]_i} p^{-1} &\qquad (p\in B_i,\ 1\le i\le s),\\
  {[y_i]_i} z^{-1}m_i^{-1} &\qquad (1\le i\le s).
 \end{aligned}
\end{equation}
Indeed, the first family gives the usual presentation of $Q$.
The other two families identify the generators of each $Q_i$
with the corresponding words in $X$ and $z$. Hence the homomorphism from the group defined by this relative
presentation onto $Q$ has an inverse given by the ordinary generators.

By \cite[Theorems 1.5 and 2.34, Definition 2.30]{Osin} there exists
$A_0\ge1$ such that every word of length $l$ representing $1$
in $Q$ is a product in
\[
                   F(X\cup\{z\})*Q_1*\cdots*Q_s
\]
of at most $A_0l$ conjugates of the relators \eqref{A:relators}
and their inverses. Here $F(X\cup\{z\})$ is the free group on
$X\cup\{z\}$. This includes the case $s=0$.

For every $j\in\ORZ$ put $F_j=h^{-1}(j)=z^jM$.
Define a metric on $F_j$ by
\[
 d_j\colon F_j\times F_j\longrightarrow\mathbb R_{\ge0},
 \qquad d_j(u,v)=|u^{-1}v|_{\ORel}.
\]
If $C$ is a left coset of $Q_i$, then $C\cap F_j$ is nonempty
since $h(y_i)=1$. For every $u\in C\cap F_j$ we have
$C\cap F_j=uP_i$ since $Q_i\cap M=P_i$. In particular its
$d_j$-diameter is at most one.

For each such coset $C$, with its index $i$ specified, define
$\Delta_C\colon\ORZ\to\mathbb R$ by
\[
 \Delta_C(0)=0,\qquad
 \Delta_C(j+1)-\Delta_C(j)=d_j(z^j,C\cap F_j)\quad(j\in\ORZ).
\]
It follows that for $u\in C\cap F_j$,
\begin{equation}\label{A:slice}
 0\le d_j(z^j,u)-\bigl(\Delta_C(j+1)-\Delta_C(j)\bigr)\le1 .
\end{equation}

Let $E$ be the set of directed labelled edges of the relative
Cayley graph of this presentation. We assign weights to the
edges so that relations inside each peripheral factor have
weight zero and the weights of all translates of \eqref{A:relators}
are uniformly bounded. Define $\omega\colon E\to\mathbb R$ by
the following rules, with opposite edges having opposite weights.
\begin{enumerate}
\item An edge labelled by a letter in $X^{\pm1}$ has weight zero.
\item The edge from $u$ to $uz$ labelled by $z$, where $h(u)=j$,
has weight $d_j(z^j,u)$.
\item An edge from $u$ to $v$ labelled by a letter of the $i$th
peripheral alphabet has weight
$\Delta_C(h(v))-\Delta_C(h(u))$, where $C=uQ_i$.
\end{enumerate}
The weight of a finite path is the sum of its edge weights.
Consecutive letters of one peripheral factor are read in a single
coset of that factor, so their weights telescope. Hence free
reduction and multiplication inside the factors preserve the
weight of a word read from a specified vertex.

Read the three types of relators in \eqref{A:relators} starting
at any $u\in F_j$. Their respective weights are
\[
 \begin{aligned}
 &d_j(z^j,u)-d_j(z^j,u\beta(x)),\\
 &0,\\
 &\Delta_{uQ_i}(j+1)-\Delta_{uQ_i}(j)-d_j(z^j,um_i).
 \end{aligned}
\]
Indeed $uzxz^{-1}=u\beta(x)$ and $uy_i z^{-1}=um_i$.
The first weight has absolute value at most $|\beta(x)|_{\ORel}$.
By \eqref{A:slice} at $u$ and the triangle inequality, the last
has absolute value at most $1+|m_i|_{\ORel}$. Choose $B_0\ge1$
bounding these finitely many numbers.

This bound is independent of the starting vertex. In a conjugate
of a relator the paths labelled by the conjugating word and its
inverse cancel in weight, since the relator gives a closed path.
The relative isoperimetric inequality therefore bounds the
absolute weight of every closed path of length $l$ by $A_0B_0l$.

Fix $g\in M$ and integers $a<b$. Consider the closed path with
successive vertices
\[
              z^{-b},\quad z^{-a},\quad gz^{-a},\quad
              gz^{-b},\quad z^{-b}
\]
at the ends of its four sides. On the first and third sides use
$z$-edges and their inverses respectively. On the other two sides
use shortest paths in the corresponding levels for the generators
$X$ and the letters $[p]_i$ with $1\ne p\in P_i$. These two sides
have weight zero, as does the first side. The weight of the
third side is
\[
 -\sum_{j=-b}^{-a-1}d_j(z^j,gz^j)
 =-\sum_{j=a+1}^{b}|\beta^j(g)|_{\ORel},
\]
since $z^{-j}gz^j=\beta^{-j}(g)$. Thus
\[
 \sum_{j=a+1}^{b}|\beta^j(g)|_{\ORel}
 \le A_0B_0\bigl(2(b-a)+|\beta^a(g)|_{\ORel}+|\beta^b(g)|_{\ORel}\bigr).
\]
Replace $g$ by $g^n$, divide by $n$ and let $n\to\infty$ with
$a,b$ fixed. Since $\beta^j(g^n)=\beta^j(g)^n$, the term
$2(b-a)/n$ disappears and all word lengths give the corresponding
stable lengths. Adding $\tau_{\ORel}(\beta^a(g))$ on both sides
gives \eqref{A:iteratebound} with $L=A_0B_0+1$. The case $a=b$
is immediate.
\end{proof}

\begin{proof}[Completion of the proof of Theorem~\ref{A:area}]
We apply Proposition~\ref{A:iterates} to $M=K_W$ and
$\beta=\alpha^k$. Its hypotheses follow from \eqref{A:sus} and
Proposition~\ref{A:relativeQ}. Use a fixed basis of $K_W$ and
the representatives $P_1,\ldots,P_s$ of the family $\ORPP_W$
in \eqref{A:induced}. By \eqref{A:compare} and \eqref{A:iteratebound},
for every $1\ne g\in K_W$ and every $n\ge1$,
\begin{equation}\label{A:marksum}
 \sum_{j=-n}^n\ORlen_{K_W}(\beta^j(g))
 \le LC_*^2\bigl(\ORlen_{K_W}(\beta^{-n}(g))
                   +\ORlen_{K_W}(\beta^n(g))\bigr).
\end{equation}

Recall that $\nu$ is the nonzero relative current constructed in
Section~\ref{A:return}. It is invariant under the homeomorphism
$\beta_Y\colon Y\to Y$ induced by $\beta$, since $\beta=\alpha^k$.
Almost every line has infinitely many marks in both directions
by the endpoint assertion following \eqref{A:induced} and
Section~\ref{A:defect} applied to $K_W$. Also
$0<\nu(\ORB_{K_W})<\infty$, since $\ORB_{K_W}$ is compact and
its countably many translates cover $Y$.

For every nonperipheral $g\in K_W$ and every $j\in\ORZ$ we have
\[
 (\beta_Y^j)_*\eta_g=\eta_{\beta^j(g)},\qquad
 \eta_g(\beta_Y^{-j}\ORB_{K_W})=\ORlen_{K_W}(\beta^j(g)).
\]
Indeed the boundary map takes the translates of the axis of $g$
bijectively onto the translates of the axis of $\beta^j(g)$,
and an automorphism preserves the multiplicity of a power.
Fix $n$ so large that $2n+1>2LC_*^2$. By Proposition~\ref{A:match}
there is a finite positive linear combination of counting currents
of nonperipheral elements which agrees with $\nu$ on all the
compact open sets
\[
                 \beta_Y^{-j}\ORB_{K_W},\qquad -n\le j\le n .
\]
Applying \eqref{A:marksum} to this combination and using invariance
of $\nu$, we obtain
\[
\begin{aligned}
 (2n+1)\nu(\ORB_{K_W})
   &=\sum_{j=-n}^n\nu(\beta_Y^{-j}\ORB_{K_W})\\
   &\le LC_*^2\bigl(\nu(\beta_Y^n\ORB_{K_W})
                         +\nu(\beta_Y^{-n}\ORB_{K_W})\bigr)\\
   &=2LC_*^2\nu(\ORB_{K_W}),
\end{aligned}
\]
a contradiction. This proves \eqref{A:estimate} on admissible
segments. Lemma~\ref{A:admiss} now gives \eqref{A:main} for all
cyclic annuli.
\end{proof}

\clearpage
\part{Combination and the proof of the main results}\label{part:comb}

\section{A combination theorem for Magnus splittings}\label{C:sec:combination}

We use the notation of Theorem~\ref{A:area}. Thus $H$ is a finitely
generated torsion-free one-relator group, $A,B$ are Magnus subgroups
of $H$, $\sigma\colon A\to B$ is an isomorphism, and
\[
 G=\langle H,t\mid t^{-1}at=\sigma(a),\ a\in A\rangle .
\]
We also allow free factors in a finitely generated free base.
In the Bass--Serre tree $T$ the edge $gA$ goes from $gH$ to $gtH$.
Write $e=A$, denote the stabilizer of a vertex or edge $y$ by
$G_y$ and the pointwise stabilizer of a segment $U$ by $K_U$.
We add one hypothesis to those of the cyclic annulus theorem.
For $D\in\ORM(G)$ recall that $D_y=D\cap G_y$ and
$T_D=\{y\in T:D_y\ne1\}$. We use the following hypotheses.
\begin{enumerate}
\item[(i)] $H$ is hyperbolic relative to $\ORM(H)$, which has
finitely many conjugacy classes, and $A,B$ are relatively
quasiconvex in this structure.
\item[(ii)] There are finitely many $G$-conjugacy classes in
$\ORM(G)$. Each $T_D$ is a nonempty subtree. The quotient
$D\backslash T_D$ consists of a finite connected graph with
finitely many rays attached. The finite graph carries $D$,
that is, the fundamental group of its induced graph of groups
is $D$. It contains the images of all vertices $v$ with
noncyclic $D_v$ and of all vertices at which two distinct
edges of $T_D$ both enter or both leave.
\item[(iii)] $D\cap A$ is finitely generated for every $D\in\ORM(G)$.
\item[(iv)] Every noncyclic $D\cap H$ is relatively quasiconvex
in $(H,\ORM(H))$.
\end{enumerate}

\begin{thm}[Combination theorem]\label{C:main}
Under \textup{(i)--(iv)}, $G$ is hyperbolic relative to $\ORM(G)$.
\end{thm}

The proof uses the fine graph characterization of relative hyperbolicity
\cite{Bow,MPW}. We first construct a graph over $T$ and prove a
linear isoperimetric inequality in it. We then collapse certain
subtrees to obtain a fine hyperbolic graph on which $G$ acts with
the required stabilizers.

The difficulty occurs at the first edge outside the chosen finite
part of $D\backslash T_D$. Powers of a generator of the cyclic
intersection can have bounded length in one vertex group and
unbounded length in the edge group, in the respective relative
metrics. We keep the edge length in estimating the area of a diagram.
At each incidence we compare paths using the peripheral structure
induced from that particular vertex. In Section~\ref{C:sec:hall}
we estimate the length lost at one end of a hallway in terms of
the other end. Sections~\ref{C:sec:polygon} and~\ref{C:sec:fill} give
the isoperimetric argument. In Section~\ref{C:sec:fine} we enlarge
the peripheral structures a finite number of times, depending on
the length of the circuit under consideration, to prove fineness.

\section{The relative metrics}\label{C:sec:metric}

Choose the finite graphs in (ii) equivariantly and denote their
full inverse images by $Z_D^0$. They are connected since they
carry $D$. The choices are well defined since $N_G(D)=D$.
For an integer $r\ge0$ let $Z_D(r)$ be the subtree of $T_D$
spanned by the vertices at distance at most $r+1$ from $Z_D^0$.
For the rest of this proof take $Z_D=Z_D(0)$ in
Theorem~\ref{A:area} and call an edge or a vertex in $Z_D$
\emph{retained} for $D$. Thus we have included the first edge
of each ray in the retained subtree. This choice is used in
\eqref{C:outward} below.

If $v\in T_D\setminus Z_D^0$, then $D_v$ fixes the projection
of $v$ on $Z_D^0$. Consequently $D_v$ is the stabilizer in
$D$ of the first edge towards $Z_D^0$ and is infinite cyclic.
For each fixed $r$ there are finitely many orbits of pairs
$(D,y)$ with $y\in Z_D(r)$, by (ii). In particular the families
\[
        \{D_y:D\in\ORM(G),\ y\in Z_D(r)\},\qquad y\text{ fixed},
\]
have finitely many conjugacy classes in $G_y$. They are
malnormal, and a nontrivial intersection determines its label $D$.

Fix a finite generating set of $H$ and a free basis of $A$.
The ordinary graphs of $gH$ and $gA$ are their Cayley graphs in
these generators, translated on the left. The latter graph is a
tree. For a vertex $v$ and an edge $f$ choose lists $\ORQQ_v(r),\ORPP_f(r)$
of representatives of the preceding families in vertex and edge
coordinates, respectively. Thus, for example, an edge subgroup in
coordinates is $g^{-1}D_fg\le A$. Use the same model lists at all
translates and keep all earlier representatives as $r$ increases.
For an incidence $f,v$ let $\ORPP_{f,v}(r)$ be a list representing
\[
                 \{D_f:v\in Z_D(r),\ D_f\ne1\}
\]
in edge coordinates. This is the structure induced from the vertex.
Choose the representatives from the edge lists so that
\begin{equation}\label{C:nested}
      \ORPP_f(r)\subseteq\ORPP_{f,v}(r)\subseteq\ORPP_f(r+1).
\end{equation}
Indeed the other vertex of $f$ is at distance at most one
more from $Z_D^0$. Membership is invariant under $G_f$.
At $r=0$ we omit $r$ from the notation.

We recall the two graphs used for these lists. For a group with
a fixed finite generating set and a peripheral list the relative
Cayley graph has an extra edge of length one for right multiplication
by each nonidentity element of each listed subgroup, with separate
alphabets. In the coned graph we instead add a vertex for each
left coset of a listed subgroup and a spoke from every element of
the coset to that vertex. We call the new vertex a cone. We use
unit lengths for all edges of coned graphs. On ordinary vertices
the two distances differ by at most a factor two. Relative
quasiconvexity means that vertices on relative geodesics with
endpoints in the subgroup are at bounded ordinary distance from it.

Write $X_v(r),X_f(r),X_{f,v}(r)$ for the coned graphs of the
three lists above on their respective cosets. Each cone has
a unique label $D$, since its stabilizer in the coset stabilizer
is $D_y$ and this group is self-normalizing there. Conversely
there is just one cone for each such label. At $f=gA$ the two
ordinary incidence maps are
\[
  i_{f,gH}\colon gA\longrightarrow gH,\quad x\longmapsto x,
  \qquad
  i_{f,gtH}\colon gA\longrightarrow gtH,\quad x\longmapsto xt.
\]
Extend these two maps to maps
$i_{f,v}\colon X_{f,v}(r)\to X_v(r)$ by taking
each cone to the cone of the same label. For an ordinary edge use
a fixed word for the image of the generator. For a spoke use a
bounded ordinary path followed by a spoke. In fact, if $\iota\colon
A\to H$ is the inclusion or $\sigma$ followed by inclusion, for
each induced representative $P$ choose $h\in H$ and $Q\in\ORQQ_v(r)$
with $\iota(P)=\iota(A)\cap hQh^{-1}$. The path from the image of the ordinary endpoint to the
coset of $Q$ is labelled by a fixed word for $h$.
Use the same choices at larger levels. The maps are
injective on cones. Their restrictions to $X_f(r)$ are defined
at both ends. All constants here can depend on $r$.

\begin{lemma}\label{C:local}
For each fixed $r$ the vertex graphs are uniformly hyperbolic
and fine. The maps $X_{f,v}(r)\to X_v(r)$ are uniform
quasi-isometric embeddings.
\end{lemma}
\begin{proof}
The nontrivial intersections with $G_v$ of members of $\ORM(G)$
carry $\ORM(G_v)$ by minimality. In particular, an intersection
meeting a member of $\ORM(G_v)$ nontrivially contains it and is
noncyclic. Choose each original peripheral representative
inside the selected representative of its containing vertex
subgroup, conjugating the former as necessary. This is possible
since all noncyclic intersections occur up to conjugacy.
Each new cyclic subgroup is generated by a loxodromic element.
It is undistorted by \cite[Theorem 1.14]{Osin} and hence relatively
quasiconvex by \cite[Theorem 1.5]{Hr}. Now (i), (iv) and
\cite[Theorems 1.1 and 1.3]{Yang} give relative hyperbolicity
in the enlarged structure and relative quasiconvexity of the
incident edge groups. Use the fine graph characterization
\cite[Proposition 4.3]{MPW} and the induced metric theorem
\cite[Theorems 9.1 and 10.1]{Hr}. Fineness at a cone also follows
directly from \cite[Theorem 3.23(2)]{Osin} by comparing a single
peripheral letter with a bounded simple bypass. There are only
finitely many incidence types. If the whole vertex group is
peripheral, the coned graph and each induced edge graph have
bounded diameter and the same assertions follow directly.
\end{proof}

In fact, hypothesis (iii) follows from (i), (ii) and (iv).
The proof of Lemma~\ref{C:local} uses only these three hypotheses.
Apply \cite[Theorem 9.1]{Hr} to $A$ in the enlarged vertex
structure at $H$. Then $A$ is hyperbolic relative to its induced
peripheral structure. Since $A$ is finitely generated, so are the
induced peripheral subgroups by \cite[Theorems 1.1 and 1.5]{Osin}.
If $D\cap A$ is noncyclic, then $D\cap H$ is noncyclic, so the
vertex $H$ is retained for $D$. Hence $D\cap A$ occurs in the
induced list up to conjugacy. The assertion is immediate if $A$
itself is peripheral in that list.

For the edge $f$ denote by $d_f$ the relative word metric for
$\ORPP_f$, and by $d_{f,v}$ that for $\ORPP_{f,v}$. For an ordinary
row with endpoints $x,y\in gA$ its length is $d_f(x,y)$.
At a first discarded edge $f=[u,w]$ for $D$, with $u\in Z_D$
and $w\notin Z_D$, we have $D_f=D_w\le D_u$. The group $D_f$
occurs up to conjugacy in $\ORPP_{f,u}$ and does not meet any
conjugate from $\ORPP_f$ or $\ORPP_{f,w}$ nontrivially. Powers of a
generator have bounded length at $u$ and grow linearly in the retained
metric and in the metric induced from $w$, by Lemma~\ref{A:marking}.
In particular there is no lower quasi-isometry inequality for
$X_f\to X_u$ in general.

\subsection{The input on cyclic annuli}
Let $\tau\colon A\to\ORR_{\ge0}$ denote the stable length
$\tau(a)=\lim_{p\to\infty}d_e(1,a^p)/p$. For a geodesic
segment $U=(f_1,\ldots,f_k)$ write $f_j=g_je$ and for $c\in K_U$
put $c_j=g_j^{-1}cg_j$. We use
\begin{equation}\label{C:ann}
              \sum_{j=1}^k\tau(c_j)
                  \le C\bigl(\tau(c_1)+\tau(c_k)\bigr)
\end{equation}
with $C>1$ independent of $U,c$, by Theorem~\ref{A:area}.
There is a useful one-sided form. Write $v_0,\ldots,v_k$
for the vertices of $U$ in order. If $c\in K_U\cap D$ and
$v_0\in Z_D$, then
\begin{equation}\label{C:outward}
              \sum_{j=1}^k\tau(c_j)\le C\tau(c_k).
\end{equation}
Indeed, for $c\ne1$ the segment lies in $T_D$. If $f_1$ is
retained for $D$, the first term vanishes. Otherwise prepend
the edge at $v_0$ towards $Z_D^0$. It exists by the extra layer
in $Z_D$, is fixed by $c$, and has zero stable length for $c$.
Apply \eqref{C:ann} to this longer segment. The reverse assertion
also holds. If both outer vertices belong to $Z_D$, all terms
vanish by convexity.

\section{Thin hallways}\label{C:sec:hall}

Over a geodesic segment $U=(f_1,\ldots,f_k)$ as above, a hallway
is given by two ordinary points $x_j,y_j$ of each edge coset.
We use the segment $[x_j,y_j]$ in the ordinary free tree as the
$j$th row and put $L_j=d_{f_j}(x_j,y_j)$. The hallway is
$\rho$-thin if at $v_j$, $1\le j<k$, the images of $x_j,x_{j+1}$
are at distance at most $\rho$ in $X_{v_j}$, and similarly for
$y_j,y_{j+1}$. An end is called short if the images of its
two points at the outer vertex, $v_0$ or $v_k$, are at distance
at most $\rho$ there. Either short end can be designated for
omission from the right hand side of the next inequality. For
$k=1$ the two ends refer to the two incidences of the same row.
Let $\epsilon_-,\epsilon_+$ equal zero at the designated ends
and one at all other ends.

\begin{thm}\label{C:hall}
There is a constant $C>1$ independent of $k,\rho$ such that for
each $k\ge1$ and $\rho\ge0$ there is $b(k,\rho)$ for which every
$\rho$-thin hallway satisfies
\begin{equation}\label{C:bound}
 \boxed{\displaystyle
      \sum_{j=1}^k L_j\le
        C(\epsilon_- L_1+\epsilon_+ L_k)+b(k,\rho).}
\end{equation}
\end{thm}

The estimate includes endpoints at cones if lengths are measured
in the coned edge graphs, with a fixed change of constants.
Indeed, replace a cone endpoint by any ordinary neighbour and use
the uniform upper bounds for the incidence maps. In particular
there is no restriction on the ordinary distances across the turns
of the original hallway. We require the underlying path in
$T$ to be geodesic, as in the usual definition of an essential
hallway. If immediate reversals are allowed, one can repeat a
single row back and forth with zero errors. When the relative
edge metric is unbounded this precludes \eqref{C:bound} with $C$
independent of $k$. Section~\ref{C:sec:fill} deals with precisely
these reversals in a filling.

\subsection{Cuts in a row}
For the moment let $d$ be any of the relative metrics in an edge
coset at level zero. In its ordinary tree every segment between two points of
a peripheral coset lies in a bounded ordinary neighbourhood of
that coset. This follows from finite generation, by expanding a
word in subgroup generators. Consequently, for points $a,b,c$
in this order on an ordinary segment,
\begin{equation}\label{C:add}
            d(a,b)+d(b,c)\le d(a,c)+E
\end{equation}
with a uniform $E$ at level zero. In fact, expand a shortest
relative word from $a$ to $c$ in the tree. Some letter interval
contains $b$, and each such interval has uniformly bounded
relative diameter. This proves \eqref{C:add}. In particular the
sum over ordered subintervals with disjoint interiors is at most
the total distance plus a constant times the number of cuts.
In particular, for points $z_0,\ldots,z_q$ in order on a row, $q\ge1$,
\begin{equation}\label{C:partition}
 d(z_0,z_q)\le\sum_{i=1}^{q}d(z_{i-1},z_i)
               \le d(z_0,z_q)+(q-1)E .
\end{equation}
If $p$ is on the ordinary axis of $1\ne h\in A$, use \eqref{C:add}
on $[p,h^np]$ and divide by $n$ to obtain
\begin{equation}\label{C:axis}
                \tau(h)\le d_e(p,hp)\le\tau(h)+E .
\end{equation}

Call a hallway ordinarily matched with bound $s$ if, at every
turn, the two corresponding pairs are at ordinary distance at
most $s$ in the vertex coset. This is required only at the two
ends of the rows. We first establish two facts for such hallways.
In their proofs $O(1)$ can depend on $k,s$ and the bounds specified
for short ends.

\begin{lemma}\label{C:interpolate}
Any ordered cuts in one row of an ordinarily matched hallway
extend to ordered cuts in all rows, with a uniform ordinary
matching bound at the cuts. Cuts may coincide.
\end{lemma}
\begin{proof}
Write $w_j=x_j^{-1}y_j\in A$. The elements
$a_j=x_j^{-1}x_{j+1}$ and $b_j=y_j^{-1}y_{j+1}$ range over
finite subsets of $G$, since an ordinary incidence multiplies
on the right by $1$ or $t$. Fix their values and the traversal
directions. Put $r_1=1$, $r_{j+1}=r_ja_j$. After translation by
$x_1^{-1}$ the segment has edges $r_je$. We keep the notation $U$
for this segment. Choose one solution $(w_j^*)$ arising with
these data. The identities $w_j=a_jw_{j+1}b_j^{-1}$ give
\begin{equation}\label{C:difference}
 d=w_1(w_1^*)^{-1}\in K_U,\quad
 w_j=\psi_j(d)w_j^*,\qquad
 \psi_j\colon K_U\longrightarrow A,\quad h\longmapsto r_j^{-1}hr_j .
\end{equation}
There are only finitely many choices of the fixed data.

By Lemma~\ref{A:segments}, $K_U$ is free of finite rank. Fix a basis.
Each $\psi_j$ is an ordinary quasi-isometric embedding, since its
image is finitely generated in a free group. Let $[1,d]$ denote
the basis segment of $K_U$. For $h$ on this segment the points
$x_j\psi_j(h)$ in the original edge cosets have consecutive
increments $a_j$, since $x_j=x_1r_j$. They trace uniform
quasi-geodesics, up to bounded final corrections $w_j^*$.
We explain the order assertion. Project these sequences to
$[x_j,y_j]$. Their distances to the projections and the successive
steps are bounded. Any decrease of the projection coordinate
is bounded. Indeed on returning to the earlier coordinate, up
to one bounded step or the final correction, two image points
are at bounded distance. The lower quasi-isometry inequality
bounds the number of intervening steps. Replacing the coordinates
by successive maxima and prescribing the endpoints therefore
moves points a bounded ordinary distance. The resulting ordered
sequences have bounded gaps. For a given cut take a first index
reaching it in the prescribed row and use the same index in all
other rows. In the prescribed row keep the exact cut. Prescribe
the two endpoints separately on every row, even if their coordinates
coincide on the given row. If $d=1$, or if any row consists of a
point, all rows have bounded ordinary lengths by the increment
identities. The assertion then follows directly.
\end{proof}

\begin{lemma}\label{C:matched}
Inequality \eqref{C:bound} holds for ordinarily matched hallways
with the constant $C$ of \eqref{C:ann} and an additive constant
depending also on the ordinary matching bound.
\end{lemma}
\begin{proof}
First suppose no end is designated. We use the argument of
\cite[Lemma 3.9]{OAI} in the coordinates of \eqref{C:difference}.
Append at most one basis letter to the reduced word for $d\ne1$
so that the resulting word $h$ is cyclically reduced. In rank
one no letter is necessary. In higher rank avoid the inverse
of the last letter and the inverse of the first. The image
of the axis of $h$ by each $\psi_j$ is a uniform quasi-geodesic
through $1$ and stays at bounded ordinary distance from the axis
of $\psi_j(h)$. Thus \eqref{C:axis} and the bounded suffix changes
give $L_j=\tau(\psi_j(h))+O(1)$. Use \eqref{C:ann}. When $d=1$,
all lengths are bounded.

Suppose next that the left end is designated. As before a point
row bounds all ordinary lengths, so we may assume that each row is
nondegenerate. Lemma~\ref{C:local} bounds $d_{f_1,v_0}(x_1,y_1)$. Expand a shortest word in this
metric and freely reduce it. Each letter leaves at most one
interval, since cancellation deletes only prefixes and suffixes
of each reduced word substituted for a letter. Thus the first row splits into boundedly many intervals
each lying at bounded ordinary distance from a coset of an
induced subgroup or having bounded ordinary length. Extend the
cuts by Lemma~\ref{C:interpolate}. If the right end is designated
as well, do the same there, extending the new cuts within each
of the resulting pieces. The earlier conditions persist under
subdivision, since the entire letter interval is in the bounded
neighbourhood. All bounds are uniform for fixed data.

Consider one of the resulting hallways, using its own endpoints
in \eqref{C:difference}. If its first row has bounded ordinary
length, so do all the other rows, by the increment identities.
Otherwise there are ordinary offsets among finitely many
possibilities such that
\[
                         w_1=u^{-1}p v,\qquad p\in P,
                 \qquad P\in\ORPP_{f_1,v_0}.
\]
Indeed the two endpoints lie near the same left coset.
Impose the analogous condition at the other end if designated,
again disposing of the bounded ordinary case. Choose the
reference solution in \eqref{C:difference} with \emph{all} these
offsets and subgroups fixed at once. Then
$w_1(w_1^*)^{-1}\in u^{-1}Pu$, and similarly at the right end
when prescribed. In the normalized coordinates this puts $d$
in a member $D$ retained at $v_0$. If $d\ne1$ and both ends
were designated, the two labels coincide by malnormality.
All edges are then in $Z_D$. In each row $\psi_j(d)$ lies in
a fixed conjugate of a retained subgroup and has bounded
relative length. The conjugating elements here depend only on
the fixed data, including $r_j$ and the label determined by
$u^{-1}Pu$.

With just the left end designated the same conclusion holds
if $U\subseteq Z_D$. Otherwise $K_U\cap D$ is cyclic, since
it fixes a vertex outside $Z_D$. The nontrivial elements $d$
are powers in this fixed cyclic group, so in each row their
images have a common axis. By \eqref{C:axis},
$L_j=\tau(\psi_j(d))+O(1)$. Apply \eqref{C:outward}. The case
$d=1$ is immediate, and we may reverse the hallway. Sum over
the pieces using the triangle inequality on the left and
\eqref{C:add} at each end which is counted. Only the additive
constant changes.
\end{proof}

\subsection{Ordinary matches at a turn}

We need the following comparison at each incidence. All geodesics
in a vertex group in this subsection and in the polygon argument
are in its relative Cayley graph. Its distances between ordinary
points will be called vertex distances. They are comparable with
the coned graph distances. We parametrize ordinary rows and
geodesics by their intervals of edge length, including real points.
For a real parameter in an ordinary row we may take the image of
either nearest vertex at a cost bounded independently of the row.

\begin{lemma}\label{C:track}
Let $I=[x,y]$ be an ordinary row in $f$ and $\gamma$ a geodesic
joining the images of its ends at $v$. There is an increasing
homeomorphism from the parameter interval of $I$ onto that of
$\gamma$ such that corresponding points have uniformly bounded
vertex distance. Moreover, each vertex of $\gamma$ is at uniformly
bounded \emph{ordinary} distance from the image of a vertex of $I$.
\end{lemma}
\begin{proof}
Use the full induced list $\ORPP_{f,v}$. In the free tree consider
the translates of the convex hulls of the limit sets of its
members. Each hull lies in a bounded ordinary neighbourhood of
the corresponding coset, and distinct translates with distinct
cosets overlap in uniformly bounded length. Indeed a finitely
generated subgroup acts cocompactly on its hull, so only finitely
many translates pass through a point. Translate a long overlap
to the identity and use local finiteness. A common ray would
give infinitely many pairs of elements of the two cosets at
bounded ordinary distance. Two pairs with the same difference
give a nontrivial intersection of the two conjugate subgroups,
contrary to malnormality.

Choose an integer $R$ greater than the overlap bound. From each
intersection of $I$ with a hull of length greater than $2R$
remove $R$ edges at both ends. The remaining intervals are disjoint.
Replace each by two bounded ordinary paths to the corresponding
coset and a peripheral letter between them, omitting a trivial
letter. Keep all other edges. The result is a uniform
quasi-geodesic in the induced relative metric. To see this,
take a subinterval between vertices surviving the replacements.
Expanding a shortest relative word and freely reducing partitions
the subinterval into at most its relative length many letter
intervals. Apart from bounded ends, each peripheral letter
interval lies in its own hull, since its endpoints before
reduction belong to the coset. Except for at most $R$ more edges
at each end that part was replaced in a single operation.
Consequently each letter interval accounts for bounded length
of the new path. A subpath starting or ending inside a replacement
can be extended to include that entire replacement at a uniformly
bounded cost.

Map the new path to the relative graph at $v$ using the ordinary
words and the two attaching paths with a single peripheral letter
between them. By Lemma~\ref{C:local} this is a uniform
quasi-geodesic. Each hull contributes at most one replacement. Different
peripheral letters therefore use distinct peripheral cosets, by
injectivity on cones. We read all attaching paths in the ordinary
alphabet, even for generators lying in peripheral subgroups. Thus it has no
backtracking, and every vertex is a phase vertex, that is, it
is not interior to a peripheral component. Every such vertex is
ordinarily close to the image of a surviving row vertex, since
the attaching paths have bounded ordinary length. Comparing this
path with $\gamma$ by \cite[Theorem 3.23(1)]{Osin} gives the second
assertion.

For the first assertion, points of each replaced interval have
images within bounded vertex distance of its replacement, since
the whole interval lies close to the coset. Following the
quasi-geodesic in order and projecting to $\gamma$ gives ordered
parameters up to bounded error. More explicitly, by stability of
quasi-geodesics the projections move in bounded steps and have
bounded reversals, by the return argument of
Lemma~\ref{C:interpolate}. Use successive maxima with prescribed
endpoints, interpolating over the ordinary edges and the replaced
intervals. This gives a continuous nondecreasing surjection
onto the parameter interval $[0,l]$ of $\gamma$. For $l>0$
take its convex combination with the linear parametrization,
giving the latter coefficient $1/(1+l)$. This changes values by
at most one and makes the map strictly increasing. For $l=0$
the ordinary row is a point by injectivity.
\end{proof}

Two geodesics with corresponding ends at distance at most $\rho$
have an increasing matching with error bounded in terms of $\rho$
and the hyperbolicity constant, provided neither is a point.
Indeed use proportional arclengths and thin quadrilaterals.
The lengths differ by at most $2\rho$ and corresponding
arclengths differ by at most $2\rho$. The same assertion applies
with the order reversed when the ends correspond in reverse order.

\begin{lemma}\label{C:turn}
Suppose two consecutive rows of a $\rho$-thin hallway meet at $v$.
Partition the first ordinary row into $p$ successive intervals.
In each interval one may keep a subinterval or discard the
interval altogether, so that the following hold.
\begin{enumerate}
\item Each discarded interval or trimmed end has bounded length
in the metric induced from $v$.
\item The kept intervals have disjoint ordered partners on the
second row. Corresponding pairs of endpoints are at bounded
ordinary distance at $v$.
\item Each gap on the second row, including the two end gaps,
has bounded length in the metric induced from $v$.
\end{enumerate}
The bounds depend only on $p,\rho$ and the fixed local data.
\end{lemma}
\begin{proof}
Use Lemma~\ref{C:track} to work on the two geodesics. If one is
a point the assertion follows by discarding everything.
For any vertex on the first geodesic sufficiently far from its
ends there is a vertex of the second within bounded ordinary
distance. Indeed complete the quadrilateral by geodesics of
length at most $\rho$ and use \cite[Corollary 3.33]{Osin}.
The two short sides are excluded by depth. Lift both vertices
to ordinary row vertices using the second assertion of
Lemma~\ref{C:track}. Their parameters on the geodesics under the
first assertion differ by a bounded amount from the chosen
coordinates and their proportional matches. This follows from
the triangle inequality on the geodesics. Thus there is a
constant $a=a(\rho)\ge1+\rho$ such that at any first coordinate
at distance at least $a$ from the ends we obtain an ordinary
match with both coordinate errors at most $a$, increasing $a$
to allow for rounding.

Carry the partition to the first geodesic. Discard intervals of
length at most $10a+4\rho$. In each remaining interval choose
coordinates $3a+2\rho$ from its two ends and take the ordinary
matches just constructed. Both choices lie in the prescribed
interval after lifting. The chosen coordinates in one such interval differ by more
than $4a$. Proportional matching changes this difference by at most
$2\rho$, and lifting costs at most $2a$ more. The remaining gap
exceeds $2a-2\rho>0$. Coordinates in distinct intervals are even
farther apart, so the order is preserved on both sides. The omitted lengths on the first geodesic are
bounded in terms of $p,\rho$, so the same is true of the gaps
on the second. Lemmas~\ref{C:local} and~\ref{C:track} convert these
bounds to the two induced metrics.
\end{proof}

\begin{proof}[Proof of Theorem~\ref{C:hall}]
We partition the rows into a bounded number of ordinarily matched
hallways on subsegments. Each end created in the interior is short
at its outer vertex, with a possibly increased bound. Here and in
this proof all bounds may depend on $k,\rho$.

Begin with the first row. Suppose the construction has reached
row $j$. Apply Lemma~\ref{C:turn} to the partition of this row by
the hallways that reach it. In each such hallway propagate the
cuts on its last row back through all its rows by
Lemma~\ref{C:interpolate}. End the discarded pieces at $v_j$.
Extend each kept piece by its partner on row $j+1$. The gaps
on row $j+1$ begin new one-row hallways, short at $v_j$.
All partitions are in order, and the new ordinary matching
bounds are uniform. A previously short end stays bounded on
subdivision by \eqref{C:add} for its induced metric and
Lemma~\ref{C:local}. From $p$ active intervals we get at most $p$
extensions and $p+1$ gaps. A point row counts as one degenerate
interval. It may terminate at a turn and be followed by a new
gap. Continuing a point interval by an ordinary match need not
be possible.

Apply Lemma~\ref{C:matched} to every resulting hallway, designating
all the new interior ends and the portions of the original ends
designated in the statement. Each original row is partitioned,
and the portions of each end which is counted have disjoint
interiors. Sum as in the last paragraph of Lemma~\ref{C:matched}.
This proves \eqref{C:bound} with the same $C$.
\end{proof}

\subsection{A consequence for a middle row}
Fix $m\ge1$ and take a hallway with indices $[-a,b]$,
$0\le a,b\le m$. Require the left end to be short if $a<m$
and the right end to be short if $b<m$. Put $L_j=0$ for missing
indices. For $1\le i\le m$ apply \eqref{C:bound} on the intersection
with $[-i,i]$, omitting just those ends at which the interval
has been shortened. With $S_i=\sum_{j=-i}^i L_j$ this gives
\[
 S_i\le C(S_i-S_{i-1})+B,\qquad
 B=\max_{1\le k\le2m+1}b(k,\rho).
\]
Put $\theta=1-1/C$. Iteration, followed by the inequality at $m$,
gives
\begin{equation}\label{C:middle}
                L_0\le C\theta^m(L_{-m}+L_m)+B .
\end{equation}
Indeed $S_0\le\theta^m S_m+(1-\theta^m)B$.
In particular for every $\lambda>1$ and all sufficiently large
$m$, every $\rho$-thin hallway on $[-m,m]$ of sufficiently large
girth $L_0$ in the retained metric satisfies
$\max(L_{-m},L_m)\ge\lambda L_0$. The threshold for the girth
may depend on $m$ and $\rho$. The independence of $C$ from $m$
is essential here.

\section{Pairing intervals in a polygon}\label{C:sec:polygon}

We use the following form of the isoperimetric characterization
of hyperbolicity \cite[Proposition 3.1]{Bow}. A connected graph is
hyperbolic if and only if every closed edge path of length $n$
can be filled with at most $Kn$ faces of perimeter at most $h$,
for some fixed $K,h$. Here we allow subdivision into discs,
cancellation of inverse edges and constant edges. Equivalently
one attaches cells along all closed paths of uniformly bounded
length. It suffices to treat simple circuits, since a path with a
repeated vertex splits into shorter closed paths. No local
finiteness hypothesis occurs in this criterion. Parallel edges
in a relative Cayley graph cause no difficulty. Identifying
them preserves vertex distances, and one recovers any choice of
edges in a boundary path at a cost of at most one bigon per edge.

\begin{lemma}\label{C:polygon}
In a fixed hyperbolic graph let a polygon have $p$ sides
which are geodesic edge paths. There is a collection of $O(p)$ pairs of
subintervals of distinct sides with the following properties.
The intervals have disjoint interiors on each side. Paired
intervals correspond in opposite boundary orders by homeomorphisms
with uniformly bounded distance between corresponding points.
The total unpaired length is $O(p)$. The constants are independent
of $p$ and of the lengths of the sides.
\end{lemma}
\begin{proof}
Treat the polygon as an abstract disc, even when images of its
sides overlap. Omit constant sides. Fix a large integer $M$ to
be chosen below. Draw a maximal collection of disjoint chords
with distinct endpoints at interior vertices of different sides,
requiring the images of their endpoints to have distance at most
$M$. Chords do not cross. For each pair of sides joined by chords
keep the two extreme chords, or the only chord if there is just
one. There are $O(p)$ chords left. Indeed on shrinking each side
to a vertex and keeping one edge per pair one obtains a simple
outerplanar graph. Between the extreme chords for a pair there
are only chords of that pair, since a chord endpoint is used at
most once. The two intervals between the extreme chords form a
pair as required, by the geodesic comparison preceding
Lemma~\ref{C:turn}. A single chord gives no paired interval.

Map each remaining chord to a geodesic of length at most $M$.
Cut along the chords and set aside the regions between extreme
chords. The remaining regions have in total $O(p)$ boundary arcs
from the original sides and $O(p)$ connecting paths of length
at most $M$. Each original side occurs in at most one interval
in a given region, since a chord issuing from that side separates
the portions on its two sides. Trim one edge from both ends of
each arc, or the whole arc if shorter, adding these edges to
the connecting paths. In each remaining region the trimmed arcs
are pairwise at distance greater than $M$ on vertices. Otherwise
one could insert a further chord in the original collection.
The removed parallel chords all lie in the regions set aside.

We prove the required bound on the total length of the trimmed
arcs. Fix a region, write $N$ for this length in the region and
$P$ for the remaining perimeter. Use filling constants $K,h$
as above for the ambient graph. Choose $R>2Kh^2+1$ and
$M>2R+2h+2$. For each oriented trimmed arc $\gamma$ with
initial vertex $p_\gamma$ define two functions on the vertex
set $V$ of the graph by
\[
 s_\gamma\colon V\to\ORR,\quad s_\gamma(x)=d(p_\gamma,x),
 \qquad
 \phi_\gamma\colon V\to[0,1],\quad
 \phi_\gamma(x)=\max(0,1-d(x,\gamma)/R).
\]
Write $\vec E$ for the set of directed edges. Define
$\omega\colon\vec E\to\ORR$ by
\[
 \omega(x,y)=\sum_\gamma
 \frac{\phi_\gamma(x)+\phi_\gamma(y)}2
                    (s_\gamma(y)-s_\gamma(x)).
\]
It is antisymmetric, has absolute value at most one and equals
one on each edge of a trimmed arc in boundary order. On a closed
path of length at most $h$ at most one summand can occur.
Subtracting from its coefficient the value of $\phi_\gamma$ at
the starting point leaves the sum around the path unchanged, since
the differences of $s_\gamma$ telescope. The oscillation of
$\phi_\gamma$ is at most $h/R$ there. The absolute value of the
sum is therefore at most $h^2/R$.
Summing over a filling of this region gives
\[
             N-P\le (Kh^2/R)(N+P),\qquad N\le3P .
\]
The sum of the $P$ is $O((M+1)p)$. This proves the lemma.
\end{proof}

\section{A linear isoperimetric inequality}\label{C:sec:fill}

\subsection{Summing over intervals}
We first show how to sum \eqref{C:bound} over a collection of
hallways of bounded length. Consider a finite collection of
ordinary rows. A row in an edge coset has two sides corresponding
to the two incidences of that edge. Suppose that the two sides of
each row are partitioned separately into finitely many intervals.
We impose the following conditions.
\begin{enumerate}
\item Each interval is either terminal or paired by a homeomorphism
with an interval of another row on the side of a common vertex.
The two rows in a pair lie over different edges of $T$.
Each pairing in the reverse direction uses the inverse homeomorphism.
\item At the common vertex the images of corresponding points of
paired intervals are at uniformly bounded vertex distance.
The image of each terminal interval has uniformly bounded vertex
diameter at the corresponding incidence.
\end{enumerate}
As before, images of nonintegral points may be taken at a nearest
ordinary vertex. Write $P$ for the number of rows plus the total
number of intervals on their two sides, and $W$ for the sum of
their lengths in the retained metrics, counting each row once.

\begin{prop}\label{C:summation}
There is a constant $K_0$ depending only on the bounds above
and on the fixed local data such that $W\le K_0P$.
\end{prop}
\begin{proof}
Use two oriented copies of each row, the orientation specifying
the outgoing side. A paired interval on this side maps to its
partner with the common incidence as incoming side. Continuing
in this way always gives a geodesic in $T$, since successive
edges are distinct. Point rows have zero weight and may be
omitted.

Fix an integer $s>2C$, with $C$ as in \eqref{C:bound}. We construct
hallways occupying consecutive positions among $0,\ldots,s-1$.
At position zero start with every oriented row. To move to the
next position subdivide the current intervals at the outgoing
division points. Extend each paired part across its pairing
and end each terminal part. Propagate each cut back through the
earlier rows of its own hallway by the inverse homeomorphisms.
At the next position also start a new hallway on every interval
terminal on the incoming side.

At each position the intervals partition every oriented row,
up to endpoints. Indeed the images of paired intervals cover
precisely the incoming paired intervals once, and the new starts
fill the complement. Subdivision at earlier positions preserves
this assertion. At any step each outgoing division point cuts
at most one current interval in its interior. Cutting a hallway,
however many earlier positions it crosses, increases the number
of hallways by only one. There are at most $P$ new starts per
step. The final number of hallways is therefore $O(sP)$.

Take the one-sided endpoint values and round by a fixed monotone
rule on each row. The resulting hallways satisfy \eqref{C:bound}
with one uniform thinness bound $\rho_0$. Designate the first end
if the hallway starts after position zero and the last end if it
ends before position $s-1$. The terminal diameter bound ensures
that these ends are short, even after subdivision. By the triangle
inequality each position contributes at least $2W$ to the sum
on the left. By \eqref{C:partition} each of the two extreme positions
costs at most $2W+O_s(P)$ before multiplication by $C$. The
additive errors are bounded by the number of hallways times
$\max_{1\le j\le s} b(j,\rho_0)$. Thus
\[
                         2sW\le4CW+O_s(P).
\]
Since $s>2C$ was fixed independently of $P,W$, this proves the
assertion.
\end{proof}

For any hallway with $k$ rows let $\delta_j$ be the sum of the two
vertex distances between corresponding endpoint images at the turn
between rows $j,j+1$, $1\le j<k$. Write $E_-,E_+$ for the vertex
distances between the two endpoint images at the first and last
outer vertices, respectively.

\begin{cor}\label{C:linearcor}
There is a constant $K_1$ such that every hallway over a geodesic
segment satisfies
\begin{equation}\label{C:linearhall}
 \sum_{j=1}^k L_j\le
 K_1\left(k+E_-+E_++\sum_{j=1}^{k-1}\delta_j\right).
\end{equation}
Consequently in Theorem~\ref{C:hall} one can take
$b(k,\rho)=O(k(1+\rho))$ after a fixed change in the multiplicative
constant.
\end{cor}
\begin{proof}
At each turn take the two geodesics of Lemma~\ref{C:track} and
join their corresponding endpoints by geodesics of total length
$\delta_j$. Count each edge of these joining paths as a separate
side. Use the chord construction in the proof of
Lemma~\ref{C:polygon}. Each chord ends at interior vertices of
two distinct sides. The joining sides have no interior vertices,
so only the two row sides can be paired.
Subdivide unpaired portions into intervals of length at most one.
At each outer incidence do this for the whole geodesic. Pull
back the partitions by Lemma~\ref{C:track}, declaring the unpaired
portions terminal. The bounds on paired points and terminal
diameters are uniform and the number of intervals is
$O(k+E_-+E_++\sum_j\delta_j)$. Proposition~\ref{C:summation}
gives \eqref{C:linearhall}. For a $\rho$-thin hallway we have
$\delta_j\le2\rho$ and each designated outer distance is at
most $\rho$. Bound each other outer distance by a fixed multiple
of its retained row length using the upper incidence inequality.
\end{proof}

\subsection{The graph over the tree}
Take the disjoint union of the graphs $X_v$. For each edge
$f=[u,v]$ of $T$ and every vertex $a$ of $X_f$ add one
edge from $i_{f,u}(a)$ to $i_{f,v}(a)$. Call it the crossing
with parameter $a$. Denote the resulting graph by $X$ and let
$\pi\colon X\to T$ collapse vertex graphs to vertices and map
crossings isometrically onto their edges. The map is equivariant
and $1$-Lipschitz. The cones and crossings with a given label
$D$ form a subtree $S_D$ mapping isometrically onto $Z_D$.
Indeed there is one cone at each retained vertex and one
crossing at each retained edge for $D$, and the projection gives
the lower distance bound. In particular $S_D$ is isometrically
embedded for the metric of $X$.

\begin{prop}\label{C:hyperbolic}
The graph $X$ is hyperbolic.
\end{prop}
\begin{proof}
Let a closed path of length $n$ in $X$ be given. Replace each
crossing at a cone by a crossing at an ordinary neighbour of
its parameter and the two incidence images of the spoke.
Each replacement costs one face of bounded perimeter. The
length is now $O(n)$ and we pair the ordinary crossings.

\subsection*{Choice of pairs}
In an abstract disc bounded by the path, pair occurrences of
crossings of the same actual edge of $T$ in opposite directions
by nonintersecting bands. Such a pairing exists by successively
removing inverse pairs in the projected closed walk in $T$.
A band with parameters $x,y$ over $f$ has the ordinary row
$[x,y]$ in the free tree of $f$. The two sides of the band
belong to the two vertex groups at $f$. Among all pairings
minimize the sum of the \emph{ordinary} lengths of the rows.
Only finitely many pairings occur.

Every complementary region is over one vertex $v$ of $T$.
Two bands bordering that region over the same actual edge $f$
have the following property. Their ordinary rows, oriented
around the region, traverse no common ordinary edge in opposite
directions. Indeed let their endpoints in boundary order be
$a,b$ and $c,d$. The other pairing joins $a$ to $d$ and $b$
to $c$ and is possible inside the two bands and the common
region. Directions of crossings are opposite at each new pair,
since the region is on the same side of $f$ for both bands.
If $[a,b]$ and $[c,d]$ traverse an edge oppositely, joining
at its two endpoints gives
\[
 d_{\rm ord}(a,d)+d_{\rm ord}(b,c)
       \le d_{\rm ord}(a,b)+d_{\rm ord}(c,d)-2,
\]
where $d_{\rm ord}$ is ordinary tree distance. This contradicts
minimality.

\subsection*{Intervals on the bands}
For this step represent each side of a band by a relative
geodesic at $v$ between the images of its endpoints. Parametrize
it over the ordinary row by Lemma~\ref{C:track}. Replace consecutive
spokes of the original boundary through a cone by one peripheral
edge, deleting a return to the same point. Treat each remaining
ordinary or peripheral boundary edge as a separate side. The
polygons so obtained have $O(n)$ sides in total. These geodesics
will only be used to partition the rows. Each relative
vertex graph has fixed hyperbolicity and filling constants
by Lemma~\ref{C:local}, since the coned and relative metrics are
uniformly comparable on ordinary vertices.

Apply Lemma~\ref{C:polygon} in every region. Transfer the interval
pairings to the ordinary rows by the parametrizations. Matched
points have images at bounded vertex distance. Subdivide unpaired
portions on the geodesic sides into intervals of length at most
one, and do the same with portions paired to original boundary
edges, whose lengths are uniformly bounded. There are $O(n)$
such intervals. Declare these intervals terminal on this side
of the band. More precisely their two endpoints have bounded distance
at the incident vertex, and this holds for every subinterval.

We also declare both intervals of a pair terminal when their bands
lie over the same $f$. To verify the required bound, denote the endpoints
of the paired portions in boundary order by $a,b$ and $c,d$,
rounding to ordinary vertices in order. We have
\[
                  d_{f,v}(a,d)+d_{f,v}(b,c)=O(1)
\]
by Lemma~\ref{C:local}. In the closed ordinary tree walk
$[a,b][b,c][c,d][d,a]$, each edge of $[a,b]$ must be traversed
in reverse on $[b,c]$ or $[d,a]$, by minimality above. Each of
these two intersections with $[a,b]$ is an interval. By
\eqref{C:add} each has bounded induced length. They cover $[a,b]$,
so it has bounded induced length as well, and likewise $[c,d]$.
This implies the required vertex bounds even after subdivision.
Rounding altered all vertex distances by a bounded amount.

There are now $O(n)$ intervals over the two sides of all the
bands. On each side of a row we either stop on an interval or
have a homeomorphism onto an interval of another row over a
different edge at that vertex. These homeomorphisms are paired
with their inverses. Passing to the other side of a band keeps
the same ordinary parameter. Thus continuing in either direction
gives a geodesic in $T$ for as long as the continuation is defined.

We have obtained the partitions required in
Proposition~\ref{C:summation}, with $P=O(n)$.
Consequently the sum $W$ of the retained lengths of all bands
is $O(n)$.

\subsection*{Filling}
For each band over $f$ with parameters $x,y$ take a shortest
path in $X_f$ between these parameters and use its incidence images
on the two sides,
in place of the auxiliary geodesics. The path has length at
most $2d_f(x,y)$. Each step gives a face with two crossings
and two incidence paths of uniformly bounded lengths.
A constant path gives a cancellation. The remaining boundary
paths in the vertex graphs have total length $O(n+W)$ by
the upper incidence bounds. Each vertex graph admits a uniform
linear filling by Lemma~\ref{C:local} and \cite[Proposition 3.1]{Bow}.
This gives a filling of the original path with $O(n)$ faces of
bounded perimeter. The same criterion proves hyperbolicity of $X$.
\end{proof}

\section{Collapse and fineness}\label{C:sec:fine}

Collapse every $S_D$ to a separate vertex, keeping all other
edges. Denote the quotient graph by $Y$ and the quotient map
by $q\colon X\to Y$. Each $S_D$ is uniformly quasiconvex by
isometric embedding and thin bigons. Adding an edge between
every two vertices of each $S_D$ gives a hyperbolic graph by
\cite[Proposition 2.6]{KR}. This graph maps quasi-isometrically
onto $Y$. A path in $Y$ lifts with at most one added edge at
each visit to a collapsed vertex, including at most two endpoint
corrections. Thus $Y$ is hyperbolic.

To prove fineness we bound first
the lengths of the parts of a circuit removed by $q$, and then
the ordinary distances between the two neighbours used at each
collapsed vertex. In both arguments the following observation
replaces the lower incidence inequality for retained edge graphs.

\begin{lemma}\label{C:back}
Suppose a path of length at most $s$ in $X$ has both endpoints
in $X_v$, where $s$ is an integer. They can be joined in $X_v(s)$
by a path of length bounded in terms of $s$. If the given path
avoids $S_D$, a replacement can be chosen to avoid the cone
labelled $D$ whenever present.
\end{lemma}
\begin{proof}
We use a local consequence of fineness. In $X_v(r)$ two ordinary
neighbours of a cone joined by a path of length at most $l$
avoiding that cone have ordinary distance bounded in terms of
$r,l$. For distinct neighbours take a simple bypass and add the
two spokes. The result is a simple circuit. Normalize the first
spoke by translation and use fineness and the finite list of
representatives. This also proves uniformity over translates.

Replace each crossing at a cone by an ordinary crossing and two
images of a spoke as in Proposition~\ref{C:hyperbolic}. These
paths use no other cone label. There are at most $s$ crossings.
Use only ordinary crossings from now on. At a given stage all
vertex paths lie in graphs of a common level $r$, initially zero.
If there is backtracking in $T$, take consecutive opposite
crossings over $f$ with parameters $p,q$, near vertex $u$ and
far vertex $w$. Let $l$ bound the current path length.
The intervening path in $X_w(r)$ gives a bound in terms of
$r,l$ for the length of a geodesic from $p$ to $q$ in
$X_{f,w}(r)$ by Lemma~\ref{C:local}. By \eqref{C:nested} this
geodesic lies in $X_f(r+1)$ and can be mapped to $X_u(r+1)$.
This removes the two crossings. All unaffected paths are kept
at the new level.

For the avoidance assertion suppose that this geodesic uses the
cone of label $D$. Let $p',q'$ be its neighbours on the geodesic.
Map the portions from $p$ to $p'$ and from $q'$ to $q$ to
$X_w(r)$. These paths, the original intervening path and the
two ordinary attaching paths join two neighbours of the far
cone of label $D$ without using it. Indeed no other cone maps
to this one, and the original vertex path avoids $D$ by induction.
The local observation bounds the ordinary distance between
these neighbours. On undoing the attaching paths it bounds the
ordinary distance between the images of $p',q'$. Injectivity of
each of the two ordinary edge homomorphisms and finiteness of
ordinary balls bound the ordinary distance from $p'$ to $q'$
in $f$. Replace the two spokes by this ordinary path before
mapping to the near side. This introduces no cone of label $D$.

At each step length is bounded by a function of $r,l$, the level
increases by one, and two crossings disappear. This proves the
lemma. The same reductions for endpoints over different vertices
leave crossings over the geodesic joining their projections.
\end{proof}

\subsection{Pairs of distinct cones}
We need the following assertion for every fixed enlargement.
It is important to allow all pairs of labels at that level in
taking a minimum.

\begin{lemma}\label{C:pairs}
Fix $r,d\ge0$. There is a bound on the length of a segment of
$Z_D(r)\cap Z_E(r)$, $D\ne E$, on each edge $f$ of which the
two cones have distance at most $d$ in $X_f(r)$.
\end{lemma}
\begin{proof}
Fix $r$. Since distances between vertices are integers, if the
assertion fails we may choose the least integer $d$ for which
the lengths of such segments are unbounded as $D,E$ vary.
Distinct cones are at distance at least two. By minimality of
$d$ there is an integer $R$ bounding the lengths of the segments
in the statement for $d-1$, uniformly over all pairs of distinct
labels at level $r$. Choose a sequence of segments for $d$ whose
lengths tend to infinity. On each segment take shortest paths between the two
cones in the successive edge graphs. In a common vertex graph the images of consecutive
paths have the same endpoints, bounded lengths, and neither
visits any cone twice. This uses just injectivity on cones and
the upper incidence bounds.

In the middle thirds of the segments, ordinary distances across
all interior cones of these shortest paths are uniformly bounded.
Otherwise, after passing to a subsequence, choose in the middle
third of each segment an edge and on its shortest path an
interior cone across which the ordinary distance tends to
infinity. Denote its label by $F$, allowing $F$ to vary with
the segment. In the common vertex graph with the next edge the
distances across $F$ still tend to infinity by ordinary properness of the incidence
and bounded attaching paths. If the next path missed $F$, the
two paths would give a bounded bypass of $F$, contradicting the
local observation in Lemma~\ref{C:back}. When both visit $F$,
their two entering neighbours are joined avoiding $F$ via
the common initial endpoint. The two exiting neighbours have
the same property via the final endpoint. Hence the respective
ordinary distances are bounded. The jump on the next path in
its edge group must therefore tend to infinity too, by the
ordinary Lipschitz bound on the incidence.

For every sufficiently long segment the chosen edge has at
least $R$ successors. Repeating the argument $R$ times, we obtain
$R+1$ consecutive edges such that all the corresponding shortest
paths pass through an interior cone with the same label $F$. On each of these edges the subpath from $D$ to $F$
has length at most $d-1$. Thus these edges form a segment in
$Z_D(r)\cap Z_F(r)$ of length greater than $R$, a contradiction.

It follows that the oriented edges on the middle thirds together
with their ordered pairs of labels have only finitely many
$G$-orbits. Normalize the first ordinary vertex of a shortest
path. All subsequent ordinary steps and all jumps at interior
cones have finitely many possibilities. The two endpoint
spokes have finitely many choices as well. A repeated orbit
on a sufficiently long middle third gives an element moving
one edge to a different edge and normalizing both labels.
This contradicts $N_G(D)\cap N_G(E)=D\cap E=1$.
\end{proof}

\subsection{Hallways bounded by cones}
We record a further consequence, although we do not need it for
the projection argument. A hallway is cone-bounded if its endpoints
in each $X_{f_j}$ are cones with the same two labels throughout
the hallway. The length of row $j$ here is their distance in
$X_{f_j}$.

\begin{cor}\label{C:strict}
For every $\lambda>1$ there exists $m_0$ such that every
cone-bounded hallway on $[-m,m]$ with $m\ge m_0$ satisfies
\[
                 \max(L_{-m},L_m)\ge\lambda L_0 .
\]
There is no lower bound on the girth.
\end{cor}
\begin{proof}
Take distinct labels, since otherwise the assertion is immediate.
The images of corresponding cone endpoints at each turn coincide.
Theorem~\ref{C:hall}, applied after replacing cones by ordinary
neighbours, gives a constant $C'>1$ independent of the number
of rows. On any interval $[i,j]$ of at most $4l+1$ rows we have
\[
              \sum_{h=i}^j L_h\le C'(L_i+L_j)+B_l
\]
with $B_l$ depending only on $l$ and the fixed data. Put
$\eta=1-1/C'$. For $l\le a,b\le 2l$ apply the recurrence
preceding \eqref{C:middle} by removing the two extreme rows
$l$ times from $[i-a,i+b]$. The remaining interval contains $i$,
so
\[
               L_i\le C'\eta^l(L_{i-a}+L_{i+b})+B_l .
\]
Fix $l$ with $2\lambda C'\eta^l<1/2$.

Suppose the inequality fails for some $m\ge l$. Choose $i$ with
\[
                 M=\max_{-m+l\le h\le m-l}L_h=L_i .
\]
Both endpoint values are less than $\lambda L_0\le\lambda M$.
If $i+m\le2l$ take $a=i+m$, and otherwise take $a=l$.
If $m-i\le2l$ take $b=m-i$, and otherwise take $b=l$.
Then $l\le a,b\le2l$, and each of $i-a,i+b$ is either an
endpoint or belongs to the interval defining $M$. It follows that
\[
               M\le2\lambda C'\eta^l M+B_l,\qquad M\le2B_l.
\]
Lemma~\ref{C:pairs} at level zero bounds the length $2(m-l)+1$
of the central segment. Hence $m$ is bounded.
\end{proof}

\subsection{Projections between the subtrees}
\begin{lemma}\label{C:projection}
For each $D$ choose a nearest vertex projection
$P_D\colon V(X)\to V(S_D)$. The sets $P_D(V(S_E))$ have
uniformly bounded diameter for $D\ne E$.
\end{lemma}
\begin{proof}
Let $x,y\in S_E$ be vertices, $p=P_D(x)$, $q=P_D(y)$.
Use geodesics $[p,q]$ in $S_D$ and $[x,y]$ in $S_E$.
By Proposition~\ref{C:hyperbolic} a vertex of $[p,q]$ is within
a fixed integer $a$ of a vertex of one of the other three
sides of the geodesic quadrilateral. If $z\in[p,q]$ is that
close to $[x,p]$, then
\[
        d_X(x,z)+d_X(z,p)\le d_X(x,p)+2a .
\]
By the choice of $p$ this gives $d_X(z,p)\le2a$. Similarly
at $q$. Thus after trimming bounded ends the whole remaining
part lies within $a$ of $[x,y]$ on vertices. This argument
also shows that $P_D$ moves the endpoints of any single edge
to points at uniformly bounded distance, by using that edge
as the opposite side.

The two chosen sides project isometrically to segments in $T$.
If $d_X(p,q)$ were arbitrarily large, their projections would
therefore have arbitrarily long common subsegments. Indeed the
ends of the trimmed segment project within $a$ of the opposite
segment, and in a tree one need only trim at most $a$ more at
either end. At each vertex $v$ in this common part the two
cones are within $2a$ in $X$, since one can move at most $a$
along $S_E$ to align the projections. By Lemma~\ref{C:back}
their distance in $X_v(2a)$ is bounded. For a common edge $f$
at $v$ use Lemma~\ref{C:local} in $X_{f,v}(2a)$ and then
\eqref{C:nested}. The two cones have bounded distance in
$X_f(2a+1)$. This contradicts Lemma~\ref{C:pairs} at the single
fixed level $2a+1$.
\end{proof}

\subsection{Lifts of circuits}
Let a simple circuit of $n$ edges in $Y$ be given. Lift it
to $X$ by inserting at each collapsed vertex the segment of its
tree between the endpoints prescribed by the two spokes.
For an inserted segment in $S_D$ apply $P_D$ to the successive
endpoints along the complementary path. The endpoints of each
original edge have projections at uniformly bounded distance.
The endpoints of every other inserted segment have this property
by Lemma~\ref{C:projection}, since a simple circuit visits a given
collapsed vertex only once. The length of the segment in $S_D$
is thus $O(n)$. The whole lift has length $O(n^2+n)$. At each
visit the two ordinary neighbours of $S_D$ are joined by a
path of this bounded length avoiding $S_D$.

\begin{lemma}\label{C:exit}
Let $x,y$ be ordinary neighbours of $S_D$ joined in $X\setminus S_D$
by a path of length at most $s$. Their ordinary distance in $G$
for the generators of $H$ and $t$ is bounded in terms of $s$.
\end{lemma}
\begin{proof}
Replace cone crossings and remove backtracking with avoidance as
in Lemma~\ref{C:back}. The remaining crossings follow the segment
from $\pi(x)$ to $\pi(y)$ in $Z_D$. We have a path of bounded
length at bounded level $r$, avoiding the label $D$. If no
crossing remains use the local observation of Lemma~\ref{C:back}.

Otherwise let $p$ be the first crossing parameter over the edge
$f=[u,w]$ starting at $u=\pi(x)$. The initial path and the spoke
at $x$ bound the distance in $X_u(r)$ from the cone of label
$D$ to the image of $p$. In $X_{f,u}(r)$ take a geodesic from
that cone to $p$. It has bounded length by Lemma~\ref{C:local}.
Write $c$ for its first ordinary vertex. Its tail from $c$ to
$p$ avoids $D$. Map this tail to the near side. The initial
path, the image of the tail traversed backwards and the ordinary
attachment at $c$ join $x$ to a neighbour $x'$ of the near
cone avoiding $D$. Thus $x,x'$ are at bounded ordinary distance.
The attachments and the ordinary crossing at $c$ put $x'$ at
bounded ordinary distance in $G$ from a neighbour $x''$ of the
far cone.

Start now at $x''$, undo its attachment and follow the image
of the tail from $c$ to $p$ on the far side at level $r+1$,
using \eqref{C:nested}. Resume the original path after the first
crossing. This avoids $D$ and has one fewer crossing. Each
new bound depends only on the preceding length and level, and
each step consumes one crossing. In fact, if $b$ pairs of crossings
were removed by backtracking and $c$ crossings remained, then
$2b+c\le s$, so at most $b+c\le s$ level increases are needed
in all. The triangle inequality proves the assertion.
\end{proof}

\begin{proof}[Completion of the proof of Theorem~\ref{C:main}]
Every ordinary vertex in $Y$ has finite degree. For a given
entrance at a collapsed vertex the lifting bound and
Lemma~\ref{C:exit} give only finitely many exits in a simple
circuit of length $n$, since an ordinary ball in $G$ is finite
and each ordinary neighbour has only one spoke to that vertex.
This proves fineness.

The graph $Y$ is connected and hyperbolic. Its edges form
finitely many $G$-orbits and have trivial stabilizers. Indeed
each has an ordinary endpoint with trivial stabilizer, and an
inversion would give torsion. The group $G$ is torsion-free by
its action on $T$. The stabilizer of the vertex obtained from
$S_D$ is $N_G(D)=D$. These are exactly the infinite vertex
stabilizers. Bowditch's definition \cite{Bow,MPW} now gives
the theorem.
\end{proof}

\section{Proof of the main results}\label{F:last}

\subsection{The induction}
\begin{proof}[Proof of Theorem~\ref{I:ma}]
Apply the one-relator hierarchy theorem of Linton
\cite[Theorem 4.13 and Remark 4.14]{OL}. It gives a finite
sequence
\[
                 G=G_0\ge G_1\ge\cdots\ge G_d
\]
in which $G_i$ is an HNN extension of $G_{i+1}$ identifying
the groups of two connected Magnus subgraphs of the same
one-relator complex for $G_{i+1}$.
All the groups embed in $G$ and hence are torsion-free.
We may stop at a free group, since the finite cyclic group
at the end of the construction must be trivial. As explained in Section~\ref{G:sec:localstatement}, each
associated subgroup is a Magnus subgroup for a suitable choice of
basis. We may choose these bases separately.

A free group contains no Baumslag--Solitar subgroup by
Lemma~\ref{E:necessary} applied to the empty peripheral structure.
This proves the assertion at the last level. Suppose it holds
at $H=G_{i+1}$ and put $L=G_i$. We verify the hypotheses of
Theorem~\ref{C:main} for $L$. The groups $L$ and $H$ are
one-relator groups, with the usual convention at a free level.
The results of Part II apply, since their assumption of relative
hyperbolicity is at $H$ alone. Inverting the stable letter
gives the convention of \eqref{R:split}.

\begin{enumerate}
\item[(i)] By induction $H$ is hyperbolic relative to $\ORM(H)$
with finitely many classes. Theorem~\ref{H:g:main}(3) gives
relative quasiconvexity of the associated subgroups $A,B$ for
this structure.
\item[(ii)] For each $D\in\ORM(L)$, Lemma~\ref{R:tree} gives a
nonempty subtree $T_D$. By Theorem~\ref{R:positive} its quotient
by $D$ is a finite connected graph carrying $D$ with finitely
many rays attached. The finite part contains all marked vertices.
The same theorem gives finite generation of $D$ and finiteness
of the classes with a marked vertex. For the others the quotient
is an unmarked circuit. Corollary~\ref{U:cor:F} applies by (i)
and shows that these classes too are finite in number.
\item[(iii)] Finite generation of $D\cap A$ follows from
Theorem~\ref{H:main}.
\item[(iv)] By Theorem~\ref{H:g:main}(1), $D\cap H$ is relatively
quasiconvex in $(H,\ORM(H))$.
\end{enumerate}

Theorem~\ref{C:main} gives relative hyperbolicity of $L$ with
respect to $\ORM(L)$. This completes the induction.
Lemma~\ref{E:necessary} proves universality.
\end{proof}

\subsection{Magnus subgroups}
\begin{proof}[Proof of Theorem~\ref{I:mb}]
Fix a relatively hyperbolic structure $\mathcal B$ on $G$ and
a presentation $G=F/\langle\!\langle w\rangle\!\rangle_F$ for
which $U$ is a Magnus subgroup. In a free group every finitely
generated subgroup is undistorted and hence relatively quasiconvex
for $\mathcal B$ by \cite[Theorem 1.5]{Hr}. Suppose $G$ is
nonfree. By the one-relator torsion theorem $w$ is not a proper
power. If $\pi(w)>2$, then \cite[Theorem 1.3]{LW}
and \cite[Theorem 7.2]{OL} give hyperbolicity,
and \cite[Theorem 4.7]{LinHyp} gives quasiconvexity of $U$.
Again use undistortion and \cite[Theorem 1.5]{Hr}.

Let $\pi(w)=2$ and let $P$ be the $w$-subgroup.
Theorem~\ref{G:geo-main} makes $G$ hyperbolic relative to $P$
and $U$ relatively quasiconvex for this structure, with
$U\cap gPg^{-1}$ cyclic or trivial for every $g\in G$.
Each infinite cyclic intersection is either parabolic for
$\mathcal B$ or undistorted in $G$ and hence in $gPg^{-1}$.
Apply Lemma~\ref{H:g:change} with $\mathcal W=\{P\}$. This also
covers $P=G$.
\end{proof}

\subsection{The CSA case}
\begin{proof}[Proof of Theorem~\ref{I:mc}]
Let $G$ be CSA. For every maximal abelian subgroup $D$ of $G$
and $1\ne a\in D$, malnormality gives $C_G(a)=D$. Distinct
maximal abelian subgroups therefore meet trivially. Every
Baumslag--Solitar subgroup is abelian. Indeed, if $sb^ms^{-1}=b^n$
with $b\ne1$ and $mn\ne0$, the maximal abelian subgroup containing
$b$ meets its conjugate by $s$ nontrivially, and so contains $s$.

Consequently the maximal abelian subgroups containing a copy of
$\ORZ^2$ form a malnormal family carrying all the Baumslag--Solitar
subgroups. Conversely every malnormal subgroup containing a copy
of $\ORZ^2$ contains its centralizer and hence the maximal abelian
subgroup containing it. This identifies $\ORM(G)$ with the indicated
family. By Theorem~\ref{I:ma} its members are finitely generated
free abelian groups and $G$ is hyperbolic relative to them.
A maximal abelian subgroup containing a loxodromic element is
cyclic by \cite[Theorem 4.3]{OE}. If it contains a nonidentity
parabolic element, it coincides with the corresponding member of
$\ORM(G)$ by malnormality. Thus every maximal noncyclic abelian
subgroup has been accounted for.

Let $U$ be a Magnus subgroup. By Theorem~\ref{I:mb} it is relatively
quasiconvex. Its intersections with the peripheral subgroups are
undistorted in those subgroups, since every subgroup of a finitely
generated free abelian group is undistorted. Apply the last assertion
of Lemma~\ref{H:g:change} with the same family in both places.
\end{proof}

\subsection{Two consequences}
\begin{cor}[Gersten's conjecture]\label{F:gersten}
A finitely generated one-relator group is hyperbolic if and
only if it contains no Baumslag--Solitar subgroup.
\end{cor}
\begin{proof}
In a hyperbolic group the commensurator of an infinite cyclic
subgroup is virtually cyclic \cite[Theorem 4.3]{OE}. Indeed a
loxodromic element has positive stable length, so commensurating
its cyclic group requires conjugating two powers with equal
absolute exponents. A Baumslag--Solitar group is torsion-free
and noncyclic, and commensurates the cyclic group generated by
its base generator. This proves necessity. Conversely the
torsion-free case follows from Theorem~\ref{I:ma} with the empty
family. In the case of torsion the spelling theorem of Newman
\cite[Theorem 3]{Newman} gives a Dehn presentation and hence
hyperbolicity.
\end{proof}

Equivalently, it suffices to exclude the groups $\ORBS(1,n)$
for $n\ne0$. In fact, if $|m|,|n|>1$, the elements $b^n$ and
$b s b s^{-1}$ in $\ORBS(m,n)$ commute. The second is a translation
in the Bass--Serre tree by the cyclically reduced normal form,
whereas $b^n$ is elliptic of infinite order. They generate a copy
of $\ORZ^2$. If $|m|=1$ or $|n|=1$, changing signs and interchanging
the two sides gives a group of the indicated form.

\begin{cor}\label{F:classify}
Let $G$ be a finitely generated torsion-free one-relator group.
A conjugation-invariant family $\ORPP$ of infinite subgroups of
$G$ is a relatively hyperbolic structure on $G$ if and only if
the following conditions hold.
\begin{enumerate}
\item The family $\ORPP$ is malnormal and has finitely many
conjugacy classes.
\item It carries every Baumslag--Solitar subgroup of $G$.
\item Every member of $\ORPP$ is relatively quasiconvex in
$(G,\ORM(G))$.
\end{enumerate}
\end{cor}
\begin{proof}
Theorem~\ref{I:ma} gives the universal relatively hyperbolic
structure. Under the first condition the second is equivalent
to carrying $\ORM(G)$. Since $G$ is torsion-free, almost malnormality
and malnormality agree for families of infinite subgroups. The
assertion now follows from the characterization of Matsuda,
Oguni and Yamagata \cite[Proposition 4.2]{MOY}.
\end{proof}

\paragraph{Acknowledgment.} We used Chat GPT 6 Pro to explore examples and proof strategies, check arguments and references, and revise
the exposition. The content of the paper was carefully checked by the authors
and the authors carry the full responsibility for the content of the paper. 


\begingroup
\small
\begin{thebibliography}{99}
\setlength{\itemsep}{3pt plus 1pt minus 1pt}
\bibitem{AHO} C.~Abbott, D.~Hume and D.~Osin, \href{https://arxiv.org/abs/1703.03010}{Extending group actions on metric spaces}, arXiv:1703.03010.
\bibitem{Agol} I.~Agol, \href{https://arxiv.org/abs/0804.0043}{The minimal volume orientable hyperbolic 2-cusped 3-manifolds}, Proc. Amer. Math. Soc. \textbf{138} (2010), 3723--3732.
\bibitem{BW} H.~Bigdely and D.~T.~Wise, \href{https://arxiv.org/abs/1211.1993}{Quasiconvexity and relatively hyperbolic groups that split}, arXiv:1211.1993.
\bibitem{Bow} B.~H.~Bowditch, \href{https://bhbowditch.com/papers/bhb-relhyp.pdf}{Relatively hyperbolic groups}, Internat. J. Algebra Comput. \textbf{22} (2012), 1250016.
\bibitem{Brown} K.~S.~Brown, \emph{Cohomology of Groups}, Graduate Texts in Mathematics, vol.~87, Springer, 1982.
\bibitem{CL} C.~H.~Cashen and G.~Levitt, \href{https://www.mat.univie.ac.at/~cashen/fibrations.pdf}{Mapping tori of free group automorphisms, and the Bieri--Neumann--Strebel invariant of graphs of groups}, J. Group Theory \textbf{19} (2016), 191--216.
\bibitem{Collins} D.~J.~Collins, \href{https://arxiv.org/abs/0904.1358}{Intersections of conjugates of Magnus subgroups of one-relator groups}, Geom. Topol. Monogr. \textbf{14} (2008), 135--171.
\bibitem{DK} F.~Dahmani and S.~Krishna M.~S., \href{https://ems.press/content/serial-article-files/30203}{Relative hyperbolicity of hyperbolic-by-cyclic groups}, Groups Geom. Dyn. \textbf{17} (2023), 403--426.
\bibitem{DS} C.~Dru\c tu and M.~Sapir, \href{https://arxiv.org/abs/math/0405030}{Tree-graded spaces and asymptotic cones of groups}, Topology \textbf{44} (2005), 959--1058.
\bibitem{FH} M.~Feighn and M.~Handel, \href{https://ems.press/content/serial-article-files/29889}{Algorithmic constructions of relative train track maps and CTs}, Groups Geom. Dyn. \textbf{12} (2018), 1159--1238.
\bibitem{Gr} J.~Gr\"ater, \href{https://arxiv.org/abs/1910.07021}{Free division rings of fractions of crossed products}, arXiv:1910.07021.
\bibitem{Hr} G.~C.~Hruska, \href{https://arxiv.org/abs/0801.4596}{Relative hyperbolicity and relative quasiconvexity for countable groups}, Algebr. Geom. Topol. \textbf{10} (2010), 1807--1856.
\bibitem{HW} G.~C.~Hruska and D.~T.~Wise, \href{https://msp.org/gt/2009/13-4/gt-v13-n4-p03-p.pdf}{Packing subgroups in relatively hyperbolic groups}, Geom. Topol. \textbf{13} (2009), 1945--1988.
\bibitem{JZL} A.~Jaikin-Zapirain and M.~Linton, \href{https://andreijaikin.wordpress.com/wp-content/uploads/2025/02/coherence_accepted_version.pdf}{On the coherence of one-relator groups and their group algebras}, Ann. of Math. (2) \textbf{201} (2025), 909--959.
\bibitem{JZLA} A.~Jaikin-Zapirain and D.~L\'opez-\'Alvarez, \href{https://arxiv.org/abs/1810.12135}{The strong Atiyah and L\"uck approximation conjectures for one-relator groups}, Math. Ann. \textbf{376} (2020), 1741--1793.
\bibitem{KR} I.~Kapovich and K.~Rafi, \href{https://arxiv.org/abs/1206.3626}{On hyperbolicity of free splitting and free factor complexes}, arXiv:1206.3626.
\bibitem{KS} M.~Kapovich and P.~Sardar, \href{https://www.math.ucdavis.edu/~kapovich/EPR/trees.pdf}{Trees of hyperbolic spaces}, Mathematical Surveys and Monographs, vol.~282, Amer. Math. Soc., 2024. We use the numbering of the linked version, Chapter~2.
\bibitem{KM} O.~Kharlampovich and A.~Miasnikov, \href{https://arxiv.org/abs/2610.25305}{Model theory and algorithms for one-relator groups}, arXiv:2610.25305.
\bibitem{OL} M.~Linton, \href{https://arxiv.org/abs/2202.11324v3}{One-relator hierarchies}, Duke Math. J. \textbf{174} (2025), 747--802. We use the numbering of arXiv:2202.11324v3.
\bibitem{LinHyp} M.~Linton, \href{https://doi.org/10.4153/S0008414X24000427}{Hyperbolic one-relator groups}, Canad. J. Math. \textbf{78} (2026), 35--61.
\bibitem{LW} L.~Louder and H.~Wilton, \href{https://arxiv.org/abs/1803.02671}{Negative immersions for one-relator groups}, Duke Math. J. \textbf{171} (2022), 547--594.
\bibitem{ULW} L.~Louder and H.~Wilton, \href{https://doi.org/10.1007/s00222-024-01246-4}{Uniform negative immersions and the coherence of one-relator groups}, Invent. Math. \textbf{236} (2024), 673--712, Sections 2--4 and 6.
\bibitem{Luck} W.~L\"uck, \emph{$L^2$-Invariants. Theory and Applications to Geometry and $K$-Theory}, Ergebnisse der Mathematik, 3rd series, vol.~44, Springer, 2002.
\bibitem{LS} R.~C.~Lyndon and P.~E.~Schupp, \emph{Combinatorial Group Theory}, Ergebnisse der Mathematik, vol.~89, Springer, 1977.
\bibitem{MPW} E.~Mart\'inez-Pedroza and D.~T.~Wise, \href{https://arxiv.org/abs/1009.3532}{Relative quasiconvexity using fine hyperbolic graphs}, Algebr. Geom. Topol. \textbf{11} (2011), 477--501.
\bibitem{MOY} Y.~Matsuda, S.-i.~Oguni and S.~Yamagata, \href{https://arxiv.org/abs/1106.5288}{The universal relatively hyperbolic structure on a group and relative quasiconvexity for subgroups}, RIMS K\^oky\^uroku Bessatsu \textbf{B48} (2014), 73--93.
\bibitem{Mut} J.~P.~Mutanguha, \href{https://arxiv.org/abs/1809.04761v2}{Hyperbolic immersions of free groups}, arXiv:1809.04761v2.
\bibitem{Newman} B.~B.~Newman, \href{https://doi.org/10.1090/S0002-9904-1968-12012-9}{Some results on one-relator groups}, Bull. Amer. Math. Soc. \textbf{74} (1968), 568--571.
\bibitem{NT} H.-A.~Nguyen and A.~T.~Tran, \href{https://nyjm.albany.edu/j/2019/25-51v.pdf}{Twisted Alexander polynomials of twisted Whitehead links}, New York J. Math. \textbf{25} (2019), 1240--1258.
\bibitem{OAI} OpenAI, \href{https://github.com/openai/math/tree/main/preprints/Baumslag-Solitar-free-one-relator-groups-are-hyperbolic-September-25-2026}{Baumslag--Solitar-free one-relator groups are hyperbolic}, preprint, 25 September 2026.
\bibitem{OE} D.~V.~Osin, \href{https://arxiv.org/abs/math/0404118}{Elementary subgroups of relatively hyperbolic groups and bounded generation}, Internat. J. Algebra Comput. \textbf{16} (2006), 99--118.
\bibitem{Osin} D.~V.~Osin, \href{https://arxiv.org/abs/math/0404040}{Relatively hyperbolic groups. Intrinsic geometry, algebraic properties, and algorithmic problems}, Mem. Amer. Math. Soc. \textbf{179} (2006), no.~843.
\bibitem{Yang} W.-Y.~Yang, \href{https://arxiv.org/abs/1101.2990}{Peripheral structures of relatively hyperbolic groups}, arXiv:1101.2990.
\end{thebibliography}
\endgroup
\end{document}